\documentclass[11pt]{article}
\usepackage[T1]{fontenc}
\usepackage{lmodern,amsmath,amssymb,booktabs,xcolor,array,amsthm}
\usepackage[letterpaper,margin=.93in,headheight=16pt,footskip=28pt]{geometry}
\usepackage{fancyhdr}
\usepackage[hypertexnames=false,hidelinks]{hyperref}

\hypersetup{bookmarksdepth=1,pdftitle={On the number of solutions of cubic and quartic Thue equations F(x,y)=1},pdfauthor={David V. Chudnovsky and Gregory V. Chudnovsky}}
\definecolor{ink}{HTML}{114B5C}
\newcommand{\sub}[1]{\par\smallskip\textbf{#1.}\enspace}
\newcommand{\GL}{\mathrm{GL}}\newcommand{\D}{\Delta}
\newcommand{\start}[1]{\section{#1}}
\newcommand{\fref}[1]{\par\small\textit{#1}\par\normalsize}
\renewcommand{\arraystretch}{1.14}

\allowdisplaybreaks[1]
\newcommand{\Q}{\mathbb Q}\newcommand{\Z}{\mathbb Z}
\newcommand{\R}{\mathbb R}\newcommand{\e}{\mathrm{e}}
\newcommand{\ord}{\operatorname{ord}}\newcommand{\disc}{\operatorname{disc}}
\newcommand{\Tr}{\operatorname{Tr}}
\newcommand{\asinh}{\operatorname{arsinh}}\newcommand{\dist}{\operatorname{dist}}
\newcommand{\N}{\operatorname{Norm}}

\newcommand{\linehead}[1]{\par\smallskip{\bfseries #1}\quad}
\DeclareMathSizes{10.95}{10.95}{8}{8}
\DeclareMathSizes{10}{10}{8}{8}

\newcommand{\avg}{\operatorname{avg}}

\newcommand{\lh}[1]{\par\smallskip{\bfseries #1}\quad}

\newcommand{\HH}{\mathcal H}

\newcommand{\habs}{\mathrm h}
\newcommand{\LL}{\mathcal L}
\newcommand{\dd}{\mathrm d}

\newcommand{\vp}{\nu_p}

\makeatletter
\renewcommand*{\l@section}[2]{\addpenalty{\@secpenalty}\addvspace{.32em plus .1em}{\bfseries\@dottedtocline{1}{0em}{3.35em}{#1}{#2}}}
\makeatother
\newcommand{\file}[1]{\texttt{\detokenize{#1}}}
\newcommand{\headfive}[1]{\par\medskip\noindent\textbf{#1.}\enspace}
\newtheorem*{fivethm}{Finite exclusion}
\begin{document}
\thispagestyle{plain}
\begingroup
\setlength{\parskip}{.24em}
\begin{center}
{\LARGE\bfseries On the number of solutions of cubic and quartic\\[4pt]
Thue equations $F(x,y)=1$\par}
\medskip{\large\scshape David V. Chudnovsky and Gregory V. Chudnovsky\par}
\smallskip 24 December 2026
\end{center}
\begin{quotation}\small
\noindent\textbf{Abstract.} Let $F$ be an irreducible integral binary cubic form of discriminant $D>0$.
Using a single-band spectral height inequality and finite computations, we
prove that $F(x,y)=1$ has at most five integral solutions for $D>361$.
For $0<D\leq10^{10}$ we find $356$ classes under $\mathrm{GL}_2(\mathbb Z)$
with exactly five solutions. Seven lie outside three explicit families.
Using the same spectral inequality, we show that for all sufficiently large $D$,
every class with exactly five solutions has a representative in one of these families.
\par\noindent We also apply the spectral inequality to irreducible integral binary quartics.
For sufficiently large $|D|$, the sharp bounds for the number of solutions of
$|F(x,y)|=1$ up to simultaneous change of sign are six for four real roots
and four for two real roots.
\end{quotation}
\medskip{\large\bfseries Introduction\par}\smallskip
The cubic equation $x^3-2x^2y-5xy^2-y^3=1$ has the six integral solutions
\[
 (1,0),\quad (0,-1),\quad(-1,1),\quad(-7,-2),\quad(-2,9),\quad(9,-7).
\]
Its discriminant is $361$. Can a cubic of larger discriminant represent
$1$ six times? Which cubics represent $1$ exactly five times?

Let $F$ be an irreducible integral binary cubic form of discriminant $D$. Let $N_F$ count the integral pairs $(x,y)$ with $F(x,y)=1$. We identify forms under $\GL_2(\Z)$.
For $D<0$, Delone and Nagell independently proved $N_F\le5$, with equality
only for the class of $X^3-XY^2-Y^3$ of discriminant $-23$
[Ben, Theorem~1.3]. Henceforth in the cubic part we assume $D>0$.
The conjecture of Nagell, refined by Peth\H{o} [Pe] and
Lippok [Li], singles out just five classes with $N_F\ge6$
[Ben, Conjecture~1.7], [BG, p.~390].

Two recent papers on this question are the starting point for the present
work. In \href{https://arxiv.org/abs/2612.29186v1}{[Eight]} the second author proved the bound five for all sufficiently
large $D$ using the integer $abc$ inequality, and, independently of $abc$,
the bound eight with one exception. In our joint paper \href{https://arxiv.org/abs/2612.33537v1}{[S]} we brought eight down to six,
with the same exception at $D=49$. The example above shows why the next step must
take account of further exceptional forms.

\linehead{Theorem 1.}
\emph{Under the single-band comparison [J] used in C.E and the finite computations of Part~C and L2,
\[
                          N_F\le5\qquad(D>361).
\]
For $D>0$ the complete list of classes with more than five solutions
is as follows.}
\begin{center}
\renewcommand{\arraystretch}{1.05}\begin{tabular}{rcr}
\toprule
$D$ & Coefficients of $X^3,X^2Y,XY^2,Y^3$ & $N_F$\\
\midrule
49  & $(1,1,-2,-1)$ & 9\\
81  & $(1,0,-3,-1)$ & 6\\
229 & $(1,0,-4,-1)$ & 6\\
257 & $(1,2,-3,-1)$ & 6\\
361 & $(1,-2,-5,-1)$ & 6\\
\bottomrule
\end{tabular}
\end{center}
See page~3 for the proof strategy, L2 for $D\le361$ and page~5 for quartics.
Theorem~1 uses no radical estimate from Part~T.
\endgroup

\clearpage
\section*{When are there exactly five solutions?}
For an infinite family it can be easy to write down five solutions and
difficult to show that the list is complete. Consider
\[
                     E_t(X,Y)=X^3-t^2XY^2-Y^3.
\]
After changing the sign of $Y$, this is Wakabayashi's equation [Wa].
He proved completeness for $|t|\ge1.35\cdot10^{14}$. Bennett and
Ghadermarzi [BG, p.~401] discussed the remaining range.

\linehead{Corollary of Theorem 1.}
\emph{Under the same hypotheses, for every integer $t$ with $|t|\ge3$,
the solutions of $E_t(x,y)=1$ are precisely}
\[
           (1,0),\quad(0,-1),\quad(t,-1),\quad(-t,-1),\quad(1,-t^2).
\]
Indeed, neither $1$ nor $-1$ is a root of $X^3-t^2X-1$, so the form
is irreducible. Its discriminant is $4t^6-27\ge2889$. The displayed
pairs are distinct and satisfy the equation. Theorem~1 excludes a sixth.
The restriction is sharp, since $E_2$ is the row at $229$.
The exceptional class of negative discriminant on page~1 is $E_1$.
Its five solutions are $(1,0),(0,-1),(1,-1),(-1,-1),(4,3)$.

\linehead{Three families.}
The other two families in [BG] are
\[
 C_t=X(X-Y)(X-tY)+Y^3,\qquad
 B_r=X(X-rY)(X-(r^4-2r)Y)+Y^3 .
\]
All parameters are integers. Ljunggren [Lj, p.~1] exhibited five solutions
for $C_t$ with the variables interchanged. Mignotte [Mi] proved
completeness for $t\ge5$. Wakabayashi [Wa, p.~285] credits Peth\H{o}
with listing both $C_t$ and $E_t$. The family $B_r$ occurs in Ziegler's
work over function fields [Zi]. Bennett and Ghadermarzi
[BG, Theorem~1.2] solved it over the integers.

\linehead{Theorem 2 (finite census).}
\emph{Under (P), the estimate (H1) of C.E and the finite computations of L and N,
exactly $356$ classes with $0<D\le10^{10}$ have $N_F=5$.}
\begin{center}
\begin{tabular}{@{}lcr@{}}
\toprule
Representatives & Parameters & Classes\\
\midrule
$C_t$ & $5\le t\le315$ &311\\
$E_t$ & $3\le t\le36$ &34\\
$B_r$ & $r=\pm2,\pm3$ &4\\
Outside the three families & &7\\
\bottomrule
\end{tabular}
\end{center}
We call a class with $N_F=5$ outside these families \emph{sporadic}.
The seven sporadic discriminants in this range are
\[
       148,\quad473,\quad1345,\quad108729,\quad783689,\quad1257849,\quad743043109.
\]
Only the first lies below $361$. Bennett [Ben, p.~1531] listed seven
classes outside the \emph{first two} families through $10^6$.
He credits Peth\H{o} with five of these classes and Lippok with
$108729$, and describes $783689$ as apparently new.
Two of his seven are $B_2$ and $B_{-2}$, at $62501$ and $810661$.
The substitutions are in L5. The table in [BG, p.~401] adds $1257849$
and still lists $810661$ separately. The last class above occurs in
[Eight, Section~17.2].

\clearpage
\section*{Why six is harder to exclude than seven}
The three real linear factors of $F$ divide the solutions into three
types. After the normalization in C1, the factor of smallest absolute
value determines the type. Seven solutions force three of one type.
That triple was central to [S]. With six solutions we may have just
two of each type. There is then no triple to which we can apply the
same argument.

\linehead{Two estimates.}
Call a solution $S=(x,y)$ a \emph{mark}. Put
\[
   P(S)=H_F(S)=-\tfrac14\det F''(S),\qquad \rho=\tfrac16\log D .
\]
All logarithms are natural. The normalized factors $\lambda_i$ of C1 have sum zero and product one at a mark. Its \emph{log point} $U(S)=(\log|\lambda_i(S)|)_{i=1}^3$ therefore lies in the plane $\sum U_i=0$. On each type we order the marks by increasing $t=-\tfrac12\min_i U_i(S)$. Then $P(S)=\e^{2\rho}(\e^{2t}+\e^{-4t})$.
The paired-solution estimate of [S], proved again in C.A, bounds the
earlier of two marks on the same type, however far away the later one
may be. If their parameters are $s\le T$, then
\[
                         s<3\rho+1.736. \tag{P}
\]
To control the last mark on each type we use a different argument.
Appendix C.E proves, for \emph{each} mark separately,
\[
                   \log P(S)<18.227\log D+96. \tag{H}
\]
The finite exclusion needs only the weaker inequality
\[
                   \log P(S)<18.227\log D+107.6. \tag{H1}
\]
Since $2\rho+2t<\log P(S)$, (H) gives $t<53.681\rho+48$, whereas
(H1) gives $t<53.681\rho+53.8$. Both put the mark in the region
$t<54(\rho+1)$ used in the computation.

\linehead{Dependencies of Theorem 1.}
Put $D_*=\lfloor\e^{21}\rfloor=1\,318\,815\,734$. The two ranges meet
at consecutive integers. Here is how the proof uses the estimates.
\begin{center}\small
\begin{tabular}{@{}p{.218\linewidth}@{\hspace{.022\linewidth}}p{.756\linewidth}@{}}
\toprule
Step & Argument\\
\midrule
{[J]} and C.E &
OpenAI's spectral inequality on $[1/4,1)$ and its cyclic comparison
are formalized in Lean. We verify their hypotheses for the cubic data on
paper. This gives (H) before any six solutions are chosen.\\[4pt]
C3 and C.C\newline $361<D\le D_*$ &
In the reduced coordinates of C3 call a mark \emph{short} if $|y|\le42\,000$. From six marks delete the last on each occupied type. By (P) at least three short marks remain. By (H1) all six have $|y|\le2^{347}$. The search completes the list for every form with at least three short marks. None has six.\\[4pt]
C2 and C4--C6\newline $D>D_*$ &
In the region above, the only possible distributions of six or more marks
are $(2,2,2)$, $(3,2,1)$ and $(3,2,2)$ up to order. C2 selects six even
in the last case. Differences of the log points lie in a rank-two lattice. With three pairs, the three lines joining the two points of each type may concur.\\[4pt]
C7, C8 and C.B &
The searches require complete candidate generation and correct execution. C7.1 rechecks all unresolved rows of C4 and all oriented rows of C6 before angular trimming. It relies on the first pass in C4, the signed search in C5 and the generation of all orientations.\\[4pt]
L2, $0<D\le361$ &
Enumeration, completion using (H1), and changes of integral basis
give the five exceptional classes.\\
\bottomrule
\end{tabular}
\end{center}

\clearpage
\section*{Could there be an eighth sporadic class?}
The same deletion that leaves at least three short marks out of six
may leave only two out of five. To count the cases of equality we
therefore retained a second list of reduced presentations with exactly two short marks. A presentation here is a coefficient tuple before identification under changes of basis. Parts L and N use (P) and (H1) to complete
the census. They do not use the upper exclusion in C4--C8.

Beyond $10^{10}$ we have partial information. For two marks let
$d(S,T)=|\det(S,T)|$. A pair with $d=1$ is a basis of $\Z^2$.
We call such a pair an \emph{edge}. For five marks write $d_1\le\cdots\le d_{10}$ for the ten values of $d(S,T)$, one per unordered pair. Distinct pairs may share a mark.
\begin{center}\small
\begin{tabular}{@{}lll@{}}
\toprule
Range of $D$ & Additional hypothesis & Classes with five solutions\\
\midrule
$0<D\le D_*$ & None & $221$, including seven sporadic\\
$D_*<D\le10^{10}$ & None & $135$, all in the families\\
$10^{10}<D\le10^{12}$ & One edge or two pairs with $d\le200$ & $729$, all in the families\\
$10^{12}<D\le10^{18}$ & At least two edges & Only family members\\
\bottomrule
\end{tabular}
\end{center}
Only the first two rows are unrestricted. The last uses (H1) and
the separate enumeration in N12 for exactly five marks.
A new sporadic class in $10^{10}<D\le10^{12}$ would have
$d_1\ge2$ and $d_2\ge201$. Part H then gives
\[
                  \max_S P(S)>D^{13/6},\qquad d_{10}>D^{13/12}.
\]
These conditions leave room for a further class.

\linehead{Theorem 3 (eventual structure).}
\emph{Fix $K>0$. For all sufficiently large $D$, at most five solutions
satisfy $P(S)\le D^K$. If five do, $F$ is equivalent to a member of
one of the three families.}

The proof of Theorem~3 in Part E uses L7 on collinearity, the theorem on
integral points on curves [ABP] and the exact calculations of E11--E12.
It is independent of (P), (H), [J] and the finite exclusion of Part~C.
We ask what could persist along an infinite sequence of
inequivalent forms. If three logarithmic points are collinear, L7
reduces the problem to the pencil $P_m=X^3-mXY^2-Y^3$. Otherwise the four differences
from one of the five points lie in a lattice of rank two. The height
bound lets us pass to a subsequence on which two independent integral
relations are fixed. Their multiplicative versions lead to curves.
The behaviour at infinity restricts the possible families.

The threshold in Theorem~3 is ineffective. To include \emph{all} solutions
we invoke (H). For $\log D>21$ it gives $P(S)\le D^{23}$, since
$18.227+96/21<23$. Thus under (H) the three families account for
all forms of sufficiently large discriminant having five solutions.

One consequence illustrates the difference between exhibiting solutions
and classifying them. For $X^3-mXY^2-Y^3=1$, a square $m=t^2\ge9$
gives the five solutions on page~2. Part E proves a converse under (H).
For all sufficiently large positive integers $m$, five or more solutions
force $m$ to be a square. The examples $m=5,7$ show why a qualification
on $m$ is necessary.

\linehead{An effective bound by a separate argument.}
Part T gives an explicit but astronomically large $D_{\mathrm T}$ above
which five solutions force membership in one of the three families.
It uses the effective radical estimate (A) of T10, obtained from OpenAI's
Lean theorem \texttt{log\_radical\_bound} in the snapshot labelled
\texttt{0a7d702} [R]. Neither Theorem~1 nor Theorem~3 requires (A).
An exhaustive search up to $D_{\mathrm T}$ is out of reach.
Whether an eighth sporadic class exists remains open here.

\clearpage
\section*{Quartic equations}
For an irreducible integral binary quartic $F$, a solution of $|F(x,y)|=1$
is a primitive \emph{column} $v=(x,y)^t$. Its \emph{direction} is the line
through $0$ and $v$. The only primitive columns on this line are $v$ and
$-v$. Thus $b$ directions give at most $2b$ solutions of $F(x,y)=1$.

For sufficiently large $|D|$, Akhtari [Ak, Theorem~1.1] gives bounds
of $26$, $14$ and $6$ directions for four, two and no real roots, respectively.
With no real roots, [C, Theorem~2(a)] gives at most four for every $D$,
with equality in just two classes up to sign, of discriminants $117$ and $144$.

For every integer $t\ge2$,
\[
           X^4-t^2X^2Y^2+Y^4
\]
takes the value $1$ in the six directions
\[
           (1,0),\quad (0,1),\quad(\pm t,1),\quad(1,\pm t).
\]
Its discriminant is $16(t^4-4)^2$. Thus six directions persist for
arbitrarily large discriminants. The examples in F1 give four directions
with two real roots and three with none, again with $F(x,y)=+1$.

\linehead{Quartic bounds.}
Write $d=\log|D|$. The last two columns give sufficient ranges. The last column assumes the two-level spectral comparison and local rules of Q3 (Input S). The examples show that the bounds are sharp for arbitrarily large $|D|$.
\begin{center}\small
\begin{tabular}{@{}cccc@{}}
\toprule
Real roots & Directions at most & Main result & Assuming Input S\\
\midrule
4&6&$d\ge21000$&$d\ge7400$\\
2&4&$d\ge3500$&$d\ge1000$\\
0&3&$|D|>144$ \ \textnormal{[C, Theorem 2(a)]}& ---\\
\bottomrule
\end{tabular}
\end{center}

For the first two rows we average over the 24 ordered triples of distinct
root indices, with repetitions of $J$ counted. For each $J\ne1$ we first
sum over 24 auxiliary points above $J$ (QS1--QS2). We deduce the counts
by geometry, without a finite enumeration.

\linehead{Conditional refinement.}
The last column uses Input S for each relevant nonrational auxiliary point
and the finite calculations of Q and QM. For two real roots, Q13--Q14
give (16) of QM9 for each column. For $d\ge1000$, Q36 gives a separate
sufficient condition, namely that the logarithmic diameter be at most $16.7d$.
The diameter is the largest difference in $\log|L_i|$ between two solution directions,
maximized over the linear factors $L_i$ of $F$. Both height arguments
use the local derivative estimates of C.E.

\linehead{Guide to the proofs.}
For cubics see C1 and C.A for (P), C.E for (H), C3 and C.C for the lower
range, and C2, C4--C8 and C.B for the upper range. L2, L5 and N1--N3
give the $356$ classes. L3 and L6 give the alternative completion using
[S]. For Theorem~3 read L7 and E, including the polynomial version in
E16. Parts N, T and H give the extensions on page~4. For quartics see
F1 and Q1 for examples, QS for the main bounds, and Q1--Q14 followed
by Q15--Q35 (four real roots) or Q36 and QM (two) for the refinement.
Equation numbers are local to each part.

\linehead{Computations and Lean.}
The ancillary files include programs, data and replay instructions
(\file{anc/README.txt}), together with Lean sources and compilation records.
The cubic and main quartic bounds use the single-band comparison [J]
and its Lean specializations in C.E and QS. We verify their hypotheses
on paper. The two-level comparison discussed in [H] and [A] enters
only in the refinement as Input S, which these Lean checks do not establish.

\clearpage\begingroup\small\setlength{\parskip}{0pt}\tableofcontents\endgroup

\clearpage\setcounter{section}{0}\renewcommand{\thesection}{C\arabic{section}}
\phantomsection\addcontentsline{toc}{part}{C / Six marks on a cubic}{\Large\bfseries C\quad Six marks on a cubic\par}\medskip\hrule\medskip
\setcounter{equation}{0}\begin{fivethm}
Let $F\in\Z[X,Y]$ be an irreducible binary cubic with discriminant
$D>361$. Write $P(S)=H_F(S)=-\det F''(S)/4$ and $\rho=(\log D)/6$.
Subject to the two finite inputs specified below, there cannot be
six distinct signed integral columns $S$
with
\[
             F(S)=1,\qquad \log P(S)<18.227\log D+107.6. \tag{H1}
\]
\end{fivethm}
The finite inputs are complete retention and correct completion of
the lower lists of reduced presentations with at least three distinct short marks ($|y|\le42\,000$), and faithful execution of
the upper-range generation and rejection tests in the launch packet R1a identified in C8. Below we give the
mathematical reductions and the precise records underlying these inputs.
Appendix~\ref{five:pair} proves the paired-start estimate (P). Only the optional alternative proof of the
lower tail uses the uniform height theorem (U).

\headfive{Consequence for all solutions}
Appendix~\ref{cubic:singleband} proves (H1) for every mark using
OpenAI's single-band spectral theorem. Thus under the two finite
inputs above, $N_F\le5$. All logarithms are natural unless indicated
otherwise.

\section{Normalization and inputs}
A mark is a solution of $F=1$. It is primitive, and two distinct marks
cannot be proportional, since the real cube map is injective. Make any
mark the first column of a unimodular basis. In this basis
$F=\N(X+Y\beta)$ with $\beta$ an algebraic integer of degree three and
$\disc\Z[\beta]=D$. In cyclic order put
\[
 \delta_i=\beta_j-\beta_k,\quad w_0^3=\prod_i\delta_i,\quad
 \lambda_i=\delta_i(X+Y\beta_i)/w_0,\quad U_i=\log|\lambda_i|,
\]
using the real cube root. Thus $|w_0|=\e^\rho$. If the next basis is
$(x,y),(z,w)$ of determinant $\varepsilon$ with $L=x+y\beta$ of
norm one, then $\beta'=(z+w\beta)/L$ belongs to the order.
The element $w-y\beta'=\varepsilon/L$ is a unit of $\Z[\beta']$
(its norm is $\pm1$), so the inverse fractional transformation is
integral there too. Further, $\delta'_i=\varepsilon\delta_i L_i$
and $w'_0=\varepsilon w_0$. Hence orders and normalized factors agree
at corresponding marks up to permutation. The Hessian transforms by
substitution since the square of the basis determinant is one.

The three factors at a mark sum to zero and have product one.
Their magnitudes are distinct. Opposites would force a zero, and a
signed equality, after cancellation of $w_0$, propagates under a
Galois three-cycle. The largest magnitude is positive in sign, the
others negative. The least magnitude specifies the type. Starting
there cyclically, write
\[
 U=(-2t,t+p,t-p),\qquad |p|=\theta(t)=\asinh(\e^{-3t}/2).
\]
We call $t$ the parameter and $p$ the signed offset. The difference of the two larger magnitudes equals the least.
Ordering gives $3t>|p|$, equivalently $t>(\log2)/6$.
In particular $|p|<.347$. Positive $p$ means that the successor of
the type is the positive factor. Expansion gives, for $i\ne j$,
\[
 \left|\det\begin{pmatrix}\lambda_i(S)&\lambda_i(S')\\
 \lambda_j(S)&\lambda_j(S')\end{pmatrix}\right|=\e^\rho|\det(S,S')|,
 \qquad P(S)=\tfrac12\e^{2\rho}\sum_i\lambda_i^2
            =\e^{2\rho}(\e^{2t}+\e^{-4t}).
\]
Thus (H1) implies
\[
            t<53.681\rho+53.8 < H=54(\rho+1).                  \tag{H2}
\]
The weaker last bound carries no converse implication. For an interval
of possible parameters with lower endpoint $t_-$, use
$\rho\ge t_-/54-1$, or $\rho\ge(3t)_-/162-1$ for tripled parameters,
rounding the right side down. At scale $S_0=10^4$ a tick represents $1/S_0$. If a $\rho$ endpoint is $r$ ticks, then $H$ is exactly $54r+540000$ ticks.

We use the paired-solution theorem [S, Section~3, equation~(1)]. For any two distinct marks
of the same type, ordered by their parameters $s\le T$,
\[
                              s<3\rho+1.736.                   \tag{P}
\]
It assumes only irreducibility, integrality and positive discriminant
here. There is no cutoff on $T$. The choice $\alpha_i=-\beta_i$ reverses
both the root differences and the real cube root, without changing
the factors. The argument applies to the pair alone.
\section{The reduction in the upper range}\label{five:frame}
For the log-plane argument suppose $\rho\ge3.5$. Work first with
\emph{all} marks having $t<H$. This is a finite set, since the bound on
$U$ bounds two independent linear forms in the column. It contains the
hypothetical six. We will choose six from this set only after proving
which affine points must be retained.

\subsection{Gaps and area}
For a same-type pair $s\le t$ use the least coordinate and a second
row to get
\[
 \e^\rho\le \e^{t-2s+\theta(t)}+\e^{s-2t+\theta(s)}.
\]
First $t>2s+\rho-1.041$ by $\log2+.347<1.041$. Then
$\theta(t)<.00016$ and the second summand divided by the first is
at most $\exp(.347-3(\rho-1.041))<.0009$. Hence
\[
                        t>2s+\rho-.002 .                        \tag{G}
\]
For different types the two least rows give
$\e^\rho\le\e^{s+t+.694}+\e^{-2(s+t)}$.
This first gives $s+t>\rho-1$, then $s+t>\rho-.7$.
The small term divided by $\e^\rho$ is now below
$\e^{-3\rho+1.4}<.000112$. Thus the other exponent exceeds
$\rho-.00012$ since $\e^{-.00012}+.000112<1$.
If one mark has parameter $s>1.4$, its offset costs $<.008$
and keeping the exact coordinate of the other mark costs at most
$.00812$ in all.

Take differences of mark logs. They are logs of absolute conjugates
of norm-one units. This map is injective on these units, since the
only real conjugates of modulus one are $\pm1$ and the degree is odd.
The image is discrete by boundedness of conjugates in bounded log
regions. Use first-two-coordinate area $V$ for any rank-two lattice of
such logs. A nonidentity unit is nonrational and generates a suborder
of discriminant at least $D$. Write $x\ge y\ge z$ for its absolute
values, $xyz=1$, and $t=\log(x/z)$ for its spread in this paragraph.
The absolute Vandermonde satisfies
\[
 \e^{3\rho}\le(x+y)(x+z)(y+z)\le 2\e^t(1+\e^{-t})^2,
\]
using $(1+y/x)(1+z/y)\le2(1+z/x)$. The last bound increases with $t$
and is too small at $3\rho-.72$ because
$2\e^{-.72}(1+\e^{-9.78})^2<1$. The spread-one hexagon in
$U_1+U_2+U_3=0$ has area one in these coordinates. Minkowski gives
\[
                V\ge V_0=(1.5\rho-.36)^2 .
\]

Put $K=2\rho-.72$. In a basis at a mark $A$ translate by the log of
$\gamma=z_0+z_1\beta+z_2\beta^2$ of norm one. The modulus of the
sum of the three signed translated factors is $|z_2|\e^{2\rho}$ by
the Vandermonde identity. If $\max U_i<K$ it is at most
$2\e^K+1<\e^{2\rho}$, since the product has modulus one.
Hence $z_2=0$ and the translate is a mark. Every such mark has
$t\le\max U_i<K<H$, so it is in the finite set being considered.

For $A$ of parameter $a$ and offset $p$, if $4a<K$, the open centrally
symmetric section $|Z_i|<K-U_i(A)$ contains no nonzero lattice step.
Otherwise a nonconstant unit and its inverse would both be affine
in $\beta$, impossible by the coefficient of $\beta^2$ in their
product. The half-widths $b_i=K-U_i(A)$ satisfy the triangle inequalities
since their sum is $3K$ and their maximum $K+2a$. Subtracting the
corner triangles gives area
$4b_1b_2-(b_1+b_2-b_3)^2=3K^2-12a^2-4p^2$.
Minkowski now yields
\[
         V\ge V_c(a)=3(\rho-.36)^2-3a^2-.347^2.                \tag{A}
\]

\subsection{A triple and the choice of six}
If $a<b<c$ are on the same type, their two differences are independent.
Indeed $c-b>b-a$ and $\theta(a)>2\theta(b)+\theta(c)$ by (G)
and
\[
 (1-\e^{-6t}/24)\e^{-3t}/2\le\theta(t)\le\e^{-3t}/2 .
\]
The last bounds follow by integrating $1-x^2/2\le(1+x^2)^{-1/2}\le1$.
Thus the absolute slopes of the consecutive chords in $(t,p)$ differ.
Use the lattice generated by the two differences here. Its area
in the original coordinates satisfies
\[
 V\le 2(c-b)\theta(a)+2(c-a)\theta(b)+2(b-a)\theta(c).
\]
By (G), $b>\rho+.229$ and $c>3\rho-.006$. The last two terms
are at most $H(\e^{-3(\rho+.229)}+\e^{-3(3\rho-.006)})<.006$,
a decreasing majorant. Retain $c-b<H-\rho-2a+.002$.
At $\rho=3.5$ we get
\[
\begin{array}{c|l|l}
 a\ge .8 &(H-\rho-1.60+.002)\e^{-2.4}+.006<21.5880 & V_0=23.9121\\
 .72\le a<.8 &(H-\rho-1.44+.002)\e^{-2.16}+.006<27.4606
                  & V_c(.8)=27.538391 .
\end{array}
\]
In the second row $4(.8)<K$. The upper slopes $53\e^{-2.4}$ and
$53\e^{-2.16}$ are smaller than the respective lower slopes already
at $3.5$, and the latter slopes increase. Therefore $a<.72$.

Whenever $a<.72$, a different type has $t>\rho-1.42\ge2.08$.
The function $a+\theta(a)$ is increasing, with derivative
$1-3\tanh\theta(a)>0$. The sharper cross determinant gives
\[
 t>\rho-.78,\qquad
 .72+\tfrac12\e^{-2.16}+\tfrac12\e^{-6.24}+.00012<.78.           \tag{X}
\]
There is no fourth member of a type by applying the triple bound
to the last three and using (G). Two triples would violate the
different-type bound. Record the three type sizes as three digits in nonincreasing order. The only distributions with at least six marks
are $222$, $321$ and $322$. In $322$ delete the later member of either
of the two types containing exactly two marks. By (G) and (X) its parameter exceeds $3\rho-1.562>K$.
Consequently every mark of the open affine triangle $\max U_i<K$
is still among the chosen six. The deleted type will be type 3.

Let $A$ be earliest among the six with parameter $a$.
In $222$ make it type 3, reversing the other two types if necessary
to give positive offset $p$. In the triple case $A$ begins the triple,
which we label type 2. The labels remaining in both cases are
\[
\begin{array}{c|ccc}
  &\text{type 1}&\text{type 2}&\text{type 3}\\\hline
 \text{marks}& S_1,B_1&S_2,B_2&B\\
 \text{parameters}&s,b_1&w,b_2&b\\
 \text{offsets}&p_1,q_1&p_2,q_2&q_3 .
\end{array}
\]
In particular $s,w<3\rho+1.736$ by (P).

\subsection{Lines and the signed frame}
We use the same letters for marks, their log points and their projections. Project to $(X,Y)=(U_1-U_3,U_2-U_3)$, multiplying first-two-coordinate
determinants by $3$. Write
\[
 A=(v,u),\quad B=(3b+q_3,3b-q_3),\quad
 S_1=(-3s+p_1,2p_1),\quad S_2=(-2p_2,-3w-p_2).
\]
For $i=1,2$ call $S_i$ the start of its pair and $B_i$ its mate. Replace $(s,p_1),(w,p_2)$ by $(b_1,q_1),(b_2,q_2)$ for the later
members. The modes below follow by division by $|\lambda_3|$.
\[
\begin{array}{c|cclc}
 \text{mode}&\text{type of }A&(v,u)&\text{relation}&
        \text{positive index}\\\hline
 0&3&(3a+p,3a-p),\ p>0 &\e^v=1+\e^u&1\\
 1&2&(-2p,-3a-p),\ p<0 &\e^v=1+\e^u&1\\
 2&2&(-2p,-3a-p),\ p>0 &\e^v+\e^u=1&3\\
 3&3&(3a+p,3a-p),\ p<0 &\e^u=1+\e^v&2
\end{array}
\]
Mode 3 is needed only after ordering concurrent pairs.
Set $v_i=B_i-S_i$, $\ell_1=b_1-s$, $\ell_2=b_2-w$,
$\eta_i=q_i-p_i$ for $i=1,2$ and
\[
 l_1=\ell_1-\eta_1/3,\quad l_2=\ell_2+\eta_2/3,\quad
 \alpha=-2\eta_1/(3l_1),\quad\beta=2\eta_2/(3l_2).
\]
Here $\beta$ is a slope. The pair lines have equations
\[
 L_1=Y-2p_1-\alpha(X+3s-p_1)=0,\quad
 L_2=X+2p_2-\beta(Y+3w+p_2)=0 .
\]

Put $m=\min(s,w)$. For three pairs, $m\ge a$ gives
$m>(\rho-.7)/2\ge1.4$. Applying the cross bound with $A$ gives
$m>\rho-a-\theta(a)-.00812$. For $a\le1$ use
$a+\theta(a)<1.025$. For $a>1$ add $m\ge a$ and use $\theta(a)<.025$.
Thus $m>\rho/2-.03$. In a triple, (X) and (G) give
$s,b>\rho-.78$, $w>2a+\rho-.002$, stronger than needed for $m$.
Set $E=\e^{-3m}<.00575$. The two later exponential majorants are
less than a thousandth of the respective earlier ones by (G).
Thus $|\eta_i|\le1.001E/2$, $l_i$ exceeds the corresponding start
plus $\rho-.004$ and $l_i<H$. The slopes are at most
$.334E/l_i<.00037$ in modulus. This proves independence.
Henceforth use precisely the lattice generated by the differences of
the selected six, of area $V$.

The four errors
\[
 |L_1(A)-u|,\quad |L_2(A)-v|,\quad
 |L_1(S_2)+3w|,\quad |L_2(S_1)+3s|
\]
are bounded by $3.1E$. For example the first is at most
$E+.334E(6s+.35)/l_1$ by $a\le s$, the third at most
$1.5E+.334E(3s+.01)/l_1$, and likewise on the other line.
In particular the opposite-start line values are negative.
At $B$ the line values are positive and $<3.01H$. Indeed each
differs from $3b$ by at most
\[
   E+\tfrac12\e^{-3b}+
       (.334E/l_i)(3b+3a_i+.01),\qquad (a_1,a_2)=(s,w).
\]
Use $b>\rho-.78$, $l_i>a_i$, $H\ge243$ for both bounds.

Define
\[
\begin{array}{lll}
 k=l_1L_1(A)/V,&x=-l_1L_1(S_2)/V,&J=k+j=l_1L_1(B)/V,\\
 h=l_2L_2(A)/V,&y=-l_2L_2(S_1)/V,&I=h+i=l_2L_2(B)/V,\\
 N=[v_1,v_2]/V=3l_1l_2(1-\alpha\beta)/V .
\end{array}
\]
Here $[v_1,v_2]$ is the determinant in the first two log coordinates, equivalently one third of the determinant in the projected $(X,Y)$ coordinates. These are integers, since
the line expressions times the corresponding $l_i$ are signed
brackets of differences. We have $N,x,y,I,J,i,j>0$.
For the last two signs compare $L_i(B)-L_i(A)$. In type 3 at $A$
the coordinate differences are $3(b-a)\pm(q_3-p)$ with
$b-a>a+\rho-.002$. In type 2 at $A$ use
$|v|<.694$, $|u|<2.218$ (since $3a+\theta(a)<2.218$)
and $3b>8.16$. In either comparison a slope of modulus below $.001$
times the other difference cannot change the sign.

Center the frame at the intersection of the two lines and take
$D_1=v_1/N,D_2=v_2/N$ as basis. By the definitions the coordinates are
\[
 S_1=(y,0),\quad S_2=(0,x),\quad A=(-h,-k),\quad B=(-I,-J).
\]
Put $n=kI$, $t'=hJ$, $d=t'-n=hj-ki$. Call $d$ the \emph{defect}. For three pairs, $d=0$ means that $A,B$ and the frame origin are collinear, so all three pair lines concur. A frame determinant divided
by $N$ is the original determinant in units of $V$. In particular
\[
 g=(xy+ky+hx)/N,\quad A'=(yj+d)/N,\quad B'=(xi-d)/N
                         \quad\text{are integers}.             \tag{I}
\]
A zero dividend allows every divisor. Write $D_1=(X_1,c_1)$,
$D_2=(f_2,Y_2)$ in the projected plane. Comparing coordinates gives
\begin{align*}
 c_1&=2(q_1-p_1)/N,\quad f_2=2(p_2-q_2)/N,\\
 hX_1&=-v-2p_2-(k+x)f_2,\qquad kY_2=-u+2p_1-(h+y)c_1 .
\end{align*}
The displacements of $S_1,S_2,B$ from $A$ are
$(h+y,k),(h,k+x),(-i,-j)$. Substitution gives
\begin{align}
 3hs&=yv+h p_1+2(h+y+g)p_2-2gq_2,\nonumber\\
 3kw&=xu-k p_2-2(k+x+g)p_1+2gq_1,\nonumber\\
 3kb&=Ju-2(j+A')p_1+2A'q_1+kq_3,\nonumber\\
 3hb&=Iv+2(i+B')p_2-2B'q_2-hq_3.                              \tag{F}
\end{align}
Eliminating $b$ yields
\[
 nv-t'u=2\{khq_3-h(j+A')p_1-k(i+B')p_2+hA'q_1+kB'q_2\}.
                                                                  \tag{E}
\]
Also $3b_1=3s-NX_1+q_1-p_1$, $3b_2=3w-NY_2-q_2+p_2$.
For $k=0$ use $jY_2=u-3b+q_3-ic_1$ and
$3w=-p_2-u-hc_1-xY_2$.

\subsection{The common exclusion tests}
\headfive{Index and signs}
In frame coordinates the five differences $S_1-A,S_2-A,B-A,B_1-S_1,B_2-S_2$ generate $\mathcal L\subseteq\Z^2$. In order they are
\[
 P_1=(h+y,k),\quad P_2=(h,k+x),\quad P_3=(-i,-j),\quad
 P_4=(N,0),\quad P_5=(0,N).
\]
It has index $N$ since the frame basis has area $V/N$ and the five
columns generate all selected differences. The gcd of all pairwise
minors is this index by Smith normal form. Dividing the minors by $N$
and taking elementary differences gives
$\gcd(k,h,x,y,i,j,N,g,A',B')=1$. Also $z\in\Z^2$ is in $\mathcal L$
exactly when its determinants with $P_1,P_2,P_3$ are divisible by $N$,
since the other two are automatic and adjoining $z$ then leaves the
index unchanged.

Encode the signs of product one by $\mathbb F_2^2$, using $0$ for
all positive and the three nonzero binary codes $1,2,3$ for the index
of the unique positive sign otherwise. Multiplication adds codes.
Via the injectivity of the log map, signs on differences give a linear
map out of $\mathcal L/2\mathcal L$. Replace the last two columns by
$P_1+P_4,P_2+P_5$. A pair with odd normalized minor is a basis modulo
two, with coordinates given by normalized determinants modulo two.
Such a pair exists by the gcd. If the routine finds no such pair,
it conservatively returns all $32$ sign patterns. For an odd minor
try all $16$ ordered images,
including rank zero and one. Add the code of $A$ at each column.
Require a nonzero code different from its type. A successor code
means a positive offset. Thus the bits in order are
$p_1,p_2,q_3,q_1,q_2$. The \emph{sign mask} is the set of five-bit patterns allowed by these maps. It contains the actual pattern.
Each allowed two-element set in $\mathbb F_2^2$ is an affine line,
so the admissible maps form an affine subspace if nonempty. On two
basis columns there are at most two choices each. Since the five
columns span, different admissible maps give different patterns.
Thus a nonempty primitive mask has one, two or four patterns.

\headfive{The closed start triangle}
If $A,S_1,S_2$ have maxima strictly below $K$, their entire closed
triangle is in the open affine region by convexity. Its oriented
determinant in lattice units is $g>0$. For three pairs use the initial
orientation, where $h>0,\ k\ge0$ as proved below. In the reordered
concurrent case both are positive. For a triple the projected determinant
is greater than
\[
    (8.16-.695)(8.16-2.219)-.695\cdot2.219>0
\]
using $3s,3w>8.16$ and $2|p_i|<.000286$. Every other point of the
translated lattice in this triangle, even on an edge, would give
another mark. None of the remaining three is available. In each
one's least coordinate its log is strictly smaller than that of each
vertex, by (G) and the ordering on its type. At the singleton of a
triple the vertices have different types from it. All marks inside
the affine region were retained and the log map on differences is
injective. Pick's theorem therefore gives $g=1$.

\headfive{Nearby points}
For a tested nonzero $(l,m)\in\mathcal L$, write $(\Delta X,\Delta Y)$
for its projected increment. Then
\begin{align*}
 h\Delta X&=-lv-2lp_2+\{hm-(k+x)l\}f_2,\\
 k\Delta Y&=-mu+2mp_1+\{kl-(h+y)m\}c_1 .
\end{align*}
For $hk\ne0$ the two main terms are $-lv/h,-mu/k$.
For the translate by $A$ replace $-l,-m$ by $h-l,k-m$ in the
main terms only. Since $(X(A),Y(A))=(v,u)$ exactly, the errors
remain those of the step $(l,m)$.
When using absolute values of $u,v$ and $k,h$ in the ratios,
the signs must agree correspondingly. This will hold in every call.
If $2|p_i|\le E$ and $N\max(|c_1|,|f_2|)\le1.001E$, an allowance
$e\ge3.2E$ covers the first numerator error by
\[
             \tfrac e3\bigl(|l|+|hm-(k+x)l|/N\bigr),
\]
and likewise the second. The separate $k=0$ rule is given below.
A strict upper bound below $3\rho-.72$ on
$\max(|\Delta X|,|\Delta Y|,|\Delta X-\Delta Y|)$ is impossible.
For a translate distinct in frame coordinates from all six, the
simultaneous strict inequalities
\[
           2X-Y<3K,\qquad 2Y-X<3K,\qquad -X-Y<3K
\]
are also impossible by the affine test. Only proposals verified by
the exact minor test are used. Failure to propose a point, a size
guard or exhaustion of the reduction loop has no exclusion force.
\section{Lower census and the join}\label{five:lower}
Put $D_*=\lfloor\e^{21}\rfloor=1\,318\,815\,734$.
In fact $D_*+.48<\e^{21}<D_*+.49$. For $361<D\le D_*$
reduce $H_F=P_0 X^2+Q_0 XY+R_0Y^2$ so that
$0\le Q_0\le P_0\le R_0$. Take a primitive shortest vector, complete it,
shear to $|Q_0|\le P_0$ and choose signs to make the leading coefficient
$a$ of $F=(a,b,c,d)$ positive and $Q_0\ge0$. Irreducibility ensures
$a\ne0$. Ties are included. We have
\begin{align*}
 P_0&=b^2-3ac,\quad Q_0=bc-9ad,\quad R_0=c^2-3bd,\\
 4P_0R_0-Q_0^2&=3D,\quad 4P_0^3-(2bP_0-3aQ_0)^2=27a^2D,\\
 P_0&\le\sqrt D,\qquad P(S)\ge 3Dy^2/(4P_0)\ge\tfrac34\sqrt D\,y^2 .
\end{align*}
Delete the last of the six given columns on each occupied type.
At least three remain. Each satisfies (P), so
\[
 y^2\le\tfrac43(\e^{5\rho+3.472}+\e^{-\rho})<42000^2.
\]
For \emph{each of the original six}, (H1) gives for $y\ne0$
\[
   \log y^2<\log(4/3)+106.362\rho+107.6<694\log2.
\]
All these denominators refer to the reduced basis.

\headfive{Coefficient traversal, repeated in L2}
Assume every irreducible reduced presentation in this range with at least
three signed marks at $|y|\le42000$ occurs in the archived three-hit lists.
Here is the exact domain of this assumption. The identities imply
$27a^2\le4P_0$, $7\le P_0\le36315$ and
$-\sqrt{P_0}\le b\le\sqrt{P_0}+3a/2$. In particular
$1\le a\le74$, $-191\le b\le302$ suffice. For each $a,b$ use all
$c$ giving the stated $P_0$ range and all $d$ with
\[
 0\le Q_0\le P_0,\quad
 4P_0^3-27a^2D_*\le(2bP_0-3aQ_0)^2
                    \le4P_0^3-27a^2P_0^2,\quad R_0\ge P_0 .
\]
Both signs of the quantity squared are allowed, including zero. Equivalently
loop over $P_0$, $b^2\equiv P_0\bmod 3a$ in the same range, then
$Q_0\equiv bc\bmod 9a$ to recover $d$. Both stride-one records give
$162\,796\,775$ presentations from $D=49$ through $D_*$, agreeing
for every $a$, and the retained multisets coincide. Records of totals
and retained rows alone cannot certify that no presentation was omitted.

\headfive{Root test and independent completion}
Let $\alpha$ be the nearest root of $f=F(T,1)$ to $x/y$, $y>0$,
with $|F(x,y)|=1$. Each other distance is at least half its gap from
$\alpha$. Since $D=a^2 f'(\alpha)^2$ times the squared opposite gap
and the sum of three squared gaps is $2P_0/a^2$,
\[
 |x/y-\alpha|\le 4\sqrt{2P_0/D}\,y^{-3}\le C\,y^{-3},
 \qquad C=4\sqrt2 D^{-1/4}<2.14 .
\]
An endpoint within $\epsilon$ of the root suffices for the ordinary
continued fraction test if $C/y+\epsilon y^2<1/2$. Indeed the
column is primitive, so Legendre's criterion applies, also for a
rational endpoint. For the latter one can append a sufficiently large
partial quotient and an irrational tail to its finite expansion. Strict
inequality persists, with all new denominators greater than the cap.

For the short sweeps the two choices $\epsilon=2^{-33}$
and $\epsilon=(3a\,2^{32})^{-1}$ suffice from $y=8$ and $6$,
respectively, since the worst sums are below $.473$ and $.494$.
For $D\ge2^{18}$ and $D\ge2^{16}$ respectively the same choices
suffice from $y=1$. Otherwise use direct small denominators.
The second grid uses $3aT+b$ as centered variable.
These bounds justify the mathematical coverage intended by the sweeps.

The earlier check \file{lower_lists.py} uses the original cubic
at three disjoint pairs of adjacent dyadics of denominator $2^{720}$
with strict opposite signs. Bisection and integer Newton steps only
propose endpoints. At $8\le y\le2^{347}$ the test at the left endpoint
costs at most $2.14/8+2^{-26}<1/2$. For $1\le y\le7$ all integers
within four of the floor of $y$ times that endpoint suffice by the
same distance bound. Include $(1,0)$ exactly when $a=1$.
For $y>0$ and value $\pm1$, multiply the column by that value.
Take the set of signed results.

This checks $33\,192$ brackets and $6\,565\,119$ convergents with
$y\ge8$, recovering the archived lists exactly. Of $11\,064$
retained presentations, the $11\,053$ with $D>361$ contain
$8625,2208,220$ lists of length $3,4,5$, respectively, and none longer.
This excludes the six columns. This argument does not need the optional
tail theorem. In L2 we repeated the completion with
\file{Lower/finish.cpp} and extended it to presentations with exactly
two short hits. Every integer $D>D_*$ satisfies
$D\ge1\,318\,815\,735$ and $\rho>3.5$. The upper calculation includes
the closed endpoint $\rho=3.5$.
\paragraph{A second completion with the roots themselves.}
For all $11\,064$ retained presentations we also computed the regular
continued fractions of the three roots without first replacing them
by rational approximations. This check shares the retained list with
L2. The program \file{exact_lower.py} checks
irreducibility by the rational root test and finds three disjoint open
unit intervals $(m,m+1)$ with opposite endpoint signs. With $y>0$,
the preceding estimate $2.14/y^3$ permits Legendre's criterion from
$y=5$. For $1\le y\le4$ we test all integers from $my-3$ through
$(m+1)y+3$ for each interval. We treat signs and $y=0$ as before.

Start with $(p,q)=(m,1)$, $(r,s)=(1,0)$ and
$G(T)=F(pT+r,qT+s)$. For $T>1$ the map $(pT+r)/(qT+s)$ is strictly
monotone and stays in the isolating interval. The opposite signs of
$G(1)$ and the leading coefficient certify that there is exactly one
root there. Find its floor $j$ by doubling and integer bisection.
Replace $G(T)$ by $T^3G(j+1/T)$ and $(p,q,r,s)$ by
$(jp+r,jq+s,p,q)$. This is the continued fraction step and preserves
the stated properties. We test $F(p,q)$ as the leading coefficient
at every convergent until $q>2^{347}$. The $6\,631\,319$ visits,
including the small denominators, reproduced every signed list. Of these visits $6\,565\,119$ had $q\ge8$, as in the dyadic computation.

\section{Three pairs with nonzero defect}\label{five:ordinary}
Start in mode 0. Let $\delta(u)=\log(1+\e^{-u})$, so $v=u+\delta$,
$u>0$, $v>\log2$. The two dominant exponents with $A$ are
$s+(2v-u)/3-p_1$ and $w+(2u-v)/3+p_2$. By the cross estimate,
$m\ge a$ and the earlier lower bound on $m$,
\[
 3m\ge\max\{u,\ 3\rho-u-2\delta-.08,\ 1.5\rho-.09\}.          \tag{N1}
\]
Here $3(.00812)<.08$. Put $\widetilde u=L_1(A)$,
$\widetilde v=L_2(A)$. Each projection error is
$\le3.1E<.018$, while $V_0/H$ increases from $>.0984$.
Therefore $h>0$ and $k\ge0$. For $k=0$ use the next section.
If $k>0$ then $u>.12$. Indeed $u\le.12$ would give
$a=(2u+\delta)/6<.156$ and $3m>8.912$. Consequently
\[
 \widetilde u\ge V_c(.156)/H>.12092,\qquad
 \widetilde u\le.12+3.1\e^{-8.912}<.120418 .
\]
The lower ratio increases with $\rho$.

\subsection{The defect interval and the remote tail}
Put $\lambda=J/k$, $\mu=I/h$, both $>1$. Subtract the two line
values with those ratios to obtain
\begin{align*}
 (1-\alpha)(3b-\lambda u)&=(1+\alpha)q_3-2(\lambda-1)p_1\\
     &\hspace{3mm}-\alpha\{\lambda(v-u)+(\lambda-1)(3s-p_1)\},\\
 (1-\beta)(3b-\mu v)&=-(1+\beta)q_3+2(\mu-1)p_2\\
     &\hspace{3mm}-\beta\{\mu(u-v)+(\mu-1)(3w+p_2)\}.
\end{align*}
Hence $|3b/\lambda-u|,|3b/\mu-v|\le\epsilon$, where
\[
 E_b=\e^{-3b}<\e^{-3\rho-2u+.006},\qquad
 \epsilon=2.2E+.51E_b<.013 .
\]
For either line use $(1+.334(3a_i+.70)/l_i)/.999<2.2$ and
$1.001/(2\cdot.999)<.51$. The same absolute error estimates work
if $u,v$ interchange size with $|v-u|\le.694$ and both projections
positive, using the actual $E_b$.
For $X=3b/\lambda-u$ and $Y=3b/\mu-v$,
$1+d/n=\lambda/\mu=(v+Y)/(u+X)$. This quotient of positive numbers
is monotone separately, so even with a negative lower numerator
\[
 \frac{\delta-2\epsilon}{u+\epsilon}\le\frac dn\le
 \frac{\delta+2\epsilon}{u-\epsilon}.                          \tag{N2}
\]
A negative, positive or vanishing defect must be considered.
For $d=0$ there is a separate concurrent calculation.

Suppose $d\ne0$. Put $C=3.01H^3/V_0^2$. The projections give
$n\le C(u+.018)$, $t'\le C(v+.018)$ and
$|d|u\le n\delta+(n+t')\epsilon$. We have
$\delta\le\e^{-u}$ and $\epsilon<2.21\e^{-u}$ by (N1).
For $u\ge c\ge4$ it follows that
\[
 1\le|d|\le \frac{H^3\e^{-u}}{V_0^2}\,3.01
 \left(1+\frac{.018}c+2.21\left(2+\frac{.036+\e^{-c}}c\right)\right).
\]
At $c=13$ the factor after the fraction is below $16.4$.
Since $H^3/V_0^2$ decreases, $16.4H^3/V_0^2<411555<\e^{13}$.
Thus $u<13$. At $\rho\ge200$, $u\ge V_0/H-.018>8.25398$,
while the same factor at $c=4$ is below $19$ and
$19H^3/V_0^2<3013.87<\e^{8.25398}$. This excludes the entire tail
without using a finite search endpoint.

Since $v$ increases, the label bounds follow from
\begin{align*}
 \max(k,h)&\le(13+.018+\e^{-13})H/V_0<133,\\
 \max(x,y)&\le(9\rho+5.21+.018)H/V_0<374,\\
 \max(i,j,N)&\le 3.01H^2/V_0<7432.952<7433<7500 .
\end{align*}
For the last inequality use $i<I,j<J$ and $|\alpha\beta|<10^{-6}$.
Dividing the linear factors by $\rho$ and quadratics by $\rho^2$
locates each maximum at $3.5$. The larger grid limits are
$175,375,7500$, respectively.

\subsection{A hull of closed cells}
The search uses three closed bands for $\rho$, $[3.5,6.2]$, $[6.2,9]$ and $[9,270]$. In this proof
tick quantities in the code are divided by $S_0=10^4$ unless otherwise
stated. Let $Q_*=10^8$ and $Q_d=10^9$. For $600\le z<130000$ put
$l=z/S_0$, $r=(z+1)/S_0$. In \file{common.hpp} the lower word $f_z$
for $Q_*\delta(l)$ comes from downward rounding throughout and its
successor bounds the upward result. Both words at the very last
endpoint are available. For a band starting at $R$ take upper words
at scale $Q_*$ for
\[
 \exp\!\big[-\max\{l,3R-.08-r-2(f_z+1)/Q_*,1.5R-.09\}\big],
       \qquad \exp(-3R+.006-2l).
\]
They bound $E,E_b$ respectively by (N1) and (G), and the first also
bounds $E_b$. Above argument $20$ for $\exp(-x)$ the word $1$ suffices.
Let $\epsilon_z$ be the upward combination with weights $2.2,.51$.
Then $l>\epsilon_z$. For the lower ratio in (N2) use
$f_{z+1}/Q_*-2\epsilon_z$ and divide by $r+\epsilon_z$ if nonnegative,
by $l+\epsilon_z$ otherwise. Substitution of the larger error comes
first, since the ratio decreases in that error. For the upper ratio
use $((f_z+1)/Q_*+2\epsilon_z)/(l-\epsilon_z)$.
Signed integer division at scale $Q_d$ is widened by one unit on each
side. These are closed enclosures, including the ends of adjacent cells.

For $k$ and $h$ find the first cells separately permitting
\[
 kV_0(R)/H(R)\le u+3.1E,\qquad hV_0(R)/H(R)\le v+3.1E .
\]
Use the right cell endpoint for $u$, augment by the upper word for
$\delta(l)$ for $v$, and round up. Start at the later index.
Here \file{volume(R0,20*S)} is the basic bound $V_0$ since
$4\cdot20\ge 2R-.72$ at all band starts. If $h=1$ fails throughout,
so do all larger $h$. The last cell allows $13$ in each projection,
and every upper test value is below $13.02$ by the error bound,
monotonicity of $v$ and two ticks of slack. Both endpoint quotients
by $V_0(R)/H(R)$ have the same integer parts $132,63,40$ in order.

For each $i$ use the suffix minimum of the lower ratios and maximum
of the upper ratios from this start to bound $j$ via $hj=ki+d$,
$n=k(h+i)$. The rounding is outward on $d$, with truncation of a
positive upper bound for an integer $j$ allowed. Keep both signs of
nonzero $d$. For the exact rational target $d/n$, the first possible
cell is bounded below by the first prefix minimum at most the target.
For positive $d$ the last is bounded above by the last suffix maximum
at least the target. For negative $d$ use the last suffix minimum at
most the target, since the upper ratios are positive. These are
monotone searches even when the individual cell bounds are not.
The first cell and one past the last give a closed hull
$[\underline u,\overline u]$ of endpoints. In particular the last
cell contributes its right edge $13$.

Use the increasing $v=u+\delta(u)$ at the endpoints of this hull.
A lower endpoint word for $v$ is $z+\lfloor f_z/(Q_*/S_0)\rfloor$
and one additional tick bounds it above. For the error take $e$ to be
$3.2$ times the smaller of the first-word prefix maximum through
the last cell and suffix maximum from the first, rounded up with two
extra ticks. Each maximum dominates every word in the hull.
Hence $e\ge3.2\max(E,E_b)$ and $e>\epsilon$. Widen both $u,v$
intervals by $e$ to obtain $[u_-,u_+]$ and $[v_-,v_+]$.
Their lower ends are positive. Use the original intervals for
$a=(u+v)/6$, giving $[a_-,a_+]$.

\subsection{Bounds before and after the join}
The definitions give
\[
 3l_1=\frac{N\widetilde v}{h(1-\alpha\beta)},\quad
 3l_2=\frac{N\widetilde u}{k(1-\alpha\beta)},\quad
 V=\frac{N\widetilde u\widetilde v}{3kh(1-\alpha\beta)} .
\]
In particular the following enclosures hold, where $[\pm e]=[-e,e]$.
\begin{align*}
 3b&\in(J/k)[u_-,u_+]\cap(I/h)[v_-,v_+],\\
 3s&\in(y/h)[v_-,v_+]+[\pm e],&
 3w&\in(x/k)[u_-,u_+]+[\pm e],\\
 3\ell_1&\in(N/h)[.999v_-,1.001v_+]+[\pm3e],&
 3\ell_2&\in(N/k)[.999u_-,1.001u_+]+[\pm3e],\\
 V&\in N[.999u_-v_-,1.001u_+v_+]/(3kh).
\end{align*}
Here $|\alpha\beta|<10^{-6}$. Write $W(r)$ for $V_0(r)$, raised to
the maximum with $V_c(a_+;r)$ when $4a_+<2r-.72$.
Both $W$ and $W/H$ are increasing, including any upward switch.
The code rounds $3r/2$ down inside the positive squared term of $V_0$.
This is a lower estimate at the current lower endpoint.

Starting with the full band, \file{core.cpp} applies the following
necessary conditions. In the formulas $r,R'$ denote current lower
and upper bounds for $\rho$.
\begin{enumerate}
\item Use $\rho\ge b_-/54-1$ and $\rho\le b_+-2a_-+.002$.
Since $24V_0/H=\rho-1.48+1.5376/(\rho+1)$, also use
$\rho\le1.5+24\min(u_+/k,v_+/h)$.
After flooring both quotients add $24$ ticks. Require
$W(r)/H(r)\le\min(u_+/k,v_+/h)$.
\item Both $3s,3w$ lie between
$\max(3a_-,3r-2\overline v+\underline u-.08,1.5r-.09)$
and $9R'+5.208$. Use the enclosures above to bound $x,y$.
Inverting the length and area formulas with $l_i<H$ gives
\[
 \frac{2.999 W(r)kh}{u_+v_+}\le N\le
   3.001 H(R')\min(h/v_-,k/u_-).
\]
For the lower endpoint we use the exact identity
$N=3kh(1-\alpha\beta)V/(\widetilde u\widetilde v)$.
Since $|\alpha\beta|<10^{-6}$, the coefficient exceeds $2.999997$.
The coarser factor $3/1.001$ alone would be insufficient.
\item For a proposed $x$ require
$1.001Nu_+\ge xu_-+3k(r-.002)-4ke$ by (G) on the second length.
For $y$ use $h,v$ on the first. Store all admissible divisors $N$
of $|ix-d|$ for each $x$ and join them with those of $|jy+d|$ for $y$.
Each divisor list is descending, including every $1\le N\le7500$
for zero. Check $N\mid xy+ky+hx$ at the join.
\item Refine the lower bound using $(\max(s_-,w_-)-1.736)/3$
and (H2) for the two lower bounds on $s+\ell_1,w+\ell_2$.
Use $\rho\le\ell_{1,+}-s_-+.002$ and its mate, and
$\rho\le\min(s_+,w_+)+(2\overline v-\underline u)/3+.027$.
Require $s_+,w_+\ge a_-$ and the upper area bound at least $W(r)$.
Then apply the gcd, closed start triangle, sign and nearby-point tests.
For the triangle the start maxima are bounded by $a_++ .347$ and
$\max(s_+,w_+)+e$.
\end{enumerate}
Positive lower estimates round down. Truncation of negative lower
estimates towards zero is harmless against a positive domain.
This applies to the lower limit on $j$ and to the lower estimates
for $s,w$ in \file{core.cpp}.
Floors of upper bounds for integer labels retain equality.
One extra tick in the length gaps (the code's $21$) covers lost upper
fractions, and $.027-.00812$ absorbs the sub-tick loss in the cross
bound. No rejection uses rounded equality in a strict affine test.

\headfive{Lowest-band subdivision}
On each subinterval \file{sharp.hpp} repeats these outer bounds with
$s,w\ge\max(a_-,r-(2\overline v-\underline u)/3-.0271)$ and
$b\ge r+2a_--.002$. For upward words $M_1,M_2,M_3$ for
$\e^{-3s},\e^{-3w},\e^{-3b}$ at scale $Q_*$, (E) implies
\begin{align*}
 Q_*|n\delta-du|\le {}&khM_3+h(|j+A'|M_1+|A'|\lceil M_1/1000\rceil)\\
                     &+k(|i+B'|M_2+|B'|\lceil M_2/1000\rceil).
\end{align*}
Take the end bounds on $\delta$ and the two ordered extrema of $du$
separately. The thousandths cover the later offsets by (G).
Repeat the area, gap, triangle and lattice checks on this interval.
A width over $9000$ ticks is bisected, with testing on both possible
closed halves until one succeeds or both fail. Widths through $9000$
are partitioned by consecutive integer endpoints into pieces of at
most $800$ ticks. This covers every boundary. Any success retains
the original hull for the solver.
\section{Signed triples and the zero projection}\label{five:signed}
For three pairs with $k=0$ the preliminary bound gives $0<u<.018$,
so $a=(2u+\delta)/6<.123$. Apply (X) and (G). For a true triple
$A$ has type 2 and $a<.72$. Thus in both settings $s,w,b>\rho-.78$.
In a true triple
\[
    .115<|v|=2\theta(a)<.694,\qquad -2.218<u<0 .
\]
The lower bound follows from the integral estimate for $\theta$ at
$.72$ and the upper bound on $|u|$ from $3a+\theta(a)$ increasing.

\subsection{Signs, errors and the zero case}
Here use $E=\e^{-3(\rho-.78)}<.000286$. The three offsets at
$S_1,S_2,B$ cost at most $E/2$ each. The later pair majorants are
smaller by a factor of at least $1000$. Thus $l_i>a_i+\rho-.003>6$,
where $a_1=s,a_2=w$, and $|\alpha|,|\beta|\le.334E/l_i$ respectively.
All four projection errors at $A$ and the opposite starts are below
$3E<.001$. At the base first use $v<.703$ in mode 0 from $u<.018$
and $v=\log(1+\e^u)$. This avoids using the later, sharper
zero-projection bound prematurely. Equivalently, the earlier
$3.1\e^{-3\min(s,w)}$ estimate already gives $|u|<.001$
at $k=0$ after (X). The respective errors are at most
\[
 \e^{-3s}(1+.334(3s+.704)/l_1),\quad
 \e^{-3w}(1+.334(3w+2.219)/l_2).
\]
At the opposite start use $1.5E+.334E(3a_i+.001)/l_i$.
At $B$ the error from $3b$ is bounded by $(3+1.01b/l_i)E$,
so the relative error is below $(1/2.72+1.01/18)E<.0002$.
Also $|\alpha\beta|<3\cdot10^{-10}$.

Set $W=V_c(.72)$. By (A) we have $V\ge W$ and
$W/H\ge27.903191/243>.1148$. Since $|\widetilde v-v|<.001$,
$h$ is nonzero and has the sign of $v$. In a triple $k\le0$, as
$k>0$ would require $\widetilde u> .1148$ with $u<0$. If $k=0$
then $|u|<3\e^{-3s}<.001$. Mode 2 would have $u<-\log2$
by monotonicity of $3a+\theta(a)$. Thus only modes 0 and 1 remain,
both with $v=\log(1+\e^u)$. Since $1+\e^{.001}<\e^{.694}$ and
$v>\log2-.001$, we have $.6921<v<.694$ and
$|\widetilde v|<.694+3E<.695$. Use the slightly wider stored
interval $[.6921,.6942]$ for $v$.

\headfive{Why the additional mark also satisfies the parameter bound}
Make $A$ the monic base. Denote its log components by $A_i$.
Here its first signed factor is positive, $0<A_1=(2v-u)/3<.464$,
$A_2<0$ and $-.232<A_3<0$. Take the affine unit $Z=S_1/A$.
Its second and third conjugates have opposite signs, so
\begin{align*}
 |\Tr Z|&\le\e^{-2s}+
 \e^{s-A_3}(|u|+2|p_1|)\e^{|u|+|p_1|}\\
 &<\e^{-5.44}(1+4\e^{.232+4(.000286)})<1 .
\end{align*}
Integrality forces $\Tr Z=0$ and the characteristic equation gives
$Z^3=MZ+1$ with $M=-\Tr(Z^{-1})\in\Z$. The unit is nonconstant
so $M\ne0$. Consequently $Z^3$ is affine of norm one at this base.
The new mark, denoted by $AZ^3$, has log vector $3U(S_1)-2U(A)$,
with both nonfirst coordinates positive. Its type is 1 and its
parameter satisfies
\[
        s<3s+A_1<9\rho+5.672<H
\]
by (P) for $S_1,B_1$. Thus it is in the original finite pool.
Type 1 has exactly two members there, including in $322$ where the
deletion was on type 3. This proves $AZ^3=B_1$ without assuming a
height theorem for a new mark. The displacement from $A$ triples,
and the transverse log difference gives
\[
        N=2(h+y),\qquad u=3p_1-q_1 .                          \tag{Z}
\]
Hence $g=x/2$ and $A'=j/2$, so $x,j$ are even.
No division by $k$ occurs.

\subsection{All signed rectangles}
Put $K_0=|k|$, $H_0=|h|$ and retain $I=h+i,\ J=k+j$.
For $\rho\ge15$, $W/H\ge W(15)/H(15)>.742$ contradicts
$|\widetilde v|<.695$ since $h\ne0$. On the finite bands use
\[
\begin{array}{c|ccccc}
 \rho&K_0&H_0&x,y&I,J&N\\\hline
 {[3.5,9]}&0\ldots20&1\ldots6&1\ldots320&1\ldots6400&1\ldots6400\\
 {[9,15]}&0\ldots5&1&1\ldots320&1\ldots4000&1\ldots6400 .
\end{array}
\]
The bounds, respectively, are $2.219H/W$, $.695H/W$,
$(9\rho+5.211)H/W$ and $3.01H^2/W$ for $I,J,N$. They decrease
on each band since $W/\rho^2$ increases there. In particular
$(9\rho+5.211)H/W<319.705<320$ on the first band. In the two bands
the last bound plus the larger small-index cap is below $6390$
and $3954$, respectively. Thus the $j=J+K_0\le6400$ test is safe.
The loop is on $I$, allowing $i=I+H_0$ for negative $h$.

In \file{triple.cpp} codes $0,1$ have $K_0=0$, modes $0,1$,
$h>0$, and even $J$. Codes $2,3$ have $K_0>0$, $k=-K_0$,
modes $1,2$ with $h=H_0,-H_0$ respectively. Retain all $I>h$,
$J\ge1$ subject to the stated bounds. The blocks of $100$ start
at $1,101,\ldots$ and include the final endpoint.

When $K_0>0$ put $z=-u$. We have $z\ge W/H-3E>.11$ and
$z<2.218$. Also $v_*=|v|$ lies in $[.11,.70]$ and is
$\log(1+\e^{-z})$ in mode 1 or $-\log(1-\e^{-z})$ in mode 2.
Since $K_0/J=|\widetilde u|/L_1(B)$ and
$H_0/I=|\widetilde v|/L_2(B)$, both $|3bK_0/J-z|$ and
$|3bH_0/I-v_*|$ are below
$(3E+.0002\cdot2.218)/.9998<.0015$. Hence
\[
       \frac{v_*-.0015}{z+.0015}\le
       \frac{H_0J}{K_0 I}\le \frac{v_*+.0015}{z-.0015}.
\]
The two functions defining $v_*$ decrease. A table lower word $f_l$
for $S_0v_*(l/S_0)$ is checked against an upward bound by its
successor. For the second mode negation reverses rounding before
and after the logarithm. On a closed cell $[l,l+1]$ in ticks
use the lower ratio $(f_{l+1}-15)/(l+16)$ and upper ratio
$(f_l+16)/(l-15)$. With $X=H_0J$, $Y=K_0I$,
the early test $X(l+16)<Y(f_{l+1}-15)$ and late test
$X(l-15)>Y(f_l+16)$ are monotone in opposite directions.
Search for the first non-early and the last non-late cell on
$1100\le l<22200$. The right endpoint of the latter is included.
For resulting endpoints $a',b'$ use $[f_{b'},f_{a'}+1]$ intersected
with $[1100,7000]$ in ticks, and pass $[-b',-a']$ for $u$.
For $K_0=0$ bypass the table, using $[6921,6942]$ for $v$ and
$[0,10]$ or $[-10,0]$ for $u$ as appropriate.

\subsection{The two positive quantities and every rounding allowance}
Put $M_1=L_1(B)/J=V/l_1$, $M_2=L_2(B)/I=V/l_2$.
Both exceed $.1148$. Because $L_1(B)/L_2(B)$ and its reciprocal
are in $[.999,1.001]$, enclose $M_2$ by $(v_*\pm.001)/H_0$,
then $M_1$ by $[.999,1.001]IM_2/J$, also using
$(z\pm.001)/K_0$ when $K_0>0$. The cap $.11$ is a safe floor.
For the opposite starts and the lengths we have
\begin{align*}
 |3s-yM_2|,\ |3w-xM_1|&<.001,\qquad
              \left|3b/(IM_2)-1\right|<.001,\\
 |3\ell_1-NM_2|,\ |3\ell_2-NM_1|&<.001,\qquad
                  V=N M_1M_2/(3(1-\alpha\beta)).
\end{align*}
Indeed $3l_1(1-\alpha\beta)=NM_2$ and similarly for $l_2$.
Each length error is $\le1.001E/2+3H(15)\cdot3\cdot10^{-10}$.
The bounds $.999IM_2\le3b\le1.001IM_2$ also follow directly
by taking reciprocals of $1\pm.0002$.

Here are the tick tests in \file{triple.cpp}. Let $[p,q]$ enclose
$S_0M_2$ and $[c,d_1]$ enclose $S_0M_1$. The height and area in
the next list are in ticks and squared ticks when their arguments
are ticks. Lower positive divisions are floored. Upper divisions
use a ceiling or truncation followed by one tick of enlargement.
\begin{enumerate}
\item Bound $\rho$ below by $b_-/54-1$, above by $b_++ .78$
and by $1.75+18\min(M_1,M_2)$ using upper endpoints, in log units.
Indeed
\[
 18W/H=\rho-1.72+
 \frac{1.72+.36^2-.72^2-.347^2/3}{\rho+1}.
\]
At the current lower endpoint $r$ require $W(r)\le H(r)\min(d_1,q)$
in tick notation.
\item Use $3(r-7800)-11$ and $9R'+52080+11$ as bounds on each
tripled start proxy, with $R'$ the upper endpoint. Divide by
$d_1,c$ for the lower and upper $x$ bounds and by $q,p$ for $y$.
Require $N\ge2.999W(r)/(d_1q)$,
$N\max(p,c)\le3H(R')+300$, with one extra unit allowed on the
upper integer quotient. For zero projection intersect with the
interval $2(h+[y_-,y_+])$ from (Z).
\item In the two divisor lists require
$Nd_1\ge xc+3r-200$ and $Nq\ge yp+3r-200$, respectively,
rounding quotients down. The two $10$-tick proxy errors and the
tripled gap loss $60$ fit in $200$. Include every divisor of zero.
In (Z) keep even $N$ and enforce $N=2(h+y)$ at the join.
Check $N\mid xy+ky+hx$, which in (Z) enforces even $x$.
\item Put $S_1^-=\lfloor(yp-12)/3\rfloor$ and
$S_2^-=\lfloor(xc-12)/3\rfloor$. Increase $r$ by the inverses of
(P) at these bounds and of (H2) at the two lower tripled proxies
$(N+y)p-80,(N+x)c-80$, subtracting $3\cdot540000$ and dividing
by $162$. Decrease $R'$ using the two upper length proxies
$\lfloor Nq/3\rfloor+80-S_1^-$ and
$\lfloor Nd_1/3\rfloor+80-S_2^-$. The single gap loss $20$, proxy
errors and floor loss fit in $80$. Also use
$\lfloor\min(yq,xd_1)/3\rfloor+7900$. Here the extra $100$ ticks
over $.78$ cover the start errors and rounding. Mode 0 additionally
has $b>\rho+.228$ since $2a>(\log2)/3$.
\item At the new $r$ require $1.001Nqd_1\ge3W(r)$.
Apply the gcd, triangle, sign and nearby-point tests.
The triangle test uses $\lfloor\max(yq,xd_1)/3\rfloor+30$.
The $30$ ticks cover the start error divided by three, the offsets
below $1.43$ ticks and the floor loss. The base itself has maximum
below $.72+.347<K$.
\end{enumerate}
For nonzero $k$ the signed nearby-point test uses $10$ ticks,
enough for $3.2E$. For $k=0$ keep the first projection formula.
Since $Y_2=-M_1/(1-\alpha\beta)$ and $|Y_2|<3H(15)$, the ticks
of $-Y_2$ lie in $[c-2,d_1+2]$. Use $mY_2$ in the second coordinate,
with error $10+\lceil3|l|/N\rceil$ ticks for both increment and
translate, by $|u|<.001$ and $N|c_1|\le1.001E<.0003$.
\section{The concurrent branch}\label{five:concurrent}
This section concerns three pairs only. For $d=0$ the line through
$A,B$ passes through the intersection of the first two lines by the
frame coordinates. Here $k>0$ since $h,j>0$ in the initial orientation.
Sort to $a=a_3\le s=a_1\le w=a_2$, keeping $A=S_3$. This can reverse
orientation. We must now allow modes 0 and 3. Write $B_3=B$,
$p_3=p$ and $v_i=B_i-S_i$, $\ell_i=b_i-a_i$, $\eta_i=q_i-p_i$
with $b_3=b$. Let $r_1=(-2,1,1)$, $\omega_1=(0,1,-1)$ and use
cyclic translates for the other types. In unprojected logs the common
point is
\[
 X=S_i-w_i v_i=t_i r_i+e_i\omega_i,\quad
 t_i=a_i-w_i\ell_i,\quad e_i=(1+w_i)p_i-w_iq_i .
\]
In the initial frame $w_1=y/N,\ w_2=x/N,\ w_3=h/i=k/j$ are positive.
They are intrinsic ratios in the oriented steps, and remain positive
after relabeling. In the sorted frame the same formulas hold with
the new indices. The line signs at $B$ and the positive differences
$i,j$ still hold as in Section~\ref{five:frame}, so $h,k>0$.
Since $|q_i|<|p_i|$ we have $|e_i|\ge|p_i|$ with the sign of $p_i$.
The half differences $e_i$ sum to zero and $3t_i=e_j-e_k$ cyclically.

\subsection{Accuracy of intersection}
Write $E=\e^{-3s}<.00575$. For the first two lines the slopes have
modulus $\le.334E/\ell_i$ using $\ell_i/l_i<1.0003$.
Their intercepts are bounded by
$E+.334E(3a_i+.003)/\ell_i<2E$, since
$3a_i+.003<2.5(a_i+\rho-.002)$ by (P).
Solving the two equations bounds both projected coordinates of $X$
by $2.1E$, so $|p|\le|e_3|<.0121$ and $|t_i|<.013$.
As a result
\[
 0<w_i\le\frac{a_i+.013}{a_i+\rho-.002}<.79,\qquad
 |p_i|\le |e_i|\le1.8|p_i|.
\]
Here the upper fraction increases in $a_i$, so substitute (P) and
then $\rho=3.5$. For the second bound use
$|q_i|/|p_i|\le \exp(-3\ell_i)/.97<.001$ from (G).
In particular $|\eta_i|\le1.001|p_i|$ for all three.

The cross determinant between the two earliest gives
$a+s>\rho-.016$, since $.0121+.00288+.00012<.016$.
The vanishing sum implies $\theta(a)\le3.6\theta(s)$.
Since $\theta(a)<.0121$, $\e^{-3a}=2\sinh\theta(a)<.025$ and
$\theta(a)\ge.999\,\e^{-3a}/2$. Thus $s-a<.43$ and
\[
 a>\rho/2-.223,\qquad M:=\theta(a)<.0052,\qquad
 |t_i|\le1.2M,\qquad |p_i|\le M.                              \tag{C1}
\]

\subsection{All three ties}
For cyclic $i,j,k'$ the bracket in original area units expands as follows.
\begin{align}
 \frac{[v_{k'},S_i+S_j-2S_{k'}]}{\ell_{k'}}
  ={}&3(a_i-a_j)+p_i+p_j+4p_{k'} \nonumber\\
    &+\frac{\eta_{k'}}{\ell_{k'}}
           (-a_i-a_j-4a_{k'}+p_i-p_j).                         \tag{C2}
\end{align}
Indeed for $(i,j,k')=(1,2,3)$ bracket with $r_3$ takes the second
minus the first coordinate and bracket with $\omega_3$ their sum.
Cyclic permutations preserve area. The coefficient of $\eta_{k'}$
in absolute value is at most
\[
 \frac{2(3\rho+1.736)+4a_{k'}+2M}{a_{k'}+\rho-.002}<7.1
\]
by (C1), or by multiplying out and using the lower bound for $a_{k'}$.
The total error from $3(a_i-a_j)$ is below
$13.2M<.069<.0984<V_0/H\le V/\ell_{k'}$.
Thus a nonzero bracket has the leading sign. A zero bracket gives
$|a_i-a_j|<4.4M<.023$.

Let $D_{ij}$ denote the absolute determinant of the two integral
start columns. The logs of $D_{13},D_{23},D_{12}$ differ respectively
by less than $.00015$ from
\[
 s+a-\rho-p_1+p,\quad w+a-\rho+p_2-p,\quad s+w-\rho+p_1-p_2 .
\]
The omitted term has size $\e^{-2(a_i+a_j)-\rho}\le\e^{-3\rho+.032}$
after normalization and $D_{ij}\ge1$, proving the stated log error.
Equality of all three determinants would put all three parameters
within $4M+.0003<.022$. Even a range of $.023$ is impossible.
Two $e_i$ have the same sign, with combined magnitude at least
$2\e^{-3(.023)}M>1.8M$, since $|(\log\theta)'|\le3$.
This already excludes a zero bracket for the extreme pair.

If the lowest two have zero bracket, their offsets have opposite
signs since $1+\e^{-3(.023)}>1.8$. Thus
$|p+p_1|\le3M(s-a)$ by the derivative of $\theta$. In (C2) this yields
\[
 s-a\le\frac{4+7.1(1.001)}{3-3M}\theta(w)<3.8\theta(w).
\]
The two dominant exponents for $D_{12},D_{23}$ differ by at most
$(1+3M)(s-a)+2\theta(w)<6\theta(w)$. Hence
\[
 |D_{12}-D_{23}|\le6\theta(w)\e^{s+w+.011-\rho}+2\e^{-\rho}
 \le3\e^{-a+.011-\rho}+2\e^{-\rho}<1 .
\]
Their common value divides $D_{13}$, since completing the primitive
common column to a unimodular basis makes the other second coordinates
equal to that common value up to sign. The ratio is at most
$\exp(4M+.0003)<2$ by $a\le w$. This forces all three equal.

If the upper two have zero bracket, $w-a<.454$. The dominant
exponents for $D_{13},D_{23}$ differ by less than $8.4M$. Therefore
\[
 |D_{13}-D_{23}|\le9M\e^{2a+.465-\rho}+2\e^{-\rho}
 \le4.5\e^{-a+.465-\rho}+2\e^{-\rho}<1 .
\]
Again their common value divides $D_{12}$, with quotient at most
$\exp(.454+.022)<2$. This excludes the last possible tie.
In the ordered frame the three brackets before division by $\ell_{k'}$,
in units of $V$ for $k'=2,1,3$, are $-(y-h),x-k,A'-B'$. We conclude
\[
                    y>h,\qquad x>k,\qquad B'>A'.              \tag{C3}
\]

\subsection{Scale, bounds and congruence}
Write $z=3a$, $\xi=3.5z/\rho$. By (C1) $4.5<\xi\le z$.
Both $u,v$ differ from $z$ by at most $.0052$ and both projected
line values at $A$ differ from $z$ by less than $.024$.
Each entry in the first row below divided by the corresponding
proxy in the second row lies in $[.98,1.02]$.
\[
\begin{array}{c|ccccccc}
 &3s&3w&3\ell_1&3\ell_2&3\ell_3&3b&V\\\hline
 \text{proxy}&yz/h&xz/k&Nz/h&Nz/k&iz/h&(h+i)z/h&Nz^2/(3kh)
\end{array}
\]
For the starts use $3s,3w>5$ and the $.018$ projection error, giving
ratios between $(1-.024/4.5)/(1+.018/5)$ and
$(1+.024/4.5)/(1-.018/5)$. For the first two lengths use the
exact $l_i$ formulas, $3|\ell_i-l_i|<.0053$, $3\ell_i>15$ and
$|\alpha\beta|<10^{-6}$. For the area use the product of the two
projection factors divided by $1-\alpha\beta$. Finally
$3\ell_3=(z-3t_3)i/h$, and addition of $z$ gives the $b$ estimate.

For $r=y-h\ge1$, (C2) for $k'=2$ gives
\[
 rV/\ell_2<1.29+13.2M<1.36,\qquad
 r<1.36H/V_0<14,\qquad \rho<1.48+24(1.36)=34.12 .
\]
The last implication uses the exact $24V_0/H$ identity.
In particular $z<9\cdot35+5.208<321$. Also
$V/\ell_2=(l_2/\ell_2)\widetilde v/h\ge.999(z-.024)/h$,
so $r(z-.024)/h<1.36/.999<1.3614$. Since
$z=3a>3(\rho/2-.223)\ge4.581$, this gives $r/h<.30$ and hence
$zr/h<1.3614+.024(.30)<1.37<1.4$.

The grid uses
\begin{gather*}
 1\le k,h,x,y,A',B'\le375,\qquad 1\le i,j,N\le7500,\qquad 1\le g\le65,\\
 \xi\le\min(37,38k/x,750h/(N+y),750k/(N+x),750h/(h+i)),\\
 \xi^2N\ge69kh,\qquad 5\max(x,y)\le4N,\qquad 5h\le4i .
\end{gather*}
Here are details of the size bounds. Put $T=3\rho+1.736$.
For $k,h,x,y$ the projection estimates suffice. For $A',B'$ use
the brackets of $v_3$ with $S_i-A$ for $i=1,2$. The ray terms
have magnitude $3\ell_3 a_i$ and the other terms total at most
$4M\ell_3+4M(a+a_i+.01)<.15H$. Thus the six small indices are
at most $(9\rho+5.21+.15)H/V_0<375$. The three step brackets give
$i,j,N$ in absolute value in units of $V$. In original units each
is bounded by $3H^2+8H(.0053)+2(.0053)^2<3.01H^2$ by expansion.
The ray contribution to the start determinant is $3(sw+as+aw)$.
Its error is at most $24TM+8M^2$ since each ray difference has
coordinate modulus $\le3T$ and the angular difference $\le2M$.
Thus $g\le9(T+.014)^2/V_0<57$. All these normalized bounds
decrease from $\rho=3.5$. For $\xi$ use (P) at $a,w$,
$3H\cdot3.5/(.98\rho)<744$ for the three later marks, and
$3(3.5)^2 V_0/(1.02\rho^2)>69$ for the area. The last two linear
conditions follow from $w_i<.79$.

By (C3) the loop may take $y=h+r$, $1\le r\le14$, and
$x>\!ky/h$ since $B'/A'=hx/(ky)$. Put $m_0=\gcd(ky,hx)$.
The coprime ratio gives
\[
 A'=mky/m_0,\quad B'=mhx/m_0,\quad
 i=mhN/m_0,\quad j=mkN/m_0,\qquad m\in\Z_{>0}.
\]
Conversely the integrality of both $i,j$ is equivalent to
$m$ divisible by $m_0/\gcd(m_0,N\gcd(k,h))$. Iterate all multiples
through $B'\le375$, for every divisor $N\le7500$ of $xy+ky+hx$
with quotient at most $65$. The loop may break when $i$ or $j$
is too large or when the upper scale has become too small for the
lower scale or area, since $i,j$ increase and the upper scale never
increases with $m$. The test $5h\le4i$ skips a single failure,
as required. Apply the gcd and both possible sign masks.

Let $U_*$ be the resulting upper bound on $\xi$, using one extra
tick after integer divisions. When $g>1$ the inequality
$1.02xU_* /(3k)<6.27$ is impossible. Indeed $3.5w/\rho$ is bounded
by that left side and all scaled angular errors are below $.006$,
whereas $3.5K/\rho\ge6.28$. This puts every start in the affine
triangle. For the nearby-point check instead scale the logs by
$U_*/z\ge3.5/\rho$. The scaled thresholds are at least
$3(3.5)-.72$ and $2(3.5)-.72$. The scaled $u,v$ are in
$(1\pm.0013)U_*$ since $.0052/4.5<.0013$.
The scaled error $3.2E$ is at most $.0045U_*$. Thus the single
scaled test is valid without fixing $\rho$.

The lower bound on $\xi$ comes from $4.5$ and $\xi^2N\ge69kh$.
In integer bisection keep the lower pointer, initially $45000$,
advancing it only at strict failures. It remains a lower bound
even if the initial pointer already satisfies the area condition.
For unscaled $u$ subtract $60$ ticks from this lower bound, and
add $60$ ticks to the upper cap $\min(321,1.4h/r)$ rounded outward,
since $\xi\le z$ and $|u-z|<.006$. Output every allowed mode
separately, using positive-index codes 1 and 2 for modes 0 and 3.

\subsection{The angular test on the unscaled interval}
By (F),
\[
 |3s-(y/h)z|\le6(y/h)\e^{-z},\qquad
 |3w-(x/k)z|\le6(x/k)\e^{-z}.
\]
For the first divide the error by $\e^{-z}$ and bound by
$1.5(1+y/h)+1.001g/h$. Indeed $v-z=p$ and each start angle
is at most $\e^{-z}/2$ in modulus. Now
$g/h=(y/h)(x+k)/N+x/N\le1.6y/h+.8$ and $y/h>1$.
Likewise $g/k\le1.6x/k+.8$. Use
$\e^{-z}\le1.01\e^{-u}$ and $|z-u|\le.51\e^{-u}$.
For $l\le u\le r'$ and $c=y/h-1>0$ this gives
\[
 cl-8(1+c)\e^{-l}\le3(s-a)\le cr'+8(1+c)\e^{-l}.
\]
Use $x/k-1$ for $3(w-a)$. Both differences are positive by the
ordering and (C2)--(C3).

For each $i$, $|q_i/p_i|\le1.001\e^{-3\ell_i}<4\cdot10^{-7}$.
Write $e_i=(1+w_i)p_i(1-\frac{w_i}{1+w_i}q_i/p_i)$.
The ratio of $\theta(a_i)$ to $\e^{-3a_i}/2$ lies between
$1-\e^{-6a}/24$ and $1$. Dividing the vanishing sum by $e_3$
and multiplying by $1+w_3$ therefore gives
\[
 0=1+h/i+\sigma_1(1+y/N)\e^{-3(s-a)}(1+\delta_1)
           +\sigma_2(1+x/N)\e^{-3(w-a)}(1+\delta_2),
\]
where $\sigma_j=\operatorname{sgn}(p_j/p)$ and $|\delta_j|<.0001$.
Indeed the multiplicative corrections lie between
$(1-4\cdot10^{-7})(1-\e^{-6a}/24)/(1+4\cdot10^{-7})$
and its reciprocal. Both signs relative to the base come directly
from the low two mask bits, complemented together for mode 3.

The code clears $iN$, rounds the lower exponent argument down, the
upper up, enlarges by the ceiling of the angular error, then uses
the decreasing exponential. The upper word comes from directed
rounding at scale $10^8$. Subtraction of one for the lower word
requires the separate check by \file{checkexp.cpp} of all $200001$
entries. Above argument 20 use $[0,10^{-8}]$. A negative lower
argument allows upper bound one since the differences are positive.
The upper argument is always nonnegative. Each factor is widened
separately. Only if every allowed relative sign pair fails is the
interval discarded.

In \file{angular.cpp} also use $|v-u|\le1.1\e^{-l}$ and the allowance
$4\e^{-l}$ for the projection and lattice errors. These follow from
$E\le \e^{-z}\le1.01\e^{-l}$ and $b>a$. Both projections are positive,
so the ordinary length and $b$ enclosures apply. Repeat the height
inverses and (G), use $a+s>\rho-.016$, $a\le s\le w$,
$s-a<.43$ and the upper area test. For the triangle $w_++ .006$
bounds every start maximum. Apply the unscaled lattice check.
The coarse intervals have width at most $1000$ ticks. For each
passing interval use closed pieces of at most $25$ ticks. Both loops
clip at the right endpoint and include any final singleton. The
left endpoint of the first success and right endpoint of the last
enclose even a disconnected surviving set.
\section{Real equations and certified rejection}\label{five:interval}
Write $c=b_1,e=b_2$ in this section. A solver input, called a row, consists of the mode,
$k,h,i,j,x,y,N$, a closed $u$ interval and a closed $\rho$ band.
Grouped binary input recovers the interval by the original table and
(N2) from the same labels, without subcell truncation. In text format the
two endpoint ticks follow the eight labels. Use
$v=\gamma u+F_0(u)$ with
\[
\begin{array}{c|ccc}
 \text{mode}&\gamma& F_0(u)& F_0'(u)\\\hline
 0&1&\log(1+\e^{-u})&-1/(1+\e^u)\\
 1&0&\log(1+\e^u)&1/(1+\e^{-u})\\
 2&0&\log(1-\e^u)&1/(1-\e^{-u})\\
 3&1&\log(1-\e^{-u})&1/(\e^u-1)
\end{array}
\]
These are the four sign relations in Section~\ref{five:frame}.
Mode 2 has $u\le-.11$, and mode 3 has $u\ge4.494$, so the two
subtractions have positive log arguments and the derivative denominators
are separated from zero. Neither zero-projection mode is singular
at the included $u=0$ endpoint.

\headfive{Initial and contracted boxes}
For a band $[R,R']$, start $s,w$ in $[R/2-.09,3R'+1.736]$ and
$b,c,e$ in $[R-.002,H(R')]$. In modes 1 and 2 change the lower
endpoints of $b,w$ to $R-1.7,R-.002$ respectively.
These enclose the bounds from (P), (G), (X) and the estimate for $m$.
Use the full band for $\rho$. In modes 0 and 3 take $a=(u+v)/6$,
and in modes 1 and 2 take $a=(v-2u)/6$. Reject if the enclosure for
$a$ lies strictly below zero. Apply $s,w,b\ge a$, (P) at $s,w$
and (H2) at $b,c,e$.
Apply (G) to $s,c$ and $w,e$, and to $a,b$ in the three-pair case
or $a,w$ in the triple case. Use the inverse upper bounds on $\rho$
from the same gaps and the inverse lower bound
$\rho\ge(\max(b,c,e)-54)/54$. For either orientation in the three-pair
case apply
\[
 s\ge\rho-(2v-u)/3-.027,\qquad
 w\ge\rho-(2u-v)/3-.027
\]
also as upper bounds on $\rho$. These use the actual coordinates at
$A$ and $.00812<.027$. Using an older enclosure on the right when
several variables change within a pass is safe by inclusion.

\headfive{Equations and scalar contraction}
Before fixing signs use $[-\e^{-3t_-}/2,\e^{-3t_-}/2]$ for an angle
at $t$. If this common box is not rejected, take all allowed masks,
evaluating $\pm\theta$ with the specified sign. Use (F) for $s,b$,
then for $w$ and the other expression for $b$ when $k\ne0$.
For $k=0$ use (Z) for $u$, then the $j$ equation for $Y_2$ and
the $k=0$ expression for $w$. Use the step equations for $c,e$.
For $k\ne0$ let $\mathcal C$ be the right side of (E) and
$G(u)=n F_0(u)+(n\gamma-t')u$.
First check interval overlap of $G$ and $\mathcal C$. If the
derivative enclosure on the current interval $I_u$ misses zero,
every possible solution lies in
\[
      I_u\ \cap\left(u_0-\frac{G(u_0)-[\mathcal C]}{[G'(I_u)]}\right)
\]
for any midpoint $u_0$ in the interval. Apply the mean-value theorem
only to $G$, using the value of $\mathcal C$ at the solution in its
enclosure. This argument requires no independence of the two sides.

\headfive{Trace tests}
At $A$ use log components $((2v-u)/3,(2u-v)/3,-(u+v)/3)$
and signs $\alpha_i$. A mark of type $i$ with parameter $t_0$ and
offset $p_0$ has signs $(-1,\varepsilon,-\varepsilon)$ cyclically,
$\varepsilon=\operatorname{sgn}(p_0)$. Its quotient $Z$ by $A$ and
the inverse are integral units. For cyclic $i,j,l$ and $\nu=\pm1$,
\[
 \varepsilon\Tr Z^\nu=
 \alpha_j\e^{\nu(t_0+p_0-A_j)}
 -\alpha_l\e^{\nu(t_0-p_0-A_l)}
 -\varepsilon\alpha_i\e^{\nu(-2t_0-A_i)} .
\]
In the unsigned pass symmetrize the last term and bound the other
offsets by their unsigned intervals. The checks at $S_1,S_2,B$
may be taken in either order or skipped. In the zero case use the
inverse at $S_1$ since the forward trace is already known. An enclosure
$[l,r]$ rejects exactly when $\lceil l\rceil>r$.

\headfive{Interval Newton elimination}
Only with fixed signs and $kh\ne0$ use
$Y=(s,w,b,c,e,u)^t$ and
$\Phi(Y)=(p_1,p_2,q_3,q_1,q_2,F_0(u))^t$.
The system $\mathcal A Y+\mathcal B\Phi(Y)=0$ consists of the first
two and the fourth equations of (F), the two later equations
\begin{align*}
 3h(c-s)-Nv+h(p_1-q_1)-2(N+k+x)p_2+2(k+x)q_2&=0,\\
 3k(e-w)-Nu+2(N+h+y)p_1-kp_2-2(h+y)q_1+kq_2&=0,
\end{align*}
and (E) with the correction subtracted. We checked the arrays in \file{newton.hpp}
by running \mbox{\file{python3 -B check_newton.py}} in \file{Computations}.
For each possible solution and the current rounded midpoint $Y_0$,
\[
 (\mathcal A+\mathcal B\operatorname{diag}(d_j))(Y-Y_0)
                   =-\mathcal A Y_0-\mathcal B\Phi(Y_0).
\]
Each nonlinear coordinate depends only on its own variable. Apply
the scalar mean-value theorem separately, with derivative $-3\tanh p$
for a signed angle $p$ and the displayed derivative for $F_0$.
There need not be a common intermediate point.

Forward interval elimination encloses the elimination on this exact
system. An uncertain pivot among the first five returns without a
Newton rejection. In back substitution a row may reject when the
diagonal interval times the current displacement interval is disjoint
from the remaining right side. This uses no division. Intersect with
a quotient only when the diagonal interval omits zero. By induction
the exact displacement survives every contraction, even when a final
diagonal interval contains zero. No nonsingularity assumption is used.

\headfive{Rounding and range}
Assume the advertised MPFR operations with correct directed rounding,
thread-local operation and exponent limits extending at least from
$-2^{29}$ to $2^{29}$. We use the standard exponent range, without
any change by the code. In \file{box.hpp}, lower and upper operations
round down and up. Negation exchanges endpoints. Multiplication of
two intervals takes the extreme values of all four directed products.
For a positive divisor interval the lower quotient uses its left
endpoint for a negative numerator lower end and its right otherwise,
and the upper quotient uses the opposite choice for its own sign.
A negative divisor is handled by sign reversal. Every minimum or maximum
of two endpoints of equal precision selects a representable endpoint
exactly, including the lower endpoint of \file{greatest}. Integer scalars satisfy
the explicit signed-long guard and are exactly representable.
For the trace test a fractional endpoint has a representable ceiling
at its own precision, and larger spacings correspond to integral
endpoints already. Integer equality is retained. An upper endpoint
converted to double with upward rounding can be strictly negative
only when the real upper bound is negative. Other double conversions
determine order, diagnostics or a split choice.

For clarity about very small nonzero pivots, the following loose
exponent bound suffices. Bound nonzero endpoint magnitudes between
$2^{-B}$ and $2^B$. At precision at most $320$ a sum or difference
uses at most $\max(B_1,B_2)+324$ by dyadic spacing, allowing zero
separately. Products or quotients by nonzero endpoints cost at most
$B_1+B_2+2$. Solver parameters are bounded by $14634$,
$|u|<322$ after outward conversion of the exact tick bounds,
and the exponential arguments have modulus below $44000$. The two
logarithms with subtraction use $u<-.109$ or $u>4.49$ even after
conversion. The angles, their nonzero hyperbolic tangents, log functions
and nonzero elementary slopes have nonzero magnitudes above
$2^{-65000}$, using the domains above and $\e^{-44000}>2^{-64000}$.
This estimate concerns elementary functions before linear cancellation.
In the nonzero-$k$ Newton calls all input coordinates stay bounded
away from zero by $.05$. Differences from midpoints can also be
bounded with the dyadic rule. In the zero branch a new near-zero $u$
is obtained only by intersecting with $3p_1-q_1$ or by at most $40$
midpoint splits in a one-sided interval. There is no division by $u$.

Thus $B=75000$ suffices for the initial augmented Newton array and
displacements, including products with the integer coefficients
and sums of at most twelve terms. Five elimination stages with
$B\gets3B+350$ suffice for the triangular array. With this last
bound $B_5$, six back substitutions starting at $75000$ increase
the bound by at most $2B_5+3000$ each (at most five subtractions,
one quotient and one recentering). The result is below $2^{28}$.
The scalar contractions have only one nonconstant derivative division
and require much less. The bounds reset because the contracted boxes
are intersected with the original domains. In particular no step
relies on arithmetic with nonfinite endpoints.

\headfive{Closed cover and retries}
Boxes pass to children by value. The unsigned root may reject all
signs at once. Otherwise all permitted signed roots must close.
Splits use a strictly interior representable midpoint and both closed
halves. If one child is undecided it is sufficient to mark the whole
row undecided. A failed interior test, a depth limit or a node cap
cannot certify the row. Finishing an iteration budget without a
contradiction gives no rejection. The saved record (a residual) for an undecided
row contains the original labels and the \emph{entire original}
$u$ interval. Retry uses the same full $\rho$ band and starts afresh.
In particular no unresolved subbox can be dropped just because other
boxes for the same labels have closed.

\headfive{Why the cover matters}
Uniqueness of the real solution of the displacement equations would be
unsafe. For instance the entry on line $8309$ of \file{lower33/retry.txt},
with sign code $20$, is
\[
 (0,35,31,1417,1600,39,37,3947,44355,87422).
\]
The audit encloses two solutions with the same signs in the same band.
Their $u$ intervals are $[5.179860,5.179861]$ and $[5.476209,5.476210]$.
The respective forward traces for $S_1/A$ lie in
$[-247.378811,-247.378810]$ and $[-339.412147,-339.412146]$.
Both exclude integrality separately. A connected interval enclosing both
contains integers. The split in $b$ at depth seven separates the branches
and each closes at depth seventeen on retry. The two real solutions
are controls for the algorithm, not integral marks.

\headfive{Checks on the execution path}
The unsigned node has a budget of three passes, a signed root eight
and a descendant four. The counter cap is relative to the beginning
of the row. The call for a split tests its lower child first. If this
child is unresolved, the upper child need not be entered. Likewise
there is no need to visit the remaining signs of an unresolved row.
In either event the row is counted once and emitted once. In
\file{verify.cpp} one worker handles each consecutive group of at most
192 inputs. Its counters and residual stream are private. Concatenation
in group order preserves the order of the parent rows. The solver
does not pass a contracted sign box to the next worker or to a retry.

There is a useful necessary relation between the available counters.
Suppose no row fails its initial sign mask. Let $R$ be rows, $A$
signed roots visited, $N_v$ nodes and $C$ the sum of the three node
rejections. Let $O$ denote unresolved rows. Let $E$ count unsigned
nodes that pass to signed roots, and let $J$ count binary splits
where just the first child was entered. Then
\[
  2E+J=N_v+R+A-2(C+O),\qquad
  O\le E\le\min(A,R),\quad A\le4E,\quad 0\le J\le O\,d_{\max}.
\]
Indeed the signed forest has $C+O-R+E$ leaves and $A$ roots.
In a forest with zero, one or two children the number of two-child
vertices is the number of leaves minus the number of roots. Every
one-child vertex lies on the path to the sole unresolved leaf in its
row. Counting all signed vertices and adding $R$ unsigned vertices
gives the identity. These checks apply to each group separately.
The right side is $15\,057\,445$ over the first pass. On retry it is
$161\,176$ with $J=0$, so all $80\,588$ retries reached fixed signs.
The sum of their mask sizes must equal $A$. This gives a check
independent of the solver's label reconstruction.

\headfive{Reconstructing saved intervals}
For each saved ordinary residual one can recompute the first and last
possible ticks by integer order statistics on the cumulative envelopes
of Section~\ref{five:ordinary}. The companion check also tests all
subset sums of the five sign columns for membership in $2\mathcal L$.
A relation holds precisely when the sum has even coordinates and its
half lies in the lattice by the minor test. There are eight such
subsets, including the empty subset. Testing the componentwise products
of the physical signs on them gives the mask without choosing a pivot.
This recovers every saved endpoint and the sign counts in the ledger.
Ordering against the complete parent files additionally uses the
archived raw audit.
\subsection{An alternative to angular trimming and interval Newton}
We give a second numerical exclusion for every ordinary retry and
for every oriented concurrent row \emph{before} angular trimming.
The remainder of the search is unchanged. This calculation uses
integer intervals and subdivides only $u$. For ordinary retries the
domain is $[0,13]$ by C4. For concurrence use $[4.494,\infty)$ in
both modes, since $3a>4.5$ and $|u-3a|<.0052$.
Neither calculation uses the stored endpoints to restrict the domain.
The concurrent check retains the upstream scale, lattice and sign
tests that produced the oriented records. It uses each recorded
orientation, then tests all four choices of signs for $p_1,p_2$.

\headfive{The concurrent tail}
The following simple comparison makes the unbounded domain inexpensive.
For each retained oriented label check $y>h$, $x>k$, $y\le2h$,
$x\le9k$, $g\le13$, $x+y\le N$ and
\[
 \frac{i}{h+i}\left[
 (1+y/N)\e^{-25(y/h-1)}+(1+x/N)\e^{-25(x/k-1)}
 \right]<.997.                                                 \tag{CT}
\]
These checks hold on the entire untrimmed list. Over all
$168\,207$ oriented records the largest left side of (CT) lies
strictly between $.99624926$ and $.99624927$. It occurs in mode~0 at
$(k,h,i,j,x,y,N)=(36,72,1252,626,38,73,626)$.
To certify the maximum, for each exponential $e^{-z}$ we used the
alternating sums through degrees 25 and 26 at $z/1024\le 200/1024$,
then squared ten times, rounding outwards at scale $2^{150}$.
Suppose $u\ge25$ and put $t=\e^{-u}<2\cdot10^{-11}$.
Then $t(1-t)\le |F_0(u)|\le2t$ and
$\e^{-3a}=t\exp(-F_0(u)/2)\le t/\sqrt{1-t}$.
As $s,w\ge a$, both initial offsets are bounded by $t$.
By (G) the three later offsets have absolute value at most
$\e^{-3(2a+3.498)}/2<t^2$. The first two equations of (F) give
\[
 3s\ge(y/h)u-80t,\qquad 3w\ge(x/k)u-80t.
\]
Indeed the losses in units of $t$ are bounded by
$2y/h+1+2(1+y/h+g/h)+2g/h$ and
$1+2(1+x/k+g/k)+2g/k$, respectively. Since $h,k\ge1$, the
bounds $y\le2h$, $x\le9k$ and $g\le13$ make the two losses at
most $63$ and $73$ in these units.
For $d=0$, the coefficients $h(j+A')/n,k(i+B')/n$ are
$i(1+y/N)/(h+i),i(1+x/N)/(h+i)$. Also
$(kh+hA'+kB')/n=(h+i(x+y)/N)/(h+i)\le1$.
Divide (E) by $nt$ and use $2|p_1|\le\e^{-3s}$,
$2|p_2|\le\e^{-3w}$. Since $y>h$ and $x>k$, both exponentials
in (CT) are decreasing functions of the parameter. Replacing $25$
by $u\ge25$ cannot increase either term. We obtain the contradiction
\[
 1-t\le |F_0(u)|/t<.997\e^{80t}+2t
 \le .997/(1-80t)+2t<1-t.
\]

\headfive{Finite intervals}
For the remaining intervals take all four choices of the signs
of $p_1,p_2$. In the sorted concurrent frame $s,w$ remain
the two starts other than $A$. For both calculations C2 gives
$\min(s,w)>\rho/2-.03\ge1.72$, so we may start with $s,w\ge1.65$.
Each node starts afresh. For a parameter with lower bound $l$
allow either sign and magnitude at most $\e^{-3l}/2$.
Apply this rule to $p_1,p_2$ on the first pass, and on all passes to
$q_1,q_2,q_3$ using $c\ge2s+3.498$, $e\ge2w+3.498$,
$b\ge(u+v)/3+3.498$. The first two equations of (F) supply
finite intervals for $s,w$. Intersect with the preceding bounds.
The last equation of (F) can raise the lower bound on $b$,
after which we bound $q_3$ again. Test (E) for inclusion of zero
with left side $nF_0(u)-du$. Repeat three times using the chosen
signs and the exact angle function for $p_1,p_2$. Test the forward
traces at $S_1,S_2$ when the respective upper parameter is below
$25$ for retries or $20$ for concurrence. If no contradiction results,
use both closed halves. Count every failed split or resource stop
as unresolved. For every concurrent record with an unresolved leaf,
discard all four partial trees and restart all four on $[4.494,25]$
at higher precision.

\headfive{Integer enclosures}
Use scale $Q=2^{60}$ or $2^{120}$. Lower and upper operations round
outwards. The exponential table bounds $\exp(-j/256)$ between
consecutive multiples of $1/Q$. Start from the alternating sums
of degrees $19,20$ for $\exp(-1/256)$ and multiply successively
with outward rounding at scale $2^{100}Q$, checking containment
at every entry. At arguments beyond $48$ or $96$ respectively,
the last upper word $1$ suffices. For the residual below $1/256$
use alternating sums of degrees $5,6$ or $11,12$, respectively.
Use reciprocals for positive arguments with checked positive divisors.

For $z=\e^{-u}<1/32$ use alternating sums of degrees $11,12$
for $\log(1+z)$ and the first twelve terms with a tail at most
$z^{13}$ for $-\log(1-z)$. For larger $z$ in mode 0 use
$2\operatorname{arctanh}(z/(2+z))$ through degree $39$,
with tail at most the argument to power $41$ since it is below $.34$.
For $\operatorname{arsinh}$ the argument is below $1/128$ and
alternating sums of degrees $5,7$ suffice.
The fast calculation uses signed 128-bit integers. Series products
before rescaling are at most $4Q^2$ and reciprocal numerators below
$2Q^2$. Linear terms and the cleared products in (CT) are below
$2^{45}Q$ by the checked label sizes. Each trace uses at most three
exponentials of stored size at most $Q^2$. The second calculation
uses arbitrary precision integers.

\begin{center}\small
\begin{tabular}{@{}lrrr@{}}
\toprule
Independent calculation & Rows & Nodes & Rows left \\
\midrule
Ordinary retries & 80,588 & 12,910,230 & 0 \\
Concurrent before trimming & 168,207 & 22,150,978 & 187 \\
Concurrent at $120$ fractional bits & 187 & 585,012 & 0 \\
\bottomrule
\end{tabular}
\end{center}
The $168\,207$ concurrent rows represent $107\,434$ distinct
seven-tuples, of which $60\,773$ occur in both orientations.
The $7\,912$ open leaves of the first pass belong to $187$ oriented
rows ($139$ distinct seven-tuples). All $4\cdot187=748$ new trees
closed. The first pass reports one-based positions in \file{rays.txt}
and exits with status 1 for pending rows. The wide pass must exit
with status 0. A separate calculation at $144$ fractional bits closed
the same $748$ sign cases in $13\,384$ nodes.
The route still requires the oriented labels, the ordinary first pass and the
signed searches. It avoids angular trimming and the Newton test on the rows above.

\clearpage
\section{Execution record and conclusion}\label{five:ledger}
Take the R1a launch packet and successful return identified by the
SHA-256 digests below, in that order. The port to the Linux data model
is included. These digests identify the original archives. The supplement
shortens local paths in the return records and supplies separate digests.
\begin{center}\small\ttfamily
68a98af6cdc9d98933b82795a344e1eb993bbca328b1d898daddfac42873a10f\\
73d11da8b92b834a2728303cd09b10a7e7e1e812ff3ac3c6bf4b222af0b9107e
\end{center}
All domains are closed, with harmless duplication at shared endpoints.
The tables count records at specified stages. A join may have several
outputs. A row can have several signs or represent no cubic at all.

\headfive{Ordinary bands}
Each band requests $k,h=1,\ldots,175$, $i,j,N=1,\ldots,7500$,
$x,y=1,\ldots,375$. The stride is one. The $16$ consecutive blocks of
the first band start at $1$ and have successive inclusive right ends
\[
  1,3,4,6,8,10,13,16,19,22,26,29,32,37,41,175 .
\]
Each other band uses one block. The active $k$ files run from $1$
through $132,63,40$, respectively. Only the first band refines the
hull after the lattice cut. The negative-defect count is among
the written rows.
\begin{center}\small
\begin{tabular}{@{}lrrr@{}}
\toprule
Stage & $[3.5,6.2]$ & $[6.2,9]$ & $[9,270]$ \\
\midrule
Ratio hulls & 2,597,783,865 & 480,571,374 & 182,450,934 \\
Coarse bounds & 1,184,049,244 & 77,552,292 & 24,831,036 \\
Nonempty left list & 1,183,919,195 & 77,533,862 & 24,830,504 \\
Divisor joins & 83,267,708,078 & 2,178,686,370 & 949,738,013 \\
Third divisibility & 23,835,497,711 & 526,729,759 & 274,515,037 \\
Area and geometry & 14,656,892,818 & 204,992,531 & 54,298,066 \\
Primitive index & 14,211,291,706 & 199,936,320 & 53,108,176 \\
Triangle & 13,219,726,884 & 173,387,008 & 45,170,038 \\
Sign mask & 6,129,237,661 & 84,517,303 & 22,435,875 \\
Lattice & 106,730,545 & 1,444,671 & 413,573 \\
Written & 20,779,328 & 1,444,671 & 413,573 \\
Of which $d<0$ & 36,185 & 2,639 & 0 \\
\bottomrule
\end{tabular}
\end{center}
\headfive{Signed and zero cases}
The lower rectangle is split across three jobs, codes $0,1$
together and codes $2,3$ separately. One job covers all four codes
on the higher rectangle. The stride in $I$ is one. The triangle
count includes the preceding divisibility, area and index conditions.
\begin{center}\small\setlength{\tabcolsep}{3pt}
\begin{tabular}{@{}lcrrrrr@{}}
\toprule
Band & Code / mode & Coarse & Joins & Triangle & Signs & Written \\
\midrule
$[3.5,9]$ & 0 / 0 & 6,632,693 & 80,896,500 & 13,932,632 & 9,730,472 & 179,663 \\
 & 1 / 1 & 6,632,693 & 80,896,500 & 13,933,802 & 9,731,306 & 179,684 \\
 & 2 / 1 & 586,265,805 & 23,383,857,393 & 1,649,952,694 & 720,039,341 & 4,276,359 \\
 & 3 / 2 & 634,923,402 & 27,727,563,828 & 1,996,840,694 & 883,439,271 & 3,439,985 \\
\midrule
$[9,15]$ & 0 / 0 & 618,824 & 3,879,290 & 891,531 & 507,868 & 1,252 \\
 & 1 / 1 & 618,824 & 3,879,290 & 891,576 & 507,898 & 1,253 \\
 & 2 / 1 & 4,498,499 & 46,218,913 & 1,389,569 & 695,278 & 21 \\
 & 3 / 2 & 8,594,271 & 176,718,849 & 7,138,488 & 872,237 & 32 \\
\bottomrule
\end{tabular}
\end{center}
The independent predictions in the supplement agree with the
$235$ ordinary ratio counts by $k$, the eight signed coarse totals
and the $19$ pairs of early concurrent counts. The signed grid logs the
coarse count by code and the output separately at each $|k|$.
The prediction tables are \file{ordinary_by_k.csv},
\file{expected_counts.csv} and \file{expected_signed.csv}
in \file{Upper/Checks/checks/prior} of the supplement.

\clearpage
\noindent
\begin{minipage}[t]{.48\linewidth}
\vspace{0pt}\small
\begin{tabular}{@{}lr@{}}
\toprule
Concurrent stage & Count \\
\midrule
Ordered pairs & 321,394,631 \\
Reduced ratio & 22,774,048 \\
Divisors & 16,919,633 \\
Scale and labels & 27,359,124 \\
Primitive index & 25,129,396 \\
Either sign mask & 16,280,758 \\
Triangle & 14,991,858 \\
Lattice & 107,434 \\
Oriented rows & 168,207 \\
Angular hulls & 2,575 \\
\bottomrule
\end{tabular}
\end{minipage}\hfill
\begin{minipage}[t]{.49\linewidth}
\vspace{0pt}
\textbf{Concurrence.}
One job covers $[3.5,270]$, with consecutive chunks of $20$ for
$1\le k\le375$ and a final chunk of $15$. The scale stage counts
admissible multiples for each divisor. Both signs survive for
$60\,773$ of the $107\,434$ lattice survivors. The two modes give
$93\,062$ and $75\,145$ rows, reduced to $1582$ and $993$ by
angular testing. The angular tick count $8\,119\,400$ sums
$z_1-z_0+1$ over the retained hulls.
\end{minipage}

\headfive{Solver}
Ordinary files store the seven labels in order, $14$ bytes per row
in format 1. For format 2 the two file indices are both $1$. Each
text row carries its own mode, labels and interval. First use
\file{verify} except on the concurrent rows, which use
\file{tighten}. Every nonempty retry file goes to \file{tighten}.
This is the same verifier built with \file{NEWTON}. Each row count
is checked against its generator or the preceding unresolved count.
\begin{center}\small
\begin{tabular}{@{}lrrrrr@{}}
\toprule
Run & Rows & Bits & Depth / limit & Nodes & Rows left \\
\midrule
\texttt{lower} & 20,779,328 & 160 & 12 / 12 & 63,767,207 & 80,588 \\
\texttt{middle} & 1,444,671 & 160 & 26 / 28 & 1,520,455 & 0 \\
\texttt{upper} & 413,573 & 288 & 0 / 32 & 421,434 & 0 \\
\texttt{zero} & 359,347 & 176 & 0 / 32 & 420,745 & 0 \\
\texttt{signed2} & 4,276,359 & 176 & 0 / 32 & 4,329,284 & 0 \\
\texttt{signed3} & 3,439,985 & 176 & 0 / 32 & 3,513,153 & 0 \\
\texttt{high} & 2,558 & 224 & 0 / 30 & 2,680 & 0 \\
\texttt{concurrent} & 2,575 & 224 & 11 / 30 & 135,873 & 0 \\
\midrule
First total & 30,718,396 &  &  & 74,110,831 & 80,588 \\
\midrule
Newton retry & 80,588 & 320 & 22 / 40 & 4,736,164 & 0 \\
\bottomrule
\end{tabular}
\end{center}
The first pass logs $4\,401\,576$ geometry, $16\,906\,897$ equation
and $28\,956\,854$ trace rejections. On retry these counts are
$68\,643$, $2\,243\,225$ and $84\,110$. They count tree nodes.
The sign-mask failure count is zero. The $80\,588$ distinct saved
rows have $35\,758$, $39\,349$ and $5481$ instances of one, two and
four signs, accounting for all $136\,380$ signed roots on retry.

\headfive{Extent of verification}
The records cover $23$ successful jobs. The nine saved deep checks
are selected runs whose disjoint union agrees with the all-job quick
scan. The first inspection rehashed $165$ job files. The subsequent
audit rehashed all $406$ against the separate raw archive, repeated the
serial deep checks and compared $81\,691\,199$ predicted band membership
decisions, including $50\,975\,378$ absences. All agreed.
These comparisons concern labels observed in at least one applicable band.
They leave as finite inputs the complete traversal before storage
and the correct execution of the interval rejections. The machine
hypotheses are given in C.B. Neither file identity nor a zero terminal
count alone establishes those inputs.

A second execution on 23 December 2026 used a fresh build from
the same C++ sources. With eight threads per job, the concurrent
job limit increased from four to six. All $23$ jobs reproduced the
SHA-256 digests of all $241$ generated inputs, $23$ retry files and
$16$ final residual files. Every recorded count agreed, including
the $240$ initial solver groups. The $80\,588$ retry rows agreed
byte for byte and no row remained open. This verifies reproducibility
under the stated machine assumptions. An omission common to both
executions must be addressed by the mathematical coverage argument
and the review of the implementation.

\headfive{Conclusion}
For $361<D\le D_*$ the short-list input and the independent completion
exclude the proposed six. Above $D_*$ the reduction selects six with
all required affine points retained. They have a covered label, a
covered sign pattern and parameters in a covered closed box.
Every rejection preserves any actual solution, and every unresolved
row was retried. The upper finite input therefore gives a contradiction.
This proves the conditional statement at the beginning. \hfill$\square$
\clearpage\setcounter{section}{0}\renewcommand{\thesection}{C.\Alph{section}}
\section{Paired starts without a cutoff on the mate}\label{five:pair}
Here is the interpolation proof of (P) from D.\,V.\ and G.\,V.\
Chudnovsky, \emph{Cubic Thue equations $F(x,y)=1$. At most six
solutions with one exception}, ``Two solutions on one type''.
We give it in the range needed here, retaining all integer orders.

Suppose two type-1 solutions $S,S'$ have $T\ge s\ge3\rho+1.736$.
The reduction identities in C3 already imply $4P_0\ge27a^2$ and
$D\ge P_0^2\ge49$, independently of (P) and of the enumeration.
We have $\rho>1/2$, $s>3.236$ and both angular moduli are below
$p=.000032$. The determinant of the least and one other factor gives
\[
 1\le|\det(S,S')|\le\e^{T-2s-\rho+p}+\e^{s-2T-\rho+p}.
\]
The second term is below $.024$, hence $T>2s+\rho-.1$.
If $T\le2s+\rho+.4$, the determinant has modulus one.
In this basis write $F=(1,c,d,1)$ in descending powers.
With $R=\e^{T-s}$ the three conjugate ratios are
$R^{-2},\sigma R\e^\eta,\sigma R\e^{-\eta}$, where $\sigma=\pm1$
and $|\eta|\le\e^{-3s}$. These give
\begin{align*}
 |c^2-4d|
 &=|4R^2\sinh^2\eta-4\sigma R^{-1}\cosh\eta+R^{-4}|\\
 &\le16\e^{-4s+2\rho+.8}+8\e^{-s-\rho+.1}+\e^{-4(s+\rho-.1)}<1 .
\end{align*}
Then $c=2h,d=h^2$, $D=4h^3-27$ and $P(S)=h^2<D$.
But $s>2\rho$ gives $P(S)>D$. Therefore
\[
                         T>2s+\rho+.4 .                        \tag{P1}
\]

\headfive{Two integer forms}
Fix any $r\ge1$ integral, $m=2r+1$, $n=3r+1$.
For $\epsilon=0,1$ set $d=r+\epsilon$, $N=n+\epsilon=m+d$.
In the form of degree $N$ with coefficients
\[
 C_i=(-1)^{N-i}\binom Ni\binom{i-r-1}d
 \quad\text{on }U^iV^{N-i},
\]
call the parts $i\le r$ and $i\ge m+\epsilon$ respectively
$L_\epsilon,H_\epsilon$. The falling-product convention gives exactly
these two blocks. Put $\mathcal P_\epsilon=H_\epsilon V'+L_\epsilon U'$.
On their support $I$ of size $m+1$,
$C_i=N!/(d!\prod_{j\in I\setminus\{i\}}(i-j))$.
Interpolation of each polynomial $\binom{i}{q}$ for $0\le q<m$
at $I$ gives $\sum C_i\binom{i}{q}=0$ by its highest coefficient.
Thus $(U-V)^m\mid H_\epsilon+L_\epsilon$.

The two simultaneous changes $(U,V)\mapsto(V,U),(U-V,-V)$
on both arguments preserve $\mathcal P_0$ up to sign.
Indeed each permutes $0,1,\infty$. With the second argument fixed
at one such point, the first has vanishing order at least $m$
there. For degrees $(n,1)$ the conditions at zero and infinity give
the two supports and the conditions at one have rank $m$ by
polynomial interpolation. The resulting line is invariant and each
change is an involution. Put
\[
 A_r=\binom{2r}r,\qquad B_r=\binom{3r+1}r,\qquad
 C_r^*=\binom{2r+1}{r+1}.
\]
The three factors on the right of the identity
\[
 H_0L_1-H_1L_0=\pm B_r C_r^*\{UV(U-V)\}^m                    \tag{P2}
\]
divide the left to order $m$ by the two supports and vanishing at one.
The degrees agree, and the term of $U$-degree $m$ fixes the constant.

\headfive{Integrality}
Use $\ell_i=X+Y\beta_i$, $U=\delta_1\ell_1(S)$,
$V=-\delta_3\ell_3(S)$ and the corresponding primed pair at $S'$.
Then $V-U=\delta_2\ell_2(S)$ and $UV(U-V)=W=\prod\delta_i$.
Permutations of the embeddings act through the two simultaneous
changes just used. In particular $|\mathcal P_0|$ is Galois invariant.
After dividing out any common integral coefficient factor,
$\mathcal P_\epsilon/W$ is integral in the splitting field. Indeed
divide the evaluated form first by $-\delta_1\delta_3$, obtaining
\[
 (H_\epsilon/U)\ell_1(S)\ell_3(S')
       +(L_\epsilon/V)\ell_3(S)\ell_1(S').
\]
Modulo $\delta_2$ the linear factors of indices $1,3$ agree, $U=V$,
and the sum of the two polynomial quotients vanishes on the diagonal.
This gives the remaining factor even at primes common to the gaps.

For $\mathcal P_0$ the integers $(g_1,g_2,g_3)=(2,3,20)$ respectively
divide the coefficient lists. Use $g_r=1$ for $r\ge4$.
If $\mathcal P_0\ne0$, the norm therefore gives
$|\mathcal P_0|\ge g_r\e^{3\rho}$.

\headfive{No exceptional order}
Arrange $U/V<0$ by placing the other negative factor in position 3.
If $\mathcal P_0=0$, then $(H_0,-L_0)=c(U',V')$ with $c\ne0$ by (P2).
The scalar $c$ has conjugates of equal modulus. To see this, take
the determinant of $(H_0,-L_0)$ with the variable second argument.
Under either simultaneous change of matrix $M$ this determinant changes
only by a sign, so the first vector transforms by $\pm M/\det M$.
Consequently $|\mathcal P_1|=B_r C_r^*|W|^m/|c|$ is also invariant.
Integrality of $\mathcal P_1/W$ gives $|c|\le B_r C_r^*\e^{6r\rho}$.

Inside each block the terms at this point have the same sign.
Thus $|H_0|\ge B_r|U|^m|V|^r$ and $|L_0|\ge A_r|V|^n$.
Use $|U|=\e^{\rho-2s}$, $|V|\ge\e^{\rho+s-p}$ and
$|U'||V'|^2\le\e^{3\rho+2p}$. Raising the scalar relation to the
third power in modulus gives
\[
 |c|^3\ge B_r A_r^2\e^{9r\rho+3rs-(7r+4)p}.
\]
With $\varepsilon=.0004$ this requires
$\exp(3r(s-3\rho-\varepsilon))\le B_r^2(C_r^*)^3/A_r^2$.

\headfive{Coefficient estimates}
Let $a_r=A_r/g_r,\ b_r=B_r/g_r,\ M_*=729/4$. We have
\[
     B_r^2(C_r^*)^3/A_r^2\le M_*^r,\qquad
                     8b_r^2 a_{r+1}\le M_*^r .                 \tag{P3}
\]
For $r=1,2,3$ substitute directly. For $r=4$,
$8B_4^2 A_5=8(715)^2(252)<M_*^4$.
Thereafter $A_{r+2}/A_{r+1}<4$ and $B_{r+1}/B_r<27/4$,
the latter by
\[
 27(2r+2)(2r+3)(r+1)-4(3r+2)(3r+3)(3r+4)=(r+1)(54r+66).
\]
Since $C_r^*/A_r<2$ the first inequality follows as well.
Now $\e^{3(1.736)-4\varepsilon}>182.43>182.25=M_*$, contradicting the necessary
condition for $\mathcal P_0=0$.

\headfive{Cover}
For $0\le j\le r$ the low coefficients in modulus are at most
$A_r\binom nj$. The high ones divided by $B_r$ have moduli
$\binom rj\binom{r+j}j/\binom{m+j}j\le\binom rj$.
With $z=|U/V|<.000064$ use $4(z+p)<\varepsilon$ and the binomial
bounds $(1+z)^n,(1+z)^r$. The lower bound for the nonzero form gives
\[
  1\le \e^{(3r-1)\rho+\varepsilon r}
        \left(a_r\e^{(3r+1)s-2T}+b_r\e^{T-(3r+2)s}\right).
\]
Hence $T$ lies outside each open interval $(L_r^*,U_r^*)$ with
\begin{align*}
 2L_r^*&=(3r+1)s+(3r-1)\rho+\varepsilon r+\log(2a_r),\\
 U_r^*&=(3r+2)s-(3r-1)\rho-\varepsilon r-\log(2b_r).
\end{align*}
But $L_1^*<T$ by (P1) and $L_r^*\to\infty$. Choose the last $r$
with $L_r^*<T$. Then $T\le L_{r+1}^*<U_r^*$, since by (P3)
\[
 2(U_r^*-L_{r+1}^*)=
 3r(s-3\rho)-(3r+1)\varepsilon-\log(8b_r^2a_{r+1})>0.
\]
This contradiction proves (P) without any bound on $T$.
\subsection{If only finitely many orders are desired}
For pairs in the pool $T<54(\rho+1)$ one can instead stop at
$r=11$ for every $D>361$. Use the same forms, $g_r=1$ for
$r\ge4$, and check the two coefficient inequalities through that
order. Use the overlaps for $r<11$. At $s\ge3\rho+1.736$,
\[
 U_r^*\ge(6r+7)\rho+(3r+2)1.736-.0004r-\log(2b_r).
\]
Now $\rho>.98$ and
$U_{11}^*>73\rho+39>54(\rho+1)$ since $2B_{11}=572195520$.
The first lower endpoint and all strict overlaps are as above. If
the range starts at $\rho=3.5$, $U_9^*>61\rho+33$ suffices.
For a statement starting at $\rho=1/2$, use
$U_{12}^*>79\rho+42>54(\rho+1)$. Each finite variant needs the
indicated upper bound on $T$.

The earlier seven-order stopping rule fails for this numerical
argument. For instance $D=473$ is the discriminant of
$X^3-5XY^2+Y^3$, irreducible by the rational root test. Put
$\rho=(\log473)/6$, so $1.026<\rho<1.027$.
The numerical choices $s=3\rho+1.736$ and $T=108$ satisfy (P1)
and even $2T+\log 2<(6\cdot18.227-2)\rho+107.6$.
Nevertheless $U_r^*<107$ for every $1\le r\le10$, by substituting
$\rho=1.027$ in the increasing expression at this choice of $s$.
Thus eleven is the first sufficient initial segment for this particular
interval cover and these content divisors on the full stated range.
These parameter values test the numerical implication alone.
No such actual pair of marks is asserted.
\section{Machine bounds for the frozen search}\label{five:widths}
Use the recorded GNU C++17 environment, two's complement, 8-bit bytes,
16-bit \file{short}, 32-bit \file{int}, 64-bit \file{std::int64_t}
(the code's $Z$), 64-bit sizes, and signed 128-bit products where
indicated. Use matching native layout and byte order when writing and
reading a binary group. The Linux records use little endian LP64.
The packed row of seven shorts has checked size 14. The builds use
assertions, OpenMP and \file{-ftrapv}. The estimates below do not
use trapping as a substitute for width bounds. See \file{widths.py}
for explicit integer comparisons.

\headfive{Labels and joins}
The ordinary defect has magnitude $\le175\cdot7500=1\,312\,500$.
The two divisor arguments are at most $4\,125\,000$.
In a signed job $i\le6406$, $j\le6400$, so
$320\cdot6406+6\cdot6400+20\cdot6406=2\,216\,440$ suffices.
For the shared limit $4\,200\,000$, the total divisor storage
$\sum_{v=1}^{7500}(1+\lfloor4200000/v\rfloor)$ equals $39\,903\,542$.
The first summand per divisor includes zero. Prefix counts fit
unsigned 32 bits. Inserting in increasing divisor order by predecrement
gives descending lists. Each ordinary worker has at most $7500^2$
generations of its stamp and at most $375\cdot7500$ stored pairs
in one generation. The stamp check prevents stale lists. In the
signed grid each touched list is recorded on its first push and
cleared before the next join. A return on an empty active list leaves
no touched list.

Every sign-coordinate magnitude is at most $8250$, hence any
unnormalized sign minor has magnitude at most $136\,125\,000$.
The sign mask shifts an unsigned one by at most 31 positions.
The largest necessary bound on a Newton coefficient in the ordinary
case is $2\cdot175(4125000+7500)=1\,446\,375\,000$.
For signed cases use $2\cdot20(2216440+7500)$, and for concurrent
cases use $2\cdot375(7500+375)$ since $A',B'\le375$ there.
The remaining coefficients including $2g$ fit the signed 32-bit
guard as well.

\headfive{Ordinary and sharp computations}
The maximal table error $\epsilon_z<.013$ gives denominator
$>(.06-.013)10^8$ and absolute scaled ratio below $16\cdot10^9$.
The products with $n\le175(7500+175)$ fit signed 64 bits.
The tick error $e$ is at most $187$, so the positive lower projections
are at least $413$ and upper ones at most $130200$.
In particular the integer conversions for the $j,x,y$ loop limits
fit 32 bits, even before intersecting with the caps.

A product deserving care is $2999\,Wkh$ in \file{core.cpp}, where
$W$ is a lower area in squared ticks. Earlier checks give $Wk\le H(r)u_+$
and $r\le15024+24\lfloor v_+/h\rfloor$. Thus in ticks
\[
 hH(r)\le(54\cdot15024+540000)\,175+1296\cdot130200,
 \qquad 2999\,Wkh<1.59\cdot10^{17}.
\]
The $N$ endpoint quotients before conversion to \file{int} are below
$3\cdot10^6$ using the same bound (also with $k$) and lower projection
$413$. The sharp correction numerator is bounded by
\[
 175^2\,10^8 +350(4132500\cdot10^8+4125000\cdot10^5)
 <1.45\cdot10^{17}.
\]
The final area checks in \file{core.cpp}, \file{sharp.hpp} and
\file{angular.cpp} promote the first factor to signed 128 bits.
Even the bounds $3(2700000)^2$ on squared-tick area and $3220000$
on angular projections give products below $10^{22}$ there.

\headfive{Signed and concurrent computations}
In the signed table the cross multiplication uses $Z$ before
multiplication by the log word. The lower divisors have $p\ge181$
and $c\ge1100$ in ticks. Even before the final intersection
$q<7100$, $d_1<46000000$. The area product
$1001Nqd_1<2.10\cdot10^{18}$ uses the 64-bit $q$ immediately
after $1001N$. The other side $3000W(r)$ is less than $2.1\cdot10^{14}$
after the band check. Endpoint conversions to \file{int} are below
$1.4\cdot10^7$.

For concurrency $xy+ky+hx\le421875$ and the step in $m$ is at most
$375^2$. The extra product tested after an increment is at most
$(375+375^2)375$. The scale products at the three height ratios
use \file{7500000LL} before multiplication. The bound
$7500000\cdot375=2812500000$ would be too large for a signed
32-bit product. The explicit \file{min<Z>} handles the LP64
type distinction. The scale-square products are below $1.1\cdot10^{15}$.
The angular combinations are bounded by
$4\cdot7500(7500+375)10^8$ including the relative allowance.
The angular argument and length products are in $Z$ as well.

\headfive{Both plane reductions}
The Euclidean step keeps the first coordinate reduced modulo $N$
and never increases the absolute second-coordinate bound $7500$.
The sign change makes the divisor positive. The weighted dot products
are evaluated only for vectors of coordinate size at most $30000$.
The weights are positive, the ordinary ratio $8v/u$ being at least
one in every call, including the angular and scaled ones. Put
$X=30000\cdot96\cdot375$ and $Y=30000\cdot8\cdot375$. Then twice
the absolute dot product is at most
$4(X^2+XY+Y^2)=5.0868\cdot10^{18}$. The norm is positive integral,
so Cauchy's inequality bounds the rounded multiplier by $1.6\cdot10^9$.
Even the last update before a fresh guard fits. The final nearest
coefficients are bounded by $2\cdot375\cdot30000+1$ since the
determinant is nonzero integral. Candidates fit below $1.36\cdot10^{12}$
before the $200000$ guard. Membership and error products thereafter
use 64 bits, including at $k=0$ with the alternative projection
below $46000000$ ticks. Failed proposals never certify exclusion.

\headfive{Counting the ordinary cones before the joins}
One can bound the counters without trusting an observed count after
a cut. For fixed $k,h$ let $L,U$ be the two suffix bounds for $d/n$
at the first permitted index, divided by $Q_d$. The union of the cell
enclosures is the whole interval $[L,U]$. Indeed neighboring cells
contain the exact $\delta(u)/u$ at their shared endpoint (put both
errors equal to zero), so they overlap. The two hull searches must
succeed for every nonzero target in that union, and the suffix screen
disallows every target outside it.

Set $X=i+h,Y=j+k$. In the rectangle
$(h,h+7500]\times(k,k+7500]$ count
\[
              k(1+L)X\le hY\le k(1+U)X,\qquad hY\ne kX .
\]
These slopes are positive. For the line $Y=aX/b$ with coprime
positive integers $a,b$, the number below or on it in
$(0,n]\times(0,m]$ is
\[
  S(t;a,b)+(n-t)m,\quad t=\min(n,\lfloor(bm-1)/a\rfloor),\quad
  S(t;a,b)=\sum_{x=1}^t\lfloor ax/b\rfloor .
\]
Strict comparison subtracts $\min(\lfloor n/b\rfloor,\lfloor m/a\rfloor)$.
Use four origin rectangles by inclusion and exclusion. To evaluate $S$,
remove the integral part of $a/b$ by the triangular number. For the
remaining coprime numerator $0<a<b$ put $j_0=\lfloor at/b\rfloor$.
Reflection in the $t$ by $j_0$ rectangle counts the boundary twice, so
\[
 S(t;a,b)=t j_0-S(j_0;b,a)+\lfloor t/b\rfloor .
\]
If the cone includes $hY=kX$, remove
$\lfloor7500\gcd(h,k)/\max(h,k)\rfloor$.

The resulting independent count in \file{cone_counts.py} agrees for
all $235$ groups. Of $3\,260\,806\,173$ nonzero-defect targets,
$196\,124\,980$, $673\,573$, $0$ in the three bands have negative
defect. Even allowing all $375^2\cdot7500$ choices per target gives
at most $3\,439\,131\,510\,585\,937\,500$ join hits.

\headfive{Other counters and input sizes}
A signed code has at most $20\cdot6\cdot6400^2\,320^2\,6400$
join hits. For concurrent records let $L_0=375$. Since $x>k$
there are at most $\binom{L_0}2$ choices of $(k,x)$.
The larger member of the reduced ratio is at least two, so
$m\le187$. For each $h,r$ use at most $65$ divisors and two
orientations. The unscaled width including both ends is bounded
by $14000h/r+122$ ticks. The sum of all possible widths is at most
\[
  2\binom{375}2\,65\cdot187
  \left(14000\cdot70500\cdot3.26+122\cdot14\cdot375\right)
  <5.49\cdot10^{18}
\]
since $\sum_{r=1}^{14}1/r<3.26$.
A single concatenation would give $159\,992$ chunks of $192$.
Rounding up separately in the $240$ initial groups gives $160\,051$
chunks in total. The largest group has $23\,249$ chunks. Only this
per-group bound enters the allocation and loop indices.

The node cap per row is $4096$. After reaching it only pending
siblings (at most 40) and remaining sign roots (at most 31) can
be visited without a new split. Even $5000$ nodes per row and eight
iterations per node keep all counters in range. The solver size checks use the recorded file lengths.
The integer-stage counter bounds precede that reliance.
\section{Coverage rules of the archived short sweeps}\label{five:short}
The retained input in Section~\ref{five:lower} can be audited against
three historical implementations. The two R1 log pairs and four data
files have matching SHA-256 entries in the earlier Five audit. That
audit also supplies the following sources and the third log.
This appendix checks the algorithms. See L2 for the subsequent fresh runs.
Only the first two sweeps and the direct completion are needed for
the argument in L2. The third sweep is an additional check.

\headfive{Coefficient ranges}
Use $P,Q,R$ here for $P_0,Q_0,R_0$ of Section~\ref{five:lower},
$G=2bP-3aQ$, $E=27a^2$. The three loops include $1\le a\le74$.
In \file{reduced.cpp} use $-191\le b\le302$ and the full range of
$c$ for $1\le P\le\lfloor\sqrt{D_*}\rfloor$, with the bounds on
$27a^2,b$ checked by squaring only when appropriate. The interval
\[
           (bc-P)/(9a)\le d\le bc/(9a)
\]
gives the $Q$ condition. Intersect it with both signs of
\[
 \sqrt{\max(0,4P^3-ED_*)}\le |G|\le
             \sqrt{4P^3-E\max(P^2,49)},\qquad
 G=2b^3-9abc+Ed .
\]
A negative upper radicand is impossible. For a positive integral lower
radicand $z$ the rounded lower end is $1+\lfloor\sqrt{z-1}\rfloor$.
A zero lower endpoint gives a single interval. Every square-root
proposal is corrected by exact squares. Test $R\ge P$.

In \file{independent.cpp} split the $P$ range into all $24$ residue
classes, starting at $1,\ldots,24$. Recover $b$ from $[-200,320]$
in its square classes modulo $3a$. Use the same two signs, with a
possibly smaller lower endpoint from the floor and with $P^2$ alone
in the upper radicand. Convert to $Q$ by $3aQ=2bP-G$. Advance the
left endpoint by the least nonnegative residue of $bc-Q$ modulo $9a$.
Recover $d$ along this progression and check $R$ and $D$ exactly.
Both sweeps include ties at each wall.

In \file{rational_census.cpp} use $-220\le b\le330$,
$1\le P\le36320$, $P^2\le D_*$, $E\le4P$. Impose the $Q,R$
conditions as linear inequalities in $d$, treating $b=0$ separately.
The discriminant is concave in $d$ with quadratic coefficient $-E$
and linear coefficient $18abc-4b^3$. On each side of the floor of
the vertex, assigning the floor to the left, scan inward from the
outer end. Bisection keeps the inclusive segment with $D\le D_*$.
Here $D\ge P^2\ge49$ already.

\headfive{Roots}
The first method checks adjacent $2^{-33}$ endpoints by opposite signs
of the original cubic and verifies the ordering of the three intervals.
A rational root found exactly permits dropping the presentation.
No analytic proposal can certify a sign. The second method uses
\[
 g(t)=t^3-3Pt+G,\qquad g(3ax+b)=27a^2F(x,1).
\]
It bisects between $-400,-m,m,400$, with a positive sign at $-m$ and
negative at $m$. Use the integer part of $\sqrt P$ if sufficient,
or the floor to $32$ binary places. This refinement suffices because
$2P^{3/2}-|G|\ge27\cdot49/(4P^{3/2})$ and the value change at the
stationary point is at most $(3\sqrt P+1)2^{-64}$. The end signs
follow from $P\le36320$. Reflection of a negative rational target
in the continued fraction test simply reflects the numerator.
The bounds of Section~\ref{five:lower} give all required convergents.

The third method locates each actual root in $(-241,241)$.
Indeed $|3a\alpha+b|\le2\sqrt P$ by $|G|\le2P^{3/2}$ and
monotonicity beyond the extrema. For a cubic with three simple real
roots, a point with positive value lies above all three exactly when
both derivatives of orders one and two are positive. Otherwise it
lies above just one. This follows from the two stationary intervals.
With negative value the reflected criterion applies.
Use these tests with integers to locate the root between consecutive
integers. Check both ends. Maintain neighboring fractions of determinant
one on either side until the sum of denominators exceeds $42000$.
At that point no admissible fraction lies strictly inside, by the
positive integral coordinates of an interior primitive column.

Each jump keeps the last consecutive mediant on the same side within
the cap, found by doubling and bisection. Write the jump as a replacement
of the column $A$ by $A+kB$, keeping $B$, and put $A_j=A+jB$ for
$0\le j\le k$. Consecutive $A_j,A_{j+1}$ are unimodular neighbors.
A primitive column strictly between them is a positive integral
combination of the two. Its denominator $y$ therefore exceeds that of
$A_{j+1}$, which separates it from the root. The error of the interior fraction is greater
than $1/y^2$ by the nonzero integral determinant. A skipped $A_j$,
$1\le j<k$, has denominator $y$ greater than that of $B$. It is
separated from the root by $A_{j+1}$, of denominator less than $2y$,
so its error is greater than $1/(2y^2)$. Outside the initial integer
interval the same exclusion holds except at its checked ends. The
necessary approximation is
strictly better than $1/(2y^2)$ for $y\ge5$ or $D>16384$.
Otherwise check $1\le y\le4$ directly with $|x|\le241y$.
Beyond that limit each $|x-\alpha y|$ exceeds one for integral $x,y$.
In all three versions taking the third distinct hit suffices, and
only an exact zero of the cubic allows an irreducibility shortcut.

\headfive{Integer widths and evidence}
Uniform bounds before imposing the sharp $b$ range are $|b|\le330$,
$|c|\le36300$, $|d|<1340000$ for the third sweep. The first two
have $|b|\le320$ and the sharper $b$ bounds before evaluating a form.
In the $2^{33}$ test with denominator $T$ use the checked
$a|x|\le233T$ even at the upper endpoint. Horner evaluation is bounded
termwise and in absolute sum by
$((233+330)233^2+36300\cdot233+1340000)T^3<2^{127}$.
In the centered test $|G|\le2P\cdot191$ keeps the inner expression
$2^{32}G-3Pt$ within signed 64 bits at $|t|\le400\cdot2^{32}$.
The full expression fits signed 128 bits. The Euclidean recurrences
are bounded by the final reduced target numerator and denominator
up to one denominator for the signed initial step. The checks in
\file{historical_lower.py} include the ordinary discriminant, substitutions and signed counters.
All three records agree for each leading coefficient and have the
same final histogram, with $2\,156\,207$ rational-root exits and
$140\,284\,196$, $19\,875\,116$, $470\,192$, $11\,064$ rows with
zero, one, two and at least three hits.
\section{An alternative check of the lower tail}
This appendix can be omitted when using the direct check through
$2^{347}$. It also verifies the stronger conclusion about every possible
missing mark on the retained three-hit list. The additional input is the uniform
height theorem [S, Section~2]. With any mark as monic
base, let $\Lambda_*$ be any full-rank sublattice of the norm-one log
lattice of the monic order, of first-two-coordinate area $V_*$ and
minimum nonzero spread $>23.54$. Every solution satisfies
\[
      T<25000\max\{3700,V_*\max(8,\rho)\},                   \tag{U}
\]
where $T$ is its least-factor parameter. There is no coset restriction.

Let $V,V_M$ be the areas for the order and the maximal order.
A nonidentity norm-one unit has spread $>1/2$. Otherwise strict
AM--GM and convexity at the vertices of the spread-$1/2$ hexagon
give a trace of its square strictly between $3$ and $4$, since
$\e^{2/3}+2\e^{-1/3}$ and $2\e^{1/3}+\e^{-2/3}$ are below $4$.
Minkowski gives $V\ge V_M\ge1/16$. Apply (U) to $64$ times the
order lattice, of area $4096V$ and minimum spread $>32$. Then
$T/V<25000\max(3700\cdot16,4096\cdot8)<2^{31}$.
If $s$ is the order index, $s\le\sqrt D<2^{16}$. Congruent maximal
units modulo $s\mathcal O_M$ have quotient and inverse quotient in the
order since $s\mathcal O_M$ is contained in it. Hence
$V/V_M\le s^3<2^{48}$ and $T/V_M<2^{79}$.

The lists are complete through $|y|\le2^{260}$ by the same root test
as in Section~\ref{five:lower}. A missing mark would have
$T>260\log2+\rho/2+\frac12\log(3/8)>175$ from the Hessian inequalities
in the reduced basis. In a monic basis take $U_0$ to be the base log
vector, $v,w$ two independent maximal-order unit logs. The attached
certificates checked by \file{base/bound.py} give
$\|U_0\|_\infty<100$, $\|v\|_\infty,\|w\|_\infty<2^{24}$.
For $10\,418$ rows the units come from other marks. For $646$ rows
they are quadratic polynomials in the generator with rational
coefficients, checked by the integral characteristic polynomial of
multiplication and norm $\pm1$. Negate if necessary. Thus
\[
 h(U-U_0)=mv+nw,\quad h=|[v,w]|/V_M\in[1,2^{56}]\cap\Z,\quad
 m,n\in\Z,\quad |m|,|n|\le2^{110}.
\]
Indeed $h$ is the sublattice index and Cramer's rule bounds both
coefficients by $2(2T+100)2^{24}/V_M$.

\headfive{Certification of the log words}
At a monic root in $[r/R,(r+1)/R]$, the numerator $x+y\beta+z\beta^2$
scaled by $R^2$ has error at most $|y|R+|z|(2|r|+1)$ at the left
endpoint. Root gaps need one tick. Check the three disjoint intervals
by strict signs. For each resulting positive magnitude enclosure of
relative width $<1/(16S)$, $S=2^{456}$, use binary logarithms of
the lower endpoints. Normalize to $[1,2)$, truncate to $512$ fractional
bits, square and renormalize $456$ times rounding down. In the case
of normalization by two, the two integer shifts together are a single
downward rounding. The error in the original log is at most
$1/(16S\log 2)+2^{-512}\sum_{j\ge0}2^{-j}/\log 2$ before the last
fractional part, whose cost is less than one word unit. Thus each
word has error $<2$ in units of $1/S$. The word determinant exceeds
$8\cdot2^{24}S+8$ in absolute value, covering the expansion error.
The base vector uses the gap logs minus $\rho$.
A binary bound of $100$ on gap logs is sufficient since
$100\log2+3.5<100$.

\headfive{Exclusion in each type}
Take the differences of words at the two nonleast positions for
$v,w$ and the gaps as $L,J,K'$ respectively. Since
$|U_j-U_k|\le\e^{-3T}$ and the common $\rho$ cancels, a missing mark
requires
\[
 |mL+nJ+hK'|\le 2\cdot2^{56}S\e^{-525}
                 +4(2\cdot2^{110}+2^{56})<2^{115}.
\]
The plus sign results from moving $hU_0$ to the right.
With $M=|L|>0$ (swap the two units if desired) and
$\|x\|_M=\operatorname{dist}(x,M\Z)$, this entails for each integer $r>0$
\[
 \min_{1\le h\le2^{56}}\|hrK'\|_M\le r2^{115}+2^{110}\|rJ\|_M.
\]
A unimodular pair of columns with positive denominators
$q\le2^{56}<q'$ and opposite weak residual signs for $(rK'\bmod M)/M$
certifies the minimum at $q$. The first coefficient of any admissible
column in this basis is nonzero and the second is zero or has opposite
sign, so the residual magnitudes add. An exact denominator below
the cap gives zero and cannot exclude.

Otherwise the lattice row $(m,n,2^{54}h,mL+nJ+hK')$ has squared
length $<2^{232}$. Check the proposed basis by the last-coordinate
relation, divisibility of the third coordinate and determinant
$\pm2^{54}$ on the first three. The second and third successive
Gram determinant ratios exceed $2^{232}$, forcing membership in
the first line by projection perpendicular to preceding rows.
If $h_1=0$ on that line it is unusable. Otherwise the checked first
row satisfies $\|m_1v+n_1w\|_\infty<245|h_1|$, including word errors.
Thus $\|U\|_\infty<345$ whereas $2T>350$. The replay excluded
$31\,455$ types by the first test (minimum floor of the separation
ratio $261$) and $1737$ by the second. These are all $33\,192$ types.
\clearpage
\section{A single-band bound for a cubic mark}\label{cubic:singleband}

\noindent\textbf{Height bound.}
Let $S$ be any integral solution of $F(S)=1$ for an integral binary cubic
with discriminant $D>0$. Then $P=H_F(S)=-\det F''(S)/4$ satisfies
\begin{equation}
                 \log P<18.227\log D+96. \label{cubic:sbh}
\end{equation}
The proof applies to each mark separately and only uses the single-band
spectral theorem and its cyclic comparison, specified below.
All logarithms are natural.

\paragraph{The fibre.}
The column $S$ is primitive by homogeneity. Take it first in a unimodular
basis, which preserves the Hessian value by the chain rule. For the
resulting $X^3+bX^2Y+cXY^2+d_0Y^3$,
\[
 P=b^2-3c,\quad G=2b^3-9bc+27d_0,\quad
 4P^3=G^2+27D,\quad D\equiv(bc+d_0)^2\bmod 4 .
\]
Thus $P>0$. Write $J=4P^3/(27D)=A/C$ in lowest positive terms.
If $J\le2^{256}$, then
$3\log P\le\log D+254\log2+3\log3$, which suffices. Assume
$J>2^{256}$, put $V=U^6$, and take the 24 values of $U$ above the four roots in $V$ of
\[
 f(V)=(V-1)(9V-1)^3+64JV=0 .
\]
Indeed for $Q=27V^2-18V-1$ we have
$f=Q^2+64(J-1)V$, $Vf'-f=(9V-1)^2Q$. The four roots of $f$
are simple and avoid $0,1,1/9$.

\paragraph{Spectral input and normalization.}
Let $K$ be the finite Galois splitting field of $f(U^6)$ with a primitive
cube root $\zeta$ adjoined. It is totally complex. Take
$y=y(U)=(1-U,\zeta-\zeta^2 U)$. At a finite place $v\mid p$
use $n_v=[K_v:\mathbb Q_p]/[K:\mathbb Q]$ and the corresponding
embedding into $\overline{\mathbb Q_p}$ with $\nu(p)=1$.
A jet is any function $\partial:\overline{\mathbb Q_p}\to\mathbb C_p$
with
\[
 \nu(\partial(x+y)-\partial x-\partial y)\ge\min(\nu x,\nu y),\qquad
 \nu(\partial(xy)-x\partial y-y\partial x)\ge\nu x+\nu y.
\]
Choose integral rows $\alpha,\beta$ with $\det(\alpha,\beta)=1$. The first row is the flag. Call $\det(\alpha,y)$ the cross and $\det(y,\beta)$ the pivot. For a nonzero pivot put $s=\det(\alpha,y)/\det(y,\beta)$.
Use cuts $\nu s\ge c$, $\nu(\partial s)\ge\eta$ for every jet,
on the same slope. Here are the two choices of weights and gains.
\[
\begin{array}{@{}lcccc@{}}
\toprule
 &c&\eta&w&g\\
\midrule
 \text{idle}&0&\eta\le0&0&\eta\\
 \text{active }(r\ge3)&r&2r/3&
 2e^{-S_\alpha/2}\sqrt{\eta(2c-\eta)}&2(w-c)/3\\
\bottomrule
\end{array}
\]
Here $S_\alpha=\tfrac12\log N(\alpha)$ and
$N(y)=y\left(\begin{smallmatrix}2&1\\1&2\end{smallmatrix}\right)y^*/\sqrt3$.
The price of the flag is $S_\alpha$. Write $g_{U,v}$ for the gain in the table at $U,v$. Active flags must have nonzero numerator. Outside finitely many places
require idle flags with $\eta=0$, still satisfying both cuts.

For a fixed $U$ let
\[
 \mathcal H(y)=\mathop{\rm mean}_{\sigma:K\hookrightarrow\mathbb C}
   \log N(\sigma y)+2\sum_{v\ {\rm finite}}n_v\log\max_i|y_i|_v ,
 \qquad
 \Lambda=\log24+2\log4+2(\tfrac43\log4-\log3)-4.83 .
\]
For any $H\ge\max(8,\mathcal H(y))$ the comparison gives
\begin{equation}
             \sum_p\log p\sum_{v\mid p}n_vg_{U,v}
                 \le H+\Lambda. \label{cubic:sbframe}
\end{equation}
Here are the exact references and specialization. In
\href{https://github.com/openai/math/tree/d8a83e95f2784780115951f4e26343f0de305676/lean/OAI/NumberTheory/Beal}{OpenAI, \emph{math}, revision \texttt{d8a83e95}, Beal}
use \texttt{Spectral.inequality} in \texttt{SpectralBound/Inequality.lean}
as the comparison argument of \texttt{Bridge.Admissible.bound}
in \texttt{Cyclic/BridgeStability.lean}, lines 202--224. Take the
hexagonal shape and $q=4$ (band $[1/4,1)$, reciprocal width 3).
In \texttt{Cyclic/BridgeCyclicFrame.lean}, \texttt{cyclic\_framed},
use the roots of $f(t^2)$ and their inverses. They are stable under
all conjugations and inversion, avoid $0,\pm1$, and include $U^3$.
The frame constant is at most $3\cdot16/2=24$. Its log plus the
budget in \texttt{Cyclic/Global.lean} is at most $\Lambda>0$.
The metric and price are those of \texttt{Cyclic/BridgeMetric.lean},
lines 28, 56 and 73--82. In \texttt{Cyclic/BridgeFrame.lean},
lines 37--39, the finite term is $-2\sum_v n_v\Delta_v$, where
$\Delta_v=-\log\max_i|y_i|_v$, giving the sign in $\mathcal H$.
All three parameters $w,c,\eta$ and the gain are entered multiplied
by $\log p$, which the cut tests divide out.
The flag at each place is fixed before quantifying over jets.
The two gain rules are \texttt{Credible.zero} and
\texttt{Credible.chosen} in \texttt{Cyclic/Gain.lean}, with
$S_\alpha\ge0$. Thus the fit, nonzero cross, credibility and finite
support hypotheses are exactly those specified here. This comparison
handles stability internally.
For the $i$th root take $g_i(v)=(\log p)g_{U_i,v}$ and $G_i=\sum_v n_vg_i(v)$. The null fits outside $p\mid6DP$ proved below make this an actual finite sum for every $i$.

For clarity, in \texttt{ThueB12.sum24} the set $R$ consists of the
roots of $f(t^2)$ and their inverses. Thus $|R|\le16$ and $U_i^3\in R$.
The field, stability and avoidance conditions were checked above.
The arguments below verify \texttt{ha} (admissibility), \texttt{h8}
and \texttt{hh} (the two height bounds), and \texttt{hg} (the weighted
totals). The conclusion is $\sum_i G_i\le\sum_i H_i+24\Lambda$.

Write $h_{\rm W}$ for absolute logarithmic height. At each embedding
$\sigma$ put $u=|\sigma U|$. Since $64J\le2000\max(u^{18},u^{-6})$,
\[
  |\log u|\ge\frac{\log(64J/2000)}{18}>9.6,
\]
where $J>2^{256}$. This excludes $1/16\le u\le16$.
Averaging the absolute logarithms gives at most
$h_{\rm W}(U)+h_{\rm W}(1/U)=2h_{\rm W}(U)$, so
$h_{\rm W}(U)>4.8$. Since $N(y)=\sqrt3(1+|U|^2)$
and the finite norms are bounded by $\max(1,|U|_v)$, take
$H=2h_{\rm W}(U)+\tfrac12\log3+\log(257/256)$, which exceeds 8.
Indeed $\log(1+|U|^2)\le 2\log^+|U|+\log(257/256)$ in the
two allowed ranges.
The coefficient length of $Cf(U^6)$ is at most
$64A+2000C<64A(1+10^{-6})$. Its primitive part has log Mahler
measure $\sum_U h_{\rm W}(U)$ by factoring over $\mathbb Q$.
This is bounded by the log coefficient length of the original
polynomial, by the circle mean formula. In particular no
irreducibility assumption on $f(U^6)$ is used. Thus summing \eqref{cubic:sbframe} over the original roots gives,
with $L_{p,v}=\sum_U g_{U,v}$,
\begin{equation}
 \sum_p\log p\sum_{v\mid p}n_v L_{p,v}
 \le 2\log A+2M+24\Lambda,\qquad
 M=\log(64(1+10^{-6}))+6\log3+12\log(257/256). \label{cubic:sbsum}
\end{equation}

\paragraph{Every jet at algebraic arguments.}
Write $\lambda x=\partial x/x$ for $x\ne0$.
Modulo $\mathcal O_{\mathbb C_p}$, logarithmic derivatives add on
products, and on integral arguments the ordinary polynomial rule
holds for coefficients in $\mathbb Z_{(p)}$. Indeed $\partial0=0$,
$\partial1$ is integral, and the jet laws give integrality on
$\mathbb Z_{(p)}$ and the stated rules by induction. In particular
$\nu(\lambda R)\ge-1$ on $\mathbb Q^\times$ by factoring off the
power of $p$. The lower bound improves to zero when $p\mid\nu R$.

For a number field $L\subset\overline{\mathbb Q_p}$ with induced
completion of ramification index $e$, we claim
\begin{align}
 \nu(\partial x)&\ge-1+1/e-\nu_p(e)
           &&(x\in L,\ \nu x\ge0),\nonumber\\
 \nu(\lambda x)&\ge-1-\nu_p(e)
           &&(x\in L^\times).                              \label{cubic:sbdiff}
\end{align}
In fact the jet modulo $\mathcal O_{\mathbb C_p}$ on
$\mathcal O_L$ is a derivation over $\mathbb Z$ with values in the
module $\mathbb C_p/\mathcal O_{\mathbb C_p}$. Extend this derivation
over $\mathbb Z_p$ by $x\otimes z\mapsto z\overline{\partial x}$
on
$\mathcal O_L\otimes\mathbb Z_p=\prod_{w\mid p}\mathcal O_{L_w}$.
The module action is through the chosen factor. The rule is balanced
and the product law holds on pure tensors. Since derivations kill
idempotents it factors through the chosen integer ring, agreeing
with the jet modulo integers also on the localization of
$\mathcal O_L$ by unit denominators. It vanishes on the maximal
unramified coefficient ring, generated over $\mathbb Z_p$ by a lift
of a residue generator satisfying $T^{p^f}=T$ with unit derivative,
where $f$ here is the residue degree. Generation follows by
reduction and Nakayama's lemma.

Take a uniformizer $\pi$ from the global prime ideal outside its
square. Its first $e$ powers starting at 1 form an integral basis
over the unramified ring by their distinct valuations modulo one.
The derivative of its monic minimal polynomial at $\pi$ annihilates
the image of the derivation. Its nonzero summands have distinct
valuations modulo one, so its valuation is at most that of the
leading term, $\nu_p(e)+1-1/e$. This proves the first bound.
Apply it to $\pi$ and a unit in $x=\pi^k u$ and use logarithmic
products for the second. Both right sides in \eqref{cubic:sbdiff}
are nonpositive. A bound of this kind obtained modulo
$\mathcal O_{\mathbb C_p}$ holds for every representative.
In particular the second line bounds $\nu(\lambda x)$ itself, giving
$\nu(\partial x)\ge\nu x-1-\nu_p(e)$ for $x\ne0$.
No assertion on the jet at arbitrary local integers is needed.

Apply \eqref{cubic:sbdiff} to each argument in its own field.
The degree for $V$ is at most four. Adjoining $\zeta$ is unramified
outside 3 and at worst quadratic there. The further degree for
$U$ divides six, since all sixth roots of unity are present.
Thus in the field of $U,\zeta$, $\nu_p(e)$ is at most $0,3,2$
for $p>3,p=2,p=3$ respectively.

\paragraph{The charts.}
Set $\gamma=\zeta-\zeta^2$ and $\kappa=\nu\gamma$,
equal to $1/2$ at 3, zero otherwise. Then $\nu(\partial\zeta)\ge-\kappa$
from the cyclotomic polynomial.
For an idle coordinate chart use $y$ if $U$ is integral and
$y/U$ otherwise. Take the coordinate of lower valuation as pivot,
the first in a tie, using rows $(1,0),(0,1)$ or $(0,1),(-1,0)$.
The slope is integral. With $z=U$ or $1/U$ in the respective charts,
the matrix determinant has valuation $\kappa$. Thus for $p\ne3$
the pivot is a unit and $\nu(\partial s)\ge\min(0,\nu(\partial z))$.
At 3 with $\nu z>0$ the first pivot is a unit. The slopes
$\zeta^2+\gamma/(1-z)$ or $\zeta+\gamma/(z-1)$ give
\begin{equation}
 \nu(\partial s)\ge\min(-1/2,1/2+\nu(\partial z)).
                                                           \label{cubic:sbhalf}
\end{equation}

For the centres $\omega=1,\zeta,\zeta^2,-1,-\zeta,-\zeta^2$
write $y(\omega)=u_\omega\alpha_\omega$. In this order
\[
 \begin{array}{c|cccccc}
 \alpha_\omega&(0,1)&(1,-1)&(1,0)&(2,-1)&(1,1)&(1,-2)\\
 u_\omega&\gamma&1-\zeta&1-\zeta^2&1&1+\zeta&1+\zeta^2
 \end{array}
\]
Use $\beta=(-1,0)$ on the first, $(1,0)$ on the fourth and $(0,1)$
elsewhere. The two groups have prices
$\frac14\log(4/3)$ and $\frac14\log12$.
Depth means valuation, so contact with $z_0$ has depth $\nu(z-z_0)$. If $l=\nu(V-1)$ is positive at $p>3$, greater than two at 2,
or at least two at 3, the six roots over $V$ have one nearest centre
each with $\nu(U-\omega)=l-\nu(6)$. Indeed the product of the six
differences is $V-1$. The centres have distinct residues for $p>3$,
form three pairs at separation depth 1 for $p=2$, and form two
triples at separation depth $1/2$ for $p=3$. A unique factor must
exceed the separation in its residue class, and rotation gives
the bijection. The pivot has valuation $\nu u_\omega$, since
$\nu(U-\omega)>\kappa$. From
$u_\omega\det(\alpha_\omega,y(U))=\gamma(U-\omega)$ we get
\[
 \nu s=l-\nu(6)+\kappa-2\nu u_\omega .
\]
In particular the cross is nonzero. We use this centre calculation at 2 and 3 only for the high
contacts $m=\nu J\ge7$ at 2 and $m\ge5$ at 3. In each case the
designated $V$ is unique with its specified depth, as shown below,
so it lies in $\mathbb Q_p$. The six $U$ then belong to $\mathbb Q_p(\zeta)$
by uniqueness at each centre under local conjugation.
Thus at these contacts the slope lies in $\mathbb Q_p(\zeta)$,
unramified at $2$ and of ramification index $2$ at $3$. For $p>3$
the bound on $\nu_p(e)$ above already gives zero. In either case
\eqref{cubic:sbdiff} applied to the slope gives
$\nu(\partial s)\ge\nu s-1$.
When all six depths are at least $r\ge3$ the active cut follows
from $r-1\ge2r/3$, and the joint gain is $rE$, where
\[
 E=\frac23\left(\sqrt{32(3/4)^{1/4}}+\sqrt{32(1/12)^{1/4}}-6\right),
 \qquad \delta=E-2 .
\]

Whenever we apply the ramification estimate to $x$, we may use $\mathbb Q(x)$ at the induced place, even when all roots are being summed in one larger field. The jet is restricted to this subfield for the estimate. The weight $n_v$ still refers to the common field $K$.

\paragraph{Prime accounting.}
Write $h=\nu P$, $d=\nu D$, $m=\nu J=3h+\epsilon-d$ with
$\epsilon=2,-3,0$ at $2,3,p>3$, respectively, and
$m_\pm=\max(0,\pm m)$. We bound
\[
 B=2m_++3\delta h-22d-L_{p,v}
   =Em_+-\delta(m_-+\epsilon)-(22-\delta)d-L_{p,v}.
\]
A cost $b_0\ge0$ at one point means an idle flag with $\eta=-b_0$.

\paragraph{Tame primes.}
If $m>0$ all $V$ are units. Since $9V-1=8+9(V-1)$,
one root has $\nu(V-1)=m$ and three have $\nu(9V-1)=m/3$,
by $729\prod(1-V)=64J$. The first six slopes have depth $m$.
The other eighteen cost at most $(18-6m)_+$ in total by
\eqref{cubic:sbdiff} on $9V-1$ and the unit derivative of $U^6$.
Activate the six at $r=m$ if $m\ge3$. Otherwise they cost zero,
and $m=1,2$ forces $d\ge1$.

If $m=0$, all $V$ are units. For $n=\nu(J-1)=0$ the unit
$f'(V)$ gives integral $\partial V$. If $n>0$, then $\nu Q=n/2$
and $Q'(V)$ is a unit since the discriminant of $Q$ is 432.
Apply \eqref{cubic:sbdiff} to $Q$ to get
$\nu(\partial V)\ge\min(0,n/2-1)$. There is no cost unless $n=1$,
when it is at most 12 and $d\ge1$ since $n=2\nu G-d$.
This proves the null fits for $p\nmid6DP$, even if $p\mid G$.

For $m=-q<0$, the only possible valuations of $V$ are $q,-q/3$
by the fibre equation. Their sum is zero so they occur once
and three times. Apply \eqref{cubic:sbdiff} to $z=U$ or $1/U$
to bound the cost by $(6-q)_++(18-q)_+\le22$.
Here $d=q+3h$. In all three ranges $B\le0$.
Indeed, on the poles $B\le22(1-q)-3(22-\delta)h$,
with equality allowed at $q=d=1,h=0$. At $m=0$ a loss of 12
requires $d\ge1$. At $m=1,2$ use $mE+18-6m<22-\delta$.
For $m\ge3$ the gain $mE$ cancels the full positive term.

\paragraph{At two.}
When $m\ge-6$ all $V$ are units.
Writing $X=V-1$, we have $\nu X+3\nu(8+9X)=6+m$.
Thus $\nu X=(6+m)/4$ for $m<6$ in this range, and
$\nu X\ge3$ for $m\ge6$.
For $m\le-2$ or $m=1$ use the general integral slope cut $-4$.
At $m=-1,0$ the quartic-field bound on $\partial X$ is $\nu X-3$,
giving $\nu(\partial U)\ge\nu X-4$. At $m=0$ improve this to
$-9/4$. Indeed $\nu X=3/2$, so $e$ for $V$ is 2 or 4.
For $e=2$ we have $\nu(\lambda X)\ge-2$. For $e=4$ write
$X=\pi^6u$ with $u$ a unit. Then
$\lambda X\equiv6\lambda\pi+\lambda u$ modulo integers.
The two terms have cuts $-2,-11/4$ by \eqref{cubic:sbdiff}.
Thus $\nu(\partial X)\ge3/2-11/4=-5/4$, giving the improvement.

For $m\ge2$, put $x=X/4$, $r_0=(U^3-1)/2$.
Then $r_0^2+r_0=x$ gives integral $r_0$. Both $2r_0+1$ and $3U^2$
are units, giving $\nu(\partial U)\ge\min(0,1+\nu(\partial x))$.
At $m=3,4,6$ use $\nu(\partial x)\ge\nu x-3$ with
$\nu x=1/4,1/2,1$ respectively.
At $m=2$ the unit $x$ satisfies
$x(2+9x)^3+(J/4)(1+4x)=0$ with derivative coefficient
$(2+9x)^2(2+36x)+J$ of valuation one. Hence
$\nu(\partial x)\ge-1$. At $m=5$ the element $w=2/x$ of depth
$1/4$ satisfies $2(w+9)^3+(J/32)(w^4+8w^3)=0$.
The derivative coefficient again has valuation one since
$6(w+9)^2$ dominates. Thus $\nu(\partial w)\ge-1$,
and $wx=2$ gives $\nu(\partial x)\ge-1/2$.

For $m\ge7$ a root with $\nu X>3$ has $\nu X=m-3$.
There is exactly one by $\sum\nu X=m+6$.
It gives six active slopes at $r=m-4$. The remaining roots
$V$ have local degree at most three and $\nu x=1$.
Thus $\nu_2(e)\le1$ in their own fields, giving
$\nu(\partial x)\ge-1$. They cost nothing.
The results, with $d\ne1$ by the discriminant modulo four, are
\[
\begin{array}{c|rrrrrrrrr}
 m&\le-2&-1&0&1&2,5&3&4&6&\ge7\\
 \midrule
 d\text{ at least}&4&3&2&4&0&2&2&2&0\\
 L_{2,v}\text{ at least}&-96&-66&-54&-96&0&-42&-36&-24&(m-4)E
\end{array}
\]
Substitute the indicated minima since $22-\delta>0$,
and drop $-\delta m_-$ in the first column. Upper bounds
for $B$ in table order, all at most $10+3\delta$, are
\[
 8+2\delta,\quad 0,\quad 10,\quad E+8+2\delta,\quad
 5E-2\delta,\quad 3E-2,\quad 4E-8,\quad 6E-20,\quad 4E-2\delta .
\]

\paragraph{At three.}
For $\nu V>0$ we have $m=-\nu V$, and for $\nu V=0$ we have
$m=\nu(V-1)$. When $a=\nu(1/V)>0$ use
$(1-W)(9-W)^3=-64JW^3$, $W=1/V$.
Then $a>2$ forces $m=6-3a$, $0<a<2$ forces $m=0$,
and $a=2$ forces $m\ge0$. Since $\sum\nu V=-6$, for
$m=-q<0$ there is one $V$ of depth $q$ and three of depth
$-2-q/3$. For $m>0$ there is one unit and three of depth $-2$.

For $m<0$ the singleton is rational locally. Hence the cuts on
$\nu(\lambda z)$ for the oriented sixth roots are $-2$ there
and $-3$ elsewhere. By \eqref{cubic:sbhalf} the total loss is at most
$6\cdot(3/2)+18(5/2-2/6)=48$. If $h>0$ then $2\nu G=3h$
since $m<0$. Thus $h\ge2$, $d\ge4$, and $B<0$.
If $h=0$ and $d>0$, then $q=3+d\ge4$. Retaining the depths gives
a loss at most $6(3/2-4/6)+18(5/2-(2+4/3)/6)=40$, so $B\le18$.
For $d=0$ one has $m=-3$. On the singleton, $V/27$ is a unit
in the induced completion $\mathbb Q_3$. Its logarithmic derivative
is integral by the first part of \eqref{cubic:sbdiff} with $e=1$.
Since $\nu(\lambda 27)\ge0$, we get $\nu(\lambda V)\ge0$.
On the other three groups the unit
$T=27V$ satisfies
\[
 (T-27)(T-3)^3+64(27J)T=0 .
\]
Multiplying the derivative coefficient by $T$ and subtracting
the polynomial gives $27(T-3)^3+3T(T-27)(T-3)^2$, of valuation one.
Thus $\nu(\partial T)\ge-1$, giving $\nu(\lambda V)\ge-1$ there.
The cuts for $\nu(\lambda z)$ are now $-1,-2$ respectively.
Since $\nu z=1/2$, \eqref{cubic:sbhalf} gives $B\le6/2+18=21$.

If $m\ge0$ and $d>0$, then $d\ge3$.
Indeed for $m=0$ this follows by $d=3h-3$. For $m>0$ we have
$3\mid P$, forcing $3\mid b$ and $27\mid G$, so
$3+d=2\nu G\ge6$. Each idle coordinate slope costs at most 3
by \eqref{cubic:sbdiff}. For $0\le m\le4$ the resulting bound is
$B\le4E+3\delta+72-3(22-\delta)$. For $m\ge5$ the unit $V$
is unique and gives the six active slopes at $r=m-2$,
since the depths are $m-3/2$ and $m-1/2$.
The other eighteen cost at most 54. This gives
$B\le2E+3\delta+54-3(22-\delta)$.

If $d=0$, positive $m$ is impossible by $2\nu G=3+d$ in that case.
Finally if $d=m=0$, then $h=1$ and $27\mid G$, so $\nu(J-1)\ge3$.
The coefficients of $f$ in ascending order have valuations
$0,2,3,5,6$, since $64J-28=36+64(J-1)$.
A unique extreme term would dominate unless $\nu V=-3/2$.
The local ramification index for $V$ is even and at most four,
hence prime to three. Now $\nu Q\ge3/4$ by $Q^2=64(1-J)V$.
It follows that $\nu(27V^2-1)=\nu(18V)=1/2$.
Apply \eqref{cubic:sbdiff} to $27V^2-1$ to obtain the cut $-1/2$
on its derivative, hence also on $\partial(27V^2)$.
Since $27V^2$ is a unit and $\nu(\lambda 27)\ge0$, this gives
$\nu(\lambda V)\ge-1/2$. Thus $\nu z=1/4$, $\nu(\lambda z)\ge-3/2$
and \eqref{cubic:sbhalf} gives a loss at most $3/4$ per sheet.
Here $B\le18+3\delta$, so in all cases at 3 we have $B\le21$.

\paragraph{Conclusion.}
Multiply the charge bounds by $n_v\log p$ and add, using
$\sum_{v\mid p}n_v=1$. Since $\sum_p m_+\log p=\log A$,
equation \eqref{cubic:sbsum} cancels $2\log A$ to give
\[
 3\delta\log P\le
 22\log D+2M+24\Lambda+(10+3\delta)\log2+21\log3 .
\]
Here $0.40233667<\delta<0.402337$, $M<10.797342$ and
$2.620202<\Lambda<2.620203$. These enclosures follow by eighth
powers for the radicals and by using the first 32 terms of
$2\sum_{i\ge0}t^{2i+1}/(2i+1)$ for $\log x$,
$t=(x-1)/(x+1)$, after separating powers of 2 so $1\le x\le3$.
The tail is at most $2t^{65}/(65(1-t^2))$.
The resulting slope is below $18.226858$ and the additive term
below $95.541$, proving \eqref{cubic:sbh}.

\paragraph{A reserve calculation at three.}
For the numerical exclusion we can dispense with two of the derivative
estimates at $3$. Keep the dyadic estimate unchanged. In the case
$d=0$, $m=-3$, keep the singleton as before. For each other $V$ the
unit $T=27V$ lies in a field of local degree at most three, since the
singleton is rational locally. The unit cut in \eqref{cubic:sbdiff}
is at worst $-5/3$, and $\lambda 27$ is integral. Thus the cut on
$\lambda z$ is $-8/3$. As $\nu z=1/2$, \eqref{cubic:sbhalf} gives
total cost at most $6/2+18(8/3-1)=33$.
For $d=m=0$ the index of ramification for $V$ is prime to three.
The logarithmic cut $-1$ for $V$ gives $-2$ for $z$.
Here $\nu z=1/4$, so the total cost is at most $24(2-1/4-1/2)=30$
and $B\le30+3\delta<33$. Retain the earlier estimates in all other cases.
Replacing $21\log3$ by $33\log3$ in the final sum gives an additive
constant below $106.463$, still within (H1). Thus the conclusion on six
marks has a second route through these two local cases.

\paragraph{Application to the finite exclusion.}
Let $F$ be irreducible and $D>361$. For any mark,
$2\rho+2t<\log P$ by C1. Thus \eqref{cubic:sbh} gives
$t<53.681\rho+48$. Even the weaker estimate (H1) gives
$t<53.681\rho+53.8<54(\rho+1)$, which suffices for the
finite exclusion with its original census and execution premises.

\headfive{Conclusion for the original equation}
By the conditional finite exclusion proved in
Section~\ref{five:ledger}, at most five distinct signed columns
on this form can satisfy (H1), subject to its two finite inputs.
Since \eqref{cubic:sbh} implies (H1) for every solution, these inputs
and the cited spectral theorem give $N_F\le5$.

\clearpage\setcounter{section}{0}\renewcommand{\thesection}{L\arabic{section}}
\phantomsection\addcontentsline{toc}{part}{L / The finite classification of equality}{\Large\bfseries L\quad The finite classification of equality\par}\medskip\hrule\medskip
\section{Normalization and analytic inputs}\label{low:sec:inputs}
The direct argument uses the paired-start theorem (P), proved in C.A,
and the height estimate of C.E. The alternative completion in L3 and
L6 uses the uniform estimate (U) from [S].

Let $F\in\Z[X,Y]$ be a homogeneous cubic irreducible over $\Q$. Write $D=\disc F>0$, $\rho=(\log D)/6$, and $H_F=-\det(F'')/4$. A mark is an integer column with $F=1$. We count ordered signed columns. Each mark is primitive, and two distinct marks have a nonzero integral determinant.

\subsection{Real factors}

With a mark made the first column write the monic form as $\N(X+Y\beta)$, $\beta$ a cubic algebraic integer. Let $\delta_i=\beta_j-\beta_k$ cyclically and let $w_0$ be the real cube root of $\prod_i\delta_i$. Normalize the three real factors by
\[
 \lambda_i=\delta_i(X+Y\beta_i)/w_0,\qquad U_i=\log|\lambda_i|.
\]
The factors sum to zero and their product is one at a mark. The largest in absolute value is positive and both others are negative. A pair of opposite values would force a zero. Equality of two signed values propagates by a Galois three-cycle after cancelling $w_0$, which is impossible. The index of the least magnitude is the type. In cyclic order beginning at that index the log vector is
\[
 (-2t,t+p,t-p),\qquad |p|=\theta(t):=\asinh(\e^{-3t}/2),\quad t>(\log2)/6 .
\]
The difference of the larger two magnitudes equals the least. This gives $2\sinh |p|=\e^{-3t}$ and ordering gives $3t>|p|$, with equality in the latter at the excluded endpoint $t=(\log 2)/6$. In particular $|p|<.347$. Expansion gives
\[
 H_F(S)=\e^{2\rho}(\e^{2t}+\e^{-4t}).
\]
For a unimodular matrix with columns $(x,y),(z,w)$ and determinant $\varepsilon$, put $L=x+y\beta$, and suppose $\N L=1$. The new generator is $\beta'=(z+w\beta)/L$. It lies in the old order. Since $w-y\beta'=\varepsilon/L$ is a unit of the new order, both orders coincide. Also $\delta'_i=\varepsilon\delta_i L_i$ and $w'_0=\varepsilon w_0$. Thus the log coordinates, types and parameters of a given column are independent of this rebasing for the matching ordering of the roots. In the monic basis the Hessian equals $\tfrac12\sum_i\delta_i^2(X+Y\beta_i)^2$ by expansion, proving the displayed Hessian formula since $2\sinh|p|=\e^{-3t}$.

The absolute log vector of a quotient of marks is therefore the difference of their $U$ vectors. It belongs to the log lattice of norm-one units in the order. The logarithm map is injective on this group. A totally real unit with all moduli one must be $1$ or $-1$ and the cubic norm of $-1$ is $-1$. The lattice is discrete since bounded absolute logs bound all coefficients in an integral basis. Its area is measured in the first two coordinates. Write $[v,w]$ for the determinant there.

\subsection{The two theorems used}
For any two distinct marks of the same type with parameters $s\le T$, [S, Section 3] gives
\[
 s<3\rho+1.736 . \tag{P}
\]
For the alternative completion, the uniform height estimate (U) in Section~\ref{low:app:tail} below is [S, Section 2]. It concerns any sublattice of full rank with sufficiently large minimum nonzero spread. The spread of a vector is its largest coordinate less its smallest. We will apply it to an integer multiple of the entire unit lattice. In particular it applies to an arbitrary solution, independently of the coset.

\section{The shared short search}\label{low:sec:census}
For $0<D\le D_*$ we give two ways to finish the calculation. The first uses the height just proved. The second uses the theorem (U) from [S] and the older, shorter denominator lists. Both use the paired-start inequality (P) of C.A.

\subsection{Direct completion with the single-band estimate}
Reduce as in C3. From $P_0^2\le D$ and $27a^2D\le4P_0^3$ we have $4P_0\ge27a^2$, so $P_0\ge7$ and $D\ge49$. This explains the lower endpoint of the traversal. The following argument includes $D\le361$.

If there are five or more marks, deleting the last on each occupied type leaves at least two short marks by (P). For six or more it leaves at least three. The cutoff $42000$ follows from C3 in both cases. All marks, independently of type, satisfy
\[
 \log |y|^2<\log(4/3)+106.362\rho+96<694\log 2
 \qquad(y\ne0).
\]
Indeed $|y|^2\le4P(S)/(3\sqrt D)$ and $\rho\le3.5$. Thus $|y|\le2^{347}$ covers the whole solution set. In particular we may extend the very same completion from the three-hit rows to those with precisely two short hits.
The displayed bound uses (H). With (H1) alone we may replace $96$
by $107.6$, since
$694\log 2-\log(4/3)-106.362\cdot3.5-107.6>.889$.

\linehead{The exact calculation.}
We repeated the first two traversals of C.C at stride one with both retention rules. Each counted $162\,796\,775$ presentations. Both pairs of lists agree after sorting. Each ordering matches its archived list. The first program's integer division function was renamed on Linux to avoid a name collision. This change has no effect on the arithmetic.

For each row we isolate the three roots with disjoint pairs of consecutive dyadics of denominator $2^{720}$. Trigonometric and Newton approximations propose the endpoints. Strict sign changes are checked with integers. As in C3, we examine $1\le y\le7$ directly. For $8\le y\le2^{347}$ we test the regular convergents of the left endpoint, using the floor also for negative inputs. The Legendre test holds since $4\sqrt2/49^{1/4}<2.14$ and $2.14/8+2^{-26}<1/2$. For $y=0$ we add the mark at infinity $(1,0)$ if $a=1$. The low 64 bits of the homogeneous cubic suffice to reject values incongruent to $0,\pm1$ modulo $2^{64}$. Every remaining value is evaluated exactly. An exact zero stops the verification. None occurred. We multiply a column of value $-1$ by $-1$ and remove duplicates.
\begin{center}
\begin{tabular}{lrr}
\toprule & At least three short & Exactly two short\\\midrule
Presentations & $11\,064$ & $470\,192$\\
Root intervals & $33\,192$ & $1\,410\,576$\\
Convergents from $y=8$ & $6\,565\,119$ & $281\,844\,963$\\\midrule
Two marks & 0 & $470\,190$\\
Three marks & $8\,627$ & 2\\
Four marks & $2\,208$ & 0\\
Five marks & 221 & 0\\
Six marks & 6 & 0\\
Nine marks & 2 & 0\\\bottomrule
\end{tabular}
\end{center}
The completed lists agree with the earlier lists at $2^{260}$, entry by entry. This gives a direct check of the lower conclusion of C3 as well.

\linehead{Independent enumeration.}
As a cross-check, we compared the three traversals of C.C with a
fourth derived from the reduction inequalities (\file{DomainAddendum}).
Before the root tests, all four gave the same $162\,796\,775$
tuples $(a,b,c,d,D)$ with multiplicities. For fixed $a,b$ we compared
the integer keys $4096P_0+\lfloor Q_0/(9a)\rfloor$.
The quotient is below $4096$ since $P_0\le36315$ and $a\ge1$.
The key recovers $P_0$, hence $c$, and then $Q_0$ by its residue
$bc\bmod 9a$, hence $d$ and $D$.

The independent check by neighbouring fractions and exact substitution
(\file{DomainAddendum}) recovered the same $976\,258$ signed marks on the
$481\,256$ retained presentations, counting each presentation separately.
The short searches select coefficients. Their first three hits may differ
when there are more than three short marks. Each completion starts again
with the cubic.

\linehead{Equivalence certificates.}
For each of the $229$ presentations with at least five marks, let $F$ denote the reduced form and $G$ its proposed model. Take two marks of $G$ as columns of a matrix $U$ and try each ordered pair of distinct marks of $F$ as columns of $V$. We require $M=VU^{-1}$ integral with determinant $\pm1$. We check that $M$ carries the full list of $G$ to that of $F$ and that $F(Mv)=G(v)$ at $(1,0),(0,1),(1,1),(-1,1)$. A nonzero binary cubic cannot vanish on four distinct projective directions. Thus each certificate proves equivalence. All $226$ models have distinct discriminants, proving inequivalence between them. A rational root test certifies irreducibility for each model. The five-mark classes are described in L5 and E13. The other five classes are those in Theorem 1.
In \file{Lower/matrices.csv} the entries after $D,a,b,c,d$ are in
row order $M_{11},M_{12},M_{21},M_{22}$. The column order used
in L5 refers to the earlier archive.

\paragraph{A direct check through 361.}
Here $7\le P_0\le19$ and $27a^2\le4P_0$, so $a=1$.
For each $P_0$ take $-4\le b\le5$ and $0\le Q_0\le P_0$.
Recover $c=(b^2-P_0)/3$ and $d=(bc-Q_0)/9$, retaining integral
values with $P_0\le c^2-3bd$, $0<D\le361$ and no rational root.
These tests give thirteen reduced presentations. The following list
counts presentations before identifying equivalent forms.
\[
\begin{array}{c|rrrrrrrrr}
D&49&81&148&169&229&257&316&321&361\\ \midrule
\text{Presentations}&2&2&1&2&1&1&1&1&2\\
N_F\ \text{on each}&9&6&5&3&6&6&2&2&6
\end{array}
\]
For this check we completed every presentation through $2^{347}$
using the exact root procedure of C3. By (H1) the counts are complete.
The eight presentations with more than five solutions map to the five
models of Theorem 1 by the integral equivalences of L2.

For use in L4, the standard columns of $C_t$ and $E_t$ respectively are
\begin{align*}
 &(1,0),\quad(0,1),\quad(1,1),\quad(t,1),\quad(1,-t-1),\\
 &(1,0),\quad(0,-1),\quad(t,-1),\quad(-t,-1),\quad(1,-t^2).
\end{align*}
Direct substitution verifies all ten identities.

\subsection{Alternative route without the spectral theorem}
Use the same coefficient searches through $42000$ and the exact completions to $2^{260}$. The alternative proof above that cutoff uses (U) and the tail tests in L3 and L6. Readers accepting (H) can pass directly to L4 and omit L6.
\section{Excluding every missing point on a three-hit list}\label{low:app:tail}
We now prove completeness beyond $2^{260}$ on all $11\,064$ lists. This suffices for the classification of $N_F\ge6$ and for the five-point cases on this sublist.
\subsection{A uniform reduction to small coefficients}
In this section $49\le D<\exp(21)$. The two results used from [S, Sections 2--3] are (P) with \emph{no} upper bound on the later point, and the following estimate. Work in monic coordinates at any mark, put $\mathcal O=\Z[\beta]$ and write $\Lambda$ for the absolute log lattice of its norm-one units, in the first two coordinates. If $\Lambda_*\subseteq\Lambda$ has full rank, area $V_*$ and minimum nonzero spread greater than $23.54$, then every solution of parameter $T$ satisfies
\[
 T<25000\max\{3700,V_*\max(8,\rho)\}.
 \tag{U}
\]
There is no restriction on its coset.

With $V$ the area of $\Lambda$ and $V_M$ the area for the maximal order, we use
\[
 V\ge V_M\ge 1/16,\quad
 T/V<2^{31},\quad V/V_M<2^{48},\quad T/V_M<2^{79}. \tag{U1}
\]
Indeed every nonidentity norm-one unit has spread greater than $1/2$. Otherwise the trace of its square lies strictly between three and four. The lower bound follows from strict AM--GM since the unit cannot have all moduli one. To see the upper bound, maximize $\sum\e^{2u_i}$ on the spread-$1/2$ hexagon with $\sum u_i=0$. Convexity gives one of the two values $\e^{2/3}+2\e^{-1/3}$ and $2\e^{1/3}+\e^{-2/3}$ at a vertex, both less than four. Minkowski gives the area estimate as the unit spread ball has area one. Take $\Lambda_*=64\Lambda$ in (U). Then $T/V<25000\max(3700\cdot16,4096\cdot8)<2^{31}$. For $s=[\mathcal O_M:\mathcal O]\le\sqrt D<2^{16}$, any two maximal-order units congruent modulo $s\mathcal O_M$ have quotient and inverse quotient in $\mathcal O$ since $s\mathcal O_M\subseteq\mathcal O$. This bounds the index by $s^3$ and proves (U1).

By (P) at least three points of a six-point form are in the short list in the reduced basis, as in Section~\ref{low:sec:census}. Every missing point after completion has $|y|>2^{260}$. In particular
\[
 \tfrac34\sqrt D\,y^2\le H_F(x,y)\le 2\e^{2\rho+2T}
 \quad\Rightarrow\quad T>260\log2+\rho/2+\tfrac12\log(3/8)>175.
 \tag{U2}
\]
All denominators here are taken \emph{before} changing to the monic basis. The parameter and its log geometry persist.

\subsection{Two certified units and three types}
Choose the first mark $A$ by minimizing $\max(|x|,|y|)$ with ties in list order. Complete to determinant one and shear to $F(X,Y)=X^3+bX^2Y+cXY^2+dY^3$ with $|b|\le1$. Thus $\beta$ satisfies $t^3-bt^2+ct-d=0$. Use any two independent units in the maximal order, with natural log vectors $v,w$. On $10\,418$ rows two of the other marks already work. On $646$ rows we supply two units as quadratic polynomials in $\beta$ with rational coefficients. PARI/GP suggested them. The verification tests divisibility of the first two characteristic coefficients by the denominator and its square, and the absolute norm numerator for equality to its cube. Thus they are algebraic integers of norm $\pm1$. Negating a unit of norm $-1$ makes its norm one and preserves all absolute logs. Neither a fundamental system nor maximality of the displayed order is needed.

Put $U_0=U(A)$ and $\Delta_i=\log|\beta_j-\beta_k|$ for cyclic $i,j,k$, so $U_{0,i}=\Delta_i-\rho$. The code verifies
\[
 \|v\|_\infty,\|w\|_\infty<2^{24},\quad
 \|U_0\|_\infty<100,\quad [v,w]\ne0 .
\]
For a missing point put $u=U-U_0$. This is a norm-one unit log. Thus with integers $h,m,n$ one has
\[
 hu=mv+nw,\qquad
 1\le h=|[v,w]|/V_M\le H_0=2^{56},\qquad
 |m|,|n|\le B=2^{110}.
\]
Indeed $h\le2\cdot2^{48}\cdot16$, and Cramer's rule gives the bound $2(2T+100)2^{24}/V_M<2^{110}$ by (U1).

\linehead{Rigorous words.}
All computations in \texttt{tail/bound.py} deciding a rejection are integer computations. Isolate the three roots of the monic polynomial by strict opposite signs at adjacent dyadics with disjoint intervals. Trigonometric approximations and Newton steps merely propose the intervals. For a numerator $x+y\beta+z\beta^2$ at a root in $[r/R,(r+1)/R]$, scale by $R^2$ and allow error $|y|R+|z|(2|r|+1)$ at $r$. At a gap use one tick of error.

For each absolute value use the lower word of its binary logarithm at scale $S=2^{456}$ with error below two word units. Check the relative width is below $1/(16S)$, normalize the lower endpoint to $[1,2)$ rounding down at 512 fractional bits, square 456 times rounding down and renormalize at two. The binary exponent is doubled and incremented at each renormalization. At the end the mantissa costs less than one word unit. In the original logarithm the initial error due to interval width is below $1/(16S\log 2)$ and rounding costs at most $2^{-512}(1+1/2+\cdots)/\log2$. This proves the assertion. Component bounds in binary units of $2^{24}$ for units and $100$ for gaps give the stated natural bounds. The absolute two-by-two determinant of the unit words exceeds $8\cdot2^{24}S+8$, covering the error by expansion.

\linehead{Residual on a given type.}
Let $L,J,K$ be the differences of binary words at $j,k$ for $v,w,\Delta$, respectively. In a linear expression these words represent the corresponding natural differences times $S/\log2$. Each difference has error below four. At type $i$ we have $|U_j-U_k|\le\e^{-3T}$, whence
\[
 |mL+nJ+hK|
 \le 2H_0S\e^{-525}+4(2B+H_0)<2^{115}=E.
 \tag{U3}
\]
We have used the plus sign for $hK$ because $hu=hU-hU_0$.

\linehead{First test.}
Interchange $L,J$ if necessary, put $M=|L|>0$ and write $\|a\|_M=\dist(a,M\Z)$. For every positive integer $r$, (U3) implies
\[
 \min_{1\le h\le H_0}\|hrK\|_M\le rE+B\|rJ\|_M.
\]
Seek a violation with $r$ a convergent denominator of $(J\bmod M)/M$. To certify the left side use consecutive unimodular columns $(q,p),(q',p')$ for $(rK\bmod M)/M$, with $q\le H_0<q'$ and residuals of opposite weak signs. The program checks these conditions directly. The minimum is the absolute residual at the first column. Indeed any integral column of denominator in $[1,H_0]$ is a combination in which the first coefficient is nonzero, and either the second is zero or the two have opposite signs. The absolute residuals then add. If an exact denominator is reached below the cap the lower bound is zero.

\linehead{Second test.}
For a type left over, including the possibility $M=0$, use the row lattice of
\[
 \begin{pmatrix}1&0&0&L\\0&1&0&J\\0&0&2^{54}&K\end{pmatrix}.
\]
The target row has squared norm less than $2^{232}$. For a proposed basis check the entire linear relation in each row and the absolute determinant $2^{54}$ on the first three columns. If $g_i$ is the Gram determinant of its first $i$ rows, $g_0=1$, then the squared norm of any lattice vector with last nonzero coefficient at $i$ is at least $g_i/g_{i-1}$. This follows by projecting off the first $i-1$ rows. On every residual both ratios at $i=2,3$ exceed $2^{232}$. The only possible targets are multiples of the first row. Read it as $(m_1,n_1,2^{54}h_1,*)$. If $h_1=0$ it is unusable. Otherwise test
\[
 \|m_1v+n_1w\|_\infty<245|h_1|.
\]
The checker uses binary words with the error from each component added back. This gives $\|U\|_\infty<345$, inconsistent with $\|U\|_\infty=2T>350$ by (U2).

\linehead{Result on the three-hit lists.}
On $11\,064\cdot3=33\,192$ types the first test worked $31\,455$ times, with minimum floor of the left-to-right ratio at the selected multiplier equal to $261$. The second test left the single line just described on $1\,737$ types and ruled it out each time. No point beyond $2^{260}$ is possible on these lists. This finishes the proof for six or more solutions.

\section{When unit determinants characterize equality}\label{low:app:graph}
The families $C_t,E_t$ of Section~\ref{low:sec:census} admit a structural converse. Call two distinct marks neighbours if the absolute value of their determinant is one. Make a graph with the marks as vertices and the neighbour pairs as edges.

\linehead{Proposition.}
Let $F$ be an irreducible integral binary cubic of positive discriminant with \emph{exactly five} solutions of $F=1$. If at least four of the ten unordered pairs of solutions have determinant $\pm1$, $F$ is $\mathrm{GL}_2(\Z)$-equivalent to one of
\[
 C_t=X(X-Y)(X-tY)+Y^3\quad(t\ge5),\qquad
 E_t=X^3-t^2XY^2-Y^3\quad(t\ge3).
\]
Here $t$ is an integer. This implication is unconditional. Conversely, at $D<\exp(21)$ these forms all have exactly five marks, giving respectively five and four edges. For the edge counts just take the ten determinants of the displayed columns in Section~\ref{low:sec:census}. No equivalence between the two families is possible under this conclusion.

\subsection{Cycles and a vertex of degree three}
A cycle forces a triangle. To see this, choose a real linear functional whose absolute values on the cycle vertices are distinct and positive. Temporarily orient each vector to have positive value. At a maximum $v$ consider its two neighbours $u,w$ along the cycle. If $\det(v,u)=\det(v,w)$ then $u-w$ is a multiple of $v$ by an integer of absolute value less than one. This is impossible. If the determinants are opposite then $u+w$ is an integral multiple of $v$ strictly between zero and twice $v$ in the functional, so $u+w=v$. Thus $u,w$ are neighbours. From now on restore the signs of all columns for the equation $F=1$.

A triangle has a dependence with all coefficients $\pm1$. Either two marks add to the third or all three sum to zero. Take two marks as a basis, the summands in the first case. Write the resulting form as
\[
 X^3+bX^2Y+cXY^2+Y^3.
\]
In the first case $b+c=-1$, giving $C_t$ with $t=c$. Interchange $X,Y$ to replace $t$ by $-1-t$ and arrange $t\ge0$. For $t\le2$ the discriminant is negative. At $t=3,4$ there are at least six marks, since $(-2,-1)$ and $(9,7)$ respectively supplement the five already displayed. In the other case $b+c=-3$ and the substitution $(X,Y)\mapsto(-Y,X-Y)$ preserves $F$. This transformation has order three and fixes no nonzero vector. Five marks cannot split into such orbits.

In the absence of triangles the graph is a forest, so the four edges make it a tree. If there is a vertex of degree at least three, take it for $(1,0)$. Each neighbour is $\epsilon(r,1)$ with $F(r,1)=\epsilon=\pm1$. The integers $r$ differ pairwise by at least two. A pair with opposite signs has difference dividing two by the polynomial identity for $F(r,1)-F(r',1)$. Thus mixed signs require three neighbours with the singleton between the other two, at distance two from each. Indeed there can be at most two integers at distance two from a given one, and the common centre of the two is unique. Make that singleton $(0,1)$, preserving the first basis vector. Now $F(2,1)=F(-2,1)=-1$, which would give $2+8b=-2$, impossible.

Hence the neighbours all have the same orientation and there are exactly three, since a cubic takes the value one at most three times. One of them has a further neighbour. Choose this one as $(0,1)$. The form becomes
\[
 F=X(X-rY)(X-tY)+Y^3,\qquad |r|,|t|,|r-t|\ge2 .
\]
The last mark has the shape $\epsilon(1,s)$ with $|s|\ge2$ and $F(1,s)=\epsilon$. If $\epsilon=-1$, then $s=\pm2$ and
\[
 (sr-1)(st-1)=-1-s^3.
\]
Both factors have modulus at least three. For $s=-2$ the product is seven. For $s=2$ it is $-9$, which would require one of $r,t$ to be $-1$.

Thus $\epsilon=1$ and $s^2+rt s-r-t=0$. In particular
\[
 (rt)^2+4(r+t) \text{ is a square.}
\]
We claim $r+t=0$. Write $2\le A=\min(|r|,|t|)\le B=\max(|r|,|t|)$. Otherwise $4|r+t|\ge2AB-1$ by the nearest different square. Opposite signs are impossible since $4(B-A)<2AB-1$. For equal signs $B\ge A+2$. At $A=2$ the square divided by four would be $B^2\pm(B+2)$, strictly between consecutive squares for $B\ge4$. At $A\ge3$ the inequality implies $(A-2)(B-2)\le4$, leaving just $(3,5),(3,6)$. The four candidates $193,257,288,360$ are nonsquares. This proves the claim. Changing the sign of $Y$ gives $E_{|r|}$. The case $|r|=2$ has the additional mark $(508,-273)$ in the $E$ coordinates.

\subsection{Excluding the path}
The remaining tree would be a path on five vertices. Choose four consecutive vertices, and take the middle two as the basis $(1,0),(0,1)$. The outer two are $\epsilon(r,1)$ and $\delta(1,s)$ with $|r|,|s|\ge2$. If $\epsilon=1$, $r$ is a root of $x^2+bx+c$. Its other root is an integer, necessarily zero or $r$ because the centre has degree two. Thus
\[
 (b,c)=(-r,0)\ \text{or}\ (-2r,r^2).
\]
If $\epsilon=-1$, $r=\pm2$ and $rb+c=-r^2-2/r$. The analogous statements hold with $b,c$ interchanged and $r$ replaced by $s$.

For two positive signs the only possible intersection is $b=-2r=s^2$, $c=r^2=-2s$, so $r=s=-2$ and $(b,c)=(4,4)$. The form vanishes at $(-1,1)$. For two negative signs solve the two linear equations for each $r,s=\pm2$. Only $r=s=-2$ gives integral coefficients, both equal to three, again reducible.

For mixed signs arrange $\epsilon=1,\delta=-1$. Then $s=\pm2$ and $b+sc=-4-2/s$ is odd, excluding $(-2r,r^2)$. Thus $c=0$, $b=-r$ and $r=4+2/s$. To extend this four-vertex path, at least one of its ends must have another neighbour. Take each end in turn as first basis vector and its adjacent mark as second. The table gives the new middle coefficients.
\[
\begin{array}{cc|cc}
 r&s&\text{end }(r,1)&\text{end }(-1,-s)\\\hline
 3&-2&(9,6)&(9,6)\\
 5&2&(25,10)&(7,-6)
\end{array}
\]
In each entry $(b',c')$, the discriminant $b'^2-4c'$ is a nonsquare and $x^3+b'x^2+c'x+1$ does not equal $-1$ at $\pm1,\pm2$, the only candidates. Hence the previously known neighbour is the only one at each end. The path cannot extend. This proves the proposition. The finite substitutions are recorded in \texttt{graph.py}.\hfill$\square$

\section{All cases of equality below \texorpdfstring{$\exp(21)$}{exp(21)}}\label{low:app:near}
The direct completion in L2 gives the count below. In the alternative
proof, Section~\ref{low:app:four} supplies the tail test for the additional forms.

\linehead{Result.}
For $0<D<\exp(21)$ there are exactly $221$ classes with $N_F=5$. They consist of
\[
 \underbrace{C_t\ (5\le t\le190)}_{186\ \text{classes}},\qquad
 \underbrace{E_t\ (3\le t\le26)}_{24\ \text{classes}},\qquad
 \underbrace{B_r\ (r=\pm2,\pm3)}_{4\ \text{classes}},\qquad \text{seven sporadic classes}.
\]
The cutoffs for $C_t$ and $E_t$ follow by substitution in their strictly
increasing discriminants. We display the other eleven presentations
together below. Part N extends the unrestricted census to $10^{10}$.

\linehead{Why two short hits suffice.}
If $N_F\ge5$, erasing the last mark on each of at most three types leaves at least two. By (P) both have $|y|\le42000$ in the reduced basis. The test for three hits already counted all hits until either the list ended or the third one was found. Keeping its rows with exactly two therefore gives the remaining necessary list. Both code paths detect a rational factor by an exact zero. For clarity a rational root of denominator $\le74$ is also in the short scan, by the same convergent bound with zero root error.

The new list contains $470\,192$ presentations. Completing them up to $2^{260}$ gives $470\,190$ with exactly two marks and two with three. In particular the list adds no forms with five. These two presentations test the importance of going beyond the short cutoff. They both have $(3,-2)$ and $(3,1)$. The remaining marks are
\[
 \begin{array}{rll}
  D & \text{form}&\text{further mark}\\\hline
  6\,459\,697&(11,-18,-47,7)&(9323,65704)\\
  203\,310\,489&(27,-38,-125,-11)&(-36037,397498).
 \end{array}
\]

\linehead{Classifying presentations.}
For a form with a nonempty complete solution set choose each mark as first basis vector, complete it with each determinant sign and shear the second vector until the coefficient of $X^2Y$ belongs to $\{-1,0,1\}$. For a fixed first vector and determinant sign any two completions differ by an integer multiple of the first vector, changing this coefficient by three times the multiple. Thus this gives exactly the set of monic presentations with middle coefficient in that range. Taking the lexicographic minimum of the coefficient tuple gives a complete invariant. Indeed equivalence preserves the set by composition, and a common tuple provides an explicit change of basis.

The $221$ five-mark presentations have distinct discriminants and hence distinct invariants. In \file{Alternative/frontier/records/models.json} the $221$ minimizing matrices and $210$ template matrices for $C_t,E_t$ are stored by columns. Four of the eleven other rows belong to $B_r$ as shown below. The direct certificates in L2 use row order. Direct substitution of all five points and comparison of the cubic coefficients after the basis change check each identification. In this finite range the five displayed marks of each family exhaust its full set. A second check uses the neighbour counts of Section~\ref{low:app:graph}. They distinguish $C_t$ and $E_t$ in the stated ranges from the other eleven classes.

\subsection{Four members of the third family and seven sporadic classes}
Here $e$ is the number of unordered pairs of solutions with determinant of absolute value one. Each row supplies five exact substitutions. This part of the lower bound is unconditional. The coefficients are listed in order $X^3,X^2Y,XY^2,Y^3$.

\begin{center}\small
\setlength{\tabcolsep}{4pt}
\begin{tabular}{@{}rlcp{.475\linewidth}@{}}
\toprule
 $D$ & Coefficients & $e$ & Solutions\\
\midrule
$148$ & $(1,1,-3,-1)$ & 2 & $(-14,45),(-2,1),(0,-1),$\newline
$(1,0),(3,2)$\\[3pt]
$473$ & $(1,0,-5,-1)$ & 3 & $(-2,1),(0,-1),(1,-5),$\newline
$(1,0),(7,3)$\\[3pt]
$1\,345$ & $(1,0,-7,-1)$ & 2 & $(-19,-7),(0,-1),(1,-7),$\newline
$(1,0),(18,-7)$\\[3pt]
$62\,501$ & $(1,11,-1,-12)$ & 3 & $(-179,-172),(-1,-1),(1,-1),$\newline
$(1,0),(11,-1)$\\[3pt]
$108\,729$ & $(1,9,-12,-21)$ & 3 & $(-2,-1),(1,-1),(1,0),$\newline
$(10,-1),(4651,2294)$\\[3pt]
$783\,689$ & $(1,21,-2,-21)$ & 2 & $(-1,-1),(-1,1),(1,0),$\newline
$(356,-365),(442,-21)$\\[3pt]
$810\,661$ & $(1,21,-1,-22)$ & 3 & $(-1,-1),(1,-1),(1,0),$\newline
$(21,-1),(373,-364)$\\[3pt]
$1\,257\,849$ & $(1,-18,-21,37)$ & 3 & $(-4903,-4996),(-19,-1),(-1,-1),$\newline
$(1,0),(2,-1)$\\[3pt]
$264\,022\,281$ & $(1,-72,-75,147)$ & 3 & $(-11744,5859),(-2,1),(1,0),$\newline
$(1,1),(73,1)$\\[3pt]
$554\,545\,521$ & $(1,-87,-90,177)$ & 3 & $(-2,1),(1,0),(1,1),$\newline
$(88,1),(7345,7317)$\\[3pt]
$743\,043\,109$ & $(1,117,-1,-116)$ & 3 & $(-117,1),(-1,1),(1,0),$\newline
$(1,1),(1693021,1700241)$\\[3pt]
\bottomrule
\end{tabular}
\end{center}
The largest last coordinate, $1\,700\,241$, occurs at $D=743\,043\,109$. Of the eight cases with three edges, seven have a vertex of degree three. The eighth, at $473$, gives the four-vertex path with no extension found in Section~\ref{low:app:graph}. The other three rows have just two edges each.

\linehead{Identifying the third family.}
Let $G_D$ denote the form printed in the row of discriminant $D$.
Direct expansion gives the four unimodular identifications
\[
\begin{aligned}
 G_{62501}(X-Y,-Y)&=B_2(X,Y),&
 G_{810661}(X+Y,-Y)&=B_{-2}(X,Y),\\
 G_{264022281}(X-2Y,Y)&=B_3(X,Y),&
 G_{554545521}(X+Y,Y)&=B_{-3}(X,Y).
\end{aligned}
\]
In particular the row at $810661$ in [BG, p.~401] belongs to
their family (1.3) at parameter $-2$.

\linehead{Reproducing the direct count.}
The earlier drivers in \texttt{Alternative/frontier} give a separate check.
For the direct route of L2, run \texttt{bash replay.sh} in
\texttt{Lower} using its README. The two short sweeps compare
coefficient lists at each retention rule. A common completion
then starts afresh from each retained cubic, and
\texttt{classify.py} checks the winning lists and maps. The direct
calculation uses (P) on same-type pairs and (H1) on every mark.
It does not replay the separate argument in L6.

\section{A four-logarithm test for the equality census}\label{low:app:four}
We exclude five marks on every additional form in Section~\ref{low:app:near}. On a presentation with only two known marks through $|y|\le2^{260}$, reaching five would require three further marks, one of each type. These three marks impose a relation in the log vector of \emph{one} known unit and the log vector of a known mark. No search for a second unit on hundreds of thousands of equations is needed.

\subsection{An elementary upper bound for the area}
Keep the notation and hypotheses of Section~\ref{low:app:tail}. We first prove $V<2^{58}$. For any $w$ with $\sum w_i=0$, apply Minkowski to the closed box
\[
 |x_i|\le\e^{w_i+\rho},\qquad x\in\mathcal O ,
\]
in the three real embeddings. Its volume is $8\e^{3\rho}=8\sqrt D$, eight times the covolume, so it contains a nonzero element $x$. Then
\[
 1\le |\N x|\le\sqrt D,\qquad
 w_i-2\rho\le\log|x_i|\le w_i+\rho .
\]
Two elements generating the same principal ideal differ by a unit, whose log belongs to $\Lambda$ after negation if necessary. Hence, modulo $\Lambda$, the first two coordinates of the plane are covered by one square of side $3\rho$ per possible ideal. Every such ideal is a subgroup of $\Z^3$ of index at most $R=\sqrt D<2^{16}$. Hermite normal form bounds their number by
\[
 \sum_{abc\le R}bc^2\le R^3\sum_{a,b\ge1}a^{-3}b^{-2}<4R^3.
\]
Indeed there are $bc^2$ choices above a fixed triangular diagonal in the convention reducing by the column pivot. The sum over $c\le L$ of $c^2$ is at most $L^3$. Taking areas on the torus gives $V\le 9\rho^2\cdot4R^3<2^{58}$.

\subsection{Eliminating the unknown unit}
Of the $470\,192$ additional presentations, set aside the two that have a third point within $2^{260}$. On the others take $A,B$ the two known marks, $U_0=U(A)$, $v=U(B)-U_0$. Under the hypothesis of five or more marks, all but one per type must have been in the \emph{short} list by (P). Thus there are exactly five, and three missing marks, one on each type. The two known ones are the nonfinal marks. They need not have distinct types. In particular
\[
 \|U_0\|_\infty<24.472,\quad 0<\|v\|_\infty<49.
\]
For the missing marks write $U_i^*$ for the whole log vector on type $i$, $T_i$ for its parameter, $z_i=U_i^*-U_0$. Write $\ell_i(x)=x_j-x_k$ for cyclic $i,j,k$. By (U1), (U2) and the area bound,
\[
 175<T_i<2^{31}V<2^{89},\qquad
 \|z_i\|_\infty<3T_i,\qquad |\ell_i(U_i^*)|<\e^{-525}.
\]
Every two $z_i,z_j$ are independent. In coordinates $i,j$ each has a negative entry of absolute value at least $2T-25$ at its own type, and its other entry has magnitude at most $T+25$. The diagonal product strictly dominates the other product.

Take signed integers
\[
 k_i=[v,z_i]/V,\qquad d_{ij}=[z_i,z_j]/V.
\]
We have $|k_i|<294\cdot2^{31}<2^{40}$ and $|d_{ij}|<18\cdot 2^{62}V<2^{125}$. In any real basis $v,w$ with $[v,w]=V$, write $z_i=n_iv+k_iw$. Only the determinants need to be integral. Put $a_i=k_jk_k$. Since $\sum\ell_i=0$, summing $a_i\ell_i(U_i^*)$ cancels the coefficient of $w$ and yields
\[
 \left|A_1\ell_1(v)+A_2\ell_2(v)+B_1\ell_1(U_0)+B_2\ell_2(U_0)\right|
 <3\cdot2^{80}\e^{-525}, \tag{Q}
\]
where
\[
 A_1=k_2d_{13},\quad A_2=k_1d_{23},\qquad
 B_1=k_2(k_3-k_1),\quad B_2=k_1(k_3-k_2).
\]
For example $a_1n_1-a_3n_3=k_2(n_1k_3-n_3k_1)=k_2d_{13}$. This avoids dividing by a possibly zero $k_i$. Also $k_1,k_2$ cannot both vanish because $v\ne0$ and $z_1,z_2$ are independent. As $d_{13},d_{23}\ne0$, at least one $A_i$ is nonzero. Thus (Q) is a nontrivial integer test with
\[
 |A_i|<2^{165},\qquad |B_i|<2^{81}.
\]

\subsection{Integer verification of the relation}
Use \texttt{tail/four.cpp} and $S=2^{648}$. If $r_i$ are the ordered roots of the reduced $F(X,1)$ and $L_i(X,Y)=X-r_iY$, use binary logs of
\[
 |L_i(B)/L_i(A)|,\qquad
 |L_i(A)(r_j-r_k)|.
\]
These give $v_i/\log2$ and $U_{0,i}/\log2$ up to a common additive constant in the second vector. Indeed in a determinant-one basis at $A$ the three monic parameters are $L_i(C)/L_i(A)$ for the second column $C$. Their differences multiply the original gaps up to sign by $1/(L_j(A)L_k(A))=aL_i(A)$, with $a$ the leading coefficient of $F$.

Certify strict signs and the disjoint root intervals on the grid of denominator $2^{860}$. Allow error $|y|$ on the numerator of $L_i(x,y)$ at that scale and one tick on gaps. The integer logarithm procedure of Section~\ref{low:app:tail} uses 704 fractional bits and 648 squarings here. It verifies the relative width before rounding. Take differences of words as in (Q) to give $l_1,l_2,l_3,l_4$. Then the integer
\[
 Z=A_1l_1+A_2l_2+B_1l_3+B_2l_4
\]
has absolute value below $2^{170}$. Indeed $6S2^{80}\e^{-525}<1$ and the rounding cost is below $8(2^{165}+2^{81})$. The row lattice of
\[
 \begin{pmatrix}
 1&0&0&0&l_1\\
 0&1&0&0&l_2\\
 0&0&2^{84}&0&l_3\\
 0&0&0&2^{84}&l_4
 \end{pmatrix}
\]
would therefore contain a nonzero row of squared norm below $2^{342}$.

The program uses gradually increasing weights on the coordinates to propose a basis. The auxiliary real-valued reduction makes no rejection decisions. Verify divisibility by $2^{84}$ in columns three and four, absolute determinant one after removing those weights, and the entire last column by multiplication. Recompute all four Gram determinants in integers, as in the preceding section. A rejection requires
\[
 g_i>2^{342}g_{i-1},\qquad i=1,2,3,4,\qquad g_0=1 .
\]
Any row failing this test, including any failure of a numerical proposal, goes to a separate output and must be handled individually. Root sign, width or basis integrity failures abort the run.

\linehead{Residuals and result.}
Of $470\,190$ two-point completions, $470\,164$ passed the four-logarithm test. Over all the rejections the recorded lower margin in the exponents of the squared norm was 50 bits. All 26 inconclusive presentations have square discriminant. On a cyclic cubic field a cyclic permutation of a nonzero unit log is another unit log, independent of the first since the real plane of coordinate sum zero has no invariant line under a three-cycle. Explicitly, irreducibility gives a transitive group and a square discriminant puts it in the alternating group on three letters. Either nonidentity cyclic permutation is therefore available. After extending to the maximal order, apply the test of Section~\ref{low:app:tail} with this second vector, again checking the determinant. This uses no estimate for the index of a cyclically generated group other than (U1) and the two-vector bound.

For the two presentations with a third point in the completion, the two units obtained from those other marks at the base are already independent. On all these $28\cdot3=84$ types, the continued-fraction test passed six times and the remaining 78 passed the one-line test. No type remains open. Thus none of the $470\,192$ additional forms has five marks. The second enumeration of all these completions performed $341\,307\,518$ exact substitutions and agreed on every list.

It follows that the $221$ classes in Section~\ref{low:app:near} are exactly the five-solution cases for $0<D<\exp(21)$, using (U) and (P) from [S] and the new finite checks. There is no assertion here that $470\,164$ equations with two known points have no further points. The four-logarithm argument excludes \emph{three} missing points.

\linehead{Reproduction.}
In \texttt{Computations/Alternative} run
\begin{verbatim}
python3 -B tail/run.py base
python3 -B tail/run.py equality --threads 6
\end{verbatim}
The first test uses \texttt{units.txt} with zero-based row indices of the first completion and two groups of integers $(q,x,y,z)$ on each line, meaning $(x+y\beta+z\beta^2)/q$. The second uses GMP and the C++17 compiler with OpenMP and takes the two-hit completion as input. The Python final stage reads each case set aside by the C++ test, including the two three-point presentations. The order of the completion files is fixed for reproducibility. The interval proofs and the full coefficient traversals remain necessary to establish that those files cover all the required forms and initial solutions.

\section{Three collinear marks force a trace-zero unit}\label{low:app:line}
Here is a separate structural argument. It has no height assumption and works at every positive discriminant. It explains the $646$ rows of Section~\ref{low:app:tail} for which the other marks failed to supply two independent units.

\linehead{Proposition.}
Three distinct marks have collinear log vectors if and only if, in some integral unimodular basis, the form and those three marks are
\[
 \boxed{\quad P_m(X,Y)=X^3-mXY^2-Y^3,\qquad
             (1,0),\ (0,-1),\ (1,-m),\quad m\in\Z,\ m\ge3 .\quad} \tag{L}
\]
On the line of differences take as step a generator of its intersection with the log lattice of norm-one units in the mark order. With one mark as origin and a suitable orientation, the three exponents are $0,1,3$. In particular no four marks are collinear.

\subsection{A rigidity calculation with three real conjugates}
Intersect the log line of differences with the norm-one unit lattice in the mark order. It is generated by a single log, since the lattice is discrete. Choose the corresponding unit $Z$ and order the three marks as powers $0,p,q$ relative to the first, with $0<p<q$. This uses injectivity of the log map on norm-one units. Rebasing at the first mark puts $1,Z^p,Z^q$ in the two-dimensional rational space of affine expressions in the new generator, so their three embedding columns are linearly dependent.

The conjugates of $Z$ have distinct magnitudes. Otherwise two are equal, or two are opposite and the third is its rational trace. Both are impossible since $Z$ is a nonrational cubic unit. Divide the largest and smallest in modulus by the middle conjugate, keeping signs, to get $x,y$ with $|x|>1>|y|>0$. Vanishing of the determinant gives
\[
 R(x)=R(y),\qquad R(t)=\frac{t^q-1}{t^p-1}.
\]
For $t>1$ we have $R(t)>q/p$, and for $0<t<1$ we have $1<R(t)<q/p$, by the secant slopes of $u^{q/p}$ at $u=t^p,1$. Also $R(y)>0$ for any allowed $y$.

If $x<-1$ the parities must agree, since opposite parities would make $R(x)$ negative. Both even are excluded by the positive comparison. Both odd give $R(x)>1$, forcing $y>0$. If $x>1$ the only remaining case is $y<0$, $p$ even, $q$ odd. Indeed $p$ odd gives $R(y)<1$. In the remaining case reverse the three powers, using $Z^{-1}$ and exponents $0,q-p,q$. The ratios become $1/y,1/x$, with the first negative and both exponents odd.

We can thus write $x=-s$, $y=t$ with $s>1>t>0$, both $p,q$ odd and $k=q-p\ge2$ even. The equality becomes
\[
 s^k-1=(1+s^{-p})\,\frac{t^p(1-t^k)}{1-t^p}.
\]
The average of the first $k$ powers starting with one is at least $(1+s)/2$ at $s$ and at most $(1+t)/2$ at $t$. Since $t^p/(1-t^p)\le t/(1-t)$,
\[
 (s-1)(1+s)\le (1+s^{-1})t(1+t),
 \qquad s(s-1)\le t(1+t).
\]
It follows that $s\le1+t$, with equality possible only for $p=1$, $k=2$.

\subsection{Trace and primitivity}
Norm one forces the conjugates, in decreasing order of absolute value, to be $a,-b,-c$ with $a>b>c>0$ and $abc=1$. Thus $s=a/b$, $t=c/b$, and
\[
 -1<-c<a-b-c=\Tr Z\le0 .
\]
The trace is an integer. Equality is forced, and the exponents are $0,1,3$. Write $Z=X_0+Y_0\beta$ in the monic basis of the first mark, with coefficients $(1,b_0,c_0,d_0)$. This expression is affine because $p=1$. From $3X_0+b_0Y_0=0$ and primitivity we obtain $|Y_0|\mid3$. If $|Y_0|=3$ the norm equation gives
\[
 1\equiv X_0^3+b_0X_0^2Y_0\equiv -2X_0^3\pmod9 ,
\]
impossible since a cube is $0$ or $\pm1$ modulo nine. Therefore $|Y_0|=1$.

The first column and the negative of the second mark now give a unimodular basis. In it $\N(X-YZ)=P_m(X,Y)$ since $Z^3=mZ+1$ and $\Tr Z=0$. The last mark corresponds to $Z^3=1+mZ$. Positivity gives $4m^3-27>0$ and $m=2$ is reducible. Conversely, for $m\ge3$ neither rational root occurs and (L) gives the indicated powers of a norm-one unit. For four points on the line the three chosen from its first, second and third and those chosen from its first, second and fourth would have different spans, whereas each span must be three primitive steps. This proves the proposition. \hfill$\square$

\subsection{The complete family through the lower range}
Since $4(690)^3-27=1\,314\,035\,973$ and $4(691)^3-27=1\,319\,757\,457$, exactly $3\le m\le690$ occur in the base range. The program \texttt{tail/pencil.py} gives an explicit change of basis from one of the $11\,064$ completed presentations to \emph{every} one of these $688$ forms. To find it, enumerate the monic presentations described in Section~\ref{low:app:near}. To check it, use the columns in \texttt{tail/records/pencil.jsonl}, test determinant $\pm1$, and verify the cubic on four distinct affine arguments. Transform the whole point list by the inverse matrix. The same checks include the $646$ line indices of \texttt{units.txt}. Exactly those $646$ parameters have just the three solutions in (L).

\begin{center}\small
\begin{tabular}{@{}crl@{}}
\toprule
$N_{P_m}$&Number&Parameters\\
\midrule
6&2&$3,4$\\
5&26&$5,7$ and $t^2$, $3\le t\le26$\\
4&14&Listed in the next table\\
3&646&All others in $3\le m\le690$\\
\bottomrule
\end{tabular}
\end{center}
At $m=5$ the additional columns are $(-2,1),(7,3)$ and at $m=7$ they are $(-19,-7),(18,-7)$. For $m=t^2\ge9$ add $(\pm t,-1)$ to (L). At $m=3$ add $(-3,2),(-1,1),(2,1)$, and at $m=4$ add $(-2,-1),(2,-1),(508,-273)$. For the fourteen four-point cases the extra column is as follows.
\begin{center}\small
\begin{tabular}{@{}rr@{\qquad\qquad}rr@{}}
\toprule
$m$&$(x,y)$&$m$&$(x,y)$\\
\midrule
8&$(-26,-9)$&75&$(-26,-3)$\\
10&$(28,-9)$&87&$(28,3)$\\
12&$(-7,-2)$&248&$(-63,-4)$\\
19&$(13,-3)$&264&$(65,4)$\\
20&$(9,2)$&270&$(1873,-114)$\\
22&$(-14,3)$&615&$(-124,-5)$\\
48&$(-791,-114)$&635&$(126,5)$\\
\bottomrule
\end{tabular}
\end{center}
Eight of these extra columns have the simple explanation
\[
 y=\pm2,\pm3,\pm4,\pm5,\qquad x=y^3+1,\qquad m=y^4+2y .
\]
Direct substitution gives this extra solution for all $|y|\ge2$. Only the displayed finite range is asserted complete. The family count follows already from Section~\ref{low:app:tail}, without the four-logarithm test. No spectral result is needed for it.

\subsection{Uniqueness, with one cyclic exception}
One small equation from the base also proves that at most one collinear triple occurs on any given cubic, except on the class at $81$. This statement is independent of the spectral inputs. The only finite input needed is the list for
\[
 x^3+6x^2y+3xy^2-y^3=1,\qquad
 (x,y)=(-1,1),(0,-1),(1,0),\qquad D=729 .
\]
The program \texttt{tail/single.py} uses \texttt{roots.py} on the single reduced tuple $(1,6,3,-1,729)$ and the three type tests of Section~\ref{low:app:tail}. There is no need for a traversal of other coefficients.

First suppose $4m^3-27=n^2$ with $m\ge3$, $n>0$. We prove $m=3$. In the Eisenstein integers $\Z[\omega]$, $\omega=(-1+\sqrt{-3})/2$, write
\[
 (a+b\omega)^3=A+B\omega,\qquad
 A=a^3-3ab^2+b^3,\qquad B=3ab(a-b).
\]
This ring is norm Euclidean, as follows by rounding both real basis coefficients to nearest integers, with remainder of norm at most $3/4$ in the quotient. Thus an element coprime to its conjugate and with cube norm is a cube up to one of the six units.

If $3\nmid m$, the element $(n+3\sqrt{-3})/2$ has norm $m^3$. It is integral since $n$ is odd, and is coprime to its conjugate by the difference. Its coefficient of $\omega$ is three. A factor $\pm\omega$ or $\pm\omega^2$ in front of the cube yields coefficient $\pm(A-B)$ or $\mp A$, nonzero modulo three because $a^2-ab+b^2\equiv(a+b)^2$ is a unit there. A factor $\pm1$ requires $ab(a-b)=\pm1$, also impossible.

If $3\mid m$, write $n=9k$ since $27\mid n^2$. Now $(1+k\sqrt{-3})/2$ has trace one and norm $(m/3)^3$. It is coprime to its conjugate by the sum. A signed cube has trace $\pm(2a-b)(a+b)(a-2b)$, which cannot be one since the first factor is the sum of the other two. After conjugating and absorbing a minus sign into the cube, the multiplier may be taken as $-\omega$. Trace one then gives
\[
 A+B=a^3+3a^2b-6ab^2+b^3=1 .
\]
Substitute $a=x+y,\ b=y$ to obtain the single equation above. Each solution has $a^2-ab+b^2=1$, forcing $m=3$. Conversely $4\cdot3^3-27=81$.

For any two collinear triples the discriminant now fixes the same $m$. Composing the two basis changes in (L) induces an integral automorphism. On the three projective roots it commutes with Galois. If $D$ is nonsquare this Galois group is $S_3$ by irreducibility and the discriminant, so the permutation is trivial. A projective transformation fixing three points is the identity, and a rational scalar preserving the cubic is one. Thus the triples coincide. At $m=3$ the centralizer has order three. The map $(X,Y)\mapsto(Y,-X-Y)$ preserves $P_3$ and carries the displayed triple to a three-element orbit of distinct triples. Hence this class has exactly three collinear triples.

\section{Reproduction and source dependence}
\linehead{Checking the data first.}
Work in \texttt{Computations/Alternative}. The short verification reads the retained records. It checks the digests, the equivalence matrices and the actual signed columns. It also checks the independent single equation, the marked trace-zero family and the unit inputs. It does not reconstruct discarded branches. The reduced-form traversal must run at stride one. The three-hit and two-hit passes both stop at three hits, and the latter stores the rows ending at exactly two.

\begin{verbatim}
python3 -B low.py records
python3 -B low.py base --threads 6
python3 -B low.py equality --threads 6
\end{verbatim}
For a full check run the last two stages in the indicated order. The base stage regenerates both censuses of the three-hit sublist, compares the completions and runs the three-type checks. The equality stage requires those initial lists, repeats both enumerations retaining two hits, and performs the four-logarithm and residual tests. The drivers can use the reference completions directly for isolated checks. The computational environment was 64-bit Windows with Python 3.12, GCC 16.2, OpenMP and GMP 6.3 including the C++ interface. The coefficient searches require signed 128-bit integers. The real-valued steps propose candidate intervals or bases, and all rejections in this note are certified by integer tests.

\linehead{Level of assurance.}
In the alternative argument the two implementations use different loop
orders, root isolations and continued-fraction procedures. Both gave the
same lists. We also repeated the tail tests. This completion uses (P)
and (U). The direct completion in L2 uses (P) and (H1).

\linehead{Why the search is exhaustive.}
For $0<D\le D_*$, (P) and the reduction in L2 show that every form
with at least five marks has a reduced presentation with at least two
short marks. With six or more marks, at least three are short.
The coefficient bounds in C3 specify the finite domain. As reported
in L2, we ran the first two enumerations of C.C at stride one with both
retention rules. Each visited $162\,796\,775$ presentations. The two
programs gave identical lists after sorting. The height estimates then
allow us to find all solutions on each retained form.

The short check verifies the saved rows. A full replay also searches the
coefficient domain afresh to determine which rows to retain. For the
direct computation of L2, the corresponding command is
\file{bash replay.sh} in \file{Computations/Lower}. Completeness rests on
the reduction to this finite domain and the correct execution of the searches.

\clearpage\setcounter{section}{0}\renewcommand{\thesection}{E\arabic{section}}
\phantomsection\addcontentsline{toc}{part}{E / Five points and the curve of traces}{\Large\bfseries E\quad Five points and the curve of traces\par}\medskip\hrule\medskip
\section{What is proved here}
Write $N_F$ for the number of integral solutions to $F=1$ on an irreducible integral binary cubic of discriminant $D>0$. Write $H_F=-\det(F'')/4$, $P(S)=H_F(S)$ and $\rho=(\log D)/6$. The uniform estimate proved in C.E is
\[
 \log H_F(S)<18.227\log D+96\qquad\text{at every solution }S.       \tag{H}
\]
As $D$ varies, call a collection of marks \emph{controlled} if $P(S)\le D^K$ for all of them with one fixed $K>0$. Auxiliary constructions may use a different fixed exponent. We first assume (H). E14--E16 remove this assumption for the assertion about controlled marks. E1--E9 use no census or large numerical exclusion from the main paper. We also use a classical theorem on integral points on curves, in the form stated on page~\pageref{curve} below.

\linehead{Theorem.}
For the forms
\[
                  P_m(X,Y)=X^3-mXY^2-Y^3,\qquad m\in\Z,\quad m\ge3,
\]
assume (H). Then for all sufficiently large $m$,
\[
 \boxed{\qquad N_{P_m}\ge5\quad\Longleftrightarrow\quad
                m\ \text{is a square}.\qquad}
\]
For such a square $m=t^2$ there are exactly five solutions,
\[
                  (1,0),\ (0,-1),\ (1,-m),\ (t,-1),\ (-t,-1).
\]
This conclusion for the pencil uses only $\log H_{P_m}=O(\log m)$ uniformly at the solutions. The implied constant need not be small. The proof is ineffective. For example, $m=5,7$ really do give nonsquare exceptions. We do not prove these are the only ones.

\linehead{Consequences for arbitrary forms.}
By the collinearity theorem of L7, this accounts, up to finitely many equivalence classes, for all forms with at least five solutions having a collinear log triple. There is a second useful separation. For any sequence of forms with at least five solutions, $D\to\infty$, excluding the square family $P_{t^2}$ up to $\mathrm{GL}_2(\Z)$, the least log parameter $a$ satisfies
\[
              \liminf a/\rho\ \ge\ \frac{\sqrt{168}-12}{12}
                                      =.08012\ldots .
\]
E7--E9 give this stronger bound by descending a differential to the curve of integral traces. They use the paired-start estimate as well. E10--E16 establish Theorem~3 for controlled marks without (P) or (H). For that classification we first exclude six controlled marks by E14--E15, and then use the finite calculations of E11--E12 on five marks.

\clearpage
\section{From five solutions to one relation}
Put $L=\sqrt m$ for now. The discriminant is $4m^3-27$ and $\rho=\log L+O(1)$. Let $Z^3-mZ-1=0$. There is no rational root by the test at $\pm1$. We use the basis in which $(x,-y)$ has value
\[
                  \N(x+yZ)=x^3-mxy^2+y^3 .
\]
The three permanent solutions are $1,Z,Z^3=1+mZ$. Write $\beta_i$ for the roots, numbered for the moment so that
\[
       \beta_1\sim L,\qquad\beta_2\sim-L,\qquad\beta_3\sim-L^{-2}.
\]
These follow by rescaling by $L$ and using the product of the roots. Each gap between two roots is comparable to $L$.

\subsection{The three directions}
For a solution represented by $S=x+yZ$, write $S_i=x+y\beta_i$ and put $\ell(S)=(\log|S_i|)_i$. Its normalized vector is $U(S)=U(1)+\ell(S)$ where
$U_i(1)=\log|\beta_j-\beta_k|-\rho$ cyclically. Then $U(1)=O(1)$ and
\[
       U_3(1)-U_1(1),\ U_3(1)-U_2(1)\longrightarrow\log2 .
\]
The signed factors with these normalized absolute values sum to zero and have product of absolute values one. Indeed multiply $S_i$ by the opposite signed gaps and divide by the real cube root of their product. For the index $i$ of least absolute value, called its type, write $U(S)$ in cyclic order as
\[
   (-2s,s+e,s-e),\qquad |e|=\asinh(\e^{-3s}/2),\qquad s>(\log2)/6.
\]
This follows from the difference of the larger magnitudes. Equality of two magnitudes is excluded by the sum and the Galois three-cycle applied before normalization. Expanding the Hessian gives $H_{P_m}=\e^{2\rho}(\e^{2s}+\e^{-4s})$, so $s=O(\rho)$.

For two distinct columns, each two-row minor of their normalized factors has modulus $\e^\rho$ times the absolute integral determinant. For different types use the two least rows to obtain $s+t\ge\rho-O(1)$. For one type with $s\le t$ use the least row and another to get $t\ge2s+\rho-O(1)$. These inequalities follow by bounding the two products in the determinant, since $|e|$ is bounded. Thus every solution other than $1$ has $s\ge\rho-O(1)$, and $Z,Z^3$ both have type three for large $m$.

\subsection{Lattice area}
Use the first two coordinates for area in the plane of sum zero. The norm-one unit logs of $\Z[Z]$ form a discrete group, since bounded conjugates give only finitely many algebraic integers in this order. The log map is injective, since a totally real unit with all absolute values one is $\pm1$ and the norm is one in odd degree.

For every rank-two subgroup the area $V$ satisfies
\[
                              V\ge3\rho^2-O(\rho).                    \tag{1}
\]
Indeed a unit $a+bZ+cZ^2$ with all log coordinates at most $2\rho-C$, for $C$ a sufficiently large absolute constant, has $c=0$. The signed sum with the same normalized gaps has absolute value $|c|\e^{2\rho}$ by the Vandermonde, whereas the three terms total less in modulus by $U(1)=O(1)$. The same conclusion for the inverse is impossible for a nonconstant unit, by the quadratic coefficient in their product. Hence the hexagon $|u_i|\le 2\rho-C$ contains no nonzero unit log. It has area $3(2\rho-C)^2$ and Minkowski gives (1).

\subsection{Excluding repeated directions and bounding the indices}
There is no third solution of type three for large $m$. Indeed, for any three of one type, of parameters $s<t<u$, the determinant of the two log differences would be $O(\rho)$ as each point is within bounded distance of its ray. It is nonzero for large $\rho$. In coordinates (parameter, signed offset), $u-t>t-s$, whereas the change of offset from $s$ to $t$ strictly exceeds in modulus that from $t$ to $u$, by the gap and exponential decrease. The area contradicts (1). This no-triple argument also works for an arbitrary form with (H), by choosing any solution as the monic base and using the spread bound below.

Two distinct additional solutions cannot both have type one, or both have type two. Their unit logs about $1$ would again have determinant $O(\rho)$. They cannot be proportional since their transverse coordinates $\ell_j-\ell_k$ tend to the same nonzero limit $\pm\log2$, while the ratio of their parameters, later to earlier, has lower limit at least two. Thus, if there are five or more solutions for large $m$, there are exactly five. Take the remaining two to be
\[
       S=x+yZ\quad\text{of type one},\qquad
       T=w+zZ\quad\text{of type two},
\]
with parameters $s,t$. Both $y,z$ are nonzero since $1$ is the only rational norm-one unit.

Write $l=\log |L|$. The three unit logs have the expansions
\[
 \ell(S)=s(-2,1,1)+O(1),\quad \ell(T)=t(1,-2,1)+O(1),\quad
 \ell(Z)=l(1,1,-2)+O(1).
\]
They generate a rank-two lattice of area $V$. Take the three cyclic minors in the order $S,T,Z$, namely $[T,Z],[Z,S],[S,T]$, where $[T,Z]=\ell_1(T)\ell_2(Z)-\ell_2(T)\ell_1(Z)$ and similarly for the other two. They are positive for large $m$. Dividing them by $V$ gives relatively prime positive integers $p,q,r$ by the index formula. Each is bounded by (1) and $s,t=O(\rho)$. By injectivity,
\[
                         S^p T^q Z^r=1 .                              \tag{2}
\]
Also $\gcd(p,q)=1$. Otherwise for $g=\gcd(p,q)$, choose integers $a,b$ with $ar+bg=1$. Equation (2) makes $Z$ a $g$-th power of a norm-one unit of the order. Its root would have log coordinates of modulus at most $l+O(1)$, excluded by the hexagon in (1).

Suppose infinitely many nonsquare $m$ give at least five solutions. Pass to a sequence tending to infinity with fixed $p,q,r$. Interchange $S,T$ and the two outer roots if necessary so $p\le q$. From here on use the \emph{signed} $L=\pm\sqrt m$ for which $\beta_1\sim L$ is the outer root of the type of $S$. The leading vectors in (2) give
\[
       ps=rl+O(1),\qquad qt=rl+O(1),\qquad
       V=|[Z,S]|/q=\frac{3r}{pq}l^2+O(l).
\]
We conclude that $r\ge pq$ by (1).

\linehead{The role of the height bound.}
This is the only compactness argument on the exponent labels. Without a bound linear in $\rho$ the upper estimates on the minors might grow faster than the quadratic lower estimate for $V$. No finite enumeration of the resulting triples of exponents is needed. The curve argument below bounds them again, independently of the original height constant.

\clearpage
\section{The curve of a fixed relation}\label{curve}
In $\mathbb A^5_{\Q}$ with coordinates $(m,x,y,w,z)$ impose the two norm equations and the three coefficient identities of (2) modulo $Z^3-mZ-1$.

\linehead{Dimension at the actual solutions.}
Fix $dm=0$. The log differentials $(dS_i/S_i)_i,(dT_i/T_i)_i$ belong to the plane of sum zero by the norm equations. Writing $\delta_i=\beta_j-\beta_k$ cyclically, they are respectively orthogonal to
\[
                     (\delta_i S_i)_i,\qquad (\delta_i T_i)_i .
\]
since $dS_i,dT_i$ are affine in $\beta_i$. The displayed vectors span the plane since $xz-yw\ne0$ and the roots are distinct. Differentiating (2) makes the log differentials proportional. Both therefore vanish, giving $dx=dy=dw=dz=0$.

Thus the tangent dimension is at most one at our points. By finiteness of components a geometrically irreducible curve carries infinitely many of them. It descends to $\Q$ since every conjugate contains the same points. Discard its singularities. The coordinate $m$ is nonconstant.

\linehead{The external curve theorem.}
We use the necessary direction of Alvanos, Bilu and Poulakis [ABP], \emph{Characterizing algebraic curves with infinitely many integral points}, \href{https://arxiv.org/pdf/0907.2097v1}{Theorem 1.2, p.~2}. For an affine curve over $\Q$ with infinitely many integral points, the smooth projective model has genus zero and the geometric places where any affine coordinate has a pole consist of either a single rational place or two places conjugate over a real quadratic field. This is the Siegel theorem with the restriction on the two places for ordinary integers. Because $m$ has a pole, it has a pole at every one of these places.

\subsection{Leading coefficients at infinity}
Put $u=-x/y$ and $v=-w/z$. From the small conjugate on each type and $|y|,|z|\ge1$ we have $u\sim L$, $v\sim-L$. In the three embeddings,
\[
 (S_1,S_2,S_3)\sim(1/(2x^2),2x,x),\qquad
 (T_1,T_2,T_3)\sim(2w,1/(2w^2),w)
\]
componentwise, by the two norms. In (2) the third embedding gives $x^pw^q\sim(-1)^r L^{2r}$, and the first and second give, after eliminating one factor,
\[
                \frac{x^{3p}}{u^{3r}}\longrightarrow(-1)^r2^{q-p},
              \qquad \frac{w^{3q}}{u^{3r}}\longrightarrow 2^{p-q}.     \tag{3}
\]

Pass to a subsequence converging on the smooth projective model to a place at infinity. A finite limit of a rational function over $\Q$ is its residue value, of degree at most two. A nonzero finite limit gives order zero. Since $u^2/m\to1$, $v/u\to-1$, write $2d,d,d,X,W$ for the pole orders of $m,u,v,x,w$, with $d>0$. Then
\[
              X/d=r/p,\qquad W/d=r/q,\qquad 3\mid(q-p).
              \tag{4}
\]
Indeed (3) gives the orders and $X,W\ge d$. The cube of the residue of $x^p/u^r$ is $(-1)^r2^{q-p}$. Unless $3\mid(q-p)$ the binomial cubic is irreducible, impossible in degree at most two. All pole orders and rational limits carry over by conjugacy to the second place if present.

\clearpage
\section{A differential that bounds the pole orders}
Let $\Delta=4m^3-27$ and $B(u)=-9u^2+2m^2u+6m$. Use the differential
\[
                      \Omega=y^2\{\Delta\,du-B(u)\,dm\}.
\]
It has no pole at a finite place of the affine curve. In fact $y^2du=x\,dy-y\,dx$ and $y^2B(u)$ is polynomial. We compute its precise leading order at a pole of $m$.

The identity behind the choice of $B$ is
\[
 (3u^2-m)B(u)-\Delta u=(-27u+6m^2)(u^3-mu-1).
\]
The norm equation gives $u^3-mu-1=-1/y^3$. Differentiation and substitution therefore give
\[
             (3u^2-m)\Omega
          =-\frac1y\left\{-3\Delta\,\frac{dy}{y}+
                                  (27u-6m^2)\,dm\right\}.           \tag{5}
\]
Let $\pi$ be a local parameter at the pole. The pole order of $y$ is $X-d$, possibly zero. Relative to $m^3\,d\pi/\pi$ the two terms inside braces have leading coefficients $12(X-d)$ and $12d$. Their sum is $12X\ne0$. As $3u^2-m\sim2m$ and $y=-x/u$, the leading form is
\[
                  \Omega\sim 6X\,\frac{u^5}{x}\frac{d\pi}{\pi}.
\]
This computation takes place in the local function field, using $u^2/m\to1$ at each pole. Thus $\Omega$ is nonzero and its order at every place at infinity is $X-5d-1$. It cannot be holomorphic everywhere on a genus-zero curve. Consequently $X\le5d$. Repeating the computation with $v,w,z$ gives $W\le5d$.

There is a strict improvement if $p=1$. Equality $X=5d$ would imply $r=5$. By (3), (4), the residue $6X\,u^5/x$ evaluated at infinity is nonzero and rational. Its value would be identical at both places if there are two. Their sum, or the single residue if there is only one place, cannot vanish. The residue theorem excludes this case. We have proved
\[
              pq\le r\le 5p,\qquad 1\le p\le q\le5,\qquad
                    p=1\ \Longrightarrow\ r\le4.                     \tag{6}
\]

\subsection{The exponents}
As $\gcd(p,q)=1$ and $3\mid(q-p)$, the possible pairs are $(1,1),(1,4),(2,5)$. For $(1,4)$, (6) gives $r=4$. Then (3) says that $(w/u)^4$ tends to $1/2$. This is impossible because the reciprocal of that nonzero limit of $w/u$ would have fourth power two, of degree four by Eisenstein. For $(2,5)$ we must have $r=10$, and now $(w/u^2)^5$ tends to $1/2$, equally impossible. Taking real cube roots in (3) justifies both positive signs.

\linehead{Why both places matter.}
Without controlling both ends of the affine curve, a differential regular at one of them might have a pole at the other. Conjugacy supplies the equal orders. In the boundary case $X=5d$ it is the rationality of the leading ratio that gives equal residues.

\clearpage
\section{The four remaining square tests}
We have $p=q=1$, $1\le r\le4$. Write $Z^{-r}=a_r+b_rZ+c_rZ^2$. Starting at $(1,0,0)$ the recurrence is
\[
     (a,b,c)\longmapsto (b-ma,c,a),
\]
since $Z^{-1}=Z^2-m$. As $(x+yZ)(w+zZ)=Z^{-r}$, the discriminant $b_r^2-4a_rc_r=(xz-yw)^2$ is a square. The four possibilities are
\[
\begin{array}{c|c}
 r& b_r^2-4a_rc_r\\
\hline
1&4m\\
2&4m^3+1\\
3&m^2(4m^3-3)\\
4&m(4m^6-11m^3+8).
\end{array}
\]
The first contradicts the choice of nonsquare $m$. The second would make two consecutive positive coprime integers have product $m^3$ by splitting an odd square minus one. Both would have to be cubes. In the third, dividing the square by $m^2$ gives an integral square since $m$ divides its square root. The resulting cubic is squarefree. In the fourth the degree-seven polynomial is squarefree since $4t^2-11t+8$ has distinct nonzero roots. Hence the two curves obtained by setting a square equal to these polynomials have genera one and three respectively, by the double cover of the line. Each has only finitely many integral points by Siegel's theorem, as in the reference on page~\pageref{curve}.

Every possibility contradicts infinitude. Conversely at $m=t^2$ the five columns on page one give one by substitution. The argument before (2) proves there can be no additional point for large $m$. This completes the theorem. \hfill$\square$

\subsection{The low examples and the difference between necessity and sufficiency}
For each power $r$ the square condition gives a useful check. If the primitive quadratic $a_r+b_rZ+c_rZ^2$ factors over $\Q$ as a product of two affine factors of positive degree, these factors can be taken integral by Gauss's lemma. Primitivity follows from the unit norm, and that same norm forces the two factor norms to be either both one or both negative one. Simultaneously negate in the latter case. When $c_r\ne0$ a square discriminant gives this factorization. Either factor may already represent a known mark, so the square test alone does not count the solutions.

At $m=7$ we have $4m^3-3=37^2$. The two extra marks from the base range give
\[
               (-19+7Z)(18+7Z)=-342-7Z+49Z^2=Z^{-3}.
\]
At $m=5$ the extra marks are $(-2,1),(7,3)$ in the original basis. They illustrate why an argument using only large-$m$ signs or asymptotic restrictions must leave a finite exceptional set. L7 lists the results through $690$.

\linehead{Arithmetic checks.}
The accompanying standard-library script verifies the differential polynomial identity, the finite exponent split, the discriminants, the small examples and the two rational signs in (3). The finiteness theorem uses the curve argument. No finite search establishes its asymptotic conclusion.

\clearpage
\section{What this says about other equations}
Here is a preliminary form of the separation in E1. For a general form with a solution, take any solution as first basis column to obtain a monic cubic and hence an order $\Z[\beta]$ of discriminant $D$. Use the log geometry and rebasing in C1--C2. Differences of solution logs are logs of norm-one units of this order. A nonidentity such unit generates a suborder. If its log spread is $b$ then its conjugate Vandermonde is bounded above by $8\e^b$, by taking twice the larger magnitude in each difference and using product one in absolute value. It is at least $\sqrt D$. Thus $b\ge3\rho-\log8$, and any independent pair has area $\gg\rho^2$ in the first two coordinates by Minkowski. Here and throughout, if a cubic has no solution it is irrelevant.

The argument preceding (2) excluding any three of the same type now works as $D\to\infty$, using $s<54\rho+54$ from (H). For forms with at least five solutions take the earliest one $A$, with parameter $a$. Among at least four remaining solutions some two $S,T$ have one type, different from that of $A$. Write $s<t$ for their parameters. Outside the square family and finitely many classes, $A,S,T$ have noncollinear logs by L7 and the theorem just proved. In particular they span a triangle with nonzero determinant about $A$.

Pass to a sequence realizing the lower limit of $a/\rho$, denoted by $\alpha$. If $\alpha\ge 1/2$ there is nothing to check. Otherwise for large $D$, $4a<2\rho-.72$ and the symmetric box about $A$ in the area estimate (A) of C2 gives the lower area bound
\[
       |[S-A,T-A]|\ge3(\rho-.36)^2-3a^2-.347^2 .
\]
The brackets here are on log vectors. Indeed, suppose a unit and its inverse translate $A$ to points whose largest logs are both below $2\rho-.72$. Both units must be affine in the rebased order, by the signed Vandermonde sum bounded by $2\e^{2\rho-.72}+1<\e^{2\rho}$. Their product cannot be one unless they are constant. The half-widths $2\rho-.72-U_i(A)$ give the stated bound by taking a quarter of the area of that hexagon.

On the other hand each point is its parameter times a permutation of $(-2,1,1)$ up to a bounded error. The two distinct directions have determinant of modulus three. Thus
\[
 |[S-A,T-A]|\le 3a(t-s)+O(\rho),\qquad
 t-s\le53\rho+a+O(1)
\]
by $s+a\ge\rho-O(1)$ and (H). Divide through by $3\rho^2$ to get $1-\alpha^2\le\alpha(53+\alpha)$. This gives the preliminary bound $\alpha\ge(\sqrt{2817}-53)/4=.01885\ldots$, strengthened below.

\linehead{Scope.}
The trace-zero proof does not depend on the full computational classification. The height consequence (H) suffices. Its proof is in C.E. For the collinearity classification the normal form of L7 suffices. This postscript makes no assertion of an effective final list of all remaining five-solution forms.

\clearpage
\section{Extending the curve argument to arbitrary five marks}
There is a stronger consequence. Write $t_j$ for the parameters of five distinct marks $P_j$, $a=\min t_j$, $T=\max t_j$. Keep the notation $\rho=(\log D)/6$. For each pair define
\[
 n_{jk}=|\det(P_j,P_k)|,\qquad H_{jk}=\rho+\log n_{jk},\qquad
 h=\min_{j<k} H_{jk}.
\]
The letter $H_{jk}$ is a logarithm here, distinct from the Hessian $H_F$.

\linehead{Proposition.}
Assume (H) and omit the square family up to equivalence. As $D\to\infty$ through such five-point configurations,
\[
        \limsup T/h<5,\qquad \limsup T/\rho<30,\qquad
        \liminf a/\rho\ \ge\ \frac{\sqrt{168}-12}{12}=.08012\ldots .    \tag{7}
\]
These statements about sequences are vacuous if there are only finitely many classes under consideration. The first conclusion uses only a uniform height linear in $\rho$. For the other two we use (P), the paired-start inequality $s<3\rho+1.736$ of Part C. There is no numerical threshold asserted for (7). The argument is independent of the computation above $\log D=21$.

\subsection{Fixed relations and a one-dimensional variety}
Take any sequence and pass to subsequences on which each $t_j/\rho$ converges and the types and signs are fixed. By E6 all five limits are positive. The same positivity holds for any other fixed linear height constant by the same proof with that constant. No three logs are collinear. The type counts must be $2,2,1$, so order the marks with the pairs first.

Write $\lambda_{ij}$ for the signed normalized factors of $P_j$ at embedding $i$, with column sum zero and product one. The five log columns $U_j$ have four differences about the first. These generate a lattice of rank two and area $\gg\rho^2$. Their minors are $O(\rho^2)$, so their minors divided by the lattice area are bounded integers. By passing to a further subsequence there are two fixed independent integer relations
\[
       \sum_{j=1}^5 c_{kj}=0,\qquad
       \sum_{j=1}^5 c_{kj}U_j=0\qquad(k=1,2).
\]
For example, solve for each of the last two differences in terms of the first two by Cramer's rule. The expressions involve only ratios of these bounded integers. Since the relative columns are norm-one units, injectivity makes the corresponding signed multiplicative relations exact.

The two columns of $(c_{kj})$ belonging to either pair are independent. Otherwise a nonzero combination of the two relations would vanish on that pair and give an affine dependence of the three complementary logs.

\clearpage
\subsection{The tangent space and the integral curve}
Over $\Q$, start with five triples $\lambda_{\cdot j}$, each of sum zero and product one. Impose
\[
                 \prod_j \lambda_{ij}^{c_{kj}}=1
                   \qquad (i=1,2,\quad k=1,2).
\]
The equations for $i=3$ follow from the products. At our real points each triple has one local parameter $t_j$. Its log derivative tends to the vector $d_i$ having $-2$ at its type $i$ and $1$ elsewhere since $\theta'(t_j)\to0$. Keep the first two coordinates of each such vector. The limiting derivative of the four relations, on the first four parameters, is invertible. Indeed each pair spans the two relation coordinates tensored with its own direction, and the two directions are independent. Thus the points lie on curves for all sufficiently large indices. Some irreducible curve carries infinitely many by finiteness of components.

Put $R_{ij}=\lambda_{ij}/\lambda_{i1}$. Take as affine coordinates of a new curve the power sums
\[
        M_{e}=\sum_{i=1}^3\prod_{j=2}^5 R_{ij}^{e_j},
        \qquad e_j\ge0,\quad \sum e_j\le3 .
\]
At the given points these are rational integers, being traces of products of units. The image is nonconstant. For instance the discriminant of the three $R_{i2}$ is $D n_{12}^6$ by expansion and tends to infinity. The cubic coefficients are obtained from the power sums by Newton's identities. The image closure is therefore a geometrically irreducible curve over $\Q$, by the same descent as in E3. The theorem there applies to its smooth model $C$.

On a finite cover of $C$ we recover the three rows up to simultaneous permutation. First split the monic cubic for $R_{i2}$, which has distinct roots generically. For each $j$ recover $R_{ij}$ from the three moments with factors $1,R_{i2},R_{i2}^2$ by Vandermonde inversion. In particular a row permutation is the only ambiguity. Every $R_{ij}$ is a unit above each finite place of this affine curve, even above a zero of the Vandermonde. Indeed its own monic polynomial has regular coefficients and constant term $-1$ by the product identity. All identities on the original triples used below are identities of these ratios or hold on a further finite cover. For the latter, the column $\lambda_{\cdot1}$ is fixed up to a cube root of unity by orthogonality to $1,R_{\cdot2}$ and product one.

\linehead{No constant terms in the leading approximation.}
Use the same invertible matrix of limiting directions in the additive log relations. It gives
\[
             t_j=r_j t_5+o(1),\qquad r_j\in\Q_{>0},\quad r_5=1.       \tag{8}
\]
Indeed the right hand errors are linear combinations of offsets tending to zero. In particular leading ratios of matching real exponentials tend to one, even when leading orders cancel.

\clearpage
\section{A descended differential for any pair}
Fix two marks, with indices $b,c$. For cyclic $i,k,l$ put
\[
  Z_i=\frac{R_{ic}}{R_{ib}},\qquad \delta_i=Z_k-Z_l,\qquad
  W=\prod_i\delta_i,\qquad L_{ij}=\delta_i\frac{R_{ij}}{R_{ib}} .
\]
We have $\sum_i L_{ij}=0$ because all relative columns lie in the plane spanned by $1,Z$. Also $\prod_i L_{ij}=W$ and $W^2=D n_{bc}^6$ at the arithmetic points. In fact rebasing at $P_b$ makes $Z$ an affine element with linear coefficient $\pm n_{bc}$. Equivalently, at these points $L_{ij}=W^{1/3}\lambda_{ij}$ with the real cube root and matched row ordering.

Consider the differential for any $j$
\[
        \omega_j=W(L_{2j}\,dL_{3j}-L_{3j}\,dL_{2j}).
\]
Cycling the rows preserves the parenthesis by the sum-zero identity. A transposition changes its sign, since each $L$ also picks up a common minus sign which cancels in the products. The factor $W$ changes sign too. Thus $\omega_j$ is defined on $C$ over $\Q$. It is regular at every finite place. On the splitting cover it is built from regular functions and their differentials. A pole of a differential below cannot disappear on pullback in characteristic zero, since an order $v$ becomes $e(v+1)-1$ at ramification index $e$.

\subsection{The order at infinity}
Use a convergent subsequence at a geometric infinite place of $C$, lifting to the splitting cover with the indicated row ordering and to a further cover for the cube root if necessary. Use a local parameter $\pi$ upstairs. Since $|W|=\exp(3H_{bc})$ tends to infinity, let $d>0$ be the pole order of $W^{1/3}$. At a mark of type one let $s_j$ denote the pole order of $L_{2j}/W^{1/3}$. It is positive by the lower parameter bound and $H_{bc}=O(\rho)$. The third normalized factor also has pole order $s_j$, and the first has zero order $2s_j$. Thus
\[
         s_j/d=\lim t_j/H_{bc}.
\]
For other types cycle the rows. With $\lambda_i=L_{ij}/W^{1/3}$ we may write
\[
 \omega_j=W^{5/3}(\lambda_1\,d\lambda_2-\lambda_2\,d\lambda_1)
          \ \sim\ -3s_j W^{5/3}\lambda_1\lambda_2\,d\pi/\pi .
\]
The coefficient is nonzero. The order upstairs is $s_j-5d-1$. If $s_j>5d$, the differential is regular there and hence downstairs. It is then regular at every infinite place by conjugacy, impossible for a nonzero differential on a genus-zero curve.

\clearpage
\section{The strict inequality and its consequences}
To exclude equality it matters that the two leading constants cannot cancel. In terms of the actual log parameters, the two-row determinant has a unique dominant term. More precisely
\[
 H_{bc}=
 \begin{cases}
 t_b+t_c+o(1)&\text{different types},\\
 t_c-2t_b+o(1)&\text{same type},\quad t_b<t_c .
 \end{cases}                                                        \tag{9}
\]
Use the two least rows in the first case and the least row and a large row in the second. The gap for a pair is at least $\rho-O(1)$. Interchange $b,c$ when necessary. These computations also prove $H_{bc}=O(\rho)$ used above.

If $s_j=5d$, equations (8) and (9) give $t_j-5H_{bc}=o(1)$. Thus $W^{5/3}\lambda_1\lambda_2$ has absolute value tending to one at the chosen real points, hence limit $\pm1$ after passage to a subsequence. The residue upstairs is therefore $\pm3s_j$. The residue downstairs is obtained by dividing by a positive integral ramification index, so is rational and nonzero. At the second place, if present, the residue is the same. This contradicts the residue theorem. Thus for every pair and every $j$ the limiting ratio $t_j/H_{bc}$ is strictly below five.

Choose the same maximizing mark and minimizing pair along a subsequence realizing the upper limit. Compactness and the preceding argument give the first strict inequality of (7). The two earlier members of the pairs have different types and both have parameter $\le3\rho+O(1)$ by (P). Their $H$ is at most $6\rho+O(1)$ by (9), giving the second inequality.

For the third use the pair $S,T$ of E6, with parameters $s<t$ and type different from the earliest $A$. Write $\alpha=\lim a/\rho<1/2$ as there and $\sigma=\lim s/\rho$. By (9) applied to $A,S$ and the first conclusion of (7),
\[
            \lim(t-s)/\rho\le5\alpha+4\sigma\le 5\alpha+12 .
\]
The area comparison of E6 now gives $1-\alpha^2\le\alpha(5\alpha+12)$, proving the asserted lower bound. \hfill$\square$

\linehead{Another necessary inequality.}
For a repeated type with $s<t$ we also have $\liminf t/s\ge4$. Indeed, for the relative unit of the later mark over the earlier let $A,B$ be its trace and inverse trace. Its conjugates are $\e^{-2(t-s)}$ and $\pm\e^{t-s\pm\eta}$ with $|\eta|=O(\e^{-3s})$, where the two large signs agree. Thus $A^2-4B=O(\e^{2(t-s)-6s}+\e^{-(t-s)})$. Along a subsequence with limiting ratio below four this integer vanishes. Write $A=2k,B=k^2$. For the relative unit $Z$ this says $Z(Z-k)^2=1$. The affine unit $Z-k$ then gives a third collinear mark, already excluded. This argument uses no classification of the graph of unit determinants.

\clearpage
\section{A common scale from the finite places}
\linehead{The three families of Theorem~3.}
Fix $K>0$ and count only marks with $P(S)\le D^K$. Up to finitely many $\mathrm{GL}_2(\Z)$ classes, the equations with at least five marks are accounted for by
\[
      C_t,\qquad E_t,\qquad
      B_r=X(X-rY)(X-tY)+Y^3,\quad t=r^4-2r .
\]
Here $C_t=X(X-Y)(X-tY)+Y^3$ and $E_t=P_{t^2}$. The triangle test below needs the exclusion of a sixth controlled mark. Read the first argument of E15 before applying that test. It uses only the preceding curve estimates, (10) below and the general bounds of E14. The conclusion is ineffective. E13 gives the explicit substitutions independently, with no novelty claim. E14--E16 give the separate argument for controlled marks, avoiding the use of the numerical exclusion.

Suppose infinitely many classes lie outside all three families. Their discriminants are unbounded. Indeed, at a mark make the form monic and shear its second coefficient to $-1,0,1$. Then $P(S)\le D^K$ at the chosen mark and the two Hessian identities of Part C bound the remaining coefficients for bounded $D$. Use the curve $C$ of E7--E9. Write $b_\infty=1$ or 2 for the number of geometric places at infinity. Measure growth in units of $\ell=-\log|\pi|$ at the chosen place \emph{downstairs}, for a local parameter $\pi$. Rates of functions are their pole orders, allowed to be negative. The rates of $t_j$ mean the limits of $t_j/\ell$, denoted by $\tau_j$. The change of local scale from upstairs introduces only a ramification index. The limits exist by (8) and are positive by E14. Use $\eta_e$ for the rate of $H_{bc}$ for a pair $e=(b,c)$. Then $\Delta_e=W_e^2$ is regular at finite places with pole order $6\eta_e$ at each infinity.

Let $G$ be the effective divisor on the finite part whose coefficients are the minima of the ten zero orders of $\Delta_e$. Set
\[
             \gamma=\deg G/(6 b_\infty)\le\min_e\eta_e.
\]
Write $L_{ij}^{e}$ for the matrix of E8 for a particular pair. These matrices for any two pairs differ by a common scalar, because their first columns are orthogonal to the same two-dimensional column space of the ratios, and $L^e_{ij}/L^e_{i1}=R_{ij}$. The scalar $f_{ee'}$ in $L^e=f_{ee'}L^{e'}$ is permutation invariant and rational on $C$ over $\Q$. Thus
\[
             f_{ee'}^6=\Delta_e/\Delta_{e'},\qquad
             \omega_j^e=f_{ee'}^5\omega_j^{e'} .
\]
At a finite place choose $e'$ attaining the minimum there. Regularity shows that the finite zero divisor of $\omega_j^e$ dominates $5(\operatorname{div}_0\Delta_e-G)/6$, where the subscript denotes zeros. Its order at each infinity is $\tau_j-5\eta_e-1$ by descent from E8. The canonical degree is $-2$. Therefore
\[
          b_\infty(\tau_j-5\gamma-1)\le-2,\qquad
                0<\tau_j\le5\gamma .                               \tag{10}
\]

\clearpage
\subsection{Discriminants of other units and the affine test}
Every element of the lattice of log differences is represented by a fixed monomial in relative units, with negative powers allowed. Here we mean any fixed integer combination along our subsequence. At a finite place use the pair $e'=(b,c)$ attaining the minimum and take its $Z$ from E8. Every $R_{\cdot j}/R_{\cdot b}$ is affine in $Z$ over the base function field by the plane identity and permutation invariance. Its linear coefficient has sixth power $\Delta_{bj}/\Delta_{bc}$ when $j\ne b$, so is regular. The constant coefficient is regular too by taking the trace. The column for $j=b$ is one. Since $Z$ is integral there, and inverse units are polynomials by their norm equations, every such monomial is in the local algebra with basis $1,Z,Z^2$. These three elements are independent in the three-row algebra after passing to the splitting field.

For a nontrivial lattice step, the discriminant of its unit is nonzero by specialization to the arithmetic points. It is divisible at finite places by $G$, by taking the determinant of the local change of columns from $1,Z,Z^2$ to $1,U,U^2$. Its pole order at infinity is at most twice the spread of the log rates of $U$ by the Vandermonde bound of E6. Hence each nonzero step has spread at least $3\gamma$. The assertion applies to every fixed step because the integral relation lattice is fixed by our minors.

For a translate of the first mark by $U$ put $K_e=\sum_i L^e_{i1}U_i$. Its square is rational and regular at finite places. For the minimizing pair $e'$ the sum is, up to sign, $W_{e'}$ times the quadratic coefficient of $U/R_{\cdot b}$, by expansion in the same basis. Thus at each finite place
\[
        \ord K_e^2\ge \tfrac13\ord\Delta_e+\tfrac23\ord G .
\]
Here $\ord G$ means the coefficient of $G$. At infinity the pole order of $K_e^2$ is at most $2(\eta_e+m)$ if $m$ is the largest translated log rate. If $m<2\gamma$, the total zeros would exceed the poles. Thus $K_e=0$ identically. At every arithmetic point this says $U$ is affine in the original monic basis at the first mark. Its coefficients there are integers since $U$ is a unit in that order. It supplies a controlled mark by E14, possibly with a larger fixed exponent. Consequently the open triangle of largest rate below $2\gamma$ contains no other lattice translates besides the five known ones, by the exclusion of six controlled marks in E15.

\linehead{Normalization.}
Divide the rates by $\gamma$ henceforth. All nonzero steps have spread at least three. Their area $V$ in the first two coordinates is at least $9/4$ by Minkowski, using the spread-one hexagon of area one. All five parameters are at most five. This argument needs no integrality assumption on the parameter of a rational parametrization of $C$.

\clearpage
\section{A small enumeration of limiting shapes}
Let the parameters in the three directions be $a,a+u$ and $b,b+v$ and $c$, with $a\le b$. The limiting vectors are exact multiples of $d_1=(-2,1,1),d_2=(1,-2,1),d_3=-d_1-d_2$. By (9), (10) and the last paragraph of E9,
\[
 u\ge3a,\ v\ge3b,\qquad
 \min(a+b,b+c,c+a,u-a,v-b)\ge1,\qquad
 M=\max(a+u,b+v,c)\le5.
\]
Use a frame with columns $(u/N)d_1,(v/N)d_2$ where $N=3uv/V$. The five coordinates are
\[
      (y,0),\ (y+N,0),\ (0,x),\ (0,x+N),\ (-h,-k).
\]
These are integers. Indeed $N$ is the index of the pair steps and the frame differences are integral by taking minors against those steps. Write
\[
 (a,b,c,u,v)=(yk,xh,hk,Nk,Nh)\,z,\qquad z>0 .
\]
The difference lattice $\mathcal L$ in the frame has index $N$. Hence
\[
     g=(xy+yk+xh)/N\in\Z,\qquad \gcd(N,x,y,h,k,g)=1,
\]
by taking all minors divided by $N$. All five labels are positive. Since $V\ge9/4$ and $a,b\le5/4$, the formulas $y=3av/V$, $x=3bu/V$, $h=3cv/V$, $k=3cu/V$ give $N,h,k\le33$ and $x,y\le8$. Also $3x,3y\le N$.

For the necessary inequalities take $z$ as large as possible, namely $5/M_0$ where $M_0=\max((y+N)k,(x+N)h,hk)$. All lower bounds and both empty-region tests are weakened by this enlargement. When $5hk<2M_0$ the triangle of the three starts is strictly inside the open affine triangle for the actual scale. Neither later point belongs to the start triangle, by its least coordinate. Pick's theorem gives $g=1$.

Membership of $(i,j)$ in $\mathcal L$ amounts to $N\mid ix+jy$ and $N\mid ik-j(h+y)$ by the index. At this point with $p=ik,q=jh$ the rate vector is $z(-2p+q,p-2q,p+q)$. For steps test the spread and for translates of $(y,0)$ the open triangle. All failed tests exhibit an explicit step. The program scans $|p|,|q|\le M_0/5$ for the first test and $2M_0/5$ for the second. These bounds follow by taking coordinate differences. The area test is $100Nhk\ge3M_0^2$.

\clearpage
\subsection{Signs and an integral trace test}
Use the sign codes of C2. The positive row of a mark has code $1,2$ or $3$, respectively, and the all-positive unit has code zero. Componentwise multiplication is exclusive-or. Two steps whose frame determinant divided by $N$ is odd are a basis modulo two. Try their sixteen possible image pairs and the two possible signs of the singleton. Retain only signs with positive row different from the least row. These are necessary because the limiting lattice has exactly the same relations as the actual lattice. This follows also from the fixed two-dimensional relation space and rank two of the limit.

The resulting count in \texttt{shapes.py} is $1768$ rows after the area, pair and Pick tests, $423$ after spread, $37$ after the triangle, and $29$ with signs, making $78$ signed rows. For the next test divide the five integer lengths
\[
       yk,\ (y+N)k,\ xh,\ (x+N)h,\ hk
\]
by their gcd $G_0$ and denote them by $m_j$. Let $w$ be the log of the positive magnitude in the singleton divided by $m_5$. Write $X=\exp(-w)$ and $Y=X^3$. Equation (8) gives $t_j=m_jw+o(1)$. The actual log vector at a frame position $(i,j)$ of a mark equals
\[
       (-2ik+jh,ik-2jh,ik+jh)w/G_0 + E(i,j),
\]
where $E$ is an affine triple of sum zero tending to zero. Indeed the frame relations are exact, so only six coefficients are unknown. For each mark let $+$ be the positive row, $-$ the other large row and $s$ the least row. The five equations and the normalization are
\[
       \exp E_+-\exp E_-=Y^{m_j}\exp E_s,\qquad E_{+,5}=0.             \tag{11}
\]
There is a unique analytic solution near zero with zero constant terms. The program verifies invertibility of the six-by-six linearization even modulo the chosen prime. The actual values therefore follow this branch. All its Taylor coefficients are rational.

For a lattice step $(i,j)$ subtract the constant term of the affine map in its spatial variables, obtaining $E^\circ=E(i,j)-E(0,0)$. Its trace is an integer at the actual points. Its expansion is
\[
  \sum_{r=1}^3 \sigma_r X^{-A_r}\exp E_r^\circ,\qquad
  A=(-2ik+jh,ik-2jh,ik+jh)/G_0 ,
\]
with $\sigma$ the signs of that step. The numbers $ik/G_0,jh/G_0$ are integral by generation from the frame differences. Thus the three exponents are integral and congruent modulo three. Only $Y$ occurs in the exponential series.

\clearpage
\section{A rank certificate and the remaining relations}
Take the constant function and traces with $\max A_r\le M'$ separately for each residue class of the exponent of $X$ modulo three. Use columns from $-M'$ through a positive ending index. If the rank in one class exceeds the number of available powers through zero in that class, some rational combination cancels every power through zero but has a nonzero coefficient later. Clearing denominators gives an integer at the points of our sequence tending to zero and eventually nonzero. This is impossible.

The program computes a lower bound on rank by reduction modulo $1\,000\,003$, then repeats modulo $1\,000\,033$. Each modulus is tested by trial division. The coefficient recursion for $B=\exp A$ with $A(0)=0$ is
\[
                   n B_n=\sum_{j=1}^n j A_j B_{n-j}.
\]
Use the terms with $j<n$ first in (11), solve by the fixed inverse matrix, then add the term $A_n$. All denominators of these operations are invertible. Gaussian elimination is only used for a lower bound on the rank of the full coefficient vectors. No conclusion is drawn from a vanishing modular minor. The two choices of $(M',\text{ending index})$ are $(2\max m_j,15)$ and $(6\max m_j,36)$. The bounds on the step scan can only reduce the rank proved.

Both computations exclude $72$ of the $78$ signed rows. The six survivors consist of two sign patterns for each of the three frames
\[
          (N,y,x,h,k,g)=(N,1,1,N-2,1,1),\quad N=3,4,5 .
\]
Put $r_0=N-2$ and return temporarily to the unscaled orders of E10. The five rates are proportional to
\[
           1,\ N+1,\ r_0,\ (N+1)r_0,\ r_0
\]
with common multiplier $z_0>0$. Write the five marks as $A,A',B,B',C_0$. The three pairs $AB,AC_0,AA'$ have the same $\eta=(1+r_0)z_0$. For any two of these pairs the ratio $f_{ee'}$ of E10 tends to $\pm1$ with error $O(\exp(-3w))$ by (11) and the dominant determinants in (9). Indeed all offsets are $O(X^3)$ and the gap between the two product exponents is at least three in units of $w$. Here $w/\ell\to z_0$ since $G_0=1$. Thus $f_{ee'}$ minus its limiting sign vanishes to order at least $3z_0$ at each infinity, by conjugacy. Its finite poles have total degree at most $b_\infty(\eta-\gamma)$ from $f^6=\Delta_e/\Delta_{e'}$. But
\[
          \eta-\gamma\le \big(1+r_0-(N+1)r_0/5\big) z_0<3z_0 .
\]
Therefore the ratio is constant. The three absolute determinants are equal.

\clearpage
\section{From equal determinants to three families}
Use $A,B$ as a basis of the sublattice they generate. The form is monic at both ends in this basis. We prove below that the sublattice has index one. Write $B=Z$ in the algebra based at $A=1$. Each of $C_0,A'$ now has second coordinate $\pm1$ and rational first coordinate. The first coordinate is integral by the monic equation. Thus they are $\epsilon(Z+r),\epsilon'(Z+t)$ with integral $r,t$. The frame gives the exact signed unit equations
\[
                    A'BC_0=1,\qquad B'=B^N/C_0
\]
by taking differences about $A$ and using injectivity of the unit log. Hence $Z(Z+r)(Z+t)=\epsilon\epsilon'=1$ since $Z$ has degree three and norm one. Taking norms shows $\epsilon=\epsilon'=1$. In particular the form on this sublattice is
\[
                    X(X-rY)(X-tY)+Y^3 .
\]
For $B'=Z^{N+1}(Z+t)$ the quadratic coefficient must be zero. Multiplication by $Z$ takes $(a,b,c)$ to $(c,a-rt c,b-(r+t)c)$. The three quadratic coefficients are
\[
\begin{array}{c|l}
3&1-r^3\\
4&r^4-2r-t\\
5&-r^5+3r^2+2rt+t^2 .
\end{array}
\]
The first two rows give $C_t,B_r$. In the last row $r\ne0$ since
$C_0\ne B$. Thus $((t+r)/r)^2=r^3-2$. The elementary calculation
in T14, independent of the height hypothesis of T, gives $r=3$ and
$t=12,-18$. The corresponding sublattice discriminants $108729$
and $1257849$ are sixth-power-free, so the index is one.
For clarity the five columns in the new basis are $(1,0),(0,1),(3,1)$,
$(t,1)$ and $B'$. To recover the L5 model apply the involution with
columns $(1,0),(a,-1)$. Its first four images are
$(1,0),(a,-1),(a+3,-1),(a+t,-1)$. The last one is recorded here.
\begin{center}\small
\begin{tabular}{rrrrr}
\toprule $D$ & $t$ & $a$ & $B'$ & image of $B'$\\\midrule
$108729$ & $12$ & $-2$ & $(63,-2294)$ & $(4651,2294)$\\
$1257849$ & $-18$ & $-1$ & $(93,4996)$ & $(-4903,-4996)$\\\bottomrule
\end{tabular}
\end{center}
These are two of the seven sporadic classes. The pencil cases $m=5,7$
give two others. No assertion that all exceptional forms come from a
limiting frame is needed.

\linehead{No enlargement.}
If a prime $p$ divides the index of $A,B$, the ambient lattice includes $(a,1)/p$ in this basis since $A$ is primitive. For $f(X)=X(X-r)(X-t)+1$, integrality of the changed coefficients forces $p^3\mid f(a)$, $p^2\mid f'(a)$ and $p\mid 3a-r-t$. Thus modulo $p$, $f=(X-a)^3$ so $a^3=-1$. Put $v=r/a$. Then $v^2-3v+3=0$, $v^3=6v-9$, $v^4=9v-18$. For $r=1$ this gives $6v=8$, forcing $p\mid28$ by elimination. For $t=r^4-2r$ we have $3-v=-v^4-2v$, giving $10v=15$, forcing $p\mid75$. The finite test in \texttt{family.py} leaves only $(p,t,a)=(7,3,6)$ for the first case and $(p,r,a)=(3,0,2)$ for the second modulo $p$. No parameter lift has both $f(a)$ and $f'(a)$ zero modulo $p^2$. Changing $a$ by $p$ cannot affect these tests since $f',f''$ vanish modulo $p$. The index is one. This completes the algebraic step in the classification. \hfill$\square$

\clearpage
\subsection{The additional family and its low representatives}
Here is a separate direct check which needs none of the curve theory. Take $|r|\ge2$ and put $t=r^4-2r$. For $B_r=X(X-rY)(X-tY)+Y^3$ the five columns are
\[
       (1,0),\ (0,1),\ (r,1),\ (t,1),\ (1-r^3,t^2+rt+r^2).
\]
For the last column the reduction used above is exactly
\[
        Z^5(Z+t)=(1-r^3)+(t^2+rt+r^2)Z ,
        \qquad Z(Z+r)(Z+t)=1 .
\]
Both factors on the left have norm one. This is also a polynomial identity after substitution into the form. The five columns are distinct since the last second coordinate exceeds one. The only possible rational roots of $B_r(X,1)$ are $\pm1$, both excluded by $|r|\ge2$ and $t\ge12$. The discriminant is
\[
            r^2t^2(t-r)^2+4(r+t)^3-18rt(r+t)-27 .
\]
It exceeds $361$. Indeed $|r|\le t/4$, $t\ge12$, so the first term is at least $9t^4/4$ and $18|rt(r+t)|\le 45t^3/8$. As a separate observation, the upper bound in Part C gives exactly five under its hypotheses. The classification does not use this observation. There are exactly three neighbour edges. They are the three through $(1,0)$ to the marks with second coordinate one. The other three pairwise differences among these neighbours have modulus at least two. For the last mark, $|1-r^3|>1$ and $t^2+rt+r^2\ge3r^2/4$ with $r(1-r^3)<0$ and $t>|r|$. Against $(r,1)$ the terms have opposite signs before subtraction. Against $(t,1)$ use $t(t^2+rt+r^2)\ge3t^3/4>|r|^3+2$. This edge count distinguishes the family from both $C_t$ and $E_t$.

\begin{center}
\begin{tabular}{rrrrr}
\toprule
$r$ & $t$ & $D$ & last $X$ & last $Y$\\
\midrule
2&12&62\,501&-7&172\\
$-2$&20&810\,661&9&364\\
3&75&264\,022\,281&-26&5859\\
$-3$&87&554\,545\,521&28&7317\\
\bottomrule
\end{tabular}
\end{center}
The four substitutions in L5 identify these presentations directly. Whether the other seven rows exhaust the sporadic exceptions remains open. The sequence argument in Part E is ineffective. Part T gives a separate explicit bound under its own hypotheses.

\section{Controlled marks and the common divisor}
\sub{Why bounded marks suffice} Write $\rho=(\log D)/6$. The Hessian formula
$H_F=\e^{2\rho}(\e^{2t}+\e^{-4t})$ gives $t=O_K(\rho)$ at the specified marks. Conversely any sequence with $t=O(\rho)$ has a fixed power bound. Thus control in the sense of E1 is equivalent to $t=O(\rho)$.

In the order at a monic mark, the Vandermonde of a nonidentity norm-one unit is at least $\sqrt D$ in absolute value and at most eight times the exponential of its log spread. Thus every nonzero step has spread $\ge3\rho-\log 8$. Minkowski gives area $\gg\rho^2$ for any independent pair of steps. No three controlled marks have the same type for large $D$. Their determinant would be $O(\rho)$ and nonzero by the increasing parameter gaps and strictly decreasing absolute offset changes, as in E2.

\sub{Collinear triples} After orientation the secant comparison of L7 gives $s\le1+t$ in that section's notation. The trace lies strictly above $-1$ and at most zero, forcing equality and line exponents $0,1,3$. The possible nonprimitive factor 3 is excluded modulo 9. Thus a collinear triple puts the form in the pencil $P_m$ of E1. The three permanent marks in that pencil are controlled automatically. The pencil argument in E2--E5 explains why the pencil admits no six controlled marks, and why five force a square parameter for large $m$.

Outside the pencil all triples are noncollinear. With five controlled marks there are two pairs and one singleton. If the earliest parameter were $o(\rho)$ on a subsequence, take a pair of another type. The determinant about the earliest mark is $O(a\rho+\rho)=o(\rho^2)$, contradicting independence. This proves positivity of all limiting rates without (P) or a particular numerical height constant.

\sub{The dimension and descent tests in E7} The first two coordinates of the three direction vectors are pairwise independent. The two coefficients on either pair form an invertible block, since a vanishing combination on the pair would leave a collinear complementary triple. The four limiting columns are therefore bases of two complementary tensor subspaces. The actual Jacobian has rank four eventually. The signed sum-zero, product-one triples are smooth here. The dimension is at most one, and finitely many zero-dimensional components cannot carry the sequence.

Take the closure of the image of one geometric curve under the mixed moments. This is where integrality enters. Its second-column discriminant $Dn_{12}^6$ is unbounded. The integral trace points are infinite and hence Zariski dense on this irreducible image. Every Galois conjugate contains them and equals the image. The mixed moments with multipliers $1,R_{i2},R_{i2}^2$ match all other entries to those rows on the dense open set with distinct roots. Galois therefore acts by simultaneous permutations on the ratios. The image descends to $\Q$ even if the original signed triples have no rational lift. Apply the integral-point theorem to this affine image before passing to a splitting field.
\sub{Pencil, E2--E5} With $dm=0$ the two logarithmic tangent vectors are proportional and orthogonal to two independent vectors in the sum-zero plane. Thus both vanish. The tangent bound, density and descent apply directly to the affine coordinates $(m,x,y,w,z)$. The pencil proof uses only controlled marks. Aside from $1,Z,Z^3$, there is at most one controlled mark of each outer type by the transverse $\log 2$ term and the area bound. Thus five require both outer types, and six are impossible.

We obtain the signed constants $(-1)^r2^{q-p}$ and $2^{p-q}$ in (3), including the interchange of the outer roots. The finite nonzero residue of $x^p/u^r$ has degree at most two, forcing $3\mid q-p$. The leading coefficient in (5) is governed by $12(X-d)+12d=12X$. At $X=5d$ with $p=1$ the residue is rational and nonzero. It cannot cancel with its conjugate. The exponent split leaves $p=q=1$ and the four square tests. The last two give squarefree polynomials of degrees three and seven, hence only finitely many integral points. The square pencil supplies all five controlled marks by direct substitution.

\sub{General case, E8--E9} At a finite zero of the splitting Vandermonde, use each ratio's own monic polynomial with constant term $-1$. The ratios and their inverses stay regular. A permutation acts on each $L$ by the permutation and its sign. The two-column alternating expression gains a sign, cancelled by $W$. Hence $\omega_j$ is a differential over $\Q(C)$. The pullback order formula $v\mapsto e(v+1)-1$ excludes hidden finite poles.

At an infinite place upstairs the leading term is $-3s_jW^{5/3}\lambda_1\lambda_2\,d\pi/\pi$ after cycling rows. When $s_j=5d$, (8) and (9) give $t_j-5H_{bc}=o(1)$. Equality of rates alone would be insufficient. The product of the magnitudes tends to one. With a real lift its sign stabilizes on a subsequence. The residue downstairs is $\pm3s_j/e\in\Q^\times$. The conjugate residue is identical, contradicting the residue theorem. No rationality of an arbitrary leading coefficient on the splitting cover is assumed.

\sub{Scope of (P)} The uniform upper limit below five for $T/h$ uses only compactness and the preceding strict inequality. The two further numerical conclusions in (7) use the paired-start estimate. They may be kept as separate results. Neither is needed in what follows.
Let $b$ denote the number of geometric places at infinity. Use valuations on the smooth base curve. Geometric degrees count each conjugate separately. Put $\D_e=W_e^2$ for each pair, $G_P=\min_e\ord_P\D_e$ at finite $P$, and $\gamma=\deg G/(6b)$.

\sub{Changing the pair} The ratios lie in a two-dimensional column space containing the unit column. The alternating cofactor column spans its orthogonal complement. Thus $L^e=fL^{e'}$ with $f$ invariant under row permutations, $f^6=\D_e/\D_{e'}$, and $\omega^e=f^5\omega^{e'}$. The $df$ terms cancel. For each finite place separately choose $e'$ attaining the minimum. Consequently
\[
 \ord_P\omega^e_j\ge \tfrac56(\ord_P\D_e-G_P).
\]
The total finite zero order is at least $5b(\eta_e-\gamma)$. Adding the orders $\tau_j-5\eta_e-1$ at infinity gives
\[
 -2\ge b(\tau_j-5\gamma-1),\qquad
 0<\tau_j\le5\gamma+1-2/b\le5\gamma.
\]
In particular the normalization by $\gamma$ is legitimate. The inequality direction and factor $b$ are essential here.

\sub{Changing the unit} At $P$ take the minimizing pair $(b_0,c_0)$ and $Z=R_{c_0}/R_{b_0}$ componentwise. Each $R_j/R_{b_0}=A_j+B_jZ$ has coefficients in the base function field. The sixth power of $B_j$ is the discriminant ratio for $j\ne b_0$, so $B_j$ is regular. The trace gives $3A_j=\Tr(R_j/R_{b_0})-B_j\Tr Z$. This is a function-field place in characteristic zero. Division by three is harmless. Inverses belong to the same algebra by the monic norm-one equation. The change from $1,Z,Z^2$ to $1,U,U^2$ now has regular determinant. Its square multiplies $\D_{e'}$ to give the discriminant of $U$. Generic independence suffices even when the specialized roots coalesce.

Every nonzero fixed step has nonzero discriminant by specialization and spread at least $3\gamma$ by the pole bound. For $K_e=\sum_i L^e_{i1}U_i$, the quadratic coefficient of $U/R_{b_0}$ gives
\[
 \ord_P K_e^2\ge \tfrac13\ord_P\D_e+\tfrac23 G_P .
\]
If the largest translated rate $m<2\gamma$, the required finite zeros have degree at least $2b\eta_e+4b\gamma$, strictly more than $2b(\eta_e+m)$. Hence $K_e=0$. At the arithmetic points $U$ belongs to the monic order, so its affine coefficients are integers. A fixed monomial in controlled relative units gives a controlled additional mark. Distinct limiting translates correspond to distinct marks.

\section{The triangle without a prior six-point bound}
We use the pair estimate (9), the coefficient bound (10) and the spread and affine tests of E14. We do not use the paired-start estimate (P). First rule out a sequence of \emph{six controlled marks}. Assume $D\to\infty$. The pencil was settled on E2--E5. Outside it we have three pairs by the no-triple argument. Label the rows so that the starts satisfy $s_1\le s_2\le s_3$,
with ends $t_i$. In the cyclic notation below, reversing the row order
reverses the orientation of the transverse vectors. This only changes
the free signs of the transverse coefficients $p_i,q_i$ after relabelling.

\sub{The gap of factor four} For each pair, $\liminf t_i/s_i\ge4$ by the final paragraph of E9. Indeed, if $t_i/s_i$ stays below $4-\epsilon$ then the trace $A$ and inverse trace $B$ of the relative unit $Z$ have $A^2-4B=o(1)$. The two large conjugates have equal sign and their log difference is $O(\e^{-3s_i})$. Integrality forces $A=2k$, $B=k^2$ and $Z(Z-k)^2=1$. The unit $Z-k$ is affine after rebasing and gives a third collinear mark. Its log is $-\frac12\log|Z|$ componentwise. This is the excluded pencil case.

\subsection{Concurrence before any enumeration}
Use actual logarithmic columns $S_i=s_i d_i+p_i v_i$,
$T_i=t_i d_i+q_i v_i$ where $d_1=(-2,1,1)$, $v_1=(0,1,-1)$ and
the other rows are cyclic shifts. Thus $|p_i|=\theta(s_i)$ and
$|q_i|=\theta(t_i)$. Pass to limits $a_i,b_i$ of $s_i/\rho,t_i/\rho$.
By E14 these are positive. We have $a_1\le a_2\le a_3$
and $b_i\ge4a_i$.

The three starts $a_i d_i$ are affinely independent. The actual
barycentric coordinates of each end with respect to the starts are
fixed rationals along a subsequence, by the bounded integral minors.
They equal their limits. Thus a single affine map takes all six limiting
columns to the actual columns. Apply (8) to the five comprising the
three starts and the first two ends, taking $L=s_3/a_3$.
It gives $s_i=La_i+o(1)$, so the affine map has linear part
$LI+o(1)$ and translation $o(1)$. In particular, if $a_1=a_2$ then
$s_1-s_2=o(1)$.

Set $g_i=b_i-a_i$ and $w_i=a_i/g_i\le1/3$. The image $X$ of the
origin is $(1+w_i)S_i-w_iT_i$ for every $i$. It follows that
\[
 e_i=(X_{i+1}-X_{i+2})/2=(1+w_i)p_i-w_iq_i,\qquad \sum e_i=0
\]
with cyclic subscripts. A unique smallest $a_i$ gives an exponentially
dominant term. If all three agree then the three $\theta(s_i)$ are
asymptotic and two terms of the same sign dominate the third.
Consequently $a_1=a_2=a<a_3=c$. Leading cancellation requires opposite
signs for $p_1,p_2$ and $w_1=w_2=w$. Hence $g_1=g_2$ and $b_1=b_2=b$.

Now use the five $S_1,T_1,S_2,S_3,T_3$. They have type counts
$2,1,2$ outside the pencil, so after relabelling we may apply (8)
and (10) to this new five. Express the rates and $\gamma$ on the common
scale $\rho$, which preserves their ratios. By (9) the starts $S_1,S_2$
give $\gamma\le\eta_{S_1S_2}=2a$. Therefore (10) implies
$4c\le b_3\le 10a$, whence $c\le 5a/2<4a\le b$. With $\epsilon=\theta(s_3)$ we
obtain $q_1,q_2=o(\epsilon)$, and the zero sum gives
$p_1+p_2=O(\epsilon)$. Write $l_i=t_i-s_i$, $f_i=q_i-p_i$.
The linear part of the affine map yields
$\sum_i(T_i-S_i)/g_i=0$ since $\sum_i d_i=0$. Subtracting coordinates
one and two gives
\[
 3(l_2/g_2-l_1/g_1)=f_1/g_1+f_2/g_2-2f_3/g_3.
\]
Using $g_1=g_2$ gives $l_2-l_1=O(\epsilon)$.
From $X_1-X_2=2e_3$ we get
$s_1-s_2=w(l_1-l_2)-e_3=O(\epsilon)$.
The opposite signs and the mean value theorem give
\[
 |p_1+p_2|\le |s_1-s_2|\sup_{u\in[s_1,s_2]}|\theta'(u)|=o(\epsilon),
\]
since $s_1\to\infty$ and $\theta'(u)\to0$.
Thus $e_3=o(\epsilon)$, contradicting $|e_3|/\epsilon\to1+w_3$.

This excludes six controlled marks for every fixed implied constant. Now start anew with any five controlled marks. Any additional translate inside the open triangle would give six with some fixed, possibly larger, implied constant. Hence the triangle applies again, and the final algebra of E13 applies to the five. There is no appeal to the numerical cutoff at the same value of $K$.

\sub{Independent enumeration} We use a triangular basis for the difference lattice. For generators $(N,0),(0,N),(-y,x),(-h-y,-k)$ take $s=\gcd(N,x,k)$, construct $(r,s)$ by B\'ezout and subtract multiples of this vector to obtain horizontal generators. Their gcd $w$ gives the other basis vector $(w,0)$. Require $ws=N$. Both tests use exact integer comparisons at the enlarged scale. Enumerate both sign characters on this basis and the two possible first signs. No Pick filter is needed.

\begin{center}
\begin{tabular}{lr}
\toprule
Stage & Count\\\midrule
Size, order, area, pair constraints and exact index &1,978\\
After both open-region tests &37\\
Admitting a sign assignment &29\\
Signed inputs &78\\
Explicit Laurent exclusions &72\\
Retained for the algebraic argument &6\\\bottomrule
\end{tabular}
\end{center}
The first count differs from 1,768 because the earlier program uses Pick. The full signed sets agree. The remaining frames have $(N,y,x,h,k)=(N,1,1,N-2,1)$ for $N=3,4,5$, two signs each. In particular the second start and the singleton have equal rates.

\section{Polynomial identities and exact Laurent certificates}
\sub{Corollary for polynomial marks} Let $F\in\Z[T][X,Y]$ be a binary cubic of nonconstant discriminant with five distinct polynomial columns in $\Z[T]^2$ representing 1 identically. Suppose infinitely many integral specializations are irreducible with positive discriminant. Then a matrix in $\GL_2(\Z[T])$ takes $F$ to $C_{t(T)}$, $E_{t(T)}$ or $B_{r(T)}$ with parameter in $\Z[T]$.

Indeed $D\to\infty$ along a subsequence and all five Hessians have polynomial growth, hence fixed power bounds. The preceding argument provides a basis from the marks on an infinite subsequence, allowing a sign in the pencil case. In that case the permanent marks and the two square marks are controlled, so the given five coincide with them. Fix the family, labels and signs by extraction. The determinant polynomial equals a fixed $\pm1$ infinitely often. The inverse matrix is therefore polynomial over $\Z$. A remaining marked column in this basis has first coordinate $t$ or $r$, up to sign. In particular for $E_t$ use the coordinate of $(t,-1)$ after the fixed sign choice. The pencil coefficient thus equals the square of an integral polynomial identically. Substitute this polynomial parameter and compare coefficients on the infinite subsequence. The identities hold over $\Z[T]$.
\sub{The Laurent rank test} With $X=\exp(-w)$ and $Y=X^3$, each trace is a convergent Laurent series near $X=0$ on the specified branch. In a single congruence class the rank of projection onto powers through zero is at most their number. If the full truncated coefficient matrix has larger rank over $\Q$, the kernel of that projection contains a vector with nonzero positive part. A nonzero modular minor certifies the requisite lower bound when denominators are units. Only this direction of the modular argument is valid.

\sub{Direct alternative} For a step $(i,j)$ let $T_{i,j}$ be its signed trace, with $T_{0,0}=1$ by convention for the constant column only. The file \texttt{certificates.json} gives for every excluded row an integer linear combination
\[
                   \sum c_{ij}T_{i,j}=q X^d+O(X^{d+1}),
                 \qquad d>0,\quad q\in\Q^\times .
\]
At arithmetic points the left side is an integer. The right side eventually has absolute value strictly between zero and one. For frame $(6,2,1,2,1)$ and sign code $22111$ the identity starts with
\[
                -2T_{-6,-3}+4T_{-4,-1}+7
                    =\tfrac{87}{4}X^3+O(X^4).
\]

\sub{Independent verification} The six units are the exponentials of the three affine coefficients in each of the first two rows of $E$. The third row uses the inverse product. For each certificate set $Y=S V$ with the recorded positive integer $S$. If the largest pole bound is $M$, only $D_0=\lfloor(M+d)/3\rfloor$ coefficients beyond the constant are required. The verifier uses integer polynomial products and inverses modulo $V^{D_0+1}$ to check all five equations (11) and the normalization. It checks the Jacobian determinant by permutation expansion, so the series agree to that order with the unique analytic branch. For steps, omit the affine constant before exponentiation. Restore the coefficient of $Y^n$ by dividing by $S^n$. Multiplication throughout by $S^{D_0}$ makes the cancellation test integral.

The largest $M$ is 301, the largest $D_0$ is 101 and no witness uses more than 102 terms. In 48 cases at most three terms suffice. The numbers of leading powers $d=1,2,3,6,20$ are respectively $8,12,38,12,2$. The six retained inputs receive no exclusion claim. On the 72 other inputs the verifier checks the trace weights on actual lattice steps, including the sign homomorphism, independently of the algorithm that found them.
\clearpage\begingroup
\setcounter{section}{0}\renewcommand{\thesection}{N\arabic{section}}
\phantomsection\addcontentsline{toc}{part}{N / Neighbours and the enlarged census}{\Large\bfseries N\quad Neighbours and the enlarged census\par}\medskip\hrule\medskip
\def\head#1{\par\smallskip\textbf{#1.}\enspace}
\def\page#1{\section{#1}}
\def\ee{\mathrm e}\def\res{\operatorname{res}}\def\dlog{d\log}
\section{What the computations establish}
Let $F$ be an irreducible integral binary cubic of positive discriminant $D$. A mark is an integral column $S$ satisfying $F(S)=1$. We count signed marks and take equivalence under $\GL_2(\Z)$. Write $d(S,T)=|\det(S,T)|$. Two marks are neighbours if $d(S,T)=1$. We call their unordered pair an \emph{edge} or a \emph{unit pair}. All pair counts refer to unordered pairs of distinct marks.

\head{Census} Use the initial census of Part L through $\lfloor\ee^{21}\rfloor=1\,318\,815\,734$, and the two inputs of N2 and the finite search of N3. Then precisely \textbf{356 classes} have five marks through $D=10^{10}$. Of these, 355 have $D>361$. The first numerical extension here is unrestricted.
\[
\begin{array}{llrr}
\toprule
\text{Form}&\text{Parameters through }10^{10}&\text{Classes}&\text{New}\\
\midrule
 C_t=X(X-Y)(X-tY)+Y^3&5\le t\le315&311&125\\
 E_t=X^3-t^2XY^2-Y^3&3\le t\le36&34&10\\
 B_r=X(X-rY)(X-(r^4-2r)Y)+Y^3&r=\pm2,\pm3&4&0\\
 \text{Remaining}&&7&0\\
\bottomrule
\end{array}
\]
The seven sporadic discriminants remain $148,473,1345,108729,783689,1257849$ and $743043109$.

\head{A second result} In $10^{10}<D\le10^{12}$ suppose $F$ has at least five marks. If one pair has $d=1$, or two different pairs have $d\le200$, then the form has exactly five marks and belongs to one of
\[
 C_{316},\ldots,C_{999},\qquad E_{37},\ldots,E_{79},\qquad B_{-4},B_4.
\]
All 729 classes occur and have different discriminants. The second result uses (H1) at every mark, elementary local geometry and the finite searches of N4--N9. It does not use the initial census, the limiting classification or the upper exclusion in C4--C8.

\head{Open range} Order the ten determinants of any five marks, with multiplicity. A further sporadic class through $10^{12}$ must satisfy
\[
 \boxed{\quad 10^{10}<D\le10^{12},\qquad d_1\ge2,\qquad d_2\ge201.\quad}
\]
We have not shown that every five-point set in this interval has two pairs with $d\le200$. The unrestricted classification remains open.
\page{Two inputs and the common denominator test}
Write $F=aX^3+bX^2Y+cXY^2+dY^3$ and
\[
 H=-\tfrac14\det F''=PX^2+QXY+RY^2,\quad
 (P,Q,R)=(b^2-3ac,bc-9ad,c^2-3bd).
\]
Here $H(S)$ is the $P(S)$ of the introduction, and $P=H(1,0)$ is its leading coefficient. Thus $4PR-Q^2=3D$. Completing the square gives
\[
 y^2\le\frac{4P}{3D}H(x,y).
\]
Our first input, with the weaker additive constant retained deliberately, is the estimate (H1) for every mark,
\[
 \log H(S)<18.227\log D+107.6. \tag{H1}
\]
This follows from (H) in C.E under the single-band comparison. The searches in Part N take (H1) as input. They do not require the two-level comparison of Q3.

\head{The reduced search only} Put $\rho=\log D/6$. The normalized log column in cyclic order is $(-2s,s+p,s-p)$ with $|p|=\theta(s)=\operatorname{arsinh}(\ee^{-3s}/2)$. Its least coordinate specifies the type and
$H(S)=\ee^{2\rho}(\ee^{2s}+\ee^{-4s})$. We use the paired-solutions result proved again in C.A,
\[
 s<3\rho+1.736\quad\text{for the earlier of two marks of one type}.\tag{P}
\]
Among five marks, deleting the last of each occupied type leaves at least two subject to (P). For a reduced Hessian, $P\le\sqrt D$. Hence, up to $10^{10}$,
\[
 y^2\le\tfrac43(\ee^{3.472}D^{5/6}+D^{-1/6})<97000^2 .
\]
For all marks the corresponding base-two logarithmic bound from (H1) is below $372.27$ for $|y|>0$.

\head{Nearest root} Let $\alpha_i$ be the root of $f=F(X,1)$ nearest to $x/y$. Each other distance is at least half the corresponding root gap. Since $D=a^2 f'(\alpha_i)^2(\alpha_j-\alpha_k)^2$ and $\sum_{j<k}(\alpha_j-\alpha_k)^2=2P/a^2$, we have
\[
 \left|\frac xy-\alpha_i\right|\le\frac{4}{|f'(\alpha_i)|\,|y|^3}
 \le\frac{4\sqrt{2P/D}}{|y|^3}.
\]
A certified rational approximation to $\alpha_i$ can therefore be used with Legendre's criterion. Marks are primitive. The programs take $y>0$, test both signs of $F$ and reverse the column when $F=-1$. The point at infinity is tested separately.
\page{The unrestricted interval}
\head{Reduction} Put $D_*=1\,318\,815\,734$. For $D_*<D\le10^{10}$ reduce the positive Hessian to $0\le Q\le P\le R$ and change both signs to make $a>0$. Irreducibility rules out $a=0$. With $G=2bP-3aQ$,
\[
 P\le 100000,\quad 4P^3-G^2=27a^2D,\quad
 27a^2\le4P,\quad -\sqrt P\le b\le\sqrt P+3a/2.
\]
The loops in \texttt{sweep.cpp} include $1\le a\le122$, $-317\le b\le501$ and every $c$ with $1\le b^2-3ac\le100000$. For each triple, intersect $0\le bc-9ad\le P$ with the two possible signed intervals of
\[
 G=2b^3-9abc+27a^2d,\quad
 4P^3-27a^2\,10^{10}\le G^2\le4P^3-27a^2\max(D_*+1,P^2).
\]
The code checks $R\ge P$ and the discriminant identity. Boundary duplicates are harmless.

\head{First pass} The nearest-root constant is below $.03$. The exact grid has denominator $2^{36}$, and $.03+97000^2/2^{36}<1/2$. Adjacent endpoint signs certify each of three roots. A rational zero discards a reducible form. A rational root in lowest terms has denominator at most $a$, so the same continued fractions also detect it if needed. The preliminary count stops at three hits as soon as retention is assured.

\head{Completion} For each retained form \texttt{finish.cpp} certifies three disjoint brackets of width $2^{-800}$ and computes convergents up to denominator $2^{375}$. The extra error multiplied by the square of the cap is at most $2^{-50}$. Signed substitutions give the following counts.
\[
\begin{array}{lr}
\toprule
\text{Reduced presentations visited}&1\,108\,361\,127\\
\text{Retained after the quick pass}&991\,689\\
\text{Full convergents examined}&649\,296\,201\\
\text{Exactly two, three, four, five marks}&980\,997,\ 8\,210,\ 2\,347,\ 135\\
\text{More than five}&0\\
\bottomrule
\end{array}
\]
For each of the 135, \texttt{classify.py} verifies a unimodular matrix, the cubic identity and the signed set of five columns. The discriminants are distinct. The output is $C_t$ for $191\le t\le315$ and $E_t$ for $27\le t\le36$.
\page{Two small pairs give a common centre}
For the rest take $10^{10}<D\le10^{12}$. Use either $K=1$ or $K=200$. Call a pair small when its determinant is at most $K$. Here is a useful way to avoid invoking the classification of collinear triples.

\head{Claim} If there are at least two small pairs, some mark has two small partners. Put $L=\rho+\log K$, $S=L/2+\delta$, with $\delta=.02$ for $K=1$ and $.001$ for $K=200$. Either we already have the required centre or every small pair has an endpoint of parameter at most $S$.

Indeed, in a monic presentation the normalized signed factors are $(\beta_j-\beta_k)(x-\beta_i y)$ divided by the real cube root of the product of the three cyclic differences. Their sum is zero and their product is one. Each two-row minor has modulus $\ee^\rho d$. Suppose both parameters $s\le t$ exceed $S$. Write $u=.002$ or $10^{-6}$ respectively, so $\theta(s),\theta(t)<u$. On different types the two least rows give a minor at least $\ee^{s+t-2u}-\ee^{-2(s+t)}>\ee^L$, impossible.

\head{One type} Set $l=t-s$. A minor of the least row and a large row has two terms of respective magnitudes $\ee^{t-2s\pm\theta(t)}$ and $\ee^{s-2t\pm\theta(s)}$. Its modulus is at least $\ee^\rho$. First $l\ge s+\rho-u-\log2$. The ratio of the smaller term to the larger is then at most $\ee^{-3l+2u}$. Substituting back gives
\[
 l>s+\rho-v,\qquad t<2s+L+v,
 \qquad v=.0021\ \text{or}\ .00001 .
\]
In particular $l>5.75$ or $l>8.40$ respectively.

Rebase at the earlier column, so the later one represents the norm-one unit $Z=x-\beta y$ with $|y|=d$. Its conjugates are $\ee^{-2l}$ and $\sigma\ee^{l\pm\eta}$, where $\sigma=\pm1$ and $|\eta|\le\theta(s)+\theta(t)$. This follows by taking componentwise ratios. The least factor is positive since the other two have equal sign. Write $A=\Tr Z,\ B=\Tr Z^{-1}$. Then
\[
 A^2-4B=4\ee^{2l}\sinh^2\eta-4\sigma\ee^{-l}\cosh\eta+\ee^{-4l}.
\]
Since $2|\sinh\eta|\le\ee^{-3s}(1+4\ee^{-3l})$ by the addition formula, the absolute value is at most
\[
 (1+4\ee^{-3l})^2\ee^{-4\delta+2v}+6\ee^{-l}<1.
\]
This integer therefore vanishes.
\page{The extra partner and the one-pair range}
\head{The zero integer creates the desired centre} We have $A=2k$, $B=k^2$. The polynomial of $Z$ is $T(T-k)^2-1$, so $N(Z-k)=1$. Since $Z$ has degree three, $k\ne0$. Thus $(x-k,y)$ is another mark, distinct from $(x,y)$, with the very same determinant $|y|$ against the earlier mark. This step also fixes the sign of the new mark.

\head{Disjoint pairs} We may therefore take one small endpoint from each of two disjoint pairs. The function $s+\theta(s)$ is increasing for $s\ge(\log2)/6$, the lower endpoint of the parameter range. If the chosen endpoints have different types their determinant is at most
\[
 \ee^{-\rho}\big(\ee^{2S+2\theta(S)}+1\big)< K+1 .
\]
If they have the same type the bound is $2\ee^{S+\theta(S)-\rho}<K+1$. Integrality finishes the claim for both values of $K$.

\head{Exactly one pair with determinant one} If there is such a pair, choose its two columns as a basis. Interchange them if necessary. The form and discriminant are
\[
 F=X^3+bX^2Y+cXY^2+Y^3,\quad B=|b|\le w=|c|,\quad
 D=b^2c^2-4b^3-4c^3+18bc-27 .
\]
We have $w\ge300$ by the upper bound $w^4+8w^3+18w^2$. A rational zero is equivalent to $b=c$ or $b+c=-2$. An additional neighbour of the first axis comes from $F(i,1)=1$ with $i\ne0$ or $F(i,1)=-1$. The first test is a square test on $b^2-4c$ and the second only involves $i=\pm1,\pm2$. The same test with $b,c$ interchanged treats the other axis. All removals on this ground are covered by the $K=1$ common-centre search.

\head{Negative $c$} Here $D\ge B^2w^2-18Bw-27$ and $D\ge4w^3-18w^2-27\ge3w^3$ since $B^2w^2-4B^3\ge0$. Hence $Bw\le1.01\sqrt D$ and $w\le10000$.

\head{Positive $c$} If $B^2<4w$ then $D\le-w^2+15w^{3/2}<0$ by maximizing $18bw-4b^3$ for $|b|\le2\sqrt w$. A square has been removed. Thus $B^2-4w\ge5$.
\page{Completing the one-pair test}
For $4w<B^2\le8w$, maximize $|18bw-4b^3|$ on this interval to obtain
\[
 D\ge5w^2-40w^{3/2}-27>2w^2.
\]
Thus $w\le707107$ and $B<2400$. For $B^2>8w$ we have
\[
 D\ge\tfrac12 B^2w^2-4B^3-18Bw-27>.45 B^2w^2,
\]
using $B\le w$ and $w\ge300$. Hence $Bw<1.5\sqrt D$ and $B<1225$. These bounds give the loops of \texttt{one.cpp}. A separate rectangular count in \texttt{recount.cpp}, in reverse loop order, checks the retained count and the loop bounds on its retained rows.

\head{Denominators} In all three ranges $P=b^2-3c\le5\sqrt D$. For negative $c$ use $B^2\le Bw$ and $3w\le30000$. For positive $c$ use either $P\le5w$ or $P\le B^2\le Bw$. Therefore
\[
 y^2\le\tfrac{20}3 H(S)/\sqrt D,\qquad
 \log_2|y|<432.32
\]
by (H1). The nearest-root constant is below $.04$. Each root has a disjoint sign bracket of radius $2/R$ around $u/R$, $R=2^{900}$. Even at $|y|=2^{433}$ the Legendre test is strict. The program visits all three continued fractions to $2^{450}$ or termination. No inference of completeness requires the last seventeen bits of that loop.

\head{Remainder filter} For a convergent $p/q$ the current Euclidean remainder is $r=|uq-pR|$. A required column satisfies $(r-2q)q^2\le R$. Thus we can reject when $r>4q$ and $\ell(r)+2\ell(q)>905$, with $\ell$ the binary length. In this case $(r-2q)q^2>rq^2/2>R$. The code also tests the exact inequality. For a required column $p$ is the nearest integer to $uq/R$, even at $q=1$. Substitution is exact.

\head{Result} The initial loops produce $7\,843\,875$ models in range. Removing $2\,051$ rational-root models and $63\,211$ with another neighbour leaves $7\,778\,613$. Of these, $17\,565$ have three marks and $69$ have four. None has five. Counts refer to presentations. The auxiliary rectangular loop has different preliminary limits and gives exactly the same retained count.
\page{A finite list from two incident pairs}
It remains to cover two unit pairs and, in the absence of any unit pair, two pairs with determinant at most 200. By the common-centre argument we may use the following columns, after a shear and a choice of orientation.
\[
 (1,0),\quad (r,n),\quad (s,m),\qquad
 0\le r<n,\quad n\le|m|,\quad k=rm-sn\ne0.
\]
The signed ordinates are $n,m$. In particular, $m=-n$ belongs to the unequal case. In the first search $n=|m|=1$. In the second $2\le n\le|m|\le200$ and $|k|\ge2$. We retain extra forms even when they have a unit pair elsewhere.

\head{Unequal signed ordinates} Suppose $n\ne m$. Since $m(r,n)-n(s,m)=(k,0)$, evaluating the cubic modulo $k$ gives
\[
 k\mid m^3-n^3 .
\]
For each signed divisor set $s=(mr-k)/n$ and require integrality. Writing $F=(1,b,c,d)$, require that $U=(1-r^3)/n$ and $V=(1-s^3)/m$ are integers. The remaining equations are
\[
 br^2+crn+dn^2=U,\qquad bs^2+csm+dm^2=V.
\]
Consequently $k\mid Um^2-Vn^2$ and
\[
 (rm+sn)b+nmc=(Um^2-Vn^2)/k .
\]
Solve the linear congruence for $b$ modulo $|nm|$, then solve for $c,d$ and require integers. These are precisely the tests in \texttt{labels.py}.

\head{One free parameter} For every retained residue the full list is obtained by adding
\[
 zY(nX-rY)(mX-sY),\qquad z\in\Z .
\]
Indeed this preserves the values and changes $b$ by $nmz$. For fixed $b$ the other two coefficients are uniquely determined. The discriminant polynomial has degree four with leading coefficient $(nmk)^2$, by taking the discriminant of the product of the three linear forms.

Write $D(z)-10^{12}=\sum_{i=0}^4 a_i z^i$. Double $R$ from 1 until $2^{4-i}|a_i|\le a_4 R^{4-i}$ for all $i<4$. If $|z|>R$, the lower terms together have magnitude at most $(15/16)a_4|z|^4$. This proves the search finite on both sides. For each passing $z$, the code rechecks the cubic values and discriminant, then translates $X$ by an integral multiple of $Y$ to put $b$ in $\{-1,0,1\}$.
\page{Equal signed ordinates}
The divisor test says nothing when $m=n$. In the translated presentation let $r,s,u$ be the roots of $F(X,n)-1$. All three are integers by monicity. Their sum, pair sum and product are
\[
 -bn,\qquad cn^2,\qquad 1-dn^3.
\]
For every prime $p\mid n$, their reductions give a splitting of $X^3-1$. Except for 3 this requires $p\equiv1\bmod 3$ and gives distinct residues. If $3\mid n$, write the three roots as $1+3v_i$. The product condition gives $\sum v_i\equiv0\bmod3$, hence the pair sum is $3\bmod9$, impossible. In particular for $n>1$ all differences are coprime to $n$.

\head{Distinct roots} Order them as $r,r+R,r+T$ with $0<R<T$. Put $h=\min(R,T-R)$. Substituting $X+rY,nY$ gives $X(X-RY)(X-TY)+Y^3$, so
\[
 J=R^2T^2(T-R)^2+4(R+T)^3-18RT(R+T)-27=n^6D.
\]
The Hessian or the pair sum gives $n^2\mid R^2-RT+T^2$. Thus $T\equiv wh\bmod n^2$ where $w^2-w+1\equiv0\bmod n^2$. For $n=1$ simply use the unique residue modulo one.

For $T>1000$ the lower bound $J\ge h^2T^4/4-36T^3-27>h^2T^4/8$ applies. Since $T\ge2h$ we can safely use
\[
 h\le501n,\qquad
 2h\le T\le\max\left(1000,\left\lfloor(8\cdot10^{12}n^6/h^2)^{1/4}\right\rfloor\right).
\]
Take both $R=h$ and $R=T-h$. For each $b=-1,0,1$ the sum fixes $r$. The pair sum and product give $c,d$ with integrality checks. The program also recomputes $D$ directly.

\head{Repeated root} Only $n=1$ remains. Translation gives $X^2(X-uY)+Y^3$, with $D=4u^3-27$. The range $1\le u\le6300$ suffices. A triple root gives negative discriminant.

The equal-ordinate search for $n>1$ adds 408 rows. In order of increasing $n$ the positive counts are $335,53,13,4,1,1,1$ for $n=7,13,19,31,43,61,133$. This includes a composite ordinate.
\page{Completeness and identification of the centred rows}
\head{Accounting} The following are counts after translation and removal of exact duplicate coefficient tuples. They precede any identification by general equivalence.
\[
\begin{array}{lr}
\toprule
\text{Source}&\text{Additional rows}\\
\midrule
2\le n\le |m|\le200,\quad n\ne m,\ |k|\ge2&128\,754\\
2\le n=m\le200&408\\
n=1,\ m=-1&4\,672\\
n=m=1,\ \text{distinct roots}&18\,792\\
n=m=1,\ \text{repeated root}&4\,899\\
\midrule
\text{Total}&157\,525\\
\bottomrule
\end{array}
\]
The first line uses 42,882 tuples before the free parameter is varied.

\head{Completing the rows} The code checks $8P<D$ on every row. Thus $y^2<H(S)/6$ and (H1) gives $\log_2|y|<439.62$ for nonzero $y$. The nearest-root constant is below 2. For $1\le y\le4$ we test every integer within three of the floor of the lower bracket endpoint multiplied by $y$. For $y\ge5$ the Legendre bound is $2/5+2^{-20}<1/2$ up to $2^{450}$ with grid denominator $2^{920}$. The three roots have disjoint certified brackets. We use the angle $\operatorname{atan2}(\sqrt{27D},-G)/3$ only to start the integer iteration, which avoids loss of precision for very close roots.

The completion examined $121\,566\,368$ convergents. There were $100\,767$ rows with three marks, $53\,803$ with four, and $2\,955$ with five. None had more. All rows completed without a rational-root removal.

\head{Identification} For each five-point result the code matches a discriminant and then verifies a unimodular matrix $M$ carrying the model points to the returned points. It evaluates $F(Mv)=F_{\rm model}(v)$ at four distinct projective arguments, sufficient for cubics. The counts are
\[
\begin{array}{lrr}
\toprule
 &\text{Presentations}&\text{Classes}\\
\midrule
 C_t\quad(316\le t\le999)&2736&684\\
 E_t\quad(37\le t\le79)&215&43\\
 B_r\quad(r=\pm4)&4&2\\
\bottomrule
\end{array}
\]
Every listed model has unit pairs. Thus the unit-free search contributed no further class.
\page{Checks, dependencies and the next question}
\head{A useful lower bound} Let $s_1\le\cdots\le s_5$ be the parameters of a hypothetical further class in the upper interval. Set
\[
 W=(\rho+\log201)/2-.001 .
\]
Two marks with parameters at most $W$ have determinant strictly below 201. Indeed the two bounds from N5, with $S$ replaced by $W$, are both below 201. Hence
\[
 s_3>W,\qquad H(S_i)>201\ee^{-.002}\sqrt D>200\sqrt D\quad(3\le i\le5).
\]
If two parameters are at most $W$, every pair involving any of the other three marks has determinant at least 201. The residual problem is to control configurations with these large determinants. A bound for the first two nonfinal marks alone need not supply two small pairs.

\head{Reproducibility} The full one-pair pass examined $6\,115\,557\,498$ convergents on all three roots of all retained models. The full pass returned 17,703 signed extra columns. The reported agreement with a preliminary pass using (P) is only an additional check. The reduced and centred runs record every winning matrix in \texttt{maps.csv} and \texttt{maps\_stars.csv}. The accompanying scripts regenerate the intermediate lists and check their SHA-256 digests. No program needs Lean, a server login or a network connection.

\head{Arithmetic details} The reduced search uses signed 64-bit loop variables and signed 128-bit fine signs. At scale $U=2^{30}$, write the grid numerator as $64t+j$, $|j|<64$. The code uses the exact expansion
\[
 64^3 F(t,U)+64^2 j F_X(t,U)+64j^2(3at+bU)+aj^3 .
\]
With $|at|\le397U$, $|c|\le90000$ and $|d|\le5200000$, the base fits before its checked $2^{106}$ bound and the correction terms are below $2^{105}$ in total. Unsigned wraparound is used only for modular rejection. Surviving values are checked exactly. The large convergents use GMP.

\page{Two edges suffice for a short list of models}
Here $D_*=\lfloor e^{21}\rfloor$ and $P_m=X^3-mXY^2-Y^3$. We now prove the following separate assertion. For
$\lfloor e^{21}\rfloor<D\le10^{18}$ a form with exactly five marks and at least
two edges belongs to one of the three families, assuming (H1) and the
enumeration below. We use the pair estimates of T2, whose elementary
derivation is independent of the radical hypothesis. We require only $\rho\ge3.5$. The pencil $P_m$ has a vertex with two neighbours by its permanent marks. Assume first that the form lies outside this pencil.

\head{Small endpoint lemma} Every edge has an endpoint of parameter at most $\rho/2+.1$. For different types, if both parameters were larger, both offsets would be below $.002$. The two least rows give a determinant at least $\exp(s+t-.004)-\exp(-2(s+t))>\exp\rho$ in normalized factors. For the same type, suppose $t>s>\rho/2+.1$. Their gap $l> s+\rho-.002>5.34$. The determinant of the least row with a large row is exactly $\exp\rho$. The two product magnitudes are $\exp(t-2s\pm\theta(t))$ and $\exp(s-2t\pm\theta(s))$. The ratio of smaller to larger is below $\exp(-3l+.004)$. Hence $t<2s+\rho+.002$. For the quotient unit $Z$ let $A=\Tr Z$ and $B=\Tr Z^{-1}$. With $\eta$ as in T2, the bound $2|\sinh\eta|\le\exp(-3s)(1+4\exp(-3l))$ gives
\[
 |A^2-4B|\le 1.01\exp(2\rho-4s+.004)+6\exp(-l)<1,
\]
which is impossible outside the pencil. Indeed $A^2=4B$ implies $A=2k$ for an integer $k$. The quotient unit $Z$ therefore satisfies $Z(Z-k)^2=1$ as in N5. In the basis of the two marks the form is $G(X,Y)=\operatorname{Norm}(X+YZ)=X(X+kY)^2+Y^3$. Hence $G(-Y-kX,X)=P_k(X,Y)$ by a determinant-one substitution.

\head{Disjoint edges} Their small endpoints must be on different types by the gap. The function $v+\theta(v)$ increases for $v>(\log2)/6$. The normalized determinant of these endpoints is at most $\exp(\rho+.204)+1<2\exp\rho$. Hence they are themselves neighbours. Thus whenever there are at least two edges, some mark has at least two neighbours.

\head{Models} Send the centre to $(1,0)$ and one neighbour to $(0,1)$. Write $F=X^3+bX^2Y+cXY^2+Y^3$. The next neighbour is $\pm(r,1)$ with $r\ne0$. If the sign is positive, $F(X,1)-1$ has three integral roots counting multiplicities. A repeated root gives $X^2(X-tY)+Y^3$ after translation, hence a pencil after swapping variables. Three distinct roots give after translation
\[
                   X(X-rY)(X-tY)+Y^3,\qquad 0<r<t .
\]
The marks $(0,1),(r,1),(t,1)$ are neighbours of $(1,0)$. Two roots at distance one give a triangle of edges with this centre. Otherwise $2\le r\le t-2$ and these four marks form a star. For negative sign, $r\mid2$. The cases $|r|=1$ give a triangle. The other two models are
\[
          r=2,\ c=-2b-5,\qquad r=-2,\ c=2b-3.
\]
A triangle of marks forces $C_t$ or an order-three symmetry whose orbits preclude exactly five marks, by the basis argument in L4.

\head{Finite ranges} Take $D_*<D\le10^{18}$. In the star list $D=r^2t^2(t-r)^2+4(r+t)^3-18rt(r+t)-27$. For $t>23000$ the lower bound $4(t-2)^2t^2-36t^3-27$ exceeds $10^{18}$ and increases. The upper bound $t^6/16+32t^3$ implies $t>52$. The pencil has $691\le m\le630000$. For the two mixed models the discriminants are $4b^4+48b^3+229b^2+510b+473$ and $(b-3)^2(4b^2-24b+9)$. Thus $40<|b|\le23000$ suffices by direct bounds.
\page{A search through \texorpdfstring{$10^{18}$}{10 to the eighteenth}}
\head{Height input} We write $P(S)$ again for the Hessian value $H(S)$ of N2. The search proves a result for bounded denominators directly. To cover every mark we assume just $\log P(S)<18.227\log D+107.6$ as in (H1). The leading Hessian coefficient $A=b^2-3c$ satisfies $0<A<D$ here by the displayed ranges and $D>D_*$. For the star use $A=t^2-rt+r^2\le t^2$. Completing the square gives $P(S)\ge 3Dy^2/(4A)$. Thus
\[
      |y|\le 2^L,\qquad L=10\,\operatorname{bitlength}(D)+80
\]
covers every solution. The sign convention in the pencil search is $X^3-mXY^2+Y^3$, with the sign of $Y$ reversed from $P_m$.

\head{Exact root coverage} Set $R=2^{2L+8}$. Integer Newton iteration proposes numerators $u$ for each root. The program proves opposite signs at $(u-2)/R$ and $(u+2)/R$ and verifies a displacement below $1/3$ from the corresponding scaled centre for the proposal. Centres are $0,r,t$ in the star, $0,\pm\lfloor R\sqrt m\rfloor/R$ in the pencil, $0,r,-b-r$ in the mixed models. They are separated by at least two and have diameter above 36 in every case. Hence root gaps exceed $1.3$ and the diameter exceeds 35.

Orient a primitive candidate as $(p,q)$ with $q>0$ and allow values $\pm1$. For the closest root $\alpha$, the other two distances from $p/q$ are each at least $.65$, and one is at least $35/4$. Consequently $|p/q-\alpha|<.18/q^3$. It follows that $|p/q-u/R|<1/(2q^2)$. The convergents of the rational $u/R$ suffice by Legendre's criterion, including the final rational itself.

The Euclidean remainder $r'=|uq-pR|$ must satisfy $(r'-2q)q^2\le R$. If $r'>4q$ and its bit length plus twice that of $q$ exceeds $\log_2 R+5$, the test necessarily fails. All surviving substitutions use exact integers. The point $(1,0)$ is automatic.

\begin{center}
\small
\begin{tabular}{@{}lrrr@{}}
\toprule
List & Presentations & Exactly four marks & Exactly five marks\\
\midrule
Star & $2\,492\,384$ & $2\,491\,604$ & $780$\\
Pencil & $629\,270$ & $47$ & $767$\\
Mixed $r=2$ & $44\,452$ & $44\,452$ & $0$\\
Mixed $r=-2$ & $44\,452$ & $0$ & $0$\\
\bottomrule
\end{tabular}
\end{center}
The run covered $9\,631\,674$ roots and $3\,429\,181\,514$ convergents. It made $17\,029\,566$ substitutions. The $767$ square pencils with $27\le t\le793$ also appear as stars after translation. The $13$ other five-mark stars are exactly $B_r$ for $4\le r\le10$ or $-9\le r\le-4$. No output has more than five. The mixed $r=2$ list always has the fourth column $(b^2+5b+7,-b-3)$.

\head{Replay and scope} To repeat the full search, run the following command in \texttt{N12}.
\begin{center}
\verb|python3 -B replay.py --full|
\end{center}
\noindent A second traversal with the same per-form routine reproduced the totals
and all $46\,813$ additional signed columns. The table counts
presentations, with overlap between stars and pencils. Under (H1) this
proves the assertion for exactly five marks with at least two edges.
Forms with at most one edge beyond $10^{12}$ remain separate.
\endgroup
\clearpage\begingroup
\setcounter{section}{0}\renewcommand{\thesection}{T\arabic{section}}
\phantomsection\addcontentsline{toc}{part}{T / An explicit threshold for the families}{\Large\bfseries T\quad An explicit threshold for the families\par}\medskip\hrule\medskip
\def\head#1{\par\smallskip\textbf{#1.}\enspace}
\def\page#1{\section{#1}}
\def\ee{\mathrm e}\def\res{\operatorname{res}}\def\dlog{d\log}
\section{A bound with no unevaluated curve constants}
Let $F$ be an irreducible integral binary cubic of positive discriminant $D$. A mark is a signed integral column $S$ satisfying $F(S)=1$. Put $P(S)=-\det F''(S)/4$ and $\rho=(\log D)/6$. We use ordinary natural logarithms and equivalence under $\GL_2(\Z)$.

Part T uses the external Lean theorem \texttt{log\_radical\_bound}
in the source snapshot labelled \texttt{0a7d702} [R]. T10 gives the specialization (A).
The supplement identifies the files used in the compilation. We have not
independently authenticated their attribution to this revision.

\head{Theorem} Using the radical estimate of T10, the classical results cited below and the elementary geometry of Part C, set
\[
 K=57\,984\,001,\qquad S_0=2^K,\qquad J=2^{S_0^{50}},
 \qquad T_0=2^{J^3},\qquad
 \boxed{D_{\mathrm T}=\exp(T_0/5)}.
\]
For $D>D_{\mathrm T}$ every form with at least five marks is equivalent to a member of
\[
 C_t=X(X-Y)(X-tY)+Y^3,\qquad E_t=X^3-t^2XY^2-Y^3,
 \qquad B_r=X(X-rY)(X-(r^4-2r)Y)+Y^3 .
\]
It has exactly five marks. The parameters are integers. In particular there are no further sporadic classes above this bound. There is no claim of enumeration up to this number.

\head{The large-determinant conclusion is stronger locally} In Part T call a mark short if its log parameter $t$ of C1 satisfies $t\le5.04\rho$. For $\rho\ge3500$ five short marks outside the pencil $P_m=X^3-mXY^2-Y^3$ force $C_t$ or $B_r$. We prove this in T2--T5, treating the six-mark case first. A pencil always has unit pairs from its permanent marks. Thus if a form has no pair of determinant one, at most four marks can be short. This assertion needs no radical estimate.

\head{The pencil in T6--T10} The 27 exponent cases in the pencil are treated explicitly, without a general effective Siegel or Belyi construction. Twelve give an extra affine unit, eleven reduce to direct size comparisons or exact polynomial identities, and four remaining square tests use a classical explicit height bound. Here the eleven include the square-family identification. T11--T13 separate the unresolved finite interval from the asymptotic statement.

\head{Transfer to another effective estimate} Suppose a bound with
$0<\eta<1/906$ gives $(1-\eta)\log c<\log\operatorname{rad}(abc)+B$ for $\log c\ge T$, $B\ge0$. The same calculation in T10 works for
\[
 \log D>\max\left\{\exp(10^{11}),\ T/5,\
 \frac{B+\log27+\eta\log4}{1/150-(151/25)\eta}\right\}.
\]
Only rational triples arising from the cubic Hessian identity are needed. In fact any estimate giving $\log P(S)\le(151/75)\log D$ beyond a specified threshold can be inserted directly. To exclude an additional sporadic class with no unit pairs it suffices to use that estimate and $\log D\ge21000$, since the pencil is absent.
\page{Numerical separation of short marks}
For a monic presentation with roots $\beta_i$ and mark $(x,y)$ use factors $(\beta_j-\beta_k)(x-\beta_i y)$ divided by the real cube root of $\prod_{\rm cyc}(\beta_j-\beta_k)$. The log column consists of the logs of their absolute values. The type is the index of the least one. This normalization is invariant under unimodular rebasing with the corresponding row ordering. In the cyclic ordering starting at the least row, the normalized log column is $(-2t,t+p,t-p)$ with $|p|=\theta(t)=\operatorname{arsinh}(\ee^{-3t}/2)<.347$. The signed normalized factors have sum zero and product one. The two-row minors of the signed factors have modulus $\ee^\rho$ times the integral determinant. We use the elementary formulas of C1--C2, valid for $\rho\ge3.5$,
\[
 \begin{gathered}
 P(S)=\ee^{2\rho}(\ee^{2t}+\ee^{-4t}),\qquad
 t_{\rm later}>2t_{\rm earlier}+\rho-.002\quad\text{on one type},\\
 \text{step spread}\ge3\rho-.72,\qquad
 V\ge(1.5\rho-.36)^2,\qquad
 \max_i U_i<2\rho-.72\ \Longrightarrow\ \text{a mark}.
 \end{gathered}
\]
Here a step is an integral combination of log differences and its spread is its largest coordinate minus its least. Also $V$ is the covolume of any rank-two subgroup of log differences, in the first two coordinates. The last assertion holds for a translate of a mark by a norm-one unit of its order. The Vandermonde sum detects its integral quadratic coefficient. The spread bound follows from the discriminant of a nonidentity unit. The covolume bound follows by Minkowski.

\head{A lower bound for a pair} Write $s<t$ for parameters of one type, $l=t-s$, $A,B$ for trace and inverse trace of the later over the earlier unit. Its conjugates are $\ee^{-2l},\ \sigma\ee^{l\pm\eta}$ with $|\eta|\le\theta(s)+\theta(t)$. Thus
\[
 A^2-4B=4\ee^{2l}\sinh^2\eta-4\sigma\ee^{-l}\cosh\eta+\ee^{-4l}.
\]
If this vanishes, $A=2k,\ B=k^2$ and the relative unit $Z$ satisfies $Z(Z-k)^2=1$. The affine element $Z-k$ has norm one by the minimal polynomial evaluated at $k$. Its log is $-\tfrac12\log|Z|$ componentwise. A collinear triple follows and L7 puts $F$ in the pencil. Thus outside the pencil $|A^2-4B|\ge1$.

\head{From now through T5 assume $\rho\ge3500$ and exclude the pencil} Three short marks on a type have independent consecutive chords, since parameter gaps increase and absolute changes of offset decrease strictly by the gap inequality. Their area in the first two coordinates is at most $6(5.04\rho)(.347)$, impossible. With five or six short marks there is a repeated type different from the type of a smallest parameter $a$. The triangle of its pair and that smallest mark is independent by L7. Replacing all three by the ideal vectors $t d_i$, where $d_i$ has $-2$ in position $i$ and $1$ elsewhere, gives area at most $3a(5.04\rho)$. The error is less than $60\rho$ by bilinearity, since each difference changes by at most $.694$ per coordinate. Thus $a>.13\rho$.

Put $\epsilon=\ee^{-.38\rho}$. All offsets are less than $\epsilon$. The preceding integer inequality implies $t\ge4s-\epsilon$ for every pair. Indeed $2|\sinh\eta|\le\ee^{-3s}(1+4\ee^{-3l})$ by the addition formula, and the last two trace terms cost at most $6\ee^{-l}$. Two-row minors similarly give $s+t\ge\rho-5\epsilon$ for different types and $t-2s\ge\rho-5\epsilon$ for a pair in increasing order.
\page{An exact affine frame with explicit errors}
Take five short marks, two pairs $A,A'$ and $B,B'$ and a singleton $C$. If there are six, order the three starts by increasing parameter and omit the last start's mate. By T2 the omitted end has parameter at least $2\rho-11\epsilon$, since the largest start is at least $(\rho-5\epsilon)/2$. Hence no translate with maximum below $2\rho-.72$ can give a new point outside the chosen five. It would be short, and a seventh short mark is impossible. Run T3--T5 first with six short marks. Only after their exclusion do we apply the open triangle test to five, since an extra translate there would make six.

Write the five parameters as $a,a+u,b,b+v,c$. Use the lattice of covolume $V$ generated by differences of the five log points. Write $D_1=A'-A$, $D_2=B'-B$ in this plane. Take $D_1/N,D_2/N$ as frame vectors, where $N$ is the index of the subgroup generated by $D_1,D_2$. Then
\[
 N=\frac{|\det(A'-A,B'-B)|}{V}\le34
\]
in log coordinates, by the area bound, $|\det(D_1,D_2)-3uv|<100\rho\epsilon$ in the orientation of the indicated rows, and $u,v\le5.04\rho$. The step coordinates are integers by the index. Translate the origin to the intersection of the two pair lines. The five frame positions $Q_1,\ldots,Q_5$ of $A,A',B,B',C$, respectively, are then
\[
        (y,0),\ (N+y,0),\ (0,x),\ (0,N+x),\ (-h,-k)
\]
with all labels integral, since the differences are integral.

\head{Error details} Use the first two coordinates and the maximum norm. Let $D_1,D_2$ be the actual pair steps. The matrix with columns $D_1/u,D_2/v$ differs entrywise from $(d_1,d_2)$ by at most $3\epsilon/\rho$ and its inverse has row sums below two. Since $u,v>\rho-.002$, replacing $A,B$ by $aD_1/u,bD_2/v$ costs at most $13\epsilon$ per column. Applying the inverse to $A-B$ gives $|yu/N-a|,|xv/N-b|<60\epsilon$. The frame origin thus has norm below $200\epsilon$. Applying the same inverse to the singleton gives $|hu/N-c|,|kv/N-c|<500\epsilon$. Positivity follows. The determinant formula for $N$ gives $h\le(3cv+10^4\rho\epsilon)/V<35$ and likewise $k<35$.

Put $z=u/(Nk)$. Then $|v/N-hz|<1000\epsilon$, so the affine map agrees with $(i,j)\mapsto z(ikd_1+jhd_2)$ to within $10^7\epsilon$ on $|i|,|j|\le1000$ in all three coordinates. Exchanging the labels of the pairs if needed, carry out this construction in the order $yk\le xh$. The inequalities $3a\le u+\epsilon$, $3b\le v+\epsilon$ imply $3y,3x\le N$ by discreteness, since $u/N,v/N>\rho/35$. Thus $x,y\le11$.

\head{Scaling} The ideal parameter lengths are $z(yk,(N+y)k,xh,(N+x)h,hk)$. Divide by $\rho-1$ and enlarge $z/(\rho-1)$ to $5.05/M$ with $M=\max((N+y)k,(N+x)h,hk)$. This only weakens the lower bounds and empty-region tests. Before enlargement the ideal area is at least $9/4$ by the slack in $V$ and the determinant error. Pair rates are at least one for the five sums or differences in E11. A step of spread below three or an extra translate of maximum below two at the enlarged scale contradicts T2 in actual coordinates. For either failure $|ik|,|jh|\le 2M/5.05$ by coordinate differences. As $M\le1530$ this lies in the stated error box.
\page{Numerical certification of the Laurent exclusions}
Put $\mathcal L=\langle Q_j-Q_1\rangle$ in the integral frame of T3. The index of $\mathcal L$ is $N$ since the two pair steps in this frame generate $N\Z^2$ with index $N$ inside $\mathcal L$. At the enlarged scale the area and pair tests are
\[
  4(5.05)^2Nhk\ge3M^2,\quad
  5.05\min(yk+xh,yk+hk,xh+hk,(N-y)k,(N-x)h)\ge M .
\]
We used the triangular basis test of E15, with all comparisons integral. The possible signs are exhausted by assigning arbitrary norm-one sign triples to the two lattice basis vectors and either allowed positive row to the first mark. Reject each assignment that gives a positive least row or an all-positive column. This is necessary by injectivity of the norm-one log. The counts are $2138$ after size, order, index, area and pair tests, $37$ after the two open-region tests, $29$ with signs and $78$ signed inputs. These $78$ signed inputs are exactly the list obtained at scale five in E11.

\head{A convergent expansion} Divide the five lengths $(yk,(N+y)k,xh,(N+x)h,hk)$ by their gcd $G$ to obtain $m_j$. Put $m=\min m_j$, $R=(yk+xh)/G$. Set $w$ equal to the log of the singleton's positive entry divided by $m_5$, $X=\ee^{-w}$. Thus $|w-Gz|<10^7\epsilon$, $w\ge3499/R$, $R\le17$. Indeed $wR$ differs from $a+b$ by less than $10^{10}\epsilon$. Write $i_j$ for the type at $Q_j$. The actual log columns differ from $wm_j d_{i_j}$ by the values of one affine correction. Write its first two rows as $e_r(i,j)=a_r+b_ri+c_rj$ and its third as their negative sum. The six coefficients $E$ are smaller than $.001$ in magnitude by T3. In every column let $+,-,s$ denote the positive, large negative and small negative rows. For complex variable $X$ solve
\[
 J E=\left(\big(\log(1+X^{3m_j}\exp(e_s-e_-))\big)_{j=1}^5,\ 0\right),
 \quad J E=\big((e_+-e_-)_{j=1}^5,e_{+,5}\big)
\]
where the second equality defines $J$. The actual signs follow from sum zero and product one. On $|X|\le r_*=\exp(-10/m)$ and $\|E\|_\infty\le.001$, the maximum row sum of $J^{-1}$ is below six by exact checking. The affine coordinate weights $1+|i|+|j|$ are at most 40 at marks and the step weights $|i|+|j|$ are at most 80 at witnesses. Double these bounds for row three. Thus the map after applying $J^{-1}$ has norm at most $12\ee^{-30+.16}$ and Lipschitz constant at most $1920\ee^{-30+.16}$. It gives a unique analytic branch containing the actual point. Only powers of $X^3$ occur in $E$.

\head{An integer too small} For a step $(i,j)$ write the trace as the sum over the three embeddings of the corresponding unit. Put $(A_1,A_2,A_3)=(jh-2ik,ik-2jh,ik+jh)/G$. They are integral by expressing the step as a combination of mark differences. Its trace is a signed sum of $X^{-A_r}\exp(e_r(i,j)-e_r(0,0))$. For each of the $72$ excluded signed inputs the certificate of E16 in \texttt{certificates.json} gives an integral combination $T$ of such traces and 1. The checker proves exactly that $T=L X^d+\cdots$ with $d>0$, $L\ne0$. Denote by $M'$ the pole bound before cancellation, by $W$ the sum of absolute weights. All terms are in the same congruence class modulo three. On $|X|=r_*$ the absolute value is below $6W r_*^{-M'}$, since $|i|+|j|\le80$ for the witnesses.
\page{The numerical conclusion and the last three frames}
Write $w_0=3499/R$. The two checks, performed over the rationals using $\ee>2.718$ and rounding the exponents on the right down, are
\[
    2|L|<\exp(dw_0),\qquad
    24W/|L|<\exp\big(3w_0-10(M'+d+3)/m\big).
\]
By Cauchy's estimate the tail starting with degree $d+3$ is bounded by
$12W r_*^{-M'-d-3}X^{d+3}$, since $X/r_*<1/2$. It is strictly less than half the leading term in magnitude. Consequently $0<|T|<1$, impossible. The explicit leading coefficients in E16 give the numerical cutoff here. The existence of a cancellation in a residue class alone gives no such estimate.

\head{If a sixth short mark was present} The six signed cases remaining have
\[
  (N,y,x,h,k)=(N,1,1,N-2,1),\qquad N=3,4,5 .
\]
Put $u_0=N-2$. The three ideal starts have parameters $w,u_0w,u_0w$. The omitted end must also be on its ideal ray. Indeed its frame coordinates are rational with a common denominator at most 34 by using the full six-point lattice in the index calculation. Each coordinate has modulus below 1000 by the inverse estimate of T3 applied relative to the origin, since each log has magnitude $\le10.08\rho+1$. The cyclic difference for its ideal column is $3z$ times $ik-jh$, and its absolute value is below $3\cdot10^7\epsilon$. Thus $ik=jh$ exactly.

All three ideal pair lines now meet at the origin. Their actual images have a common point. Write $s_i,t_i$ for the starts and ends and $p_i,q_i$ for the signed offsets. The cyclic half-differences of that common point are $(1+\alpha_i)p_i-\alpha_i q_i$, with $\alpha_i$ the ideal start divided by the ideal gap. T2 gives $0<\alpha_i<.34$. The three half-differences sum to zero. When $u_0>1$ the first dominates exponentially. When $u_0=1$ the three $\theta(s_i)$ differ by factors less than $1.001$ and $|q_i|<.001|p_i|$, so two like signs outweigh the third. Six short marks are impossible.

\head{Equal determinants at a finite input} Now $G=m=1$. The contraction bound improves to $\|E\|\le 13\ee^{-3w}$ at the actual point. Each absolute determinant for $AB,AC,AA'$ is within $10^4\exp((1+u_0)w-\rho-3w)$ of $\exp((1+u_0)w-\rho)$, by the unique dominant two-row product. The other product loses at least $3w$ in the ideal exponents. This error is less than $1/3$, since $w\le(5.04\rho+1)/((N+1)u_0)$. Thus the three positive integers coincide.

T14 supplies the required algebra. The exact affine relations give $A'BC=1,\ B'=B^N/C$ relative to $A=1$. In the $A,B$ sublattice the form is $X(X-rY)(X-tY)+Y^3$. The first two frames yield $r=1$ or $t=r^4-2r$ with index one. The last has $s^2+2=r^3$ with $s=(t+r)/r$, hence $r=3$, $t=12,-18$. Its two discriminants are far too small. This proves the assertion of T1 for five short marks outside the pencil.
\page{The pencil reduces to 27 exponent triples}
Work with $Z^3-mZ-1=0$, so $X^3-mXY^2+Y^3$ is the norm of $X+YZ$. Let $l=\frac12\log m$, $\rho=\frac16\log(4m^3-27)$, and take $l\ge3500$, with all parameters at most $5.04\rho$. Label the two outer roots by 1 and 2, the middle root by 3. The permanent marks $1,Z,Z^3$ have $Z,Z^3$ of type 3. Three marks on a type are impossible by T2. On either outer type there is at most one extra mark. Indeed two such unit logs measured from 1 would have area $<100\rho$ since both are within two of their ideal rays coordinatewise. They cannot be proportional. Their transverse differences are within $.01$ of the same signed $\log 2$, while their least log coordinates have magnitude ratio above $1.9$ by the gap.

Here the bounds follow by bracketing the outer roots within $2/m$ of $\pm\sqrt m$ and the middle root between $-2/m$ and $-1/(2m)$. The log of $1$ after normalization has coordinates of absolute value below one and its middle coordinate exceeds either outer one by $\log 2$ to error below $.001$. Each extra parameter is at least $\rho-2$ by taking a minor with 1. The actual unit log of $Z$ differs from $l d_3$ by less than $.001$, using the root product.

\head{The labels} For five marks take $S=x+yZ,T=w+zZ$ on types one and two with parameters $s,t$. As in E2 take the three cyclic minors of the unit logs of $S,T,Z$ divided by their lattice area $V$, obtaining relatively prime positive $p,q,r$ with $S^p T^q Z^r=1$. Interchange the outer labels so $p\le q$. The open hexagon $|U_i|<2\rho-2$ contains no nonzero unit log, since then both the unit and its inverse translated from 1 would be affine. Consequently $V\ge3(\rho-1)^2$. The same test excludes any proper power representation of $Z$ by a norm-one unit in the order. Hence $\gcd(p,q)=1$, by B\'ezout with $r$ if a common divisor exists.

For explicit rounding, $pV,qV,rV$ differ from $3tl,3sl,3st$ respectively by at most $20l,20l,20(s+t)$. These bounds follow by expanding two-row determinants, with unit log errors at most two for $S,T$ and $.001$ for $Z$. With $l-2\le s,t\le5.04(l+1)$ and the area bound this gives $q<5.1$, $r/p<5.1$ and $pq/r<1.03$. Integrality yields
\[
          1\le p\le q\le5,\qquad \gcd(p,q)=1,\qquad pq\le r\le5p .
\]
There are 27 triples. The argument so far applies to five short marks in the pencil and bounds their number by five. For $p=q=1$, $ST=Z^{-r}$ is a product of two integral linear expressions. Its quadratic discriminant must be a square. For $r=1,\ldots,5$ this gives, respectively,
\[
 4m,\quad4m^3+1,\quad m^2(4m^3-3),\quad m(4m^6-11m^3+8),
 \quad4m^9-19m^6+22m^3+1 .
\]
The first gives the square family. T10 treats the other four. In the next three sections we exclude all $p<q$ for $l\ge3500$.
\page{Twelve extra units and six elementary exclusions}
Put $L=\sqrt m=\ee^l$, $\alpha=r/p,\ \beta=r/q$. The unit logs of $S,T,Z$ differ coordinatewise by less than 20 from $l\alpha d_1,l\beta d_2,ld_3$, where $d_i$ has $-2$ in position $i$ and $1$ elsewhere. Indeed the two coordinate differences with row three give
\[
 |ps-rl|,\ |qt-rl|\le \tfrac23(2(p+q)+.001r)
\]
after division by 3. Divide by $p,q$ respectively and use $q/p\le5$.

\head{The twelve with $p\ge2$} Each entry gives $(i,j,k)$ for the unit $U=S^iT^jZ^k$, in order of increasing $r$.
\[
\begin{array}{c|c|l}
(p,q)&r&(i,j,k)\\\hline
(2,3)&6,\ldots,10&(1,1,2),(-1,-1,-3),(-1,-1,-4),(1,1,3),(-1,-1,-5)\\
(2,5)&10&(1,2,4)\\
(3,4)&12,\ldots,15&(1,1,3),(-1,-1,-4),(1,1,4),(-1,-1,-5)\\
(3,5)&15&(1,2,5)\\
(4,5)&20&(1,1,4)
\end{array}
\]
Direct substitution gives $\max v\le5/3$ for $v=i\alpha d_1+j\beta d_2+kd_3$. It is distinct from all five ideal columns divided by $l$. The exact kernel on the three units is generated by $(p,q,r)$, which is also the ideal kernel, so $U$ is new. Its maximum log is at most $5l/3+160$. Adding the normalized column of 1 gives maximum below $2\rho-.72$. Hence $U$ gives a sixth short mark, impossible by T6.

\head{The ten with $p=1<q$} For $T=w+zZ$, take the ratio of embeddings 2 and 3 in the relation. We obtain
\[
 |3q\log|w|-3rl-(1-q)\log2|<.01,\qquad
 |\log|w|-\log|z|-l|<.001 .
\]
Indeed the small conjugates of $S,T$ are below $\ee^{5-2l}$, so $x/y$ and $w/z$ are within $\ee^{5-2l}$ of the respective negative outer roots. The ratios $|S_2/S_3|$, $|2w^3T_2/T_3|$, $|\beta_2/\beta_3|/L^3$ are respectively $2,1,1$ to relative error below $10^{-6}$ by the root brackets, the root product and the norm.

For $r=q$ these estimates give $|z|<1$. This excludes four cases. For $(q,r)=(3,4),(4,5)$ the integer $h=w^2-mz^2=(1-z^3)/w$ has $0<|h|<1$, since $|z|\le2L^{r/q-1}$ and $|z|>1$. Four cases remain.
\page{Eliminating the remaining four unequal pairs}
In order to keep the exponents small put
\[
 H=h^3,\quad V=z^3,\quad v=|V|,\quad b=r/q.
\]
This $H$ is local notation, unrelated to the Hessian. The preceding estimates give
\[
 \tfrac12 L^{b-1}< |z|<2L^{b-1},\quad v>10^{2000},
 \qquad |h|\le4|z|^2/L .
\]
In particular $h\ne0$ in all four cases. For $q=2$ and $r=3,4,5$ the bounds on $|H|$ are respectively $10^6,10^6v,10^6v^{4/3}$. For $(q,r)=(3,5)$ the bound is $10^6v^{1/2}$.

\head{Elimination} Compute in the basis $1,Z,Z^2$, with $Z^3=mZ+1$. Since $Z^{-1}=Z^2-m$ and $T^{-1}=h-wzZ+z^2Z^2$, the quadratic coefficient of $Z^{-r}T^{-q}=S$ is zero. Define
\[
 F_{qr}(H,V)= h^{2r-q-2}z^{2r-2}[Z^2]
  (Z^2-m)^r(h-wzZ+z^2 Z^2)^q
 \quad\text{after}\quad w=\frac{1-z^3}{h},\quad m=\frac{w^2-h}{z^2}.
\]
The four expressions are integral polynomials in $H,V$ by direct expansion. Their values vanish. This identity is the only elimination used. The included checker expands the inverses by repeated multiplication in the cubic ring.

\head{First and fourth cases} For $(2,3)$ the equation is
\[
 (2H+1)V^2+(2H-2)V+(H-1)^2=0 .
\]
The leading coefficient is an odd integer, impossible by the bounds above.

For $(3,5)$ put $P=4H^2-V+6$. The difference $F_{35}-(V^4+V^3)P$ has sum of absolute coefficients below 1000. Each monomial $H^iV^j$ has $i\le4,\ i+2j\le7$. Hence
\[
 |P|\le 2\cdot10^{27}v^{-1/2}<1 .
\]
Thus $P=0$. The resultant check on the next section excludes a common zero. This handles the fourth case without taking fractional powers of a signed quantity.
\page{Two small integer certificates}
For $(2,4)$ and $(2,5)$ write $F=F_{2r}$, of degree $d=r-1$ in $H$. The certificate consists of an integral polynomial $P(H,V)$ of degree $d-1$ in $H$ and a rational Laurent polynomial $A(V)$. Put $B=[H^{d-1}]P$. With $\|\ \|_1$ denoting sum of absolute coefficients, the identities checked are
\[
\begin{gathered}
 A=-2V^2+\sum_{j=-8}^1 a_j V^j,\qquad \|A\|_1<10^8,\\
 E=(H-A)P-BF,\qquad \|E\|_1<10^{29},\\
 H^iV^j\text{ in } E\quad\Longrightarrow\quad i\le3,\quad 4i+3j\le5 .
\end{gathered}
\]
At an integral solution, $|H-A|>v^2$, so
\[
 |P|\le 10^{47}v^{-1/3}<1 .
\]
Thus again $P=0$. As an example the first polynomial is
\[
 (1408V+4688)H^2+(3872V-2596)H-704V^3+1880V^2-632V-707 .
\]
All coefficients, including those of the second polynomial, are in \texttt{identities.json}. An entry $[i,j,c]$ means $cH^iV^j$.

\head{Why these certificates exist} The large branch of $F=0$ at $V=\infty$ has $H/V^2\to-2$, a simple root after rescaling. Formally divide by $H-A$ on this branch. Multiply the quotient by an undetermined polynomial in $V$ of degree 1 or 3, respectively. In the coefficient of $H^i$ cancel negative powers $V^{-j}$ for $1\le j\le\lfloor4i/3\rfloor$. Keep the polynomial part and clear denominators. Only the finite identities above are used in the proof.

\head{A common zero is impossible} In the three cases $(2,4),(2,5),(3,5)$ the Sylvester determinants in $H$ at $V=2$ modulo 101 are $52,63,35$. Thus each resultant is a nonzero integral polynomial in $V$. Its coefficient norm is at most $7!(10^{22})^7<10^{159}$ by the checked coefficient norms of $F,P$. Every root has modulus at most $1+10^{159}$, contradicting $v>10^{2000}$. These checks use only rational arithmetic. This completes the unequal-exponent cases.
\page{An explicit value of the global cutoff}
\head{The four square tests} For $r=2,3,4,5$ in T6 remove $m^2$ from the third test, which leaves an integral square. The four polynomials are squarefree by Euclidean division with their derivatives. Degrees are $3,3,7,9$ and coefficient heights at most 22. Apply [BEG, Theorem~2.2, equation~(2.6)] over $\Q$ with only the infinite place and multiplier 1. A deliberately enlarged bound is
\[
 \log m\le36^{10^5\cdot9^4}\,22^{50\cdot9^4}<\exp(10^{10}) .
\]
Thus $\log D>\exp(10^{11})$ already eliminates these four pencil alternatives whenever the five marks are short. This step needs no new height theorem.

\head{The effective radical estimate}
Take $K=57\,984\,001$ and $\eta=64000/K$, so that
$\lceil64000/\eta\rceil=K$ and $0<\eta<1/906$.
For positive coprime integers $a,b$ with $c=a+b$, the effective
radical bound gives
\[
 \log c\ge T_0\quad\Longrightarrow\quad
 (1-\eta)\log c<\log\operatorname{rad}(abc). \tag{A}
\]
Here $\operatorname{rad}$ denotes the product of the distinct prime
divisors. We use the effective abc theorem of OpenAI,
\texttt{log\_radical\_bound}, in the source snapshot labelled
\texttt{0a7d702} [R]. We compiled the 569 modules in its dependency tree
with Lean 4.34.1. The specialization \texttt{ThueSmaller.smaller}
uses precisely the tower of T1. The external theorem, this specialization
and the rational identity below were checked with only
\texttt{propext}, \texttt{Classical.choice} and \texttt{Quot.sound}.
We give the application to the cubic here.

\head{Application to the Hessian}
Write $L=\log D>T_0/5$. In particular
$L>\exp(10^{11})$, since $J>2^{50}$ gives
$\log(T_0/5)>2^{149}-2$.
For any mark write $P=P(S)$. In $4P^3=G^2+27D$ the case $G=0$ gives
$\log P<(151/75)L$ directly. Otherwise take
\[
 g=\gcd(G^2,27D),\qquad (a,b,c)=(G^2,27D,4P^3)/g.
\]
These are positive integers with $a+b=c$ and $\gcd(a,b)=1$. Since
$a\mid G^2$ and $c\mid4P^3$,
\[
 \operatorname{rad}(abc)\le |G|(27D/g)\,2P<108P^{5/2}D/g .
\]
If $\log c\ge T_0$, (A) yields
\[
 (\tfrac12-3\eta)\log P<L+\log27+\eta\log4-\eta\log g<L+4.
\]
Now
\[
 (\tfrac12-3\eta)\frac{151}{75}
   =1+\frac{1-906\eta}{150}=1+\frac1{150K}.
\]
Thus $L>600K=34\,790\,400\,600$ suffices for
$\log P<(151/75)L$, as required. If $\log c<T_0$, then $g\le27D$
gives
\[
 3\log P<T_0+L+\log(27/4)<6L+2<(151/25)L .
\]
Hence in all cases $2\rho+2t<\log P<(151/75)L$ and $t<5.04\rho$.
The preceding arguments now apply to every mark and prove the theorem.
\page{A new restriction inside the finite gap}
The enormous threshold leaves an interval that includes most discriminants of interest. Here is a separate result in the first unresolved range. It uses neither (A) nor a height theorem as a local input.

\head{Proposition} Suppose $10^{10}<D\le10^{12}$. Suppose there are no unit pairs of marks, and among all pairs at most one has absolute determinant at most 200. Then at most four marks have $t\le4\rho$. In particular any five marks include one with
\[
 \boxed{\quad P(S)>D^{5/3}.\quad}
\]
For an eighth sporadic class in this interval the pair hypotheses follow from the second result of N1 with its stated inputs. They are properties of the whole form. If there were extra marks, one could always choose five containing the endpoints of two prescribed pairs.

\head{The two starts} Here $3.837<\rho<4.606$. In T11--T13 the cap is $t\le4\rho$, and a small pair has absolute determinant at most 200. The pencil has unit pairs. For two marks of one type with $s<t$ and determinant $d$,
\[
 t\ge2s+\rho+\log d-.002,\qquad
 s\ge\rho\ \Longrightarrow\ t>4s-.003.
\]
For the first bound use the two-term minor in T2, the ordinary gap $t-s>s+\rho-.002$ and $\theta(t)\le\ee^{-3t}/2$. For the second, if $t\le4s-.003$, then $l=t-s>7.67$ and
$|A^2-4B|\le(1+4\ee^{-3l})^2\ee^{-.006}+6\ee^{-l}<1$ in T2. Three marks on one type under the cap are impossible since the middle parameter exceeds $\rho+.22$.

Each start of a pair under the cap is at most $\rho+.001$. Two such starts on different types have determinant at most
$\exp(\rho+.002+2\theta(\rho+.001))+\exp(-\rho)<101$
by monotonicity of $s+\theta(s)$. Thus six under the cap would already give three small pairs. Five require two pairs $A,A'$ and $B,B'$ with starts $a,b$, and a singleton $C$ of parameter $c$. Only $AB$ can be small. Write $u,v$ for the two gaps. Then
\[
 u-a,\ v-b\ge \rho+\log201-.002,\qquad
 a,b\le(3\rho-\log201+.002)/2 .
\]
\page{Keeping the finite frame errors explicit}
For different types with parameters $s,t$ and determinant $d\ge2$, the minor gives
\[
 s+\theta(s)+t+\theta(t)\ge\rho+\log d-.001.
\]
Indeed first use $\ee^{s+t+\theta(s)+\theta(t)}\ge 2\ee^\rho-1$ to see $s+t>3.8$, then restore the term $\ee^{-2(s+t)}$. The larger of $a,b$ exceeds 1.9 by this bound and $\theta\le.347$, so its offset is below $.002$. Using the upper bound on that parameter gives
\[
 \min(a,b)+\theta(\min(a,b))\ge
 -\rho/2+\log2+\tfrac12\log201-.004>1+\theta(1).
\]
Thus $a,b>1$ and both offsets are below $.025$. Using $AC$ gives $c>4.9$. All five offsets are at most $.025$, and the end offsets are below $.00001$.

\head{Normalized coordinates} In this paragraph and the next section divide log columns and parameters by $\rho$. Denote the normalized parameters by $a_*,b_*,c_*$ and normalized gaps by $U,V$. Then
\[
 a_*+b_*>1.14,\quad a_*+c_*,b_*+c_*>2.12,\quad
 U-a_*,V-b_*>2.14,\qquad U,V>2.15 .
\]
Use $d_1,d_2$ as basis of the log plane. The coordinates of any cyclic offset of magnitude $p$ have moduli at most $2|p|/3$. Thus in this basis the starts and the two gaps differ from the ideal vectors by at most $.0045$ per coordinate. The singleton is within the same tolerance of $(-c_*,-c_*)$.

Use the exact integral frame of T3, with $N$ the pair index. In ordinary first-two log coordinates the covolume divided by $\rho^2$ is $>1.95$. The absolute pair determinant after this division differs from $3UV$ by less than $.30$. Since $U,V\le4-1/4.606$, $N\le22$. The pair directions are independent by the same error estimate.

Put $Y=y/N$, $X=x/N$. The difference of the starts gives
\[
 |YU-a_*|,\ |XV-b_*|\le .009+.0045(|Y|+|X|).
\]
Since $a_*,b_*<1$, $U,V>2.15$, the larger of $|Y|,|X|$ is below $1/2$. The two errors are below $.014$. Positivity follows. Also $a_*,b_*<.926$ and $U\ge a_*+2.14$, $V\ge b_*+2.14$, so $Y,X<1/3$.
\page{The 167 finite frames}
In the $d_1,d_2$ basis the frame origin has both coordinates below $.00675$ in modulus. Use the off-axis coordinate of the intersection on each line. The singleton equation similarly gives, with $H=h/N$ and $J=k/N$,
\[
 |HU-c_*|,\ |JV-c_*|\le .01125+.0045(|H|+|J|).
\]
Thus $|H|,|J|<2$ and both errors are below $.03$. Since $c>4.9$ before normalization, $H,J>0$.

\head{Enumeration} Take $3\le N\le22$, $1\le x,y\le N/3$ and $1\le h,k\le2N$. A containing interval $[l,u]$ for $U$ is given by
\[
 l=\max(2.15,2.12/(1-Y),2.05/(Y+H)),\quad
 u=\min(4.02/(1+Y),4.05/H).
\]
Indeed these bounds follow from the preceding estimates for $YU,HU$ and from the cap. Use $X,J$ in place of $Y,H$ to bound $V$ by $[m,v]$. Require $3uv+.30\ge1.95N$, $Hl\le Jv+.10$ and $Jm\le Hu+.10$. Tighten the two upper endpoints simultaneously to $\min(u,(Jv+.10)/H)$ and $\min(v,(Hu+.10)/J)$, and require $Yu+Xv\ge1.10$.

The lattice generated by $(N,0),(0,N),(-y,x),(-h-y,-k)$ must have index $N$. Up to interchanging axes, exactly 167 candidates survive these relaxed tests. For each, \texttt{finite.txt} supplies a new position $(i,j)$ with $|i|,|j|\le N$ in the coset of $(y,0)$. Put $p=iU/N$, $q=jV/N$. Over the four corners of the containing rectangle the largest certified value of
\[
                  \max(q-2p,p-2q,p+q)
\]
among the chosen witnesses is $1829/1100<1.67$. The same holds throughout by convexity. Actual normalized coordinates differ from these by at most $3(.00675+2\cdot.0045)<.048$. The maximum is below $2-.72/\rho$. The affine criterion gives a new mark under the cap, contradicting T11. Index and coset tests are checked both by a triangular basis and by gcds of minors. This proves the proposition.

\head{Scope} This is a lower bound on the largest Hessian. Part N and this proposition still leave the configurations with very large marks. Neither proves that the seven known sporadics exhaust all positive discriminants.
\page{Algebra after equality of the determinants}
Here we give the algebra used in E13 and T5, including the elementary solution for $N=5$. Denote the three equal determinants in absolute value by $n$. Use the basis $A=1,B=Z$ of their sublattice, with $Z$ the relative unit. The rational first coordinates of $C,A'$ are integral by monicity since the second coordinates are $\pm1$. Hence $C=\epsilon(Z+r)$ and $A'=\epsilon'(Z+t)$ with $r,t\in\Z$. The frame identities follow from
\[
 Q_{A'}+Q_B+Q_C=3Q_A,\qquad Q_{B'}-Q_A=N(Q_B-Q_A)-(Q_C-Q_A)
\]
and injectivity. Thus $Z(Z+r)(Z+t)=\epsilon\epsilon'$. The degree and norm of $Z$ give $\epsilon\epsilon'=1$. Taking norms at each shift gives $\epsilon=\epsilon'=1$. Now $B'=Z^{N+1}(Z+t)$ must be affine. Multiplication by $Z$ takes the three coefficients to $(c,a-rtc,b-(r+t)c)$. Setting the quadratic coefficient to zero yields
\[
\begin{array}{c|l}
 N&\text{required equation}\\\hline
 3&1-r^3=0\\
 4&r^4-2r-t=0\\
 5&-r^5+3r^2+2rt+t^2=0.
\end{array}
\]
For the first two cases a prime $p\mid n$ would give an ambient column $(a,1)/p$ because $A$ is primitive. For $f(X)=X(X-r)(X-t)+1$ we need $p^3\mid f(a)$, $p^2\mid f'(a)$ and $p\mid3a-r-t$. Hence $a^3=-1$ modulo $p$ and $v=r/a$ satisfies $v^2-3v+3=0$. For $r=1$ this gives $6v=8$, hence $p\mid28$. For $t=r^4-2r$ we obtain $10v=15$, hence $p\mid75$. Testing the four primes leaves only $p=7$, $t=3$, $a=-1$ in the first case and $p=3$, $r=0$, $a=-1$ in the second, modulo $p$. The two tests modulo $p^2$ are unchanged by lifting $a$. In the first case $3f(-1)+2f'(-1)=7$. In the second $f(-1)\equiv r$, $f'(-1)\equiv3-2r\pmod9$. Both lifts fail.

For $N=5$, $r\ne0$ since $C\ne B$. Put $s=(t+r)/r$. Then $s^2+2=r^3$ and $s$ is integral. Both $s,r$ are odd by the valuation at two. In $\Z[\sqrt{-2}]$, norm-Euclidean by rounding both coordinates, the conjugate factors are coprime and the units are cubes. Write $s+\sqrt{-2}=(a+b\sqrt{-2})^3$. Then $b(3a^2-2b^2)=1$, giving $b=1$, $a=\pm1$. Hence $r=3$, $t=12,-18$ and $Dn^6=108729,1257849$, respectively.

For $C_t$ interchange variables to replace $t$ by $-1-t$. For large discriminants the standard parameter ranges follow. The five marks in $C_t$ are the three columns $(0,1),(1,1),(t,1)$ together with $(1,0)$ and $(1,-t-1)$ by substitution. In $B_r$ take $(1,0),(0,1),(r,1),(t,1)$ and $(1-r^3,t^2+rt+r^2)$, with $t=r^4-2r$. In $P_{t^2}$ take $(1,0),(0,-1),(1,-t^2),(\pm t,-1)$. All columns are distinct in the large-parameter ranges.

\endgroup
\clearpage\begingroup
\setcounter{section}{0}\renewcommand{\thesection}{H\arabic{section}}
\phantomsection\addcontentsline{toc}{part}{H / A lower bound for the largest Hessian}{\Large\bfseries H\quad A lower bound for the largest Hessian\par}\medskip\hrule\medskip
\def\head#1{\par\smallskip\textbf{#1.}\enspace}
\def\page#1{\section{#1}}
\def\ee{\mathrm e}\def\res{\operatorname{res}}\def\dlog{d\log}
\section{Statement and scope}
Let $F$ be an irreducible integral binary cubic with positive discriminant $D$. A mark is an integral column $S$ with $F(S)=1$. Write
\[
 H(S)=-\det F''(S)/4,\qquad
 d(S,T)=|\det(S,T)|,\qquad \rho=\tfrac16\log D .
\]

\head{Local proposition} Here $H(S)$ denotes the Hessian $P(S)$ of the introduction. Suppose
\[
 10^{10}<D\le10^{12},\qquad
 d(S,T)\ge2\ \text{for all distinct marks},
\]
and at most one unordered pair of distinct marks has $d\le200$. Then among any five marks at least one satisfies
\[
 \boxed{\qquad H(S)>D^{13/6}.\qquad}
\]
Moreover, among the same five marks some pair satisfies $d>D^{13/12}$ (H11). The proposition uses elementary unit geometry, the collinearity result of L7 and a finite interval computation. It uses neither a global upper height bound nor a global upper bound on the number of marks.

By the second result of N1, under its hypotheses any eighth sporadic class in this interval satisfies the pair restrictions. Indeed a unit pair or two pairs of determinant at most 200 would put the form in a known family. This application uses (H1). A second execution of the searches in Part N reproduced all seven output digests recorded in the supplement. Part H uses a separate interval computation.

\head{Idea} Set $X=D^{1/6}$. Two-row minors of normalized mark columns are integral multiples of $X$. The signed sums at lattice translates are integral multiples of $X^2$. These two sets of necessary conditions must hold for the \emph{same} real number $X$. We retain this dependence while enclosing the five columns by one real parameter. Two symmetric cases also admit a direct determinant argument.

\head{Limitation} The argument raises the lower bound from $D^{5/3}$ in T11. It does not exclude configurations with a still larger mark. The unrestricted census remains complete only through $10^{10}$ under the previously stated inputs.
\page{Unit coordinates and three integrality tests}
Choose a mark as the first basis vector. Every mark is primitive, so the new presentation is monic. Let $\beta_i$ be the three roots of $F(T,1)$. For cyclic $i,j,k$ put
\[
 L_i(S)=\frac{(\beta_j-\beta_k)(x-\beta_i y)}
 {(\prod_{\rm cyc}(\beta_j-\beta_k))^{1/3}},\qquad S=(x,y),
\]
using the real cube root. The signed column has sum zero and product one. Its two large entries have opposite signs, with the positive one larger in absolute value. Write $\ell_i=\log|L_i|$. Its type is the least row. In cyclic order starting there the logs are
\[
 (-2s,s+p,s-p),\quad |p|=\theta(s)=\operatorname{arsinh}(\ee^{-3s}/2),
 \qquad s\ge(\log2)/6.
\]
Here $H(S)=\ee^{2\rho}(\ee^{2s}+\ee^{-4s})$. In Part H a mark is short if $s\le5.5\rho$. We shall prove that the form has at most four short marks in all.
Thus for any five marks of this form one parameter exceeds $5.5\rho$.
In proving this assertion we may choose the five from the entire set of short marks.

\head{Integral steps} Quotients of mark units $x-\beta y$ generate norm-one units of $\Z[\beta]$. Their logs form a discrete lattice with injective log map. A step is a log of such a unit. A position is a translate of a mark by a step. Signs multiply componentwise. The normalized factors are unchanged up to row permutation when rebasing at another mark, as follows from the fractional linear change on the roots.
\begin{enumerate}
\item Each two-row minor of two signed mark columns has absolute value $X d(S,T)$ by direct expansion.
\item For a position the underlying unit is $z_0+z_1\beta+z_2\beta^2$. The modulus of the sum of the three signed factors is $X^2|z_2|$ by the Vandermonde identity. A zero sum gives a mark. In particular a maximum log below $2\rho-.72$ forces a mark, since $2\ee^{2\rho-.72}+1<\ee^{2\rho}$.
\item For a step, the sum of its signed conjugates is the rational integer trace.
\end{enumerate}
A nonzero step has spread at least $3\rho-.72$, where spread is maximum minus minimum. Indeed the unit generates a suborder of discriminant at least $D$. For absolute conjugates $x\ge y\ge z$, product one and $r=\log(x/z)$, its absolute Vandermonde is at most $2\ee^r(1+\ee^{-r})^2$. The spread-one hexagon has area one in the first two log coordinates. Thus a rank-two lattice has covolume $\mathcal V\ge(1.5\rho-.36)^2>1.95\rho^2$ by Minkowski.
\page{Gaps and the five positions}
We have $3.837<\rho<4.606$. For different types with parameters $s,t$ and determinant $d\ge2$, the two least rows give
\[
 s+\theta(s)+t+\theta(t)\ge\rho+\log d-.001 .
\]
Indeed $dX\le\exp(s+t+\theta(s)+\theta(t))+\exp(-2s-2t)$ first gives $s+t>3.8$. For one type, equality of parameters gives identical least factors and hence identical marks. For $s<t$, the two products in a minor of the least row and a large row give
\[
 t\ge2s+\rho+\log d-.002 .
\]
First bound their sum by $2\exp(t-2s+.347)$. Then $t>3.7$, and the smaller-to-larger ratio is at most $\exp(.694-3(t-s))<.0001$. These bounds suffice.

\head{A factor of four} A collinear triple of marks would put the form in the pencil by L7, which has a unit pair. For $s\ge.6\rho$ one has $t>4s-.01$. Indeed write $l=t-s$. The later unit divided by the earlier has conjugates $\ee^{-2l},\sigma\ee^{l\pm\eta}$ with $|\eta|\le\theta(s)+\theta(t)$. For trace $A$ and inverse trace $B$,
\[
 A^2-4B=4\ee^{2l}\sinh^2\eta-4\sigma\ee^{-l}\cosh\eta+\ee^{-4l}.
\]
Zero would give $A=2k,B=k^2$ and $Z(Z-k)^2=1$ for the quotient $Z$. The affine norm-one unit $Z-k$ relative to the earlier mark gives a third collinear mark. Otherwise, if $t\le4s-.01$, the absolute value is at most $(1+4\ee^{-3l})^2\ee^{-.02}+6\ee^{-l}<1$, since $l>6.8$. This uses the addition formula for $\sinh$. Consequently any short pair starts below $1.376\rho$.

\head{No three on one type} For short parameters $s<t<u$ on one type the triangle determinant is bounded by $2(u-s)(\theta(s)+\theta(t)+\theta(u))<11\rho(.348)$, by the gap and $\theta(s)<.347$. It is nonzero by L7 and smaller than $\mathcal V$.

Take five short marks with types $1,1,2,2,3$, named $A,A',B,B',C$. Write their parameters $a,a',b,b',c$ in this order, with each pair increasing. If there are six short marks choose the earlier of the third pair for $C$. No seventh short mark is possible. We can interchange the two paired types.
\page{Keeping offsets small}
Among $AC,BC$ at least one determinant is at least 201. In the different-type inequality one parameter in such a pair exceeds 4, so its offset is negligible. For the first estimate use $\theta\le.347$ for both offsets and the paired start bound $1.376\rho$. Thus
\[
 c\ge\rho+\log201-.001-1.376\rho-2(.347)>2.8,
\]
which gives $\theta(c)<.001$. Using $\theta(a),\theta(b)\le.347$ alone would be wasteful. Instead use monotonicity of $s+\theta(s)$ up to $1.376\rho$ for the paired start. It gives $c>.74\rho$. If a sixth short mark was omitted its parameter is greater than $2(.74)\rho+\rho+\log2-.002>10$. Consequently every new position of maximum log below 10 must have nonzero signed sum.

\head{A lower bound for both starts} Suppose $a\le.60$. By the different-type inequality $b>3$ and then $b>\rho$ since $a+\theta(a)\le.60+\theta(.60)<.683$. Write $v=b'-b<4.5\rho$. The determinant of $A-B,B'-B$ in log coordinates has modulus at most
\[
 (3a+\theta(a))v+.1\le1.883(4.5\rho)+.1 .
\]
To see this, the ideal direction of $B$ is $(1,-2)$ in the first two coordinates, so its determinant with the offset of $A$ costs at most $\theta(a)$. The offsets at $B,B'$ are below $.000006$, and the other errors together cost less than $.1$. The function $3a+\theta(a)$ is increasing.

In a basis at $A$, the centrally symmetric section $|Z_i|<2\rho-.72-\ell_i(A)$ in the sum-zero plane contains no nonzero step. Otherwise both a unit and its inverse give affine expressions relative to $A$ by H2, impossible by the quadratic coefficient of their product. The half-widths satisfy the triangle inequalities since $4a<2\rho-.72$. Subtracting the corner triangles and applying Minkowski gives
\[
 \mathcal V\ge 3(\rho-.36)^2-3a^2-\theta(a)^2
 >1.883(4.5\rho)+.1 .
\]
This contradicts the nonzero triangle determinant. Hence $a,b>.60$.

\head{Numerical ranges} Now the start offsets are below $1/12$, the end offsets below $.00001$, and $c>.74\rho$. For a different-type pair one parameter exceeds $1.9$, so the cost of both offsets and the minor error is below $.087$. These bounds will be used without assumptions on the largest mark outside the chosen five.
\page{An integral frame at finite discriminant}
Divide the log plane and all parameters on this and the next section by $\rho$. Use $a_0,b_0,c_0$ for the scaled starts and singleton, $U=(a'-a)/\rho$, $V=(b'-b)/\rho$. Each of
\[
 a_0+b_0,\quad a_0+c_0,\quad b_0+c_0,\quad U-a_0,\quad V-b_0
\]
is at least $1.12$ and at least four are at least $2.12$. For different types the total loss before division by $\rho$ is below $.087$ by H4, since one parameter exceeds $1.9$. For a common type it is below $.002$. Thus the two lower bounds follow from $1+(\log2-.087)/4.606>1.12$ and $1+(\log201-.087)/4.606>2.12$. Also $U,V>1.88$. For example, if $AA'$ is the exceptional pair with $d(A,A')\le200$ then $a_0+b_0\ge2.12$, so $a_0\ge.744$ and $U-a_0\ge1.15-.002/\rho$.

Let $D_1,D_2$ be the two scaled pair differences and $N$ their index in the lattice generated by all differences of the five scaled log points. In the basis $d_1=(-2,1,1)$, $d_2=(1,-2,1)$ the coordinate errors from $(U,0),(0,V)$ are at most $.0145$ each, since an offset contributes at most two thirds of its modulus. Thus the first-two log determinant differs from $3UV$ by less than 1. The directions are independent and $1.95N\le3UV+1$, hence $N\le47$.

Use the basis $D_1/N,D_2/N$ and take the origin at the intersection of the pair lines. The coordinates are
\[
 (y,0),(y+N,0),(0,x),(0,x+N),(-h,-k).
\]
They are integers because multiplication by $N$ takes every difference into the pair lattice, and $B-A$ determines $x,y$. Put $Y=y/N$, $Z=x/N$, $L=h/N$, $K=k/N$. In the $d_1,d_2$ basis
\[
 |YU-a_0|,\ |ZV-b_0|\le.0145(2+|Y|+|Z|).
\]
First $|Y|,|Z|<.77$ by $a_0,b_0\le1.376$ and $U,V>1.88$. Thus the errors are below $.052$. For $a_0\le.62$ use $U>1.88$, otherwise use $U>3a_0-.01/\rho$. This gives $0<Y<.363$ and similarly for $Z$. Substituting back gives errors below $.04$ and then $Y,Z<.36$. In particular $N\ge3$.

Using the off-axis coordinate of each line bounds the origin in this basis by $.0145(1+.36)<.020$ per component. Therefore
\[
 |LU-c_0|,\ |KV-c_0|\le .021+.0145(|L|+|K|).
\]
This gives $0<L,K<3.1$ and errors below $.12$, using $.74<c_0\le5.5$.
\page{Screening the frames}
\head{Bounds} For each $N$ use $1\le y,x\le.36N$ and $1\le h,k\le3.1N$. Order the two pairs $(y,h),(x,k)$ lexicographically. The upper bound for $U$ is
\[
 u=\min\{5.54/(1+Y),\ 1.416/Y,\ 5.62/L\}.
\]
Use $Z,K$ for the upper bound $v$ for $V$. Tighten to $\min(u,(kv+.24N)/h)$ and $\min(v,(hu+.24N)/k)$ simultaneously. These operations are rounded up in units of $.0001$ in \texttt{screen.py}. The five lower inequalities in H5 are checked against upper endpoints, with the stated allowances $.04,.12$. The area and parameter bounds are also imposed.

\head{Lattice and signs} The frame lattice $\mathcal L$ generated by $(N,0),(0,N),(-y,x),(-h-y,-k)$ has index $N$ in $\Z^2$. We check this by gcds of minors. Take a triangular basis for $\mathcal L$. Assign each basis unit one of the four norm-one signs, coded by 0 for all positive or the index of the only positive row. Multiplication of codes is bitwise exclusive or. Choose either admissible positive row of $A$ and propagate by the steps. Exactly one row must be positive at each mark, different from its type. This enumerates signs even if the paired types were interchanged.

\head{Two eliminations} For a step $(i,j)$ put $p=iU/N,\ q=jV/N$. Its ideal log vector is
\[
 (q-2p,p-2q,p+q).
\]
For $|i|,|j|\le N$, let $\mu,\nu$ be the unscaled changes of the two offsets along the pairs. The largest error bound comes from the combination $(i\mu-j\nu)/(N\rho)$ up to sign. Each entry has error at most $2(1/12+10^{-5})/\rho<.044$. The spread error is at most $4(1/12+10^{-5})/\rho<.087$. Since $2.72+.087<3-.72/\rho$, a nonzero step of ideal spread below $2.72$ violates H2. For an extra position $(i,j)\in(y,0)+\mathcal L$ in the same box add the origin error $3(.020)$. Ideal maximum below $1.70$ gives actual maximum below $1.804<2-.72/\rho$, forcing a new mark of maximum log below 10, impossible. The search can use any subset of this box.

For a linear upper bound on $rU+sV$, use the rectangle or substitute $hU=kV+\delta$, $|\delta|\le.24N$, eliminating either variable. The smaller of these valid upper bounds suffices. The spread equals $3\max(|p|,|q|,|p-q|)$.
\[
\begin{array}{lr}
\text{After size and index checks}&10289\\
\text{Admitting signs}&9032\\
\text{First excluded by spread / extra position}&2041\ /\ 6908\\
\text{Remaining frames / signed inputs}&83\ /\ 228
\end{array}
\]
The split of the $8949$ exclusions between the two tests depends on their order. Maximizing the linear forms directly on the clipped rectangle in a separate enumeration gave the same surviving frames and sign lists.
\page{The symmetric frame of index three}
Return to unscaled logs. Suppose $(N,y,x,h,k)=(3,1,1,1,1)$. In the log plane we have
\[
 A'=3A-B-C,\qquad B'=3B-A-C .
\]
Each identity is affine. In the $d_1,d_2$ coordinates the singleton direction is $-d_1-d_2$. From the first identity,
\[
 |a'-3a-c|,\ |b-c|
 \le\tfrac23(3\theta(a)+\theta(b)+\theta(c)+\theta(a')).
\]
The second gives the corresponding bounds with $a,b$ exchanged. The right sides are below $.23$. Since $c>.74\rho>2.83$, substitution gives errors below $.001$. Substituting once more, all four errors are bounded by $2\ee^{-3c}$ since the start and singleton offsets are below $.51\ee^{-3c}$ and the end offsets below $.1\ee^{-3c}$.

\head{Equal integers} Each of $d(A,B),d(A,C),d(A,A')$ differs from $\ee^{a+c-\rho}$ by less than $.1$. Indeed the dominant product in each minor, before dividing by $X$, has log $a+b$, $a+c$ or $a'-2a$, up to the sum of at most two offsets. This differs from $a+c$ by less than $4\ee^{-3c}$. The smaller product contributes less than $.001$ after division by $X$ by the same parameter bounds. The second affine identity gives $|a-c|\le2\ee^{-3c}$ as above. Hence the main error is below $5\exp(a-2c-\rho)<.01$. Hence all three integers coincide.

\head{A unit pair follows} Rebase at $A=1$ and denote $B$ by the unit $Z$. Then $C=\epsilon(Z+r)$ and $A'=\epsilon'(Z+t)$ with $r,t$ rational by the equal determinants and signs $\epsilon,\epsilon'\in\{\pm1\}$. Algebraic integrality gives $r,t\in\Z$. Injection of the norm-one log map gives $A'BC=1$ and $B'=Z^3/C$. Thus $Z(Z+r)(Z+t)=\epsilon\epsilon'$. Its monic cubic has constant term $-\epsilon\epsilon'$, so $N(Z)=1$ gives $\epsilon\epsilon'=1$. Evaluating at $-r,-t$ gives both signs positive. Now $Z^4(Z+t)=B'$ is affine in $Z$. Reduction by $Z^3=1-(r+t)Z^2-rtZ$ gives quadratic coefficient $1-r^3$, so $r=1$.

Write $n=d(A,B)$. If $p\mid n$ is prime, the ambient lattice contains $(aA+B)/p$ for an integer $a$. In this basis $f(T)=T(T-1)(T-t)+1$ must satisfy $p^3\mid f(a)$, $p^2\mid f'(a)$ and $p\mid3a-1-t$. Thus $a^3=-1$ and $3a^2-3a+1=0$ modulo $p$. This forces $p=7,\ a=-1,\ t=3$ modulo 7. But $3f(-1)+2f'(-1)=7$, and the two divisibilities modulo 49 are unchanged by lifting $a$. Hence $n=1$, impossible.
\page{A second direct check at index seven}
For $(N,y,x,h,k)=(7,1,1,3,3)$ put $w=a'/8$ and
\[
 E=(\theta(a),\theta(a'),\theta(b),\theta(b'),\theta(c))^t.
\]
The two possible lists of positive rows at the five marks are $(3,3,1,3,1)$ and $(2,3,3,3,2)$. Write $4w+u,4w+v$ for the dominant product logs in the minors $AC,BC$ using their respective least rows. Solving the affine equations of H9 gives, for the first list,
\[
\begin{pmatrix}
a-w\\ b-w\\ c-3w\\ u\\ v
\end{pmatrix}=
\begin{pmatrix}
-1/3&1/24&-2/3&-1/12&0\\
10/9&-13/72&7/9&5/36&-2/9\\
0&1/8&4/3&5/12&-1/3\\
2/3&1/6&2/3&1/3&2/3\\
10/9&-1/18&10/9&5/9&-14/9
\end{pmatrix} E.
\]
For the second list negate columns one, three and five.

The first two errors are below $.17$ and the third below $.12$. Since $a+b\ge \rho+\log2-.168>4.36$, we have $w>2$. Thus $\theta(a),\theta(b)<.0021$, and substitution brings all three errors below $.005$. Also $w\le .6875\rho<3.17$ and $b'>2w+4.51>3w$. Hence
\[
 \theta(a),\theta(b)<.51\ee^{-3w},\qquad
 \theta(a'),\theta(b'),\theta(c)<\ee^{-8w}.
\]
The last two rows give $|u|,|v|<.01$ and $|u-v|<.6\ee^{-3w}$. The two smaller products have logs $-2(a+c)$ and $-2(b+c)$. The reverse triangle inequality gives
\[
 |d(A,C)-d(B,C)|<.62\ee^{w-\rho}+.001<1.
\]
Thus these determinants have the same modulus. But
\[
 d(A,B)<\exp(2w+.02-\rho)+.001<7.
\]
Consequently $d(A,C)=d(B,C)\ge201$. Since $C$ is primitive and $A\ne\pm B$, one of $A+B,A-B$ is a nonzero integral multiple of $C$. Taking its determinant with $A$ gives $d(A,B)\ge d(A,C)$, a contradiction.

The extended replay includes both signs of this frame independently of this argument.
\page{Reducing each signed frame to one interval}
\head{Log equations} At position $(i,j)$ the first two logs have the form $\ell_r=\alpha_r+\beta_r i+\gamma_r j$ and the third is their negative sum. For each mark $P$ write $m$ for the least row, $+$ for the positive row and $-$ for the remaining row. Impose the five equations
\[
 (\ell_+(P)-\ell_-(P))/2=E_P,\qquad s_P=-\ell_m(P)/2,
\]
where $E_P=\theta(s_P)$. Fix $s_P=\tau$ at the first index maximizing
$(yk,(y+N)k,xh,(x+N)h,hk)$. This rule selects a coordinate and imposes no size ordering on the actual parameters. The resulting six equations are inverted over $\Q$, with nonzero pivots checked. All logs are linear in $(E,\tau)$. For steps omit the affine constants.

\head{Enclosures} Cover $0\le\tau\le25.34$, since $5.5\rho<25.34$. Use lower bounds zero for $E$ and upper bounds $1/12,10^{-5},1/12,10^{-5},10^{-3}$ with the slack of H4. Enclose each $s_P$, enforce the necessary bounds $.60\le s_P\le25.34$, and intersect each angle interval with the range from monotonicity. Three passes suffice in the run. The code permits seven at depth 19 or more. Any empty intersection excludes the interval.

\head{Scale} Enclose the absolute minors $AB,AC,BC,AA',BB'$ using the two least rows for different types and the least and cyclically next rows for equal types. Each is $nX$ with $n\ge2$ integral, at least four with $n\ge201$. Start with $46\le X\le100$ and $X\ge\exp(2\tau_{\rm left}/11)$. The smallest and second smallest upper endpoints divided by 2 and 201 respectively give further upper bounds for $X$.

For extra positions enclose the absolute signed sum. It equals $nX^2$ with $n\ge1$ integral if the maximum log is below 10 or the lower endpoint is positive. Otherwise skip this test. In the first case already $X\le\sqrt{\text{upper endpoint}}$. For steps test whether the absolute trace interval contains an integer. For both tests take up to six candidates of each kind in $|i|,|j|\le 2N$, omitting known marks and the zero step, ordered by the maximum coefficient of $\tau$ among the three logs, using only values at most one.
\page{Integer tests and replay}
For an interval $[l,u]$ containing $nX^d$, $d=1,2$, and $L\le X\le R$, take
\[
 i=\max(n_{\min},\lceil l/R^d\rceil),\quad j=\lfloor u/L^d\rfloor .
\]
An empty list excludes the branch. For a shortest list of length at most 65 branch over its integers, intersecting the scale with $[(l/n)^{1/d},(u/n)^{1/d}]$. Otherwise retain the whole scale. On each branch use two passes through the tests, intersecting with $[(l/j)^{1/d},(u/i)^{1/d}]$. If all branches fail, discard the interval. If any survives and no trace excludes it, bisect the parameter interval with both halves closed. An unresolved leaf aborts certification.

\head{Rounding} Arithmetic uses integers in units of $1/S=2^{-96}$. Real lower bounds round down and upper bounds up, including integer square roots with one unit added on the upper side. Integer lists instead use ceiling below and floor above. Fixed initial angle endpoints allow for rounding down by one unit, by the strict margins in H4.

For $x\le-80$ use $[0,1/S]$ for $\exp(x)$. Otherwise $x\le110$ is checked. Horner evaluation of degree 24 at $x/512$ has total rounding error below $2/S$ by a geometric series of ratio $.215$. The Taylor remainder is below $1/S$. Widen by $8/S$ before nine outward squarings. For $\operatorname{arsinh} u$ use $0\le u<.083$ and terms $v_0=u$,
\[
 v_i=-v_{i-1}u^2(2i-1)^2/(2i(2i+1)),\qquad 1\le i\le14.
\]
Rounding $u^2$ and each term down costs less than $2/S$ per term by induction with ratio below $.007$. The alternating tail is below $.083^{31}<1/S$. Widen by $100/S$.

\head{Completed runs} The table gives terminal exclusions. Both runs reached depth 18 with zero unresolved intervals.
\[
\begin{array}{r|rrrr|r}
\text{Signs}&\text{Minors}&\text{Extra position}&\text{Scale}&\text{Trace}&\text{Nodes}\\\hline
224&559&474&10853&24&23596\\
226&567&474&31869&6417&78428
\end{array}
\]
The second run and H7 account for all 228 signed inputs. This proves the local proposition, since $s>5.5\rho$ implies $H>\ee^{13\rho}$.

\page{A large determinant in the same five marks}
\head{Corollary} Under the hypotheses of H1, the largest of the ten absolute determinants satisfies
\[
                  \boxed{d_{\max}>D^{13/12}.}
\]
Suppose the contrary. Choose a largest parameter $m$, so $m>5.5\rho$ by the proof just given. For any parameter $t$ of a different type,
\[
 m+t<7.5\rho+.349,\qquad t<2\rho+.001 .
\]
Indeed the two least rows give $\exp(m+t-\theta(m)-\theta(t))\le Xd+1\le\exp(7.5\rho)+1$. For the second inequality, if $t\ge2\rho$ both offsets are below $.000001$. Also, different types with $d\ge201$ have parameter sum above $2.07\rho$ by H3, since one parameter exceeds 4.

\head{At most two marks of the largest type} Every pair on another common type has $d\le200$, by $t<2\rho+.001$ and the same-type gap with $\log201>\rho+.69$. There can be at most one such pair. Thus the multiplicities are $2,2,1$, the first pair being $a,m$ and the other $b,t$ in increasing order. Now $a+b>2.07\rho$. We have $m>4a-.01$ by H3 or directly if $a<.6\rho$. Thus
\[
 m+t>m/2+2(a+b)+\rho+.686>7.89\rho,
\]
contradicting the upper bound.

\head{At least three marks of the largest type} Write $a,b,c$ for its first three parameters. Then $b>2a+\rho+.691$ and $c>4b-.01$. A fourth would have parameter $q>4c-.01>32a+16\rho+10$. In the minor with the first mark the larger product has log at least $q-2a-.347$ and the other product is below one. This contradicts the determinant cap.

There are therefore two outside marks. Choose one of parameter $t$ with determinant at least 201 against the first mark. We have $8a+4\rho+2.75<m<7.5\rho+.349$, whence $a<1.72$. Applying the different-type inequality first with both offsets bounded by $.347$ gives $t>6$, so $\theta(t)<.001$. It follows that
\[
 a+t>\rho+5.301-\theta(a),\qquad a>5.30-\rho-\theta(a).
\]
Starting with $\theta(a)<.347$ gives successively $a>.347$, $a>.517$, $a>.587$, using $\theta(.347)<.177$ and $\theta(.517)<.107$. Finally
\[
 m+t>5\rho+8.055+7a-\theta(a)>7.5\rho+.349
\]
since $\rho<4.606$. This is the last contradiction.

\endgroup

\clearpage\setcounter{section}{0}\renewcommand{\thesection}{F\arabic{section}}
\phantomsection\addcontentsline{toc}{part}{F / Families with many representations}{\Large\bfseries F\quad Families with many representations\par}\medskip\hrule\medskip

\section{Quartic examples}
For integers $T\ge3$ consider
\[
 A_T=Y^4+(X-TY)(X-4TY)(X-9TY)^2,\qquad
 B_T=Y^4+(X-TY)^2(X-4TY)^2 .
\]
Here $B_T$ is local to this example. Both forms take the value $+1$ at
$(1,0),(T,1),(4T,1)$, and $A_T$ does so also at $(9T,1)$.

A proper monic integral factor of $A_T(X,1)$ of degree $k\le2$ takes values $\pm1$ at the three sites. Subtracting its values at two sites shows that the difference is divisible by their distance, at least $3T$. All three values would therefore coincide, impossible. For $B_T$ put $g=(X-T)(X-4T)$. The quadratic $g-i$ has no root in $\Q(i)$, since such a root would be a Gaussian integer with both differences from $T$ and $4T$ units. A root generates $i$ over $\Q$ and so has degree four. This proves irreducibility.

The second form is positive definite. For the first, real roots are possible only in $(T,4T)$, where the logarithm of the absolute value of the product is strictly concave, tends to $-\infty$ at both ends and is positive at $2T$. There are two simple real roots. Finally write either polynomial as $1+T^4g_0(X/T)$. Its absolute discriminant is $4^4\prod_{g_0'(z)=0}|1+T^4g_0(z)|$, counting multiplicities. Each double site contributes a factor one, and all the other critical values of $g_0$ are nonzero. The growth orders are therefore $T^8$ and $T^4$, respectively. For the four-real case see Q1.
\clearpage\setcounter{section}{0}\renewcommand{\thesection}{QS\arabic{section}}
\phantomsection\addcontentsline{toc}{part}{QS / Quartics from the single-band comparison}{\Large\bfseries QS\quad Quartics from the single-band comparison\par}\medskip\hrule\medskip
\section{The main quartic bounds}
\lh{Theorem}
Let $F$ be an irreducible integral binary quartic of discriminant $D$, and write $d=\log|D|$. Count directions $P$ with $|F(P)|=1$ modulo simultaneous negation. Using the comparison theorem of C.E, one obtains
\[
\begin{array}{@{}ccc@{}}
\toprule
 \text{Real roots}&\text{Directions at most}&\text{Sufficient range}\\
\midrule
4&6&d\ge 21000\\
2&4&d\ge 3500\\
\bottomrule
\end{array}
\]
Both bounds follow without Input S of Q3 or a finite enumeration. The examples in F1 and Q1 show sharpness. For the smaller thresholds $7400$ and $1000$, see the conditional corollary in Q1.

\lh{How to read the proof}
QS2--QS4 establish the height estimate using the single spectral band of C.E. We use the algebraic identities and geometry of Q2, Q4, Q6--Q8, Q10--Q12 and Q14, independently of the comparison assumed in Q3. QS5 and QS6 use the geometric arguments of Q15--Q22 and QM9--QM16. We give all changes to the bounds used there. In particular, the numerical hypotheses at the start of Q16 and in (16) of QM9 are replaced by the bounds below.

\lh{The estimate}
If there is no solution the assertion is immediate. Otherwise choose one as the first column of an integral unimodular basis and adjust the overall sign of $F$ so that $F(1,0)=1$. In this fixed chart write $F=\prod_i L_i$ with $L_i=X-\alpha_iY$. For any solution direction choose a representative $P$ and a basis partner $Q$ with $[P,Q]=\det(P,Q)=1$. Set
\[
 u_{ijk}=\frac{(\alpha_j-\alpha_k)L_i(P)}{(\alpha_i-\alpha_k)L_j(P)}
       =\frac{\beta_j-\beta_k}{\beta_i-\beta_k},\qquad
 \beta_i=-L_i(Q)/L_i(P),\quad [P,Q]=1 .
\]
The $\beta_i$ are integral and have the same difference valuations as the $\alpha_i$ since each $L_i(P)$ is a unit. Use the mean over the 24 ordered triples of distinct indices, retaining multiplicities. We prove
\[
 \avg\habs_\infty(u)\le6.959d+430,\qquad
 \Xi(P)\le3(27.836d+1720),\qquad
 \LL\le27.836d+1721.5.                                      \tag{QS}
\]
Here $\habs$ is absolute logarithmic height and $\habs_\infty$ its archimedean part. We set $\Xi(P)=12\avg\habs_\infty(u)$ and $\LL=\max_{i,P,P'}\bigl|\log|L_i(P)/L_i(P')|\bigr|$ over solution directions $P,P'$. Q14 gives the last two bounds from the first without using Q13.

\lh{Choice of map}
Use Q10--Q11 to select one map for the entire column,
\[
 J_0=\frac{4(u^2-u+1)^3}{27u^2(1-u)^2},\qquad
 J_1=\frac{(u^2+14u+1)^3}{108u(1-u)^4}.
\]
Use $J_0$ for four real roots. For two real roots use $J_1$ unless one ordered ratio is within $.01$ of $-7+4\sqrt3$, in which case use $J_0$. The geometry of Q10 and the homogeneous estimates of Q11 give, at every triple,
\[
 J\ne0,\qquad \habs_\infty(1/J)\le14,\qquad 6\habs(u)\le\habs(J)+14.
\]
As in Q14, choose positive multiples $r_i$ of $L_i$ with $\prod r_i=F$ such that $\Delta_{ij}=|\det(r_i,r_j)|$ agrees on complementary pairs. Put $g_i(P)=\log|r_i(P)|$. Write $K=\max_{i<j}\log\Delta_{ij}$ and $l=K-\min_{i<j}\log\Delta_{ij}$. Then
\[
  -\Xi/4+l/2\le g_i(P)\le\Xi/12+l/4+1.5 .
\]
Subtract the lower bound for one column from the upper for another. The term $-l/4$ can be dropped. No height of a quotient has to be estimated.

The coefficient of $\log|D|$ in (QS) comes from primes dividing $D$ just once. The enlargement of the spectral frame affects only the additive constant.

\section{The frame for a fixed fibre}
Fix one $J\ne1$. Put $f_J(V)=(V-1)(9V-1)^3+64JV$. Its 24 roots in the variable $U$, where $V=U^6$, are simple by Q2. Take a common finite Galois field $K$ containing the quartic splitting field, a primitive cube root $\zeta$, and the roots for all conjugates of $J$. It is totally complex. For each $U$ take the row
\[
 y=(1-U,\zeta-\zeta^2U).
\]
The 24 points $M_U=[1-U:\zeta-\zeta^2U]$ are the auxiliary marks above $J$. We sum over $U$ before averaging over ordered triples. QS4 handles $J=1$ separately. Let $R$ consist of the roots of $f_{J'}(t^2)$ for all conjugates $J'$ of $J$, together with their inverses. There are at most 24 conjugates since $J$ belongs to the quartic splitting field. Thus $|R|\le384$. This set contains $U^3$, avoids $0,1,-1$ since $J'\ne0$, and is closed under both conjugation and inversion. These two closure properties imply the required \texttt{inverseStable} condition.

\lh{The precise comparison}
At the revision \texttt{d8a83e95} of OpenAI's \emph{math} used in C.E, apply \texttt{Bridge.cyclic\_framed} with the hexagonal shape. Its frame constant is at most $3|R|/2\le576$. Apply \texttt{Bridge.Admissible.bound} with \texttt{Spectral.inequality} and $q=4$ separately to each of the 24 rows. The cubic lemma \texttt{ThueB12.sum24} has the stronger hypothesis $|R|\le16$ and is not used. The number of rows being summed for each $J$ is still 24. The general bound imposes no exclusion of a rational mark.

At $v\mid p$ use $\nu(p)=1$, $n_v=[K_v:\Q_p]/[K:\Q]$. Use the jets and slopes of C.E, with the flag chosen before quantifying over jets. The entries $w,c,\eta,g$ below are in valuation units, hence multiplied by $\log p$ for the comparison. For an integral basis of determinant one $\alpha,\beta$ take $s=\det(\alpha,y)/\det(y,\beta)$ with nonzero denominator. Require $\nu s\ge c$ and $\nu(\partial s)\ge\eta$ for every jet. The two gain rules are
\[
\begin{array}{@{}lcccc@{}}
\toprule
 & c&\eta&w&g\\
\midrule
\text{idle}&0&\eta\le0&0&\eta\\
\text{active}& r>0&2r/3&2\e^{-S_\alpha/2}\sqrt{\eta(2r-\eta)}&2(w-r)/3\\
\bottomrule
\end{array}
\]
Here $S_\alpha$ is the log norm of the primitive flag in the C.E metric. For active flags the numerator is nonzero. In \texttt{Credible.chosen} the gain formula requires no lower bound of 3 on $r$. In C.E that convenient cutoff ensures the derivative test via $r-1\ge2r/3$. We check the test separately below, in particular at $r=3/4$.

\lh{Summation}
Write $G_v=\sum_U g_{U,v}$. Taking $H_U=2\habs(U)+8$ is valid since the squared archimedean norm is $\sqrt3(1+|U|^2)$ and the finite matrix is integral. The Gauss norm and circle mean estimate in Q8 gives $\sum_U\habs(U)\le\habs(J)+\log2064$. Consequently
\[
 \sum_{p,v\mid p}n_vG_v\log p\le2\habs(J)+2\log2064+24(8+\Lambda),           \tag{SB}
\]
where $\Lambda=\log576+2\log4+2(\tfrac43\log4-\log3)-4.83\in(0,5.799)$.

\section{Local estimates at the tame primes}
Write $m=\nu(J)$, $m_+=\max(m,0)$ and $d_p=\nu_p(D)$. A charge $A_v$ means
\[
 G_v\ge E m_+-A_v,\qquad
 E=\tfrac23\left(\sqrt{32(3/4)^{1/4}}+\sqrt{32(1/12)^{1/4}}-6\right).
\]
As in C.E, for contacts at the six centres $\omega^6=1$ use the primitive flags in the directions $y(\omega)$. Three have price $\tfrac14\log(4/3)$ and three have price $\tfrac14\log12$. The six active gains at common depth $r$ add to $Er$. No such mark has zero cross since $J\ne0$.
For idle charts take the coordinate of lower valuation as pivot, first in a tie. At $p>3$ the unit $\zeta$ has integral jet by its separable reduction. Thus a quotient of integral affine functions of $z=U$ or $1/U$ with unit denominator has derivative depth at least $\min(0,\nu(\partial z))$, by the two jet rules modulo integers.

\lh{Jets}
By the derivation argument on algebraic integers in C.E, an integral slope in a field with local ramification index $e$ satisfies
\[
 \nu(\partial s)\ge-1+1/e-\nu_p(e),\qquad
 \nu(\partial s)\ge\nu s-1-\nu_p(e)\quad(s\ne0).
\]
Use the constituent field of the argument, keeping $n_v$ unchanged. For $p>3$ all necessary fields are tame. Indeed the two successive quartic splitting steps have degrees dividing 24 each, followed by roots of unity and sixth roots. If $m>0$, the simple branch at $V=1$ has $\nu(V-1)=m$. Its six lifts have primitive slope depth $m$ by the unit marking determinant.

\lh{Good reduction}
For $p>3$ with $d_p=0$, both $u,1-u$ are units over an unramified field. Each map has a cubed numerator up to a unit, and its difference from 1 has a squared numerator up to a unit. Thus $m$ is a nonnegative multiple of 3 and, if $m=0$, the depth at 1 is even. The Q6 lifting argument makes every chart unramified. Indeed the local orders over 0 are $1,3$ and over 1 are $2,2$. Scaling displacement from the centre by a uniformizer to the corresponding quotient depth leaves simple residual roots. All ensuing sixth roots are of units. Idle charts cost zero, and when $m>0$ the six contacts admit $r=m$ since $m-1\ge2m/3$. Thus $A_v=0$. Away from finitely many places all flags are idle with $\eta=0$, as required in (SB).

\lh{Repeated prime divisors}
If $p>3$ and $d_p\ge2$, use only idle charts for $m<3$, at cost at most one each. Otherwise take the six contacts with $r=m$ and the other 18 idle. In either case $A_v\le24+3E<32\le16d_p$.

\lh{Simple prime divisors, first twelve triples}
For $p>3$ and $d_p=1$, Q12 gives one pair at distance of valuation $1/2$ and all other differences of valuation zero. The twelve triples missing at least one member of the pair have $u,1-u$ units over a field of ramification index dividing 2. The same lifting proof works in this field's value group, with $m\in\tfrac32\Z_{\ge0}$. Idle charts cost at most $1/2$. For $m=0$ the charge is at most 12, and for $m\ge3$ it is at most 9. At $m=3/2$ the six derivative depths are at least $1/2$. Taking $r=3/4$ gives $A_v\le9+3E/4<12$.

\section{The remaining places and the global bound}
\lh{Simple prime divisors, other twelve triples}
Four triples approach each of $0,1,\infty$ to depth $1/2$. In that order the pole depths $q=-m$ are $(1,1,1)$ for $J_0$ and $(1/2,2,1/2)$ for $J_1$. The equation for $V$ has one root of valuation $q$ and three of valuation $-q/3$, by the Newton polygon. Use the idle charts with $z=U$ or $1/U$ integral. Six have $\nu z=q/6$ and eighteen have $\nu z=q/18$. Since $q\le2$, in either chart $\nu z\le1/3$.

The pivot after scaling is a unit since the marking determinant is a unit. The chart rule of C.E gives $\nu(\partial s)\ge\min(0,\nu(\partial z))\ge\nu z-1$, using tameness and $\nu z\le1$. Thus we may take
\[
 A_v=6(1-q/6)+18(1-q/18)=24-2q .
\]
Averaging over these twelve triples gives 22 for either map. The overall mean charge at a simple prime is therefore at most $(12+22)/2=17$. This calculation requires no choice of an inertia generator.

\lh{Wild primes}
At 2 and 3 a field containing a single slope has degree at most $24\cdot24\cdot2=1152$, by adjoining one $U$ and $\zeta$ to the quartic splitting field. We may use $\nu_p(e)\le11$. Each idle chart costs at most 12. If $m>31$, apply Hensel's lemma at the six centres to $f_J(U^6)$. At $\omega^6=1$ the value has depth $m+\nu(64)$. The derivative with respect to $U$ is $6\omega^5(8^3+64J)$ there. Since $m>31$, its depth is $10$ at $2$ and $1$ at $3$. The resulting six roots are distinct, with $\nu(U-\omega)\ge m-10$.
The primitive slope depth is at least $m-11$ by Q7. The determinant of $y(\omega),y(U)$ has depth $\nu(\zeta-\zeta^2)+\nu(U-\omega)$. The two row scales have depths at most $1/2$ each, and the first coordinate in the primitive flag basis is a unit since the second has positive depth. The derivative depth is at least $m-23\ge2(m-31)/3$. Take $r=m-31$ there and idle elsewhere. For $m\le31$ take all idle. Thus $A_v\le288+31E<363$.

\lh{Average}
If $J=1$, omit the fibre and assign zero gain. Its height and all $m$ vanish and the same nonnegative allowances apply. Put $\delta=E-2>.40233667$ and $d_1=\sum_{p>3,\ d_p=1}\log p$. Using $\sum_{p,v\mid p}n_vm_+\log p=\habs(J)-\habs_\infty(1/J)$ in (SB) gives
\[
 \delta\,\avg\habs(J)\le17d_1+16(d-d_1)+C_0,\quad
 C_0=363\log6+14E+2\log2064+24(8+\Lambda).
\]
At each place counted by $d_1$, exactly four triples have $\nu(u)=-1/2$. Hence
\[
 \avg\habs_\infty(u)\le
 \left(\frac{17}{6\delta}-\frac1{12}\right)d_1+
 \frac{16}{6\delta}(d-d_1)+\frac{C_0}{6\delta}+\frac{14}{6}.
\]
The coefficients are below $6.959$ and $6.628$, respectively, and the constant is below $430$. This proves (QS).

\lh{Scope of verification}
In Lean 4.34.1 we checked \texttt{ThueQuarticR1.sum24} and imported it in a separate file. Its only reported axioms were \texttt{propext}, \texttt{Classical.choice} and \texttt{Quot.sound}. The theorem sums the comparison for 24 rows under the stated hypotheses, with $|R|\le384$. The construction of $R$, admissibility of the flags, the height estimates and the two geometric arguments are proved in the text.

\section{Four real roots}
For $d\ge21000$, (QS) gives $\LL<28d$. As in Q15, write the three complementary determinant lengths in nonincreasing order as $\e^K,\e^{K-B},\e^{K-C}$, so $0\le B\le C$ and $C=l$ of QS1. We give the changes to Q15--Q22, ending at the volume contradiction. In particular no hypothesis on the smaller diameter from the opening of Q16 is carried forward.

\lh{Large deficit}
The degree and lattice estimates of Q15--Q16 use only $d$ and the deficit $C$. In Q17 for $6\le C\le24$, the two large coordinate ranges are now at most $56d$ each. The determinant and plane minor bounds are
\[
 6(56d)^2(2.01\e^{-6})<94d^2<.0180d^3,\qquad
 (56d)^2/(.047d^2)<67000.
\]
The first forces coplanarity, the second bounds the signed minors, since the Euclidean length of a difference is at most $56d$. Keep $M=10^6$. For $C>24$ the reference-point deviation sum in Q17 is at most $4\cdot28d$. With the same box width $d/15$, the number of boxes is at most $(840M+2)^2<(M+1)^3$. Thus the same relation of absolute coefficient sum at most $6M$ follows. Q18 excludes it with no change. Each side has at most three marks. In the second chart take $w^\prime=u/w$ and $v^\prime=w^\prime/u=1/w$.

\lh{Small deficit}
Now $C<6$. Suppose there are seven marks. As in Q19 define the distances $d_{ij}=\Delta_{ij}\exp(-g_i-g_j)$ and the size $x$ by $\max_{i<j}d_{ij}=\exp(K+x/2)$. A mark is deep if $x>7$ and shallow otherwise. At a deep mark the isolated root $i$ is the common endpoint of the three longest edges in this metric. Write $r_i(v)$ for the range of the three entries of $v$ off $i$. For a deep pair at $i$ let $R$ be the log vector $g$ of the larger mark minus that of the smaller. Put $U=R_h-R_i$ for any $h\ne i$ (Q20). Then $U\le56d$. Subtracting the smaller mark's log vector from that of a third mark gives $v$ with $|v_i|\le28d$. Three deep points at $i$ would span area below $d$ by $r_i(v)\le.0037$, contradicting noncollinearity and the plane minimum $.0478d^2$.

There is at most one shallow mark. Among at least six deep marks there are at least two pairs. For two distinct pairs Q20 gives $U_i+U_j\le2\LL$, so the shorter has $U\le28d$. If a third mark has size $x'\le20$, its range $r_i(v)$ is at most $2C+x'+.002\le32.002$. Its area with this shorter pair is at most
\[
 (\sqrt3\,28d/2+.01)\sqrt{2/3}\,32.002+.0031(2/\sqrt3)28d
   <650d<.0478d^2 .
\]
This first excludes a shallow mark. There are then three pairs and one singleton. Choosing two pairs disjoint from any specified mark proves that all seven sizes exceed 20.

\lh{Parity and volume}
Label the singleton $P_4$ and the pairs $(P_i,P_i')$ as in Q20, with sizes $x_i<y_i$ in each pair. In coordinates $Y=(g_4-g_j)_{j=1}^3$ put $R_i=Y(P_i')-Y(P_i)$, $U_i=(R_i)_i$ and $H_{ij}=Y(P_i)-Y(P_j)$. For $\{i,j,k\}=\{1,2,3\}$ put $p_k=|\det(R_i,R_j,H_{ij})|/V$ with $V$ the unit lattice covolume in these coordinates. Apply (1) of Q21 at $T=20$, with $b=2B$, $c=2C$. Each diagonal $U_i$ exceeds $7000$. Each off-diagonal entry and each transverse error in $H_{ij}$ has modulus at most $\epsilon=2.01\e^{-20}$ by the long-edge ratios of Q21. Thus the pair vectors are independent. In the two pivot rows, $|(H_{ij})_a|\le x_a+12+.012<U_a/2$. After row scaling the elimination multipliers are bounded by $.5/(1-\epsilon/7000)<.502$. This bounds the transverse error after elimination by $(1+2\cdot.502)\epsilon$, with relative pivot determinant error at most $(\epsilon/7000)^2$. For each pair of indices $U_iU_j\le(28d)^2$. Both $p_2,p_3$ are positive since $b\ge\e^{-c}>\e^{-12}$ and the error is below $3\cdot10^{-8}$. By the sign character of Q21 at least one of them is even. Consequently
\[
 V\le(28d)^2\left(3\cdot10^{-8}+
  \max\{\min(b,c/2),b/2\}\right)<.48122(28d)^2 .
\]
Indeed $\e^{-b}+\e^{-c}=1$ and $b\le c$, so the first minimum is at most $\log((1+\sqrt5)/2)$, and $b/2\le(\log2)/2$. But $V>.0183d^3$ by Q16, impossible since $.48122\cdot28^2/.0183<20617$.

\section{Two real roots}
Take $d\ge3500$, $L=28.4d$. By (QS), $\Xi\le3L$. Number the real roots $1,2$ and the conjugate pair $3,4$. Put $a=\log(\Delta_{13}/\Delta_{12})$, $X=g_3-g_1-a$, $Y=g_3-g_2-a$ and $t=X-Y=g_2-g_1$ as in QM9--QM10. By Q14, $|g_i-g_j|\le L$ at each mark, so $|t|\le L$. The two tails are $t\ge16$ and $t\le-16$, with $u=|t|$. The center is $|t|<16$. Since $a$ is fixed, each coordinate has range at most $2L$. We use QM10--QM16 with these replacements for (16). Here $D_*=d-12\log2$ is local to the mixed proof. The case is called short diagonal if the log lattice of QM11 contains a vector $(w,w)$ with $0<4|w|<D_*$, and ordinary otherwise. The rank-two area bounds are $V_s=D_*^2/18$ and $V_o=5D_*^2/72$, respectively. In the short diagonal case $\rho$ denotes the least positive value of $x-y$ on that rank-two lattice in the coordinates of QM11.

\lh{Relations and tails}
The weakest comparisons occur at $d=3500$. We have
\[
 \frac{V_o}{L+1}>8.51,\quad \frac{V_s}{L+1}>6.81,\quad
 \frac{(L+1)^2}{V_o}<11700,\quad
 \frac{16L^2}{V_s}<234000.
\]
Twice the area of a triangle in this rectangle is at most $4L^2$. Thus each of the four signed affine minors in a lattice basis has modulus at most $4L^2/V_s$. Their absolute values sum to at most $16L^2/V_s<234000$, so we may keep the bound $250000$. In the collinear alternative of QM12 the coefficient bound $9(2L)/D_*<600$ suffices. For a nearly axial collinear triple use $90$ instead of $80$, since $3.08(L+16)/D_*<88$. The determinant and angle estimates of QM13 still exclude three marks on one tail.

If four marks lie on the tails, there are two on each. Use the angle variable $\Omega=(Z-\lambda)/(Z-\bar\lambda)$ of QM10, where $Z=r_2(P)/r_1(P)$ and $r_3=\e^a(r_2-\lambda r_1)$ with the phase choices of that section. The reference angle is $\arg(\lambda^2)\in(0,\pi]$. In the ordinary case the absolute net coefficient $m$ of QM13 is at most $11700$. If $a\ge3.80$, the reference angle multiplied by $m$ is between $E$ and $11700(1.001)\e^{-7.60}<5.87$, where now $E=\e^{-2a}$ as in QM10. The angle error is below $.029E$, a contradiction. In the short diagonal case QM14 gives $1\le h\le90$, $|j|\le180$ by $\rho\ge D_*/3$. Here $a\ge1.50$ would give upper bound $90(1.001)\e^{-3}<4.49$, with error below $.001E$. Thus $a<3.80$ or $a<1.50$, respectively.

\lh{Centers}
The two-center exclusion of QM14--QM15 is unchanged. It uses the same $250000$ and rules out four marks on the tails at $a>101$. With five marks there must therefore be exactly one center $C$ and two pairs. By (17), $X_C,Y_C>-8.294$ in the ordinary case and both exceed $-3.694$ in the short diagonal case. By (21) all tails have $u>410$.

If $X_C\ge4$, then $|Y_C|\le1/(\e^4-2)$. The positive pair with $C$ has determinant at most $(L+1)(|Y_C|+.001)<V_s$, so the triple is collinear. Its slope meets the $.02$ test. The absolute weighted angle sum about 1 is below $3.4$ since $|\Omega_C-1|\le2\e^{-4}$ and the coefficients are bounded by 90. It must vanish, yet the center term dominates since $X_C<16.001$ and the tails exceed 410. Likewise $Y_C<4$.

Now \emph{both} pair-center determinants vanish, since their bounds divided by $L+1$ are at most $8.295$ or $4.001$ respectively, below the corresponding area ratios. Thus the nonzero determinant case of QM17--QM21 never arises here. For the use of QM16, its old bound of 8 on the center coordinates is unnecessary. On the positive pair the slope is at most $3\e^{-16}/(u'-u)<.02$, and on the negative pair interchange $X,Y$. A collinear center lies on this same line, with distinct $t$ by $|t_C|<16$. Each triple has $t$-range at most $L+16$. Hence the coefficient bound 90 applies to both. The collinear contradiction of QM16 follows. Indeed $|\log|z_i||\le360\eta$ and $\big||z_i|^2-1\big|\le1000\eta$. Its first-order error $10^{11}\eta^2$ still suffices with coefficients 90, while some $|w_i|\ge\eta/180$ contradicts $|w_i|\le10^{13}\eta^2$. To see the error margin explicitly, $|z_i-\omega_i|\le10^4\eta$ and $|z_i|\le2$ in QM16. In the expansion of the three logarithms after division by $b_i+c_i$, the quadratic error is bounded by $2(10^8+180)\eta^2$. Replacing $\omega_i$ by $z_i$ in the linear term costs at most $180\cdot10^4\eta^2$. Both fit the stated allowance. This proves the second line.
\clearpage\setcounter{section}{0}\renewcommand{\thesection}{Q\arabic{section}}
\phantomsection\addcontentsline{toc}{part}{Q / Quartic geometry and the conditional refinement}{\Large\bfseries Q\quad Quartic geometry and the conditional refinement\par}\medskip\hrule\medskip

\section{Collection bounds and the conditional corollary}

Let $F$ be an irreducible integral binary quartic, $d=\log|D|$. Count directions with $|F(P)|=1$ modulo simultaneous negation. Write $[P,Q]=\det(P,Q)$. For the collection being counted let $\mathcal L$ be the maximum of $|\log|L_i(P)/L_i(Q)||$ over its pairs and all embeddings in the monic chart of Q2. The following bounds are elementary implications, with the indicated finite calculations.
\[
\begin{array}{crll}
\text{Real roots}&\text{Maximum}&\text{Range}&\text{Sufficient hypothesis}\\\hline
4&6&d\ge7400&\mathcal L\le22.5d\\
2&4&d\ge2600&\mathcal L\le22.82d\\
2&4&d\ge1000&\mathcal L\le16.7d\ \text{or (16) of QM9}
\end{array}
\]
These are implications for the specified collection. Q15--Q35 treat four real roots. Q36 and QM1--QM27 treat two. The first line needs no enumeration when $d\ge13241$, and the second needs none throughout its range.

\lh{Conditional corollary}
Assume Input S of Q3. For $d\ge7400$ there are at most six directions in the four-real case. For $d\ge1000$ there are at most four in the mixed case.

Indeed, Q10--Q14 give the first diameter bound for all marks and give the individual column estimate (16) of QM9 in the mixed case. For the latter conclusion we use (16) directly. The smaller diameter $16.7d$ is an alternative sufficient condition. Without enumeration the same input gives six directions for $d\ge13241$ and four in mixed signature for $d\ge2600$.

The mixed example in F1 gives four positive representations. For $t\ge2$ the form $X^4-t^2X^2Y^2+Y^4$ has discriminant $16(t^4-4)^2$ and the columns $(1,0),(0,1),(\pm t,1),(1,\pm t)$. There is no rational root. A monic quadratic factorization over $\Z$ would force opposite linear coefficients and equal constants $\pm1$, hence $t^2\pm2$ a square. This is impossible.
\start{The marked configuration}
All heights below are absolute and logarithmic.

For a scalar $z$ in a number field of degree $n$, use
\[
 \habs(z)=\habs_\infty(z)+\sum_{p,v\mid p} n_v\max(0,-\nu_v(z))\log p,\qquad
 \habs_\infty(z)=n^{-1}\sum_{\tau}\log^+|\tau z|.
\]
The sum over embeddings counts complex conjugates separately, $\nu_v(p)=1$ and $n_v$ is local degree divided by $n$. This normalization is invariant under extension.

A solution is primitive. If there is none the claim is immediate. Complete one solution to a unimodular matrix and change the overall sign if necessary. In the new coordinates $F=\prod_{i=1}^4 L_i$ with $L_i=X-\alpha_iY$, for algebraic integers $\alpha_i$. At every solution $P$, $L_i(P)$ is a unit because its norm is $\pm1$. We always use all 24 ordered triples of distinct indices, with repetitions of values retained. Put
\[
 u=u_{ijk}(P)=\frac{(\alpha_j-\alpha_k)L_i(P)}
                       {(\alpha_i-\alpha_k)L_j(P)} .
\]
For a unimodular partner $Q$ of $P$ set $\beta_i=-L_i(Q)/L_i(P)$. Subtraction gives
\[
 \beta_i-\beta_k=\frac{\det(P,Q)(\alpha_i-\alpha_k)}{L_i(P)L_k(P)},
 \qquad
 u=\frac{\beta_j-\beta_k}{\beta_i-\beta_k},\qquad
 1-u=\frac{\beta_i-\beta_j}{\beta_i-\beta_k}.
\]
In particular the six ratios for one unordered triple are its anharmonic transforms. The four $\beta_i$ are distinct algebraic integers, with the same signature and the same difference valuations as the original roots. The discriminant is unchanged. At $p\nmid D$ the splitting field is unramified and $u,1-u$ are units. At all places permutation by embeddings preserves the full list.

\lh{The fibre and its marks.} We call each projective point $M_U$ below an auxiliary mark. Rationality of a mark in the comparison refers to $M_U\in\mathbb P^1(\Q)$.
For $J\ne0,1$ use
\[
 f(V)=-\frac{(V-1)(9V-1)^3}{64V},\qquad
 f(U^6)=J,\qquad M_U=[1-U:\zeta-\zeta^2 U],
\]
where $\zeta$ is a primitive cube root of unity. With $C=27V^2-18V-1$,
\[
 64V(f-1)=-C^2,\qquad -64V^2 f'=(9V-1)^2 C .
\]
The fibre therefore consists of 24 distinct nonzero finite $U$. Its homogeneous marking matrix has determinant of modulus $\sqrt3$ at infinity and valuation $\nu(3)/2$ at finite places. For a rational mark $[a:b]$ the inverse formula is
\[
 U=(b-a\zeta)/(b-a\zeta^2)\in\Q(\zeta),\qquad |U|=1.
\]
Neither a coordinate zero nor the point at infinity causes an exception to this formula.\par

\start{Input S for the conditional refinement}
In this section $\partial$ ranges over the jets of C.E. At each place fix the flag, chart and cuts $c,b'$ before quantifying over jets. These cuts are lower bounds for $\nu(s)$ and $\nu(\partial s)$, respectively, and must hold on the same slope for every jet. The following two-level comparison is an additional hypothesis for the conditional corollary. It is not used in Part QS.

Let $E$ be a common finite Galois field containing the data, $n_v=[E_v:\Q_p]/[E:\Q]$, $\nu(p)=1$. Use finite sup norms and the Hermitian norm at infinity of Gram matrix $\left(\begin{smallmatrix}2&1\\1&2\end{smallmatrix}\right)/\sqrt3$ for $h_L$. Write $\habs$ for ordinary height. At each finite place use a primitive rational row extended to a basis of determinant $\pm1$, and its integral chart $s$. For each nonrational auxiliary mark $M=M_U$ of Q2 assume the following comparison separately
\[
 \sum_{p,v\mid p} n_v L_v\log p\le R h_L(M),\quad
 L_v=\int_1^5 I_{a(z)}(wz)\frac{\dd z}{z^2}-wS .
\]
Here $a=1$ raised to 2 on $[3/2,5/2)$ and $[7/2,9/2)$, $R=\int a\,\dd z/z^2=356/315$,
$B_0=\int_{a=2}\dd z/z^2=104/315$. For a flag $\alpha$ with complementary row $\beta$, the chart is $x=\lambda(\alpha+s\beta)$ and $S=h_L([\alpha])$. A weight $w=w_v\ge0$ is fixed across slots at the given place, zero outside finitely many places. With $0\le c\le\nu(s)$ and $b'\le\min(c,\nu(\partial s))$ use
\[
 I_1(x)=\min(x/2,c-x/2),\quad I_2(x)=\min(x,b',2c-x).
\]
For the individual chart let $e$ be the ramification index of $\Q(s)$ at the induced place. By \eqref{cubic:sbdiff} in C.E the following two estimates hold for every such jet,
\[
 \nu(\partial s)\ge-(1-1/e+\vp(e)),\qquad
 \nu(\partial s)\ge\nu(s)-1-\vp(e)\quad(s\ne0).
\]
At an inactive place choose as flag the row corresponding to a unit coordinate after primitive scaling. At $w=c=0$, $b'=-b_*\le0$ gives $L_v=-B_0 b_*$. For positive tests take $b'=2c/3$, $w=k_i c$. The six centres in order $1,\zeta,\zeta^2,-1,-\zeta,-\zeta^2$ give
\[
 \begin{array}{c|ccc|cc}
 i&\multicolumn{3}{c|}{\text{primitive rows}}&S_i&k_i\\ \hline
 0&(0,1)&(1,-1)&(1,0)&\log(4/3)/4&4/11\\
 1&(2,-1)&(1,1)&(1,-2)&\log(12)/4&10/33
 \end{array}
\]
By homogeneity take $c=3$, $w=3k_i$. The cuts are $1,3/2,2/w,5/2,3/w,7/2,4/w,9/2,5$. In order, the minima in $x=wz$ are $x/2,x,2,x/2,3-x/2,2,6-x,3-x/2$. On $[u,v]$ the affine piece $ax+b$ contributes $aw\log(v/u)+b(1/u-1/v)$. Adding gives
\[
 g_i=L_v/w=3-\frac{247}{105w}+\tfrac12\log\frac{1024}{525w^6}-S_i .
\]
Thus six equal depths $c$ give $cE_*$, with $E_*=3(k_0g_0+k_1g_1)$. In particular
\[
 1.295273727398445<E_*<1.295273727398446,\qquad
 .16511499<\Delta=E_*-R<.166 .
\]\par

\start{A first map with four real roots}
The inverse estimate also works over complex fields.

Set $t=u$ and $J=J_0(t)$, where
\[
 J_0(t)=\frac{4(t^2-t+1)^3}{27t^2(1-t)^2},\qquad
 4(t^2-t+1)^3-27t^2(1-t)^2=(t+1)^2(2t-1)^2(t-2)^2 .
\]
All the conjugates of $t$ are real since the splitting field is totally real, and they avoid $0,1$. Thus $J\ge1$ in each embedding. At equality $t$ is $-1,1/2$ or $2$, so $\habs(t)\le\log2$. No spectral estimate is needed at equality.

\lh{The rational-mark test passes.}
If $M_U$ is rational, $V=U^6$ is in $\Q(\sqrt{-3})$ and $\overline V=1/V$. Since $J$ is real, subtraction gives
\[
 0=f(V)-f(1/V)=
 -\frac{(V-1)(V+1)(27V^2-46V+27)(27V^2+10V+27)}{64V^3}.
\]
Both quadratic discriminants, $-800$ and $-2816$, are nonsquares in $\Q(\sqrt{-3})$. Indeed a negative rational number that is a square in this field has the form $-3a^2$, $a\in\Q$, and neither positive integer has odd 3-adic valuation. The same reasoning excludes $-1=(U^3)^2$. The only remaining option $V=1$ gives $J=0$. This also closes the apparent $125/4$ case in a test that stops after $V=\pm1$. Thus all 24 comparison points meet the nonrationality hypothesis with $t=u$, even before the small-height bypass.

\lh{The coefficient $1/6$ is correct.}
Use the degree-six pair $4(X^2-XY+Y^2)^3,\ 27X^2Y^2(X-Y)^2$. Normalize the local sup norm of $(X,Y)$ to one. At a finite place, vanishing of $XY(X-Y)$ modulo the maximal ideal makes $X^2-XY+Y^2$ a unit. The total loss is at most $\log108$.

At infinity interchange the coordinates if necessary and set $Y=1$, $|X|\le1$. If both $|X|$ and $|X-1|$ are at least $1/4$, the second coordinate has modulus at least $27/256>1/10$. In either remaining disk the quadratic has modulus at least $1-1/4-1/16$. The first coordinate then suffices. Homogeneity and summation prove
\[
 6\habs(t)\le\habs(J_0(t))+\log1080 .
\]\par

\start{An alternative map with two real roots}
The auxiliary cover here and the corresponding mixed estimates in Q6--Q8 give an alternative argument. The direct construction of Q10--Q14 used in Q1 and the proof in Part QS do not need this cover.
The disk argument must work at every conjugate of the selected parameter.

\lh{Choice of polynomial.}
Here $t$ is a preimage of $u$ under a polynomial $G$ chosen below. Thus $G(t)=u$ and $J=J_0(t)$ with $J_0$ as in Q4. To form $G$ apply $z^{17}$, then $(2z-1)^2$, then zero, one or two maps chosen from $z^2,(z-1)^2$. For $\omega=\exp(i\pi/3)$ and its conjugate the first power interchanges them, and the next map gives $-3$. In the following order the actual degrees and coefficient lengths are
\[
 \begin{array}{c|rrrrrrr}
 G(\omega)&-3&9&16&81&64&256&225\\\hline
 \deg G&34&68&68&136&136&136&136\\
 \|G\|_1&9&81&64&6561&6400&4096&4161 .
 \end{array}
\]
Take the seven open disks of radius $1/4$ about the listed values of $G(\omega)$. The six ratios from one unordered triple of root indices lie in the orbit $z,1-z,1/z,1/(1-z),z/(z-1),(z-1)/z$. If one lies in the open disk of radius $1/4$ at $-3$, label it $z$. Every value then has modulus below 5. In a positive disk, $\Re z>8.75$, whence $\Re(1-z)<-7$ and the four fractional values have modulus below 2. No orbit meets two disks. The four triangles cover every conjugate by Q2. Select a missed disk and the corresponding $G$.

\lh{Degree.}
After undoing the quadratic maps, let $w=t^{17}\ne0$. Suppose every choice of $t$ has degree at most 12. Since $\Q(w)\subset\Q(t)$, the norm $a$ of one root down to $\Q(w)$ satisfies $a^{17}=w^k$, $1\le k\le12$. Write $bk+17c=1$. Then $a^bw^c$ is a seventeenth root in $\Q(w)$. For any other root the field it generates contains $\Q(w)$ and hence the ratio to this root, a primitive seventeenth root of unity of degree 16. This contradicts the assumption. Choose $[\Q(t):\Q]>12$. Since $J_0(t)\in\Q(t)$ and $[\Q(t):\Q(J_0(t))]\le6$, this gives $[\Q(J_0(t)):\Q]>2$, excluding both branch values and all rational marks.

\lh{Archimedean bound.}
Take $N=136$. For $|t|\ge4$, $|t^2-t+1|\ge11|t|^2/16$ and $|1-t|\le5|t|/4$, so $|J|>1/10$. Otherwise $|t^2-t+1|^3\le43200|J|$. Some $\eta=\omega,\bar\omega$ therefore has $|t-\eta|\le(43200|J|)^{1/6}$. On $|t|\le4$ one has $|G'|\le N4^N9^7<\e^{4N}$. Thus $|J|<\e^{-30N}$ forces $|u-G(\eta)|<43200^{1/6}\e^{-N}<1/4$, a contradiction. This applies to every embedding separately since $G$ has integral coefficients and the missed disk was chosen from the entire list of ratios. At equality the claimed loss bound already holds. Finally $\habs(u)\le N(\habs(t)+\log9)$ by the same length bound.\par

\start{Good primes and the other tame primes}
Here $m=\nu(J)$ and $m_+=\max(m,0)$.

Write $P_0=6$ in the real case and $102$ in the mixed case. Fix one place above $p$. Let $L_v^{\rm tot}$ denote the sum of the 24 chosen local terms of Q3 for this one $J$. A charge $C$ means $L_v^{\rm tot}\ge m_+ E_*-C$.

\lh{Good primes $p\nmid P_0 D$.}
In the mixed case all inverse steps for $G$ preserve unramifiedness. Each polynomial is integral with unit leading coefficient and takes $\{0,1\}$ into $\{0,1\}$. Hence an inverse point is integral and avoids both residues whenever its image does. All square roots are of units at an odd prime, and the seventeenth root is of a unit away from 17. These lift after unramified extension. In either signature $t,1-t$ are units over an unramified field.

It follows that $m$ is a nonnegative multiple of 3 and, when $m=0$, $\nu(J-1)$ is even. The polynomial in $V$ has unit leading and constant coefficients here. Its fibre is separable away from $0,1$. Over 0 the two centres $1,1/9$ have multiplicities 1 and 3. Over 1 the two roots of $C$ on Q2 are distinct units, each of multiplicity 2, since its discriminant is 432.

Locally $J-J_c=X^a$ times a unit, for $X$ displacement from the centre and $a=1,2,3$ as appropriate. Divide $X$ by $p^{\nu(J-J_c)/a}$ and the equation by $p^{\nu(J-J_c)}$. The residual roots are simple after residue extension since $p\nmid a$. This accounts for all sheets. Sixth roots of the resulting units are again unramified. In particular every zero-weight charge is zero. For $m>0$ the six simple contacts over $V=1$ have primitive depth $m$ since the marking determinant is a unit. Their derivative depth is at least $m-1\ge2m/3$. Take $c=m$. The good-prime charge is zero.

\lh{Primes $p\mid D$, $p\nmid P_0$.}
The initial quartic splitting degree and the relative splitting degree of the quartic in $V$ divide 24. For the intervening equations, after unramified extension the needed roots of unity are present, so only factors of $2,3$ and, on the mixed route, 17 enter the ramification index. All are prime to $p$. In this argument a tower of intermediate fields suffices. The index for a chart divides the index of a containing local field because indices multiply in towers. Each inactive chart costs at most $B_0$. When $m>1$ the same six simple branches have primitive depth $m$ and derivative depth at least $m-1$. Take $c=m-1$. When $m\le1$ use zero weights. These choices work for fractional $m$ as well. The charge is at most $24B_0+E_*<9.23$.\par

\start{Large valuations at 2, 3 and 17}
The index belongs to one chart. No bound on the index of the common Galois field enters.

Use $N=1,L=11$ in the real case and $N=136,L=18$ in the mixed case. For $p\mid P_0$ the field of a single chart is contained in $\Q(t,U,\zeta)$, of degree at most
\[
 24N\cdot24\cdot2=
 \begin{cases}
 1\,152<2^{11}&\text{real},\\
 156\,672<2^{18}&\text{mixed}.
 \end{cases}
\]
Indeed $\Q(t)$ is obtained over the triple using an equation of degree at most $N$, and adjoining one $U$ costs at most 24. Rational flag changes introduce no field extension. Local degrees and indices for the constituent field are bounded by this global degree. Hence $\vp(e)\le L$ suffices. The zero-weight cost per chart is at most $(1+L)B_0$. At 17 on the real route the usual good or tame argument applies.

\lh{The Hensel calculation.}
For $m\ge L+20$ use
\[
 P(X)=(X^6-1)(9X^6-1)^3+64JX^6 .
\]
At each $\eta^6=1$ the value has depth $m+\nu(64)$ and $P'(\eta)=6\eta^5(8^3+64J)$ has valuation $\nu(6\cdot8^3)\le10$. Thus the value depth strictly exceeds twice the derivative depth. Each of the six roots lifted this way has $\nu(U-\eta)\ge m-10$. They are distinct because two sixth roots of unity differ at depth at most one.

\lh{The actual primitive chart.}
Let $x(U)=(1-U,\zeta-\zeta^2 U)$. The minimum valuation of the two coordinates of either row $x(U),x(\eta)$ is between 0 and $\nu(3)/2$ by applying the adjugate to recover a multiple of a unit. Their determinant is $(\zeta-\zeta^2)(U-\eta)$. Dividing by both row scales therefore leaves primitive determinant depth at least $m-11$. In the unimodular basis starting with the indicated rational flag the first coordinate is now a unit. The quotient $s$ has that same depth bound.

Apply the logarithmic rule to this quotient itself. It gives
\[
 \nu(\partial s)\ge m-12-L\ge 2(m-L-20)/3.
\]
Use $c=m-L-20$ if positive. At equality or below threshold use zero weights. In all cases the charge is bounded by $24(1+L)B_0+(L+20)E_*$, below 136 and 201 respectively.\par

\start{Global summation}

\lh{Mark heights.}
The polynomial for $U$ is
\[
 729U^{24}-972U^{18}+270U^{12}+(64J-28)U^6+1 .
\]
At a finite place its coefficient sup norm is at most $\max(1,|J|_v)$ and at infinity its length is at most $2064\max(1,|J|)$. Multiplicativity of the Gauss norm at finite places and the circle mean of the logarithm at infinity bound the sum of the root heights by $\habs(J)+\log2064$. The leading coefficient cancels by the product formula. The marking matrix is integral at finite places. At infinity its two coefficient rows are Hermitian orthogonal with squared norm $\sqrt3$ in the metric of Q3. Thus the norm of $x(U)$ is $3^{1/4}(1+|U|^2)^{1/2}\le4\max(1,|U|)$. This gives
\[
 \sum_U h_L(M_U)\le \habs(J)+\log2064+24\log4<\habs(J)+42 .
\]

\lh{Adding local charges.}
The positive valuations of $J$, summed with $n_v\log p$, are at least $\habs(J)-H$ by the height of $1/J$, for $H=0$ or $4080$. Since $\sum_{v\mid p}n_v=1$, summing Input S and Q6--Q7 gives
\[
 \Delta\habs(J)\le9.23d+A\log P_0+1.30 H+42R,\qquad
 (A,P_0)=(136,6)\ \text{or}\ (201,102).
\]
The weights have finite support. Summing the 24 separate comparisons costs $R$ times the \emph{sum} of the mark heights above. Neither irreducibility of the fibre nor a joint comparison on the marks is used.

\lh{Diameter.}
Put $v_i=\log|L_i(P)/L_i(Q)|$. If $\habs(u)\le C_0d$ uniformly, the sum of the 24 heights of $u(P)/u(Q)$ is at most $48C_0d$. At infinity all embeddings permute the list, so the infinite contribution is $2\sum_{i<j}|v_i-v_j|$. Since $\sum v_i=0$, each $4|v_i|\le24C_0d$. Thus $\mathcal L\le6C_0d$.

\section{A restriction on the comparison}
If $\habs(J)<54$, Q4 gives $\habs(t)<10.164120$ and in the mixed case $\habs(u)<1681.143<1700$, which can be used separately from Q8. For the direct maps below $6\habs(u)<68$. These small-height alternatives need no spectral input. Otherwise each individual mark has
\[
 h=h_L(M_U)\ge\habs(U)-\tfrac14\log3
 \ge (54-\log2064)/24-\tfrac14\log3>1.65733 .
\]
Indeed the archimedean conversion adds at least $\log3/4$ and the integral adjugate loses at most $\log3/2$ at finite places. The forward pair for $J$ has length at most 2064. This proof does not require $J$ to be rational.

Let $W_\alpha$ be $\sum n_v w_v\log p$ on a single primitive flag $\alpha$ of type $i$. Since the contact depth is bounded by the primitive determinant depth and $w_v=k_i c_v$, the product formula applied to $\det(\alpha,x(U))\ne0$ gives
\[
 W_\alpha\le k_i(h+S_i).
\]
In detail, subtract the local minimum row valuation from the finite determinant valuation. The sum equals $h+S_i$ plus the average log of the normalized archimedean determinant, which is nonpositive since the Gram determinant is one.

Let $W_i$ be the total for type $i$ and $W=W_0+W_1$. The \emph{chosen lower tests} on Q3 give $T_M=\sum n_v L_v\log p\le.412W+.433W_0$ and $W_0\le(12/11)(h+.072)$. These upper bounds use $b'=2c/3$ even if the derivative is better. If the elementary estimate does not already give $T_M\le Rh$, even the weaker threshold $Rh-.24313213$ implies
\[
 R+W>R+\frac{Rh-.24313213-.433(12/11)(h+.072)}{.412}
 >1.596h+.457.
\]
For $h\ge1.613$, $W>1.90$. Each of $k_0(h+.072)$, $k_1(h+.622)$ and $R/2$ is below $.23(1.596h+.457)$ by checking slopes and the left endpoint. In the convention where the conjugates share total mass $R$ equally, a nonrational mark has at least two conjugates, none equal to a rational flag, so each receives at most $R/2$. This gives a 23 percent restriction on individual lines.

\start{Two maps remove the preliminary cover}
Keep $t=u$ in both signatures. The choice is made once for each column.

In addition to $J_0$ on Q4 use
\[
 J_1(u)=\frac{(u^2+14u+1)^3}{108u(1-u)^4}.
\]
Both degree-six maps are invariant under $u\mapsto1/u$. The key second identity is
\[
 (u^2+14u+1)^3-108u(1-u)^4=(u+1)^2(u^2-34u+1)^2.
\]
At $p\nmid6D$ both maps therefore meet all the divisibility and unramifiedness requirements of Q6. For four real roots take $J_0$. For two real roots the next selection proves $|J|\ge10^{-6}$ at every embedding.

\lh{First choice.}
Let $\gamma=-7+4\sqrt3\in(-.072,-.071)$. If all 24 ordered ratios have distance at least $.01$ from $\gamma$, take $J_1$ for all of them. By reciprocity, at any embedding we may assume $|u|\le1$. The distance to the other root $-7-4\sqrt3$ exceeds 12. The numerator then has modulus at least $.12^3$, and the denominator at most $108\cdot16$. This gives $|J_1|\ge10^{-6}$.

\lh{Second choice.}
Suppose a ratio lies within $.01$ of $\gamma$. After a similarity, this triangle has vertices $0,1,u$ with
\[
 .061<|u|<.082,\qquad |1-u|>1.061,\qquad |\Im u|<.01.
\]
The three side lengths are distinct. In the mixed configuration $\beta_1,\ldots,\beta_4$ of Q2, a triangle with both complex conjugates is isosceles. Our triangle therefore contains both real points and just one complex point $c$. Each angle has sine below $.01/.061<1/6$, by twice the area divided by the adjacent side product. The conjugate triangle has the same properties.

The two remaining triangles have vertices $x,c,\bar c$ with $x$ one of the real points. Their base-to-arm ratio is $2|\Im c|/|c-x|<1/3$, twice the sine just bounded. Thus every triangle has shortest-to-longest ratio below $1/3$. A ratio within $1/4$ of either primitive sixth root would instead give at least $3/5$. Take $J_0$. With $|u|\le1$ by reciprocity, both factors of $u^2-u+1$ have modulus at least $1/4$. Hence $|J_0|\ge1/(27\cdot4^6)>10^{-6}$.\par

\start{The direct height comparison and exceptions}
Both maps cost less than 14 in the inverse comparison and at most 14 at infinity.

For $J_1$ use the homogeneous pair
\[
 (X^2+14XY+Y^2)^3,\qquad 108XY(X-Y)^4 .
\]
At finite places normalize $\max(|X|,|Y|)=1$. If only one coordinate is a unit the quadratic is a unit. Otherwise put $v=\nu(X-Y)$. The denominator has valuation $\nu(108)+4v$. Away from 2, the quadratic is a unit if $v>0$ by $(X-Y)^2+16XY$ and the denominator suffices if $v=0$. At 2 the denominator has valuation at most 10 if $v\le2$. For $v>2$ the quadratic has valuation exactly 4. Thus the finite loss is at most $12\log2+3\log3$.

At infinity set $Y=1$, $|X|\le1$ by symmetry. For $|X|<1/32$ the quadratic has modulus above $1/2$ by direct subtraction. For $|1-X|<1/2$ use $16X+(X-1)^2$. Otherwise the second coordinate has modulus at least $108/(32\cdot16)>1/8$. With Q4 and Q10 this proves for either choice
\[
 6\habs(u)\le\habs(J)+14,\qquad
 \habs_\infty(1/J)\le14 .
\]

\lh{A rational mark causes no loss of coverage.}
If even one mark is rational, every embedding of its $U$ has modulus one, hence $|J|\le2000/64<32$ at every embedding. Write $u=X/Y$ with $X=\beta_j-\beta_k$, $Y=\beta_i-\beta_k$. These are integral representatives. The valuation of the denominator of either homogeneous pair is at most
\[
 \nu(108)+4\big(\nu X+\nu Y+\nu(X-Y)\big)\le\nu(108)+2\vp(D).
\]
The numerator is integral, so $\habs(J)\le2d+\log3456<2d+9$. The case $J=1$ satisfies the same inequality and $J=0$ is already impossible. This bypass does not invoke Input S.

\lh{Direct route.}
For the other $J$, Q6--Q8 now use $N=1$, $P_0=6$, $A=136$, $H=14$ in both signatures. In particular the constant $L$ of Q7 can be taken to be 11. We refine the average charge next.

\start{A prime dividing the discriminant just once}
Assume $p>3$, $d_p=\vp(D)=1$ and use the direct maps of Q10.

Exactly one pair coalesces in reduction. Indeed the Sylvester determinant of the monic quartic and its derivative has valuation one. Its nullity modulo $p$ equals the degree of their gcd, by factoring out that gcd in the equation $Af+ Bf'=0$ with the Sylvester degree bounds. Nullity $r$ forces divisibility by $p^r$ by integral row reduction. Since $p>3$, there is one double root and two simple ones. After unramified extension the factors separate by Hensel. The difference of the double pair has valuation $1/2$ by the discriminant product. Its quadratic factor is ramified, and inertia interchanges just this pair. The same holds for the $\beta$ configuration.

\lh{Twelve triples omit at least one of the pair.}
Here $u,1-u$ are units in a field of index at most 2. The good-prime lifting proof applies over this field, with valuations in $\frac12\Z$. Indeed $m=\nu(J)\in\frac32\Z_{\ge0}$ and for $m=0$ the depth at 1 is twice a value in $\frac12\Z$. Individual chart indices divide 2. Each inactive chart costs at most $B_0/2$. At $m=0$ the charge is at most $12B_0$. For $m\ge3$ use $c=m$ on six contacts and pay at most $9B_0$ for the others. At $m=3/2$ the derivative depth is at least $1/2$. Choose $c=3/4$, so $2c/3=1/2$ and the charge is
\[
 9B_0+\tfrac34 E_*<3.947<12B_0 .
\]

\lh{Twelve triples contain both.}
Four approach each of $0,1,\infty$ to depth $1/2$. The pole depths $q=-\nu(J)$ in this order are $(1,1,1)$ for $J_0$ and $(1/2,2,1/2)$ for $J_1$. At $q=2$ the coalescing pair is $i,j$. Inertia sends $u$ to $1/u$, so $J_1$ is unramified. For $J_0$ all three transpositions preserve the value, by invariance under $u\mapsto1/u$ and $u\mapsto1-u$. This point matters since the indices below are then odd. Explicitly, the three cases are
\[
\begin{array}{c|c|cc}
 q&\text{base index divides}& e_1& e_3\\\hline
 1/2&2&12&36\\
 1&2&6&18\\
 2&1&3&9
\end{array}
\]

At $V=0,\infty$ write $1/J=Z^r A(Z)$, with $Z=V,1/V$, $r=1,3$ respectively and $A(0)$ a unit. For each $r$ put $e_r=6r/q$. This is an integer prime to $p$. Over an unramified base enlarged as needed, adjoining $p^{1/e_r}$ contains the field of $J$ because $e_r$ is even whenever that field may be ramified. Indeed an odd-residue-characteristic ramified quadratic becomes the square-root extension of $p$ after adjoining square roots of units. Set $Z=p^{q/r}Y$. The scaled equation on units has $r$ simple residue roots. Their unit sixth roots lift after unramified extension too, and $p^{q/(6r)}$ is available. Thus each of $6r$ charts has index dividing $e_r$. All have zero weight. Their total charge is at most
\[
 \big[6(1-q/6)+18(1-q/18)\big]B_0=(24-2q)B_0 .
\]\par

\start{Averaging all 24 ordered triples}
Keep distinct the 24 ordered triples for $P$ and the 24 marks for each one of them.

Let $d_p=\vp(D)$ and $d_1=\sum_{p>3,\ d_p=1}\log p$. Write an overbar for the arithmetic mean over the 24 ordered triples of a fixed $P$. The same choice of map is used for all of them. At each place over a prime counted by $d_1$, the mean pole depth on the twelve pole triples is one for either map. Q12 gives the mean charge
\[
 \tfrac12(12B_0)+\tfrac12(22B_0)=17B_0 .
\]
Here and below an upper bound on a charge is enough. At $p>3$ with $d_p\ge2$ use $9.23<5d_p$. At 2 and 3 retain the constant $136\log6$ and allow another $5d_p\log p$ at each.

\lh{Uniformity at exceptional triples.}
First assign these allowances to each triple separately at each place. The non-pole allowance for $d_p=1$ is $12B_0$, and the pole allowance is $(24-2q)B_0\ge20B_0$. For a rational mark or $J=1$, Q11 gives $\Delta\habs(J)<.166(2d+9)$. The contribution proportional to $d$ fits termwise in the above allowances. The constant is covered by $42R$. The same conclusion follows for $\habs(J)<54$ from $\Delta\habs(J)<9$. So one may sum the inequalities even when some comparisons were bypassed.
\[
 \Delta\,\overline{\habs(J)}
 \le17 B_0 d_1+5(d-d_1)+136\log6+1.30\cdot14+42R .
\]
Permutation by embeddings is sufficient here. In particular the ordering membership in the two groups may change with the place.

\lh{Keep only the infinite part.}
At every place above a prime counted by $d_1$, four of the 24 ratios have valuation $-1/2$ and all others have nonnegative valuation. This contributes exactly $1/12$ in the mean, before the $\log p$ factor. All other finite contributions are nonnegative. By Q11,
\[
 \overline{\habs_\infty(u)}\le \tfrac16\overline{\habs(J)}+14/6-d_1/12
 \le 5.582111\,d+315 .
\]
Indeed with $\delta=.16511499$ the coefficient of $d_1$ is at most $17B_0/(6\delta)-1/12<5.582111$, the other coefficient is below $5.048$, and the constant is below $314.587$. Using only $.165$ at this step would change the tight bound on Q14.\par

\start{From one column to a uniform diameter}
The following use of the infinite height avoids another factor from comparing quotients.

Write $b_{ij}=\log|\alpha_i-\alpha_j|$. Balance the rows by $r_i=s_iL_i$, where
\[
 \log s_i=\tfrac14\sum_{j<k}b_{jk}-\tfrac12\sum_{j\ne i}b_{ij}.
\]
Then $\prod s_i=1$, $\log\Delta_{ij}=\log|\det(r_i,r_j)|=(b_{ij}+b_{kl})/2$ for complementary pairs. Label the three opposite pairs $12,34$ then $13,24$ then $14,23$ with lengths $\e^{K-l},\e^K,\e^{K-b}$ respectively, $0\le b\le l$. Pl\"ucker's identity implies $\e^{2K}\le2\e^{2K-2b}$, so $b\le(\log2)/2$. Also $d=12K-4l-4b$. For a column put $g_i=\log|r_i(P)|$, $h=\max g_i$, $z_i=h-g_i$, $z=\max z_i$. Then $\sum g_i=0$.

The sum of $\log^+|u|$ over all orders at any one embedding is the same, so set
\[
 \Xi=12\overline{\habs_\infty(u)}
 =\tfrac12\sum_{i,j,k\ {\rm distinct}}\log^+ |u_{ijk}(P)|.
\]
By Q2 the absolute ratio equals $\Delta_{jk}|r_i(P)|/(\Delta_{ik}|r_j(P)|)$ since the scaling factors cancel. For fixed $i<j$ the two choices of $k$ give log moduli $g_i-g_j\pm q_{ij}$, where $q_{ij}=|\log\Delta_{jk}-\log\Delta_{ik}|$. Reversing $i,j$ negates them. Use $|a+b|+|a-b|=2\max(|a|,|b|)$. Thus
\[
 \Xi=\sum_{i<j}\max(|g_i-g_j|,q_{ij})
 \ \ge\ 3z,\qquad
 \Xi\ge4|g_i|+2l\quad\text{for every }i .
\]
For the first bound sort the four entries. Their sum of differences is three times the range plus the middle gap. For the second, the incident edges contribute at least $|\sum_{j\ne i}(g_i-g_j)|=4|g_i|$. The remaining three offsets are $b,l-b,l$.

For a row $k$ with $z_k=0$ the three-row determinant identity gives
\[
 \Delta_{ij}\le\Delta_{ik}\e^{-z_j}+\Delta_{jk}\e^{-z_i}.
\]
If $z_i=z$, this yields $z_j\le\log 2+K-\log\Delta_{ij}$, also when $k=i$ or $j$. Sum over $j\ne i$. Thus $4h=\sum z_j\le z+l+b+3\log2\le z+l+6$, independently of the diameter. Consequently $g_i\le\Xi/12+l/4+1.5$ and $g_i\ge-\Xi/4+l/2$. Since $l$ is independent of the column and row scaling cancels, Q13 yields
\[
 |\log|L_i(P)/L_i(Q)||\le4(5.582111d+315)+1.5.
\]
The bound is $22.328444d+1261.5$. Its ratio to $d$ is below $22.499$ at $7400$ and below $22.814$ at $2600$, decreasing thereafter. Moreover $\Xi(P)\le3(22.328444d+1260)$ directly by Q13. This last estimate is the input in QM9 at $d\ge1000$.

\lh{A smaller sufficient comparison for the quartic conclusions.}
For Q10--Q14 one need only use the positive tests of Q3 when all six flags receive weight. Indeed bypass every $\habs(J)<20d$ in Q13 since $3.32d$ fits even the smallest individual allowance. For the remaining marks Q9 gives $h_L(M_U)>832$ when $d\ge1000$. Pair $U$ and $-U$ and let $H_*$ be their mean mark height. At every positive place negation interchanges the two types of flags, keeping our chosen depth $c_v$ the same. This is true also for the distinguished lifts at 2 and 3 by uniqueness in the respective Hensel neighborhoods. For a fixed flag write $C_\alpha$ for the sum of $n_v c_v\log p$ on that flag. It equals the corresponding sum on the partner flag for the other mark. By Q9,
\[
 C_\alpha\le H_*+(S_0+S_1)/2<1.00042H_*.
\]
Let $C_*=\sum_\alpha C_\alpha$. Inactive contributions are nonpositive, so the two left sides total at most $E_* C_*/3$. If this does not exceed $2RH_*$ we need no comparison for this pair. Otherwise $C_*/H_*>6R/E_*>5.23514$, hence each $C_\alpha>.233H_*$. Each mark then has total positive weight greater than $1.72H_*$ by subtracting $3(k_0-k_1)1.00042H_*$ from $5.23514 k_0H_*$. In particular each rational flag has less than $22\%$ of the total mass including $R$, and every nonrational line less than $.04\%$, since its mass is at most $R/2$. It suffices to assume the individual comparisons on these data. The elementary argument in a bypassed pair supplies the sum only. This restriction concerns only the conditional corollary of Q1.

\start{A four-column determinant for a single unit}
Here and below $d=\log|D|$. Keep the balanced rows of Q14. Use $B,C$ for the two deficits $b,l$ there, $0\le B\le C$, and write $\Delta_{ij}=\exp(K-\ell_{ij})$, $K=d/12+(B+C)/3$. In the real case $0<B\le C$ and $\exp(-2B)+\exp(-2C)=1$ by signed complementary products.

For a unit $\gamma$ in $\mathcal O=\Z[\alpha_1]$, let $v_i=\log|\gamma_i|$ at the four embeddings. Their sum is zero. The three coordinates
\[
   \theta=(v_1+v_2,v_1+v_3,v_1+v_4)
\]
are Euclidean isometric on this hyperplane. Let $a\ge b'\ge c'$ be their sorted absolute values. The six pair differences are the six sums and differences of the three coordinates up to signs. Consequently $S=\sum_{i<j}|v_i-v_j|=4a+2b'$. If $\gamma$ has degree four its power order has discriminant divisible by $D$, while each conjugate difference has modulus at most twice the larger modulus. Thus $S\ge d-12\log 2$.

\lh{Small units are fractional linear.}
The determinant with rows $(1,\alpha_i,\gamma_i,\alpha_i\gamma_i)$ is an integral multiple of the power-basis determinant of modulus $\exp(d/2)$. Its six Laplace terms have moduli
\[
           \Delta_{ij}\Delta_{kl}\exp(v_i+v_j)\le \exp(2K+a).
\]
For $a<d/2-2K-\log6$ it vanishes. A rational column dependence gives $\gamma$ as a fractional linear function of $\alpha_1$, nonconstant if $\gamma$ is not rational. In this case $\gamma$ has degree four. Also $a-b'\le2C+\log5$ by comparing a term with exponent $a$ against the other five. Hence $6(a+b')/2=S-(a-b')\ge d-12\log2-2C-\log5$.

For reference, a quadratic unit in a field with a real embedding has two copies of each of two real values, of moduli $\exp(\pm t)$ with $t\ge\log((1+\sqrt5)/2)$ by the integral trace and norm. Across its equal-image blocks the four divided differences $(\gamma_i-\gamma_j)/(\alpha_i-\alpha_j)$ have nonzero integral product by polynomial division and Galois invariance. Every index occurs twice. Thus $4(t+\log2)\ge\sum_{\rm across}\log\Delta_{ij}$. In particular $t\ge K-B/2-\log2$ if the blocks are the two pairs of deficit $C$.

\start{Euclidean volumes for four real roots}
The elementary proof in real signature assumes $d\ge7400$ and $\mathcal L\le22.5d$. Let $\Lambda$ be the log group of units of $\mathcal O$. Its kernel on units is $\{\pm1\}$ by a real embedding. It is discrete by the degree tests. For $C\le24$ every nonzero vector has Euclidean length at least
\[
 \lambda_0=\tfrac{\sqrt2}{6}(d-12\log2-2C-\log5).
\]
Indeed for $a$ outside the fractional linear test use $\|v\|_2\ge a$, and otherwise use that test.
For rank three let $V$ be the covolume in $Y_k=v_4-v_k$, $1\le k\le3$. These coordinates multiply Euclidean volume by two by their Gram determinant. In rank two use ordinary Euclidean area. We will use
\[
 \begin{array}{c|ccc}
 C\le&24&6&.75\\\hline
 \lambda_0/d>&.2338&.2350&.2353\\
 \text{area of any independent pair}/d^2>&.047&.0478&.0479\\
 V/d^3>&.0180&.0183&.0184
 \end{array}
\]
The planar area bound $\sqrt3\lambda_0^2/2$ follows by completing a shortest vector to a basis and reducing the second along the first.

\lh{The three-dimensional bound.}
For clarity we prove $V\ge\sqrt2\,\lambda_0^3$. Scale the minimum to one and take a shortest vector. It is primitive. In the perpendicular projection choose a shortest vector of squared length $s$ and reduce its lift to component $0\le t\le1/2$ along the first vector, reversing sign if needed. Then $s+t^2\ge1$. If $s\ge\sqrt{2/3}$ the planar area bound on the projection suffices. Otherwise complete these two vectors to a basis and let $h$ be the last perpendicular height. The plane lattice tiles by triangles of squared side lengths $1,s+t^2,s+(1-t)^2$. Every point is within their circumradius of a vertex, by taking the barycentric average of the squared distances. Reducing the third vector therefore gives
\[
 sh^2\ge s-(s+t^2)(s+(1-t)^2)/4
 \ge s-(1-\sqrt{1-s})/2\ge1/2 .
\]
Indeed the product decreases for $\sqrt{1-s}\le t\le1/2$ and $3/4\le s<\sqrt{2/3}$. This proves the claim after undoing the scaling and changing coordinates.

\start{The clustered real case}
Suppose $C\ge6$. Take a real projective coordinate $w$ with the four roots at $u,0,1,\infty$, where $u=\exp(-2C)$. Indeed order with the largest complementary product on $14,23$ and smallest on $12,34$. The resulting coordinate gives $|u|=\exp(-2C)$, $|1-u|\le1$, forcing this sign. On the side $|w|\le\sqrt u$ put $v=w/u$. For the other side use $u/w$ instead, interchanging the pairs. Up to additive constants the coordinates $(g_4-g_j)_{j=1}^3$ are
\[
 X=-\log|1-v|,\quad Y=-\log|v|,\quad Z=-\log|1-uv|,\qquad |uv|\le\e^{-C}.
\]
Write $h(v)=|v(1-v)(1-uv)|$. For distinct marks
\[
 \e^K\le\e^K |[P,Q]|=\frac{|v-v'|}{(h(v)h(v'))^{1/4}}.
\]
In coordinates $(w,1)$ the product of the four unscaled factors is $w(w-u)(w-1)$ and the largest complementary determinant product is one. Normalizing to absolute product one contributes $\e^{-K}$ to the determinant, then $w=uv$ cancels the powers of $u$.

\lh{An integral relation on any four points of this side.}
First suppose $6\le C\le24$. Each of the first two coordinate ranges is at most $45d$, while the third is at most $2.01\e^{-6}$. The absolute affine determinant is at most $6(45d)^2(2.01\e^{-6})<.0180d^3$. Thus the points are coplanar, also if the group has smaller rank. In fact no three real marks are collinear, as proved below. In a basis of the induced plane lattice take the signed affine minors. Each is bounded by $(45d)^2/(.047d^2)$ since the Euclidean length of a difference is at most $45d$. This gives integral coefficients of sum zero and absolute sum at most $6M$, $M=10^6$.

For $C>24$ choose a reference among the four points minimizing the sum of the absolute deviations in $g_1,g_2$. This is at most $4\cdot22.5d$, by averaging and sorting in each coordinate. Form combinations of the other three differences with multipliers $0,\ldots,M$. Boxes of width $d/15$ require at most $(675M+2)^2<(M+1)^3$ boxes by the arithmetic-geometric mean inequality on the spans. A collision gives weights of the same bounds for which $a_i=\sum c_Pg_i(P)$ satisfy $|a_1|,|a_2|\le d/15$ and $|a_3-a_4|\le12M\e^{-24}<.001$. Thus $\max|a_i|<.067d$ and $S\le8\max |a_i|$ excludes a quartic unit. A quadratic one has equal images at 3 and 4, then $t\ge K-B/2-\log2>.067d$. Again the weighted log vector is zero.

\start{Excluding that relation}
Use the nontrivial integral relation just obtained on $X,Y,Z$. Discard points of zero weight. If the largest $|v|=V$ in the support is at least $\e^{20}$, then every other $|v'|$ is at most $\max(2,V\e^{-2K+4})$. Indeed for $|v'|\ge2$ use $h(v)\ge |v|^2/3$ and the same at $v'$ in the determinant formula. Since $.996|v|\le |Z|/u\le1.004|v|$, the largest term then dominates all others. Thus $|v|<\e^{20}$ throughout the support.

Call points with $|v-b|<\e^{-20}$ tails at $b=0,1$, of depth $s=-\log|v-b|$, and call the others central. For the latter $h(v)>\e^{-20}/3$, since one of $|v|,|1-v|$ is at least $1/2$. For a tail $h(v)>.99\e^{-s}$. The determinant formula and $K\ge60$ give at most one central point, and in its presence every tail has $s>4K-108\ge132$. Two tails at the same $b$, in increasing depth, obey $s'\ge3s+4K-4$ by $|v-v'|\le2\e^{-s}$.

With no central point, approximate $Z(v)$ by $Z(b)$ on each tail. The total error is at most $1.004\cdot6M u\e^{-20}<u/2$, whereas $Z(1)-Z(0)\ge u$. Each group has weight sum zero. For a single group the smallest depth dominates, since
\[
 .996u|v-b|\le |Z(v)-Z(b)|\le 1.004u|v-b|.
\]
Otherwise there are two pairs. The change of $X$ between the tails at 1 exceeds $4K-4$, while at 0 it is at most $4\e^{-20}$, and the roles reverse for $Y$. Project on the coordinate of the pair with larger weight modulus. Cancellation is impossible.

If a central point $A$ occurs, choose $b$ so at most one tail $B'$ is at $1-b$. Put $\rho=|c_{B'}/c_A|$, zero if absent. Project on $-\log|v-(1-b)|$ and then on $Z-Z(b)$. With $r=|v(A)-b|\ge\e^{-20}$ we find
\[
 132\rho\le|\log|v(A)-(1-b)||+10^{-48},\qquad
 .996 r\le 1.004\rho+10^{-48}.
\]
The errors use $2\cdot6M\e^{-132}<10^{-48}$. The absolute logarithm is at most $42r$ because it is at most $21$ if $r\ge1/2$, and at most $2r$ otherwise. This contradiction leaves at most three points on each side.

\start{Separation in the real case}
\lh{No three collinear real marks.}
Two distinct marks have distinct log vectors since their ratio of affine factors is a nonconstant rational fractional linear transform of a root. For three collinear marks order them along the line and take ratios to the first extreme. By discreteness they belong, up to sign, to a cyclic group. Absorbing the gcd of exponents into the generator gives $\pm\gamma^m,\pm\gamma^n$, $0<m<n$, $\gcd(m,n)=1$. The generator has degree four since its $m$th power does. The rational linear dependence of the three factors gives a trinomial $a+bT^m+cT^n$ with four distinct real roots. Descartes' rule requires two of each sign and hence alternating coefficients both for $T$ and for $-T$. Both exponents would be even.

\lh{Sizes and gaps.}
Now $C<6$. For any real column normalized to $|F(P)|=1$, put
\[
 d_{ij}(P)=\Delta_{ij}\exp(-g_i-g_j),\qquad
 \max d_{ij}(P)=A=\exp(K+x/2).
\]
These are distances of four real points in the chart at $P$ by Q2, using a real partner of determinant 1. Thus $x\ge0$. For $x>7$ a unique isolated root $i$ has
\[
 A/1.002\le d_{ij}\le A\quad(j\ne i),\qquad
 d_{jk}\le1.002 A\e^{-x}\quad (j,k\ne i).
\]
Indeed take a diameter $ij$, label $k,l$ with $d_{ik}\ge A/2$, then $d_{jl}\le2A\e^{-x}$ by complementary products. So $d_{il}\ge A/2$, $d_{jk}\le2A\e^{-x}$ and the long edges are at least $(1-2\e^{-x})A$. Hence, writing $O_1(c)$ for an error bounded in modulus by $c$,
\[
 g_i=-\tfrac12(B+C)-3x/4+O_1(3.1\e^{-x}),\qquad
 g_j=\tfrac12(B+C)-\ell_{ij}+x/4+O_1(3.1\e^{-x}) .
\]
This follows by summing the log identities on the three long edges, whose logs differ from $\log A$ by at most $2.01\e^{-x}$. For two columns isolated at the same $i$ with sizes $x\le y$ and determinant of modulus at least one,
\[
                    y\ge3x+4K-4\log3.
\]
Indeed on a diameter $ij$ put $\gamma_j=L_j(Q)/L_j(P)$. Use $A\le |[P,Q]|A=|\gamma_i-\gamma_j|\le3\exp((y-x)/4)$ by the estimates just proved.

\start{Three paired directions}
Call an integral mark deep if $x>7$ and shallow if $x\le7$. In any normalized column the log distances belong to $[K-2C-x/2,K+x/2]$, by complementary products. Hence $|g_i|\le(3/2)(2C+x/2)$ by summing the incident identities. There is at most one mark with $x\le7$ by the unit minimum.

For a difference $v$ write $r_i(v)$ for the range of the three log coordinates other than $i$. Its perpendicular distance to the line with these three entries equal is at most $\sqrt{2/3}\,r_i(v)$ by the variance bound for three numbers. For two deep points at $i$ with increasing sizes $x,y$, write $R$ for their difference in this order, and $U=R_h-R_i$ for any one $h\ne i$. Then
\[
 r_i(R)\le .0037,\quad
 U=y-x+O_1(.012)>2x+d/3-5,\quad
 \|R\|\le\sqrt3\, U/2+.01 .
\]
Here the subscripts of $R$ denote log coordinates. For a third mark subtract the first to get $v$. The area spanned is at most
\[
          \|R\|\sqrt{2/3}\,r_i(v)+.0031\,(2/\sqrt3)|v_i| .
\]
Indeed split $v$ along the indicated line and its perpendicular. For a third deep point at $i$, the range is at most $.0037$, so the area contradicts the plane minimum and noncollinearity.

If a shallow mark occurs among seven, six deep points require at least two pairs at distinct roots. Comparing $g_i-g_j$ between the two later points gives $U_i+U_j\le 2\mathcal L$ since the two starts have sizes above 7. The comparison is independent of the off-index choices for $U_i,U_j$ since $y_i+y_j+2(B+C-\ell_{ij})\le2\mathcal L+.012$. Thus one pair has $U\le22.5d$. For a third point of size $x'$ we have $r_i(v)\le 2C+x'+.002$ by subtracting the identities for $\log d_{ij}-\log d_{ik}$ at the two points. The fixed offsets cancel. When $2C+x'\le21.5$ the area bound gives less than $344d<.0478d^2$, impossible. This excludes the shallow case and gives three pairs and one singleton, all deep.

Label the singleton 4 and the pairs with $(2\ell_{14},2\ell_{24},2\ell_{34})=(0,b,c)$, where $b=2B,c=2C$. Let $P_i,P_i'$ be the pairs with sizes $x_i<y_i$ and write $P_4$ for the singleton with $x_4=z$. Call $P_1,P_2,P_3,P_4$ the four starts, allowing the replacement of the singleton described in Q24. Use $Y_k=g_4-g_k$ for $1\le k\le3$ and set
\[
 R_i=Y(P_i')-Y(P_i),\qquad U_i=(R_i)_i,\qquad H_{ij}=Y(P_i)-Y(P_j).
\]
The columns $R_i$ are independent by the estimates above. Comparing $g_i$ gives $3y_i+y_j\le4\mathcal L+.024$, so $3U_i+U_j\le90d$, $U_i\le30d$.

\start{An index which must be even}
For $i<j$ among the three pairs and remaining $k$, put
\[
 p_k=\frac{|\det(R_i,R_j,H_{ij})|}{V},\qquad
 (w_1,w_2,w_3)=(c-b,c,b).
\]
Each nonzero $p_k$ is the index of the lattice generated by $R_i,R_j,H_{ij}$ in the unit log lattice. The $w_k$ are real parameters. For $T\ge7$ with all starts of size $>T$ we have
\[
       \left|\frac{p_k V}{U_iU_j}-w_k\right|\le 10\e^{-T-2\ell_{ij}}. \tag{1}
\]
This holds also before taking absolute values, orienting the determinant in row order $i,j,k$. In fact $|(H_{ij})_a|\le x_a+2C+.012<.501U_a$ for $a=i,j$. At $P_i$ the error in replacing $Y_k$ by $\ell_{ik}-\ell_{i4}$ is bounded by
\[
 \frac{d_{k4}}{\min(d_{ik},d_{i4})}\le1.002^2\e^{-x_i-2\ell_{ij}} .
\]
This uses the ratio of two long edges and their complementary products. The same holds at the other three marks. Hence $(H_{ij})_k=w_k+O_1(2.01\e^{-T-2\ell_{ij}})$ and the same error bounds the last entries of $R_i,R_j$. Eliminate the first two coordinates of $H_{ij}$ with multipliers below $.502$ in modulus by the two-by-two inverse. The relative error in the diagonal product of that minor is at most $(4.02\e^{-T})^2/(U_iU_j)$. This proves (1), as $w_k\le 12$ and $\ell_{ij}<6$ (for $k=3$ use $b\le 2\e^{-c}$). Thus $p_2,p_3>0$, since $b\ge\e^{-c}$. By $p_3$ alone $b\ge .0183d/(22.5)^2-.010>.257$, so $C<.75$. The area proof now excludes $x\le20$ at any of the seven marks, using the shorter of two other pairs. Hence (1) holds with $T=20$.

\lh{Parity.}
In the coordinate with roots $a_2=0,a_1=\e^{-c},a_3=1,a_4=\infty$, the singleton has coordinate $w$ outside $[0,1]$. The ratios $d_{23}/d_{24},d_{23}/d_{34}$ there are $1/|w-1|,1/|w|$, both below $.002$. If $w>1$ take $k=3$, otherwise $k=2$. At a mark isolated at a different finite index $i$, the sign of the coordinate minus $a_k$ agrees with that of $a_i-a_k$, since $|w(P)-a_i|/|w(P)-a_k|=d_{k4}/d_{i4}<.002$. Hence the character $\operatorname{sgn}(\gamma_k/\gamma_4)$ on unit logs is positive on $R_i,R_j,H_{ij}$ but negative on $H_{i4}$. Its index-two kernel thus contains the first three vectors. Consequently $p_k$ is even.

\start{A small range of indices}
We have $V>.0184d^3$, so (1) gives $w_k>.2689p_k-3\cdot10^{-8}$, $b>.2689$, $c<1.45$. Thus
\[
 0\le p_1\le4,\qquad 1\le p_2\le5,\qquad 1\le p_3\le2 .
\]
Also $5d<U_i\le30d$. Indeed use (1) at $k=3$ to bound $U_1,U_2$ from below, and at $k=2$ for $U_3$. If $p_2=1$, parity forces $p_3=2$, so $b>.537$, $c<.89$, as needed. By (1) and parity,
\[
  V\le (22.5d)^2\left(3\cdot10^{-8}+
      \begin{cases}\min(b,c/2)&p_2\ \mathrm{even},\\ b/2&p_3\ \mathrm{even}.\end{cases}
           \right)<.48122(22.5d)^2 . \tag{2}
\]
The first minimum is at most $\log((1+\sqrt5)/2)$ by $\e^{-b}+\e^{-c}=1$ and monotonicity. These bounds already give a proof without enumeration for $d\ge13241$, since $.48122(22.5)^2/.0184<13241$. In what follows we may assume $7400\le d<13241$.

\lh{A cube of small quotients.}
Set $s=d/3-10$. In the coordinates $\Theta=2\theta/s$ the lattice has covolume $W=4V/s^3<3.60$ by (2). We call differences of sup norm below 2 short in these coordinates. Every nonzero short vector has sup norm greater than one since it corresponds to a fractional linear function by the determinant test, and $6a\ge S\ge d-12\log2>3s$.

If $W\ge8/3$ then $(p_1,p_2,p_3)=(1,2,1)$. In fact $V/(22.5d)^2>.3565$ since $d\ge7400$. This forces $p_3=1$, then $p_2=2$ since $c<1.21$. Also $c>.712$, so $p_1>0$. If $p_1\ge2$, then $c-b>.712$ gives $b<.41$. By (1), $U_1/U_2<.71$ and hence $U_1U_2\le(90d)^2(.71)/(3.71)^2$, contradicting the lower bound on $V$ at $k=3$.

If $W<8/3$, averaging translates of the open cube of side two gives at least four lattice points in some translate. For $W\ge8/3$ it gives at least three. Call a pair with short difference a short edge. Our goal in either case is a \emph{matching}, two disjoint short edges covering the four starts, with the possible replacement at label 4 described in Q24.

\start{What a short pair represents}
Consider a finite set of at least two lattice points whose pairwise differences are short. Divide their units by the first one. All the resulting nontrivial functions of $\alpha_1$ are rational fractional linear functions. Any two have ratio of the same type. This is a rational-function identity because clearing denominators gives degree at most three. Two distinct such functions must therefore share a zero or a pole in the rational projective line, and a pairwise intersecting family of these ordered zero-pole pairs shares the same zero throughout or the same pole throughout. Here intersections must be in the same position. Invert all units if necessary. The lattice configuration thus comes, up to translation and possible reflection, from rational directions. Clear a common denominator of the affine factors and remove common content. Each column is primitive since if a prime divides both entries of one, the unit ratios force it to divide all the factors in the power basis.

The four-factor products have common absolute norm $N$. Scale columns by $N^{-1/4}$ to evaluate $g,x$. Differences of $g$ still belong to $\Lambda$, and every difference has $\|v\|_\infty\le3s/2<d/2$ in the original logarithms. The scaled columns need not be integral. A nonconstant fractional linear representation of a ratio fixes the two directions uniquely by the same degree argument.

\lh{Possible labels.}
Here use $x>14$ for isolation. There is at most one other point by the unit minimum. Two isolated points cannot share a root. At a paired root $i$ this follows even for an isolated point and one with $x\le14$: the difference $v$ has off-index range at most $14+2C+.001<15.501$, so its area with $R_i$ is less than $331d<.0479d^2$, as in the area estimate above. If collinear, choose any $j$ for which $p_k\ne0$. The vector $p_k v$ is then an integer multiple of $R_i$ by the index. This is impossible since $p_k\le5$, $U_i>5d$ and every $Y$ coordinate of $v$ has modulus at most $2s$.

At root 4 a repeated label gives a difference with all three $Y$ coordinates within $4\cdot10^{-6}$ of one another and common size $T$ between $.2d$ and $.67d$, by the minimum and the off-index estimates. Use $R_2,H_{24}$ and this vector. In row difference $Y_1-Y_3$ the three entries have moduli at most $3\cdot10^{-8}$, within $3\cdot10^{-8}$ of $c$, and below $4\cdot10^{-6}$, respectively. Dividing their absolute determinant by $U_2$ gives $Tc+O_1(.001d)$ by expansion since $|H_{24}|_\infty\le45d$. It is positive and the original determinant is less than $V$, a contradiction.

\start{Identifying the actual starts}
In a collection of at least three mutually short points, a point of size at most 14 is impossible: the other two must use distinct labels and at least one would be a paired root. We therefore have at least two paired labels. For four points take a pair $i,j$ with $1\le p_k\le2$, possible since all labels occur. For three points we only need the case $(1,2,1)$, when any pair of paired labels will do.

Orient their log difference $v$ from $j$ to $i$. In $Y$ its $k$th entry agrees with that of $H_{ij}$ within $2\cdot10^{-6}$ by the complementary long-edge estimate in (1). Its entries have modulus below $2s$. Thus $\det(R_i,R_j,v-H_{ij})$ has modulus less than $V$ and is zero. For instance eliminate the $i,j$ coordinates with multipliers below two, using $U_a>2x_a+d/3-5$, $U_a>5d$ and $|(H_{ij})_a|\le x_a+2C+.012$ for $a=i,j$. Hence $p_k(v-H_{ij})$ is an integral combination of $R_i,R_j$. Both coefficients have modulus below one. Indeed the vectors $v,H_{ij}$ have the same sign in each axial coordinate, positive for $i$ and negative for $j$. Thus the coefficient on $R_a$ has modulus bounded by
\[
       p_k\big(\max(2s,x_a+2C+.012)+.01\big)/U_a<1 .
\]
It follows that $v=H_{ij}$. The unit ratio is the original one up to sign. Consequently the primitive directions are the original marks. Their norm gives $N=1$, and the entire configuration consists of genuine unit marks.

Any such configuration has all its sizes below $2s+.001$. Indeed on distinct labels $i,j$ the $i,j$ log spread of their difference is $x_i+x_j+2(B+C-\ell_{ij})+O_1(.001)\le 2s+O_1(.001)$, using $2a$ for the spread. In particular all entries $g$ have modulus below $d$. At the paired labels only the starts can occur. A new point would give a third point at the root, excluded by the area argument since the range is now below $.004$ and the change from the first mark below $23d$ in each coordinate, by way of the shared mark. No later point has such small size. Similarly an extra point at 4 must have $x>20$ by the area argument using a short pair axis ($U\le22.5d$). There can be only one such fourth start of size less than $2s+.001$, by the determinant argument at 4, which used only the size of the axial change, its upper bound $.67d$ and its lower bound from the unit minimum. We allow this point to replace the original singleton.

\start{Short vectors outside a triangle}
We still need two disjoint short edges when $8/3\le W<3.60$, hence indices $(1,2,1)$. The cube gives a triangle. In the absence of two disjoint short edges on the actual starts, all triangles use the same three labels, since two distinct triples give disjoint edges. Each triangle is a translate of this one or its negative. A short vector outside its three unoriented edges cannot form a triangle with any other short edge.

\lh{No duplicate labels.}
Any short vector on two paired labels is fixed by the preceding identification. There is at most one unoriented short vector joining $i$ to 4 for any paired $i$. In fact orient two such vectors alike. Their difference $v$ has $|Y(v)|_\infty\le4s$ and $|Y_j(v)-Y_k(v)|\le4\cdot10^{-6}$ for the remaining $j,k$ by the complementary estimates since both pairs use sizes above 14. On $H_{i4}$ that row difference has modulus within $3\cdot10^{-8}$ of $w_i>.2688$. Expand the determinant of $R_i,H_{i4},v$ in these coordinates. Its modulus is below $U_i(4s\cdot1.45+.001d)<V$, so $v=aR_i+b'H_{i4}$. Using the row difference gives $|b'|\le(4\cdot10^{-6}+3\cdot10^{-8}|a|)/.2688$, and the axial component gives $|a|\le(4s+45d|b'|)/(5d)$. Thus $|b'|<.000016$. The area with $R_i$ is below $.000016\cdot26d\cdot45d<.0479d^2$. Collinearity and the index-one pair for $i$ force $v=0$. Finally there is at most one extra vector with an endpoint of size at most 14. Its other endpoint uses 4. Two such vectors would be collinear since both have length below $d$ and distance below 13 from the same axis, and the minimum in cube norm exceeds one.

\lh{Coordinates.}
Let $e_i$ be the four sign triples of product $-1$, negative on the coordinates whose index pair contains $i$ and positive otherwise. For an isolated point of size $x>14$ the scaled coordinates $\Theta(g)$ differ from $(x/s)e_i$ by at most $.0007$ in sup norm. In each of the three positions the correction is the sign times the same $2\ell/s$ for all labels, with error below $10^{-7}$, by the sum of the two log entries. A point of size at most 14 has scaled norm below $.0071$ by the distance bounds. Thus any extra edge can be written, up to sign, as $t e_i-u' e_l$ within $.01$, with $i$ a triangle vertex and $l$ the missing label. For the one possible small endpoint put its parameter zero, assigning it the other label needed beside 4.

\start{Using the volume of overlaps}
We first record a test for a unit $\gamma=z_0+z_1\alpha+z_2\alpha^2+z_3\alpha^3$ to be affine. Here $f(T)=T^4+b_1T^3+\cdots$ is the monic form and $q_i=\log|s_i\gamma_i|$ uses the balanced factors. By Lagrange interpolation
\[
 z_2-(b_1+\alpha_l)z_3=\sum_{i\ne l}\gamma_i(\alpha_i-\alpha_l)/f'(\alpha_i).
\]
The product over $l$ is an integer. Since $|f'(\alpha_i)|=\exp(d/4)/|s_i|^2$, this product has modulus at most $\exp(-d)\prod_l\sum_{i\ne l}\exp(q_i)\Delta_{il}$. Thus $\gamma$ is affine, hence a mark, if
\[
      3q_{(1)}+q_{(2)}<d-4K-4\log3,
\]
in descending order. In scaled $\Theta$ coordinates the left side multiplied by $2/s$ is a convex piecewise linear function $\mathcal A$, the maximum of $-(3e_i+e_j)\cdot\Theta/2$ over distinct $i,j$. It is $4$-Lipschitz for sup norm and $\mathcal A(t e_i+u'e_l)=2(t+u')$ for distinct labels and $t,u'\ge0$. The scaled threshold exceeds 4.

Suppose still that there is no matching. Write $f(v)=\prod_r(2-|v_r|)$ for the overlap volume of the cube with its translate by a short vector $v$, and $g$ for the common intersection volume for the fixed triangle. Integrate the number $N$ of lattice points in a translated cube over a fundamental domain. We have $N\le3$ and
\[
 \int N=8,\quad \int \binom{N}{2}=\sum_{\{\pm v\}} f(v),
 \qquad \int \binom{N}{3}=2g.
\]
Indeed, unfold the translates of each configuration, with two choices for the triangle up to translation because it is noncollinear. Hence
\[
        8\le2W+2g,\qquad W\ge8-\sum f+2g .
\]
Write $x\le y\le z'$ for the three ordered parameters $x_i/s$ on the triangle, and $\alpha'=2-x-y$, $\beta'=2-x-z'$, $\delta=2-y-z'$. For any two distinct starts
\[
 x_i+x_j\ge d/3-6
\]
since $\Delta_{ij}\le\exp(g_i(P_i)+g_j(P_j))+\exp(g_i(P_j)+g_j(P_i))$, giving $x_i+x_j\ge4K-4(B+C)-4\log 2-.001$. Therefore $\alpha'\le1$. Also $|g-\beta'\delta^2|\le .006$ if the widths are positive, using the positive parts of the widths otherwise. Indeed the three coordinate widths of the overlap before corrections are $\beta',\delta,\delta$, as each coordinate separates one label from the other two. Each changes by at most $.0014$. Since $g>.4$ we have $.62\le\delta\le\beta'\le\alpha'\le1$, $z'\le .88$.

\start{Forcing a matching}
Write $t_i=x_i/s$ on the triangle and let $v=t e_i-u'e_l+O_1(.01)$ be an extra short vector as above. Then $t+u'\le2.01$. The balanced log point of $P_i$ minus this lattice vector cannot be a mark. Indeed such a mark would form a short edge with $P_i$. Its size cannot be at most 20, by the area argument with a shorter available paired axis, comparing through $P_i$ (coordinate changes below $24d$). It cannot repeat the label of $P_i$, by the short-vector test for a repeated label. At a different label the spread bound gives size below $2s+.001$. The preceding uniqueness arguments at paired labels and at 4 identify it with a start, allowing the one replacement at 4. The edge would then be a triangle edge or give a matching.

If $t\le t_i$, apply the affine test to that difference. As it is within $.011$ of $(t_i-t)e_i+u'e_l$, we have
\[
          u'-t\ge2-t_i-.025,\qquad f(v)\le(z'+.04)^3 .
\]
There is at most one such vector up to sign. Otherwise orient the two as displayed. Both have $t\le .4575$ and $1.095\le u'\le2.01$, so their difference is short, giving a forbidden triangle.

If $t>t_i$, subtract the edge from another vertex $j$ to $i$. The result cannot be short. Thus $2\le t+u'+t_j-t_i+.012$. Two coordinates of $v$ have absolute value at least $t+u'-.01$, giving
\[
        f(v)\le2\max(0,\min_{j\ne i}t_j-t_i+.04)^2,
\]
using just the other two vertices. There are at most four extras, at most two assigned to the smallest vertex. Thus this case costs at most $4(\beta'-\delta+.04)^2+.013$ in total.

On a triangle edge with parameters $x,y$ the overlap is at most $(2-x-y)^2(2-y+x)+.0001$, and likewise on the others. Indeed the common coordinate corrections cancel on the equal signs and increase the absolute values on the opposite signs up to $2\cdot10^{-7}$. Put $A'=\alpha'$, $B'=\beta'$, $C'=\delta$. Combining the bounds, $W$ is at least
\[
\begin{split}
 8&-A'^2(2-B'+C')-B'^2(2-A'+C')-C'^2(2-A'+B')+2B'C'^2\\
 &-(z'+.04)^3-4(B'-C'+.04)^2-.03,\qquad z'=1-(B'+C'-A')/2 .
\end{split}
\]
This exceeds $3.63$. The expression decreases in $A'$, since $B'^2+C'^2\le2A'^2$, then is concave in $B'$ at $A'=1$. On each boundary $B'=C'$ or $B'=1$ it is concave in $C'$. Substitution at $.62$ and 1 gives the claim. This contradiction proves the matching.

\start{An exact cyclic product before saturation}
Use the small fourth point of the matching from now on as $P_4$, updating $z$ if necessary. The pair estimates and $p_k$ do not change. We have
\[
     20<x_i\le2s+.001,\qquad \sum_{i=1}^4 x_i\le4s+.002 .
\]
Put $H_i=H_{i4}$ and $H=(H_1,H_2,H_3)$, $R=(R_1,R_2,R_3)$. With $(h_1,h_2,h_3)=(0,b,c)$ define $G$ by
\[
    G_{ii}=x_i+z+h_j+h_k,\qquad G_{ij}=z+h_k
       \quad (i,j,k\ \text{distinct}).
\]
Every entry of $H-G$ has modulus below $13 E$, $E=\exp(-x_*)$, $x_*=\min(x_1,x_2,x_3,z)>20$. Write $\iota=(1,1,1)^{\rm T}$. The minimum eigenvalue of $\operatorname{diag}(x_i)+z\iota\iota^{\rm T}$ is above 20 and its correction to $H$ has row and column sums in absolute value below 5, so $\det H>0$. In fact $I=\det H/V\le9$. The uncorrected determinant is the sum of the four triple products of the sizes, at most $4(d/3)^3$ by averaging at fixed sum. The correction costs less than $80d^2$ by expansion since each entry is below $1.34d$ with correction below $2.2$.

Put
\[
 m=\det R/V,\qquad F_0=mR^{-1}H,\qquad M=\operatorname{diag}(U_i/m)F_0 .
\]
Here $m$ is a positive integer below $630000$, since $\det R/\prod U_i=1+O_1(E^2)$ and $\sum U_i\le3\cdot22.5d$. Taking coordinates in a lattice basis shows $F_0$ is integral and each two-by-two minor is divisible by $m$, by the adjugate identity and Cauchy--Binet. Each entry of $R^{-1}H$ has modulus below $.28$ since $U_i>5d$ and off-diagonal entries of $R$ have modulus below $4.02 E$. Thus
\[
       |M_{ij}-G_{ij}|\le16 E,\qquad
       M_{12}M_{23}M_{31}=M_{13}M_{32}M_{21}.
\]
Indeed the difference of the corresponding products for $F_0$ is divisible by $m$ by successively interchanging two column indices. Its absolute value divided by $m$ is at most
\[
        6\cdot16 E(.67d)^2 m/(.999 V)<1
\]
by symmetry of $G$. This argument does not yet require $I=1$.

\start{First order in the actual logarithms}
Use the chart with $(a_1,a_2,a_3)=(u,0,1)$, $u=\exp(-c)$, and $a_4=\infty$. Write $\epsilon_i=w(P_i)-a_i$ for $i\le3$ and $\epsilon_4=1/w(P_4)$. Then
\[
 \epsilon_i=\sigma_i\exp(-x_i-h_j-h_k)(1+O_1(100 E)),
 \qquad \epsilon_4=\sigma_4\exp(-z)(1+O_1(100 E)),
\]
where the $\sigma_i$ are signs. Indeed $1/|w(P_4)-a_i|$ is at most $5E$ by taking the ratio of a short edge to a long edge at 4, using distances $|a_i-a_j|\ge.23$. Also $|w(P_i)-a_i|/|w(P_i)-a_j|\le1.002^2 E$ by the long edges at $i$. At $P_4$,
\[
 H_{ii}=\log|w(P_4)-a_i|-\log|\epsilon_i|,\qquad
 d_{i4}(P_4)=\frac{\e^K\prod_{r=1}^3|w(P_4)-a_r|^{1/2}}{|w(P_4)-a_i|}.
\]
The second identity follows from the normalization used for the clustered case. It gives $|\log|w(P_4)|-z|\le40E$ by the long-edge estimates. The first then gives the claimed approximation at $i$. At the later three marks the displacements have modulus below $5E^2$ by the same-root gap.

Write $L_{ij}=z+h_k$ for $i\ne j$, $D_j=G_{jj}$, and
\[
 t_i=x_i+h_i-\frac{(h_j-h_i)(h_k-h_i)}{z+h_i},\qquad
 \nu_i=t_i/U_i .
\]
For distinct $i,j,k$ an expansion of $H=R F_0/m$ gives
\[
 M_{ij}-L_{ij}
 =-a_i\epsilon_4+
 \frac{\epsilon_j}{a_i-a_j}\left(1+\frac{D_j}{U_j}\right)
 +\frac{\epsilon_k L_{kj}}{(a_i-a_k)U_k}
 +E_0+O_1(10^5 E^2),
\]
where $E_0=\log|w(P_4)|-z$ is common. To check the error, expand
$(H)_{ij}$ here as the matrix entry $\log|w(P_4)-a_i|-\log|w(P_j)-a_i|$. Each logarithm relative to its reference uses $|\log(1+t)-t|\le2t^2$ for $|t|\le1/2$. The off-diagonal entry of $R$ in row $i$, column $j$ is $-\epsilon_j/(a_i-a_j)+O_1(500 E^2)$. Use $|(F_0)_{kj}/m|\le .28$ and $|M_{kj}-G_{kj}|\le16E$ when moving these terms to the right.

\start{The leading signed relation}
The exact product identity for $M$ gives
$\sum_{\rm cyclic}\log(M_{ij}/M_{ji})=0$. All entries here are positive. On substituting the preceding expansions, the common error $E_0$ cancels. The coefficient of $\epsilon_i$ is
\[
 (1+\nu_i)\left(\frac1{(a_i-a_j)L_{ij}}-\frac1{(a_i-a_k)L_{ik}}\right)
\]
for cyclic $i,j,k$, since $D_i-L_{ij}L_{ik}/L_{jk}=t_i$. Multiplying by $z\exp(x_*)$ gives
\[
 \left|\sum_{i=1}^4\sigma_i (1+\nu_i) C_i\exp(x_*-x_i)\right|\le10^6 E,\qquad \nu_4=0 .\tag{3}
\]
Here with $A_0=z/(z+c)$, $B_0'=z/(z+b)$,
\[
  C_1=(1-u)A_0+u B_0',\quad C_2=A_0-u,\quad
  C_3=B_0'-(1-u),\quad C_4=1-u A_0-(1-u)B_0'.
\]
The bound allows the six errors of $10^5E^2$ before scaling, the log remainders with relative arguments at most $16E/z$, and the displacement errors above. In each log term the scaling by $z$ is offset by $L_{ij}\ge z$.

\lh{Exponential precision from a single small size.}
In fact $x_*\ge .16d$. Otherwise all other sizes exceed $x_*+90$, by $x_i+x_j\ge d/3-6$. We have $0<\nu_i<.2$ at the finite labels and $.15<C_i\le1$ there, since $.23<u\le1/2$ and $z>20$. Also $.26/(z+2)\le C_4\le 1$. Thus the single term at $x_*$ exceeds the bound in (3) plus $4\exp(-90)$, impossible. Here if $x_*=z$ use $20<z<.16\cdot13241$ and $(z+2)\exp(-z)\le22\exp(-20)$. We have used (2) to restrict $d<13241$. Henceforth $E<10^{-500}$.

\start{Saturation of the four starts}
We prove $I=1$. If $I>1$, take a nonzero coset of the span of the three $H_i$ in the log lattice. Write its barycentric coefficients on the four starts reduced to $[0,1)$. They have denominators dividing $I$, and sum to $1,2$ or $3$. This means that up to an integral combination of the $H_i$, the representative is the sum of these multiples of the balanced logs minus their total times the fourth log.

For sum one, the convex combination itself gives the balanced logs of a unit. Each $x_i\le2s+.001-.16d$ by the matching, so each scaled start is within $.0007$ of $t e_i$ for $0\le t<1.53$. The affine test therefore applies by convexity. The resulting mark has scaled sup norm below $1.54$ and is new since $\det H\ne0$. Its size is below $2s+.001$ by the coordinates of isolated points. Its differences from original marks have each component below $24d$ in modulus by way of a shared paired start. The area argument with a shorter axis excludes $x\le20$, and the area and determinant arguments already given exclude any repeated label. Sum three, or sum two with a zero entry, reduces to sum one by negation.

In the other case subtract one from two of the four coefficients to give $c_i$ of sum zero, choosing the two so that
\[
             \sum |c_i|x_i\le\tfrac12\sum x_i .
\]
This holds on average. The resulting nonzero unit vector has $\theta$ sup norm at most $\sum |c_i|x_i/2+4C+.001\le s+3.01<d/2-2K-\log6$, so is fractional linear. The resulting coefficient vector has two strictly positive and two strictly negative coefficients of modulus at least $1/I$. Up to a common additive constant its four log entries are
\[
             -c_i(x_i+B+C)-\sum_{j\ne i}c_j\ell_{ij}+O_1(10^{-6}).
\]
The two middle entries have gap at least $.32d/9-6>2C+\log5$, contrary to the fractional linear test since the middle gap is $a-b'$.

\start{Small integer coefficients}
Write the three unit vectors integrally as
\[
        R_i=\sum_{j\ne i} A_{ij}\big(Y(P_i)-Y(P_j)\big).
\]
We claim $1\le A_{ij}\le60$. Work in the analogous frame omitting $j$ and let $H'$ consist of the differences from $P_j$, with coordinates $g_j-g_l$ for $l\ne j$. Then $A_{ij}=\iota^{\rm T}(H')^{-1}R'_i$, where $R'_i$ denotes $R_i$ in the new frame. Put $H'_0=\operatorname{diag}(x_l)_{l\ne j}+x_j\iota\iota^{\rm T}$ and $S_0=\sum_l 1/x_l$. The row and column sums of $H'-H'_0$ in absolute value are below 5 by the formula for $G$ after relabelling. The row $\iota^{\rm T}(H'_0)^{-1}$ has entries $1/(x_l x_j S_0)$, of sum below $1/x_j$. Thus
\[
  \left| A_{ij}-\frac{U_i}{x_i x_j S_0}\right|
   \le\frac1{x_j}\left(.001+\frac{5(U_i+.001)}{.16d-5}\right)
   <.055\,\frac{U_i}{x_i x_j S_0}.
\]
Indeed $R'_i$ differs from the $i$th axis vector of length $U_i$ by less than $.001$ in norm. Use the inverse identity, $x_i<.51d$, $S_0\le25/d$ and $U_i>5d$. In fact $x_i+x_j>.3325d$, $x_i x_j>.0275d^2$. Also $G$ equals the uncorrected matrix in the index estimate plus the sum over $k$ of $h_k$ times the outer square of the indicator of the two remaining positions. These additions are positive semidefinite. Thus
\[
 (x_i+x_j)x_k x_l+x_i x_j(x_k+x_l)\le\det G<V+.00001d^3<.033d^3
\]
for the complementary pair $k,l$, by (2). Hence $\sqrt{x_kx_l}<.245d$ and $x_i x_j S_0>(.3325+2\cdot.0275/.245)d$. This proves the claim.

Put $t_i=A_{i4}$, and let $A$ have column $i$ with diagonal $\sum_{j\ne i}A_{ij}$ and entries $-A_{ij}$ in rows $j\ne i$ up to 3. Then $R=H A$, $m=\det A$, $F_0=\operatorname{adj} A$. The cyclic product identity for $M$ implies
\[
              A_{12}A_{23}A_{31}=A_{13}A_{32}A_{21}.
\]
Indeed $F_0$ has positive entries and can be made symmetric by positive diagonal row scaling, by that identity. The inverse is symmetrizable as well. Expanding the oriented determinants of (1) in this basis gives exactly
\[
 A_{21}t_3-A_{31}t_2=p_1,\quad A_{12}t_3-A_{32}t_1=p_2,\quad
 A_{13}t_2-A_{23}t_1=p_3 .
\]
Here a zero index gives zero on both sides, and every nonzero index has the indicated sign by (1).

\start{Recovering the real scales}
For the integer data put
\[
  \rho=1+\frac{p_1 A_{13}}{p_3 A_{31}}
       =\frac{p_2 A_{23}}{p_3 A_{32}},\qquad
  r=\left(\frac{A_{13}}{p_3 A_{31}},\frac{\rho}{p_2},\frac1{p_3}\right).
\]
The equality follows by substituting the three linear determinants and the cyclic product identity. For finite pairs $A_{ij}/A_{ji}=r_i/r_j$, so $r_i(F_0)_{ij}=r_j(F_0)_{ji}$. This holds even if $p_1=0$. Now $M_{i3}/M_{3i}$ differs from one by less than $32 E/(z-16E)$ for $i=1,2$. Thus $r_i/r_3<6.1$ and $|U_i/U_3-r_i/r_3|<E$ since $z\ge.16d$, $U_i/U_3<6$. From (1) and the estimate for $\det R$,
\[
 \left| U_3/m-b/p_3\right|,\quad \left| U_2/m-c/p_2\right|\le 11E,
 \qquad |U_i/m-br_i|<100E,\quad |c-\rho b|<600E .
\]
In particular $1\le\rho<5.4$. Let $\widehat b>0$ solve $\exp(-\widehat b)+\exp(-\rho\widehat b)=1$. By monotonicity $|b-\widehat b|<600E$. Define
\[
 \begin{gathered}
   h'=(0,1,\rho),\qquad X_4=Z=(F_0)_{32}/p_3,\\
   X_i=r_i(F_0)_{ii}-Z-\sum_{j\ne i,\, j\le3} h'_j,\qquad
   Y_i=X_i+mr_i,\qquad W_0=m^2r_1r_2r_3 .
 \end{gathered}
\]
Then $|x_i-\widehat b X_i|$, $|y_i-\widehat b Y_i|$ and $|U_i-\widehat b m r_i|$ are below $10^{12}E$ wherever defined. Indeed use $M_{32}=z+O_1(16E)$, its diagonal estimates, $|(F_0)_{ij}|\le 90000$, $m<630000$, $|y_i-x_i-U_i|\le13E$. Similarly $|V-\widehat b^3 W_0|<10^{20}E$ by $V=(1+O_1(E^2))\prod U_i/m$, using the $U_i/m$ estimates before multiplying out. Hence $W_0>.018399(d/\widehat b)^3$.

\start{A finite integer test}
Use increasing subscripts in parentheses to denote order statistics of the four $X_i$ and three $Y_i$. Put
\[
   J_*=\max(X_{(1)}+X_{(4)},X_{(2)}+X_{(3)})
\]
for the matching, replacing it by $X_{(3)}+X_{(4)}$ when $p\ne(1,2,1)$ since then all edges are short. The first formula minimizes the larger pair sum over matchings. Thus
\[
 \begin{gathered}
 Q_*=\max\left(10670,\ \frac{3Y_{(3)}+Y_{(2)}-1}{90},\
                    \frac32(J_*+27)\right)\le d/\widehat b, \\
 d/\widehat b\le\min\left(3(X_{(1)}+X_{(2)})+68,\ 25(X_{(1)}+1)/4\right).
 \end{gathered}
\]
Use $.2689<\widehat b<.694$, $d\ge7400$, $3y_i+y_j\le90d+.024$, the matched bound $2s+.001$, the lower separation $d/3-6$ and $x_*\ge.16d$. For $10670$ use $\widehat b\le\log2$.

The program \texttt{lattice.py} loops over the stated index ranges with $p_2p_3$ even. When $p_1=0$, (1) forces $c-b\le10E$, so $p_2\le 2$. For each $t_1,t_2,t_3$ in $[1,60]$ solve the first two linear determinants in the same box. Given $v=A_{12}A_{31}$, $w=A_{21}A_{32}$ the last determinant and cyclic equality force
\[
       (A_{13},A_{23})=p_3(v,w)/(v t_2-w t_1).
\]
Use only positive integral answers in the box. Compute the adjugate by deleting row $j$ and column $i$ for entry $ij$, with the cofactor sign. In particular $(F_0)_{32}=A_{23}A_{11}+A_{13}A_{21}$ with $A_{11}$ the diagonal entry.
\[
 \begin{array}{lr}
 \text{Linear equations alone}&92\,471\,583\\
 \text{Cyclic equality also}&1\,942\,995\\
 m<630000,\ \rho<5.4,\ \max r_i\le 7&1\,749\,635\\
 W_0\ge.018399 Q_*^3&27\,752\\
 \text{Both upper bounds on }Q_*&447
 \end{array}
\]

\start{A signed exclusion, including cancellation}
For each remaining row, \texttt{real.py} brackets $\widehat b$ on the mesh $10^{-7}$ by monotonicity and keeps $W_0\ge .018399(7400/b_+)^3$ using the upper endpoint. Each three-digit code in the top row gives $p_1,p_2,p_3$ in order. There are 132 cases, with multiplicities
\[
\begin{array}{c|rrrrrr}
p&012&021&022&121&221&341\\ \hline
&11&11&73&34&1&2 .
\end{array}
\]
Substitute $b=\widehat b$, $c=\rho\widehat b$, $x_i=\widehat b X_i$, $U_i=\widehat b m r_i$ into (3), taking the minimum afresh. The absolute signed sum must be below $10^{20}E$. Indeed the changes of each size, $U_i$, $b,c$ are bounded by $10^{12}E$, the exponential is $1$-Lipschitz on the negative half-line, and all denominators $z,z+b,z+c,U_i$ exceed 1000. The rational functions defining $C_i,\nu_i$ have partial derivatives below 10 in modulus there in the stated ranges, by their formulas. Use all signs up to overall negation.

When $\rho=1$, $X_2=X_3$ and model $\nu_2=\nu_3$, the model terms 2 and 3 with opposite signs cancel exactly since $u=1/2$. For these signs only, remove them. In every case let $J$ be the remaining indices and normalize the model sum using $X_J=\min_{i\in J}X_i$. The code checks
\[
        b_-(2\min_i X_i-X_J)>200 .
\]
Thus even with this renormalization the error is below $10^{21}\exp(-200)$. The exact interval lower bound for the absolute value is above $.00032$ in every test. This contradiction excludes seven marks.

Only rational arithmetic is needed. The model values $\nu_i,A_0,B_0'$ are rational, and the $C_i$ affine in $u$. For $\exp(-t)$ with $0\le t<50$ halve to $[0,1]$, enclose by alternating sums through degrees 17 and 16, then square back with outward rounding to the mesh $10^{-22}$. For $t\ge50$ use $[0,2^{-50}]$. The coefficient and exponential intervals are multiplied independently. The full list in \texttt{rows\_7400.txt} records the parameters and lower bounds. No inference from the accuracy of floating point numbers or independence of logarithms is used.

\start{Two real roots under a diameter bound}
Here is an independent way to use the mixed argument with a diameter hypothesis. We use the coordinates, area bound and exact angle formulas QM9--QM16 below. Denote the diameter allowance by $D_0$. Use (16)--(18) of QM9--QM10 for $L,a,X,Y,H=X+Y$ and $t=X-Y$. In QM12 the two tails have $t\ge16$ and $t\le-16$, with height $u=|t|$. A central mark $C$ has $|t_C|<16$.

For $d\ge1000$ and $D_0=16.7d$ the proof in QM9--QM21 and QM22--QM27 applies unchanged after the following observations. The ranges of $X,Y$ are each at most $2D_0$ by log differences, enough for every rectangle bound. A tail of height $u$ has one real log coordinate $-a/2-3u/4+O_1(.001)$ and the other $-a/2+u/4+O_1(.001)$. Thus two points on the same tail have $u$-difference below $4D_0/3+1$. If a center or the opposite tail is present, each $u$ is below $4D_0/3+20$, using $H_C<16.001$, $|t_C|<16$. These bounds are below $L$ of (16), since $|H_C|$ is not needed for the tail estimate. Indeed $g_1(C)\ge -a/2-12.001$ and similarly for $g_2(C)$. If all marks lie on one tail, QM13 needs only the $u$-difference bound to exclude three. These are the only uses of (16) including its bound on $|a|$, which there just bounds the rectangle.

\lh{A wider diameter, with no enumeration.}
For $d\ge2600$ one can take $D_0=22.82d$. Use $L'=4D_0/3+20$ for individual bounds as above and the same rectangle of side $2D_0$. In QM12--QM16 the coefficient sum $250000$ still suffices by $4(2D_0)^2/V_s<152000$ and the collinear estimate there. Use 100 in place of 80 for the three nearly axial points, since $3.08(L'+16)/D_*<95$. The three-tail argument is unchanged. For two pairs let $U,U'$ be the changes of positive tail heights and negative tail heights in absolute value. Comparing the real log entries of the later marks gives
\[
 3U+U',\ U+3U'\le 4D_0,\qquad UU'\le D_0^2 .
\]
Here we dropped both initial heights, each at least 16. The transverse errors on each pair are at most $3\e^{-16}$, so $|\det(R,S)|\le(D_0+1)^2$ in the notation of QM17. Thus in the ordinary case $m\le7550$ and $a<3.56$ by QM13 since $7550(1.001)\exp(-7.12)<6.12$. In the short diagonal case the integer $h$ of QM14 is at most 93, and $|j|\le186$. Thus $a<1.50$ since $93(1.001)\exp(-3)<4.64$.

The two-center argument is unchanged. With one center all tails have $u>410$. Now $X_C,Y_C<4$. Indeed if $X_C\ge4$, the transverse bound on $Y_C$ in QM15 gives collinearity since $V_s/(L'+1)>4.70$. The angular log sum has modulus below $3.7$ with the new coefficient 100, again impossible. Interchange the coordinates for the other assertion. A single collinear triple forces the other by QM15 with $4$ replacing $3.29$ and $V_s/(L'+1)>4.70$. QM16 still works with 100, using $400\eta$ for $320\eta$ and $\eta/200$ for $\eta/160$. With two nonzero determinants put $B_*=\max(|X_C|,|Y_C|)$. We have
\[
  V\le (U+.001)(B_*+.001),\qquad V\le (U'+.001)(B_*+.001)
\]
by direct expansion, using (21) and the exponential errors. Consequently $V/(D_0+1)\le B_*+.001$. But $B_*<7.814$ in the ordinary case and $B_*<4$ otherwise, whereas $V_o/(D_0+1)>7.86$ and $V_s/(D_0+1)>6.28$. This settles the wider diameter. All numerical comparisons here are weakest at $d=2600$.

\clearpage\setcounter{section}{0}\renewcommand{\thesection}{QM\arabic{section}}
\phantomsection\addcontentsline{toc}{part}{QM / Quartic interpolation and the mixed case}{\Large\bfseries QM\quad Quartic interpolation and the mixed case\par}\medskip\hrule\medskip
The notation and equation numbers restart here. The main mixed bound in QS6 uses the arguments of QM9--QM16 with the estimates specified in QS6. The conditional refinement uses the numerical hypotheses below. QM1--QM8 give a common-root estimate without a height hypothesis. The counting argument for two real roots begins at QM9. It uses that estimate only for the finite calculations. In particular (16) below follows from Q13--Q14 under the stated comparison hypothesis.

\start{A size attached to each mark}
\fref{The setup is integral. The geometry uses absolute values in a fixed complex embedding.}
Let $F$ be an irreducible integral binary quartic with discriminant $D$, and count primitive marks $P$ satisfying $|F(P)|=1$ modulo simultaneous negation. Put $d=\log |D|$. Once a mark exists, take it to $(1,0)$ by an integral unimodular change and adjust the overall sign. Write
\[
 F=\prod_{j=1}^4 L_j,\qquad L_j(X,Y)=X-\alpha_jY,\qquad f(T)=F(T,1).
\]
All $L_j(P)$ are units. If $[P,C]=\det(P,C)=1$, the four roots in the chart based at $P$ are $\beta_j=-L_j(C)/L_j(P)$. Set
\[
 d_{jk}(P)=|\beta_j-\beta_k|
 =\frac{|\alpha_j-\alpha_k|}{|L_j(P)L_k(P)|},\quad
 A(P)=\max_{j<k}d_{jk}(P).
\]
The distances do not depend on $C$. The three products of distances on complementary edges are independent of $P$. Their maximum is $W=\e^{2K}$ and their product is $\sqrt{|D|}$, so $K\ge d/12\ge0$. Define
\[
 x(P)=\log(A(P)^2/W)\ge0,\qquad A(P)=\e^{K+x(P)/2}.
\]
\lh{Isolation.} If $x=x(P)>12$, there is a unique isolated vertex $i$. With $r=1.001$ and $A=A(P)$,
\[
 A/r\le d_{ij}\le A\quad (j\ne i),\qquad
 W/A\le \max_{j,k\ne i} d_{jk}\le r W/A .
\]
Indeed take a diameter $ij$, name the other indices $k,l$, and interchange $i,j$ to get $d_{ik}\ge A/2$. Then $d_{jl}\le 2A\e^{-x}$, whence $d_{il}\ge A/2$ and $d_{jk}\le2A\e^{-x}$. By the triangle inequality all edges at $i$ have length at least $(1-2\e^{-x})A>A/r$. Complementary products give both remaining bounds, including the lower bound using the maximum $W$. Uniqueness forces $i$ to be fixed by complex conjugation. It is a real root.

\lh{Goal.} For two distinct marks $P,Q$ isolated at the same $i$ with $12<x(P)\le x(Q)$ we will prove $x(P)\le12K+12$. Neither the degree of the splitting field nor any height hypothesis enters the constants.

\start{A gap and four triangles}
\fref{Both sizes are measured in the original marked quartic. No ordering of real roots is required.}
Write $x=x(P)\le y=x(Q)$, $A=A(P)$, $A'=A(Q)$, under the common isolation hypothesis. Put $\gamma_j=L_j(Q)/L_j(P)$. The four absolute values have product one. For $j\ne i$,
\[
 r^{-1}A/A'\le|\gamma_i\gamma_j|=d_{ij}(P)/d_{ij}(Q)\le r A/A'.
\]
Multiplying the three inequalities bounds $|\gamma_i|$ from both sides within $r^{3/2}$ of $(A/A')^{3/2}$. Thus $|\gamma_j|\le r^{5/2}(A'/A)^{1/2}$. On a diameter $ij$,
\[
 A\le |[P,Q]| A=|\gamma_i-\gamma_j|\le 3\e^{(y-x)/4},
 \qquad \boxed{y\ge3x+4K-4\log3.} \tag{1}
\]
For each omitted index $l$, order the other three as $a,b,c$. Form
\[
 U=(\alpha_b-\alpha_c)L_a(P),\quad V=(\alpha_b-\alpha_a)L_c(P),
 \qquad U-V=(\alpha_a-\alpha_c)L_b(P)
\]
and their primed versions at $Q$. Put $M_l=\max(|U|,|V|,|U-V|)$. These three lengths are the three distances in the triangle divided by $|L_l(P)|$. Therefore
\[
 r^{-3}\e^{4K+x}\le\prod_l M_l\le r\e^{4K+x}. \tag{2}
\]
The primed inequalities replace $x$ by $y$. For $l\ne i$ put $\sigma_l=d_{il}d_{jk}/W$ where $\{i,l,j,k\}$ is the full index set. These ratios are common to both marks. The largest is one, the middle at least $1/2$ by the signed relation between complementary products before taking absolute values. With $\sigma_*=\min\sigma_l$,
\[
 \prod_{l\ne i}\sigma_l=\e^{d/2-6K},\qquad
 \sigma_*\prod_{l\ne i}\sigma_l\le 2\e^{d-12K}. \tag{3}
\]
For $l\ne i$ put edge $jk$ at $U$. Then $\sigma_l\e^{-x}\le |U|/M_l\le r^2\sigma_l\e^{-x}$ and likewise at $Q$. For $l=i$ put the edge opposite the minimizing $il'$ at $U$. Now $|U|/M_i,|U'|/M_i'\le r\sigma_*$. These choices agree at both marks.

\start{Two integral interpolation forms}
\fref{An all-order version of the cubic paired-start construction in C.A.}
For integers $t\ge1$ put $n=3t+1$, $m=2t+1$, $A_t=\binom{2t}t$, $B_t=\binom nt$, $C_t=\binom{2t+1}{t+1}$. For $\nu=0,1$ set
\[
 \begin{split}
 H_\nu+L_\nu^*&=\sum_{j=0}^{n+\nu}(-1)^{n+\nu-j}\binom{n+\nu}{j}
    \binom{j-t-1}{t+\nu} U^j V^{n+\nu-j},\\
 P_\nu&=H_\nu V'+L_\nu^* U'.
 \end{split} \tag{4}
\]
Here the second binomial is polynomial in its top entry. The low block $L_\nu^*$ has $j\le t$ and the high block $H_\nu$ has $j\ge m+\nu$. All intervening terms vanish. The sum is
\[
 [w^{t+\nu}](1+w)^{-t-1}\big((U-V)+wU\big)^{n+\nu},
\]
so $(U-V)^m$ divides it. It follows that
\[
 H_0L_1^*-H_1L_0^*=\pm B_t C_t \{UV(U-V)\}^m. \tag{5}
\]
In fact $U^m,V^m,(U-V)^m$ all divide the determinant in the polynomial ring. The total degree is $2n+1=3m$ and the leading term in $U$ comes from $-H_1L_0^*$ with the stated modulus.

\lh{Divisibility in the number field.} Put $\delta_l=(\alpha_b-\alpha_c)(\alpha_b-\alpha_a)(\alpha_a-\alpha_c)$. Both $P_\nu/\delta_l$ are algebraic integers. Divide first by the two differences at $b$. What remains is
\[
 (H_\nu/U)L_a(P)L_c(Q)+(L_\nu^*/V)L_c(P)L_a(Q).
\]
Modulo $\alpha_a-\alpha_c$ the two linear-factor products agree, and $U=V$. The polynomial $(H_\nu/U)+(L_\nu^*/V)$ vanishes on this diagonal by (4), including at zero. This proves the last division without assuming coprimality of any differences. Also
\[
 |UV(U-V)|=|\delta_l|/|L_l(P)|,\qquad \prod_l|\delta_l|=|D|.
\]

\start{Relabelling and the two norm bounds}
\fref{The interpolation determinant can vanish at the primary order. The adjacent order covers this case.}
Write $T=(U,V)^{\mathrm T}$ and $R(T)=(H_0,-L_0^*)^{\mathrm T}$, so $P_0=\det(R(T),T')$. Up to a scalar $R$ is the unique homogeneous vector of degree $n$ such that for each linear form $h=U,V,U-V$,
\[
                     h(T)^m\mid h(R(T)).
\]
Indeed the first two conditions leave the disjoint exponents $0,\ldots,t$ and $m,\ldots,n$ in the difference of the components after $V=1$. Vanishing through derivative $m-1$ at 1 has rank $m$ by the Vandermonde determinant on distinct exponents, giving dimension $2(t+1)-m=1$.

Relabelling $a,b,c$ acts on both $T,T'$ by the same integral linear transformation permuting $U,V,U-V$ up to signs. For instance swapping $a,c$ swaps $U,V$, and swapping $a,b$ gives $(U-V,-V)$. Each generator $g$ is an involution, so uniqueness gives $R(gT)=\pm gR(T)$. Thus $|P_0|$ does not depend on the ordering. The same holds for the largest absolute value of the three components $H_0,-L_0^*,H_0+L_0^*$.

\lh{Nonzero case.} In the splitting field the Galois group is transitive on omitted indices. If $P_0\ne0$ for one triangle it is nonzero for all. Each omitted index occurs equally often in the absolute norm of $P_0/\delta_l$. Hence
\[
                         \prod_l |P_0(l)|\ge |D|. \tag{6}
\]

\lh{Zero case.} Otherwise $R(T)=c_lT'$ with $c_l\ne0$ by (5). The modulus of $c_l$ is invariant under relabelling. Now (5) gives
\[
 |P_1(l)|= B_t C_t |UV(U-V)|^m/|c_l|\ne0,
\]
also independent of ordering. The same norm argument for $P_1/\delta_l$, using $\prod_l|L_l(P)|=1$, gives
\[
                 \prod_l |c_l|\le (B_t C_t)^4 \e^{(m-1)d}. \tag{7}
\]
These arguments use transitivity on single roots only. No transitivity on triples or unordered pairs is necessary.

\start{The nonzero alternative}
\fref{The product of the four small edges supplies the discriminant factor, even near a cusp.}
By the coefficients of (4), for $z=U/V$,
\[
 H_0=(-1)^t B_t U^m V^t\,\mathbb E(1-zY)^t,\quad
 Y\ \text{has density proportional to } y^t(1-y)^t\quad (0<y<1).
 \tag{8}
\]
Indeed the $j$th moment is $\prod_{h=1}^j(t+h)/(2t+1+h)$ by integration. For $u=|U|/M_l$ and $v=|U'|/M_l'$, the coefficient bounds give
\[
 \frac{|P_0|}{M_l^n M_l'}\le
 B_t(1+u)^t u^m+A_t(1+u)^n v. \tag{9}
\]
For the first term expand (8) and majorize $|V|$ by $M_l$. For the second use $\binom{2t-j}t\le A_t$ on the low block.

Write $w=\min(y,mx)$. For each $l\ne i$ the right side of (9) is at most
$(A_t+B_t) r^{4t+2m}\sigma_l\e^{-w}$ since $u<.001$, $n\le4t$. For $l=i$ each block has coefficient sum in absolute value at most $2^t B_t$ by (8) and the swap symmetry. Retaining $u^m$ or $v$ gives the bound $2^{t+1}B_t r^m\sigma_*$. Multiplying, (2), (3) and (6) yield
\[
 \begin{split}
 3w&\le nx+y+(12t-4)K+E_t,\\
 E_t&=\log\big(2(A_t+B_t)^3\,2^{t+1}B_t r^{12t+7m+n+1}\big)<9t. \end{split} \tag{10}
\]
Here $E_t/t<8.89,7.90,7.74$ respectively at $t=1,2,3$. For $t\ge4$ use $A_t\le4^t$ and $B_t\le(27/4)^t$. The latter follows by successive ratios, or by bounding $\binom{3t}t/(27/4)^t$ by its first value $4/9$ and the extra ratio by $3/2$. Then
\[
 E_t/t\le4\log(27/4)+\log2+
 \frac{2\log2+3\log(1+(16/27)^4)}4+38\log r<8.81.
\]

\start{Uniform lower bounds on a block}
\fref{Needed in the zero alternative. The triangle may be complex and need not be thin.}
In (8) write $S=2Y-1$, $v=-z/(2-z)$ and $Q_j=\mathbb E(1+vS)^j$. Then the expectation in (8) is $(1-z/2)^t Q_t$. We have $Q_0=Q_1=1$, and
\[
 (2t+j+1)Q_j=2(t+j)Q_{j-1}+(j-1)(v^2-1)Q_{j-2},\qquad j\ge2. \tag{11}
\]
Indeed integrate the derivative of $(1-S^2)^{t+1}(1+vS)^{j-1}$ between $-1$ and 1 and use $v^2 S^2=((1+vS)-1)^2$.

If $|1-v^2|\le4/3$, induction gives $|Q_j/Q_{j-1}|\ge2/3$ through $j=t$. For the induction step, with $\lambda=(j-1)/(2t+j+1)<1/3$, the bound is $1+\lambda-2\lambda$. When $|1-v^2|\le1$ the same method gives ratios at least one.

\lh{Choice of orientation.} Put $|V|=M_l$ and let $u=|U|/M_l$, $a=|U-V|/M_l$. Then
\[
 |1-v^2|=\frac{4a}{2+2a^2-u^2}.
\]
If the smaller remaining length is at most $M_l/2$, put it at $a$. This gives $u\ge1/2$ and $4a/(1+2a^2)\le4/3$. Otherwise put the smaller at $u$, giving $4a/(2+a^2)\le4/3$. Since $|1-z/2|\ge1/2$,
\[
                  |H_0|\ge \frac{B_t M_l^n}{2\cdot12^t}. \tag{12}
\]
For the three triangles $l\ne i$ choose the small edge at $a<.001$. Then $u\ge.999$, $|1-v^2|\le.004$, and
\[
                  |H_0|\ge \frac{B_t M_l^n}{2.01^t}, \tag{13}
\]
since $.999^3/2>1/2.01$. The freedom to reorder in this estimate comes from the invariance of $|c_l|$ in QM4.

\start{The zero alternative and the bound}
\fref{All interpolation orders are available. There is no truncation depending on a height window.}
Suppose $P_0=0$ for some $t$. Since $|c_l|\ge |H_0|/M_l'$, (2), (12) and (13) give
\[
 \prod_l|c_l|\ \ge\
 \frac{B_t^4 r^{-3n-1}\exp(4(n-1)K+nx-y)}
 {2\cdot 12^t\, 2.01^{3t}}.
\]
Comparing with (7), using $d\le12K$ and $C_t\le4^t$, yields
\[
 y\ge nx-12tK-10.84t. \tag{14}
\]
Indeed $3\log2.01+\log24+4\log4+13\log r<10.84$.

Take $l\ne i$ with $\sigma_l=1$, put its small edge at $U$, and use $|V|=M_l$. Now $u\le.001$, $u\le a$ and $|1-z/2|\ge.999$. The second orientation estimate in QM6 gives $|1-v^2|\le4/3$ also here. From (8), (11), and the low-block bound,
\[
 \frac{r^2\e^{-y}}{1-r^2\e^{-y}}\ge
 \left|\frac{U'}{V'}\right|=\left|\frac{H_0}{L_0^*}\right|
 \ge\frac{B_t u^m(.999\cdot2/3)^t}{A_t r^{4t}}\ge2^{-t}\e^{-mx}.
\]
The denominator on the left allows the larger long edge to switch at $Q$. Thus $y\le mx+.70t$. Together with (14), this implies $x\le12K+11.54$.

\lh{Conclusion.} If $x>12K+12$, (10) applies for every $t$. With $c_t=(12t-4)K+9t$ it excludes
\[
 \frac{(3t+1)x+c_t}{2}<y<(3t+2)x-c_t.
\]
By (1) $y$ exceeds the first left endpoint. Consecutive intervals overlap because $3t(x-12K)>9(3t+1)$, and their right endpoints tend to infinity. This contradiction proves
\[
          \boxed{\text{Two marks isolated at the same root imply }
                      \min(x(P),x(Q))\le12K+12.}
\]

\start{Consequences of the common-root estimate}
\fref{This reduction is unconditional and applies to any signature.}
Let $r_1$ be the number of real roots. All but at most $r_1$ marks satisfy
\[
                  x(P)\le 12K+12,\qquad A(P)\le \e^{7K+6}. \tag{15}
\]
Indeed a larger mark has one isolated real root by QM1, and no two larger marks can use the same root. In particular seven marks for a totally real quartic, or five in mixed signature, require at least three marks satisfying (15). With no real roots all marks even satisfy $x\le12$.

\lh{An additional gap.} For three marks at a given isolated root in increasing order $x_1,x_2,x_3$, (1) and (15) for the earlier of the last two give
\[
 x_1\le(8K+12+4\log3)/3.
\]
Four such marks are impossible. Otherwise $x_3\le12K+12$, whereas iterating (1) twice gives $x_3\ge9x_1+16K-16\log3>12K+12$.

\lh{Integral representatives.} In any chart in (15), changing the companion column by a multiple of $P$ translates all four roots by the same integer. Place their real mean in $[-1/2,1/2]$. Then $|\beta_j|\le A+1/2$ by convexity of the disk about each vertex. In the resulting monic integral polynomial, the coefficient of degree $4-j$ has modulus at most
\[
                  \binom4j\big(\e^{7K+6}+1/2\big)^j .
\]
This is a finite range at bounded $K$. It is much too large to be a practical census by itself.

\lh{Limitation.} A bound on $d$ is not an upper bound on $K$ by the product identity in QM1. One must also control the ratio of the smallest complementary product to the largest. Nor does (15) bound the last mark at each real root. The following mixed argument takes its window from the earlier height calculation instead. The use of (15) is identified in QM17 and QM23.

\start{The mixed plane and the hypothesis}
\fref{Here and through QM27 the quartic has two real roots, numbered 1 and 2.}
Put $b_{ij}=\log|\alpha_i-\alpha_j|$ and
\[
 \log s_i=\tfrac14\sum_{j<k} b_{jk}-\tfrac12\sum_{j\ne i} b_{ij},
 \quad r_i=s_iL_i,\quad g_i(P)=\log|r_i(P)|.
\]
Thus $\prod s_i=1$, $\sum g_i=0$, and $\Delta_{ij}=|\det(r_i,r_j)|$ has log $(b_{ij}+b_{kl})/2$ on complementary pairs. By conjugation the four crossing lengths are $\e^k$, and $\Delta_{12}=\Delta_{34}=\e^{k-a}$. Hence $k=d/12+a/3$. This $k$ may be smaller than $K$ of QM1.

For $i<j$ let $q_{ij}=|\log(\Delta_{ih}/\Delta_{jh})|$ with either other index $h$. The following is the only height input in the mixed proof. Assume, on the marks to be counted,
\[
 \Xi(P)=\sum_{i<j}\max(|g_i-g_j|,q_{ij})\le3L,\qquad
 L=22.328444\,d+1260. \tag{16}
\]
The identity for $\Xi$ and the conditional bound (16) are those of Q14. QM22--QM27 treat the interval $1000\le d<1400$.

\lh{Elementary claim.} Assuming (16), $d\ge1400$ permits at most four mixed marks. Indeed the sum of the pairwise distances of four real numbers is three times the range plus the middle gap. Also $\sum q_{ij}=4|a|$. We may therefore use
\[
               |g_2-g_1|\le L,\qquad |a|\le 3L/4 .
\]

\start{Exact real and angular coordinates}
\fref{The argument at the complex place must be retained.}
In the basis $r_1,r_2$ the two coefficients of $r_3$ have modulus $\e^a$ by the crossing lengths. After a phase rotation, sign choice on a real row and choice of conjugate,
\[
 r_3=\e^a(r_2-\lambda r_1),\qquad |\lambda|=1,\quad
 c=\Re\lambda\ge0,\quad E=2\Im\lambda=\e^{-2a}.
\]
The last equality follows from $\Delta_{34}$. In particular $a\ge-\log(2)/2$, so $k>116$ for $d\ge1400$ and $k>83$ throughout $d\ge1000$. For each mark put
\[
 \begin{array}{lll}
 Z=r_2/r_1\in\R^\times,&t=\log|Z|,&\sigma=\operatorname{sign}Z,\\
 X=\log|Z-\lambda|=g_3-g_1-a,&Y=\log|1-\lambda/Z|=g_3-g_2-a,& H=X+Y .
 \end{array}
\]
Direct substitution gives
\[
 X-Y=t,\quad H=\log(2\cosh t-2\sigma c),\quad
 g_3=a/2+H/4,\qquad X,Y\ge-2a-\log2. \tag{17}
\]
For $Y$ use $|1-\lambda/Z|=|1/Z-\bar\lambda|$. The angle is recorded by
\[
 \Omega=\frac{Z-\lambda}{Z-\bar\lambda},\qquad
 |\Omega-1|=E\e^{-X},\qquad
 |\Omega/\lambda^2-1|=E\e^{-Y}. \tag{18}
\]
Interchanging $X,Y$ by replacing $Z$ by $1/Z$ sends $\Omega$ to $\lambda^2/\Omega$. Both formulas remain valid.

For two marks, priming the second set of coordinates, the exact determinant is
\[
 \e^k|[P,Q]|=\e^{-(H+H')/4}
 \frac{|Z-Z'|}{\sqrt{|ZZ'|}} . \tag{19}
\]
Indeed $g_1=-a/2-H/4-t/2$ and $\Delta_{12}=\e^{k-a}$. In particular the left side is at least $\e^k$ for distinct marks.

Every integral affine relation on $(X,Y)$ gives a product of units with all log moduli zero. This unit is $\pm1$ since the field has a real embedding. Hence the same coefficients give an exact multiplicative relation on $\Omega$, by taking the quotient of the two complex embeddings. The converse is not needed.

\start{A six-sided area bound}
\fref{The short diagonal can come from a real quadratic subfield.}
Differences of marks belong to the log group $\Lambda$ of units of $\Z[\alpha_1]$, in coordinates $(x,y)=(v_3-v_1,v_3-v_2)$ for conjugate log moduli $v_i$. Set
\[
 D_*=d-12\log2,\qquad N(x,y)=|x-y|+2|x|+2|y|.
\]
For a quartic unit, $N=\sum_{i<j}|v_i-v_j|\ge D_*$. Indeed its power order has discriminant divisible by $D$, while each conjugate difference has modulus at most twice the larger modulus. Sum logarithms and use $\sum v_i=0$.

For a quadratic unit the two real images are equal, and the two complex places carry the other real value. Hence $(x,y)$ is diagonal. Write the moduli as $\e^{\pm h}$. On the four crossing edges the product of $(u_i-u_j)/(\alpha_i-\alpha_j)$ is a nonzero rational integer, by polynomial division in the order and Galois invariance of the unequal-image pairs. Its denominator in absolute value is $\e^{4k}$, since the balancing factors cancel. Thus $\e^h+\e^{-h}\ge\e^k$, giving first $h\ge k-\log2$, then $h\ge k-.001$. In particular $|x|=2h\ge D_*/6$.

The log group is discrete by these bounds. For rank two let $V$ be its covolume. The ball $N\le1$ has vertices $\pm(1/3,0),\pm(0,1/3),\pm(1/4,1/4)$ and area $5/18$.
\[
 \begin{array}{ll}
 \text{Ordinary case, no }0<N<D_*: &V\ge 5D_*^2/72,\\
 \text{Short diagonal case}:& V\ge D_*^2/18 .
 \end{array} \tag{20}
\]
The first bound is Minkowski's planar theorem. In the second take the shortest diagonal generator $(w,w)$, $D_*/6\le w<D_*/4$. The projection $x-y$ is cyclic. Lift its least positive value $\rho$ with $|(x+y)/2|\le w/2$. Since $N=\rho+4\max(\rho/2,|(x+y)/2|)\ge D_*$, we have $\rho\ge D_*/3$. Thus $V=w\rho$. The diagonal generator is quadratic, so its complex quotient is 1. In this case the angle character on $\Lambda$ factors through $x-y$.

\start{Separating the marks}
\fref{Use the two tails $t\ge16$, $t\le-16$ and the center $|t|<16$. In counts, a tail or a center means a mark in the corresponding region. The height of a tail mark is $u=|t|$.}
On the positive tail let $u=t$. Then $|Y|\le1.001\e^{-u}$ by the logarithm series, $X=u+Y$. On the negative tail let $u=-t$ and interchange $X,Y$. In either case $|H-u|<.001$. In the center,
\[
             -4a-\log4\le H<16.001,\qquad X,Y<16.001.
\]
For the lower bound use (17) and for the upper bound $|Z-\lambda|\le1+|Z|$ and its reciprocal version.

\lh{Three elementary gaps.} For two marks on the same tail in order $u\le u'$, for two central marks, and for a tail and a center $C$, respectively,
\[
 \begin{split}
 u'&\ge 3u+4k-3,\\
 |H-H'|&\ge4k-35>429,\\
 u&\ge4k+H_C-35 . \end{split} \tag{21}
\]
For the first use $|Z-Z'|/\sqrt{|ZZ'|}\le 2\e^{(u'-u)/2}$ in (19), and for the third use $2\e^{(u+16)/2}$. For the second instead use $|Z-Z'|\le\e^X+\e^{X'}$ to get
$\e^k\le2\exp(|H-H'|/4+8)$. The same center gap gives changes of $X,Y$ in the direction of increasing $H$ exceeding 198.

\lh{Integer relations.} For $d\ge1400$ the following roundings follow from (16), (20). Write $V_o=5D_*^2/72$, $V_s=D_*^2/18$.
\[
 \frac{V_o}{L+1}>4.13,\quad
 \frac{V_s}{L+1}>3.30,\quad
 \frac{(L+1)^2}{V_o}<7870,\quad
 \frac{(L+1)^2}{V_s}<9840 .
\]
Both $X,Y$ lie in $[-2a-\log2,L+1]$ by (16)--(17), hence have range at most $2.5L+2$. In rank two any four points admit a relation with absolute coefficient sum at most $250000$. In a lattice basis take the signed three-point affine minors. Each has modulus at most $(2.5L+2)^2/V<62000$, using the area of the containing rectangle to bound twice the area of a triangle. If all minors vanish or the group has rank one, take any three collinear points. Their log differences are nonzero since a unit of zero log is $\pm1$. Divide signed differences along the line by the primitive step. As $N\ge2D_*/3$ and differences have $N\le6(2.5L+2)$, coefficients below 600 suffice.

\start{Three marks and four marks on tails}
\fref{The angle identity replaces the false no-three-collinear rule.}
For collinear points with distinct $t$ and $|\Delta Y/\Delta t|\le.02$ (or with $X$ instead), the positive $t$ step of the primitive vector on the line is at least $D_*/3.08$. Indeed it is off the diagonal, and $N\le3.08|\Delta t|$. Thus any three such points with $t$ range at most $L+16$ admit a nontrivial integral affine relation, with each coefficient of modulus at most $80$, by dividing the signed $t$ differences by the primitive step. All three coefficients are nonzero.

\lh{Three on one tail are impossible.} Their absolute affine determinant is at most $5(L+1)\e^{-16}$ by the narrow transverse range, less than $V_s$. Hence they are collinear, also if the log group has rank one. They satisfy the slope bound by (21). Use their angle relation and principal logs relative to 1 on the positive tail, or $\lambda^2$ on the negative tail. By (18) each log has modulus between $.999 E\e^{-u}$ and $1.002 E\e^{-u}$. The weighted sum has modulus below one and exponentiates to one, so is zero. The term with smallest $u$ dominates the other two by (21), a contradiction.

\lh{Four tail marks give two on each tail.} Write $A,D$ on the positive and $B,F$ on the negative tail, in order. The determinant of $D-A,F-B$ in the plane is nonzero by (21) and the transverse errors. For the signed-minor relation of QM12 the absolute net coefficient on the negative pair is
\[
                   m=|\det(D-A,F-B)|/V\le (L+1)^2/V .
\]
This follows by adding the two signed minors, or taking $A$ as origin. The total error in the angle relation after replacing the angles by their references is at most $250000\cdot1.002 E\e^{-16}<.029 E$ in radians. In the ordinary case $a\ge3.60$ would give
\[
 E\le m\cdot2\arcsin(E/2)\le7870\cdot1.001\e^{-7.20}<5.90 .
\]
This is farther than $.029E$ from $2\pi\Z$, impossible. Thus four tail marks require $a<3.60$ in the ordinary case.

\start{The short diagonal and two centers}
\fref{The large-cluster argument uses only one four-point dependence.}
In the short diagonal case of QM11 let $h=(t_D-t_A)/\rho$, $j=(t_B-t_A)/\rho$. These are integers with $1\le h\le71$, $|j|\le142$. The factorization of the angle character gives
\[
                 (\Omega_B/\Omega_A)^h=(\Omega_D/\Omega_A)^j .
\]
If $a\ge1.25$, then $E\le h\cdot 2\arcsin(E/2)<5.84$. The tail errors total below $.001 E$, impossible. Thus four tail marks require $a<1.25$ in this case.

\lh{Suppose five marks include at least two centers.} By (21) and the center range we have $a>101$. Thus four tail marks are impossible. Remove the center of smallest $H$. For every remaining center $X,Y\ge-2a-\log2+198$, so $|\Omega-1|\le2\e^{-198}$. Both types of tail also have $|\Omega-1|<3\e^{-198}$ by (18). Use the four-point relation of QM12. Call a mark supported if its coefficient in this relation is nonzero. The sum of its weighted principal logs of $\Omega$ is zero, since its modulus is below one. It must involve a center. A relation on at most three tails would need three on one tail, already excluded, or a pair on one and a singleton on the other. Such a triple has nonzero determinant by (21) and the transverse bounds. Indeed the slope across the pair has magnitude at most $3\e^{-16}/(u'-u)$, and from the earlier of the pair to the opposite tail the change along the pair's axis is at most $u+.001$, while the transverse change exceeds 15.

Choose the supported center $C$ of smallest $X$. If $X_C<-16$, its log has modulus at least $.999 E\e^{-X_C}$. Other centers cost at most $1.001E\e^{-X_C-198}$ each, and tails at most $1.002E$ each. Even with the coefficient sum bound these cannot cancel. Otherwise $X_C\ge-16$, $Y_C\ge-32$, $H_C\ge-48$. There are no other supported centers, by the gap in $X$. Every supported tail has $u\ge4k-83>380$ by (21).

\start{Projection and the one-center case}
\fref{The center need not be near an axis. Both signs of the real quotient were kept in (19).}
Interchange $X,Y$ if necessary so that at most one supported tail $B$ is negative. Write $p_C,p_B$ for the weights and put $p_B=0$ when absent. The new angles are $\lambda^2/\Omega$ if switched, and are still close enough to 1 for the log sum to vanish. Projection onto $Y$, and the angle sum, give respectively
\[
 379 |p_B/p_C|\le |Y_C|+10^{-130},\qquad
 .999\e^{-X_C}\le1.002 |p_B/p_C|+10^{-130}.
\]
Indeed each positive tail contributes at most $1.002\e^{-380}$ before weighting, dividing the angular estimate by $E$. On a negative tail $Y_B>379$ and $\e^{-X_B}\le1.001$. But $\e^{X_C}|Y_C|<237$. For $X_C\le2$ this follows from $|Y_C|\le32$. Otherwise $|Z|\ge\e^{X_C}-1$ so $|Y_C|\le 1/(\e^{X_C}-2)$. Because $X_C<16.001$ the two displayed inequalities contradict this bound. This excludes two or more centers in a set of five.

\lh{Exactly one center.} By QM13 at most four marks lie on the tails. Thus we have one center $C$ and two marks on each tail. In the ordinary case $X_C,Y_C>-7.894$ since $a<3.60$. In the short diagonal case both exceed $-3.194$ since $a<1.25$. In both, (21) gives $u>410$ for every tail.

For the positive pair and $C$ the affine determinant is at most
$(L+1)(|Y_C|+.001)$ by expanding along $Y$. The corresponding estimate at the negative pair uses $|X_C|$. If $X_C\ge3.29$, then $|Y_C|\le1/(\e^{3.29}-2)$, giving collinearity at the positive pair by QM12. The slope bound of QM13 holds since $u>410$, so its three coefficients are at most 80. Now $|\Omega_C-1|\le2\e^{-3.29}$, the absolute weighted sum of principal logs is below 6.1, and the center term dominates since $X_C<16.001$. This is impossible. By symmetry $Y_C<3.29$ also. In the short diagonal case both triples are collinear. In the ordinary case, if one is collinear, say at the positive pair, the slope of that pair gives $|Y_C|<.001$ by extrapolation over $u+16<u'-u$. Then $1\le \e^{X_C}(1+\e^{-Y_C})$ gives $X_C>-.70$, forcing the other collinearity too. Otherwise both determinants are nonzero and QM17 applies.

\start{Two collinear triples cannot coexist}
\fref{A first-order complex argument. There is no integer-rounding condition on the centered quartic.}
For the two pairs ordered by $u$ let $p_1,q_1$ be the reciprocals of their real $Z$ values on the positive tail, and $p_2,q_2$ the $Z$ values on the negative tail. Set $\lambda_1=\lambda,\lambda_2=\bar\lambda$ and
\[
 z_1=Z_C/(Z_C-\lambda),\qquad z_2=-\lambda/(Z_C-\lambda),
 \qquad z_1+z_2=1 .
\]
Put $\eta=\max_i|p_i|<\e^{-410}$. By (21), $|q_i|<\e^{-460}|p_i|$. The slope test of QM13 applies to both triples since both center coordinates have modulus below 8. Taking the quotient $r_3/r_2$ at the first pair or $r_3/r_1$ at the second and normalizing by the center gives
\[
 \{z_i(1-\lambda_i p_i)\}^{b_i}
 \{z_i(1-\lambda_i q_i)\}^{c_i}=1,
 \quad 0<|b_i|,|c_i|,|b_i+c_i|\le80 .
\]
Thus $|\log|z_i||\le320\eta$ and $\big||z_i|^2-1\big|\le1000\eta$. Subtracting the two squared moduli gives $|\Re z_1-1/2|\le1000\eta$. It follows that $|z_i-\omega_i|\le10^4\eta$ for conjugate sixth roots $\omega_i$ with real part $1/2$, and $1/2<|Z_C|=|z_1/z_2|<2$.

Take principal logs of $z_i/\omega_i$ and $1-\lambda_i p_i,1-\lambda_i q_i$. Six times the weighted sum exponentiates to 1 and has modulus below 1. Expand using $|\log(1+w)-w|\le2|w|^2$ for $|w|<1/2$. With $w_i=(b_ip_i+c_iq_i)/(b_i+c_i)$ real this gives
\[
             |z_i-\omega_i-z_i\lambda_i w_i|\le10^{11}\eta^2 .
\]
Sum over $i$. Since $z_1\lambda=-Z_C z_2$, $z_2\bar\lambda=-z_1/Z_C$, the two real directions have determinant $|\Im z_1|>.8$. Inversion gives $|w_i|\le10^{13}\eta^2$, whereas one has $|w_i|\ge\eta/160$. This eliminates the collinear case.

\start{Two unit minors leave a finite problem}
\fref{The noncollinear case. Here $A,D$ denote the positive pair and $B,F$ the negative pair.}
Use lower-case $u=t_A$, $v=-t_B$, $w=\min(u,v)>410$, $\eta=\e^{-w}$. Write the center as $(-b,-b')$. Identify a mark with its point in the plane. Put
\[
 P=A-C,\quad Q=B-C,\quad R=D-A,\quad S=F-B,
 \qquad [T,T']_\Lambda=\det(T,T')/V.
\]
By QM15 both relevant determinants are nonzero. Since $V_o/(L+1)>4.135$ and both center coordinates are below 3.29,
\[
 4.13<b,b'<7.9,\qquad [R,P]_\Lambda=[Q,S]_\Lambda=1. \tag{22}
\]
Indeed their moduli are less than $7.901/4.135<2$, and their signs follow from the axes. In particular $0<a<3.60$. Since $V_o/(L+1)>8$ at $d=2700$ and increases, $d<2700$ and $L<62000$. At $d\ge2600$ one could already stop without a finite test by using $a<3.56$ in the ordinary case as in QM20.

In the present labelling $K=k$. At $t>410$ the crossing edges $13,14$ have length $\e^{k+t/2}$ in the chart, $23,24$ have length $\e^{k-t/2}$, and $34$ has length $\e^{k-2a-H/2}$. Hence the isolated vertex is 1, and $x\ge t$. Likewise the negative tail isolates vertex 2. By QM7 applied to both pairs,
\[
                       u,v\le12k+12<d+27 .
\]
The small member of each pair has $x\le12k+12$ since $x=\max(|t|,H,-4a-H)$ differs from $|t|$ by less than $.001$ there and (21) orders the pair.

Define the positive integers $m=[R,S]_\Lambda$, $s=[P,S]_\Lambda$, $r=[R,Q]_\Lambda$, $I=[P,Q]_\Lambda$. Directly,
\[
  mP=sR+S,\quad mQ=R+rS,\quad sr-1=mI,\quad IR=rP-Q. \tag{23}
\]
Interchange tails so $s\le r$. This preserves the normalization by QM10.

\start{Recovering the two real scales}
\fref{All approximations below have error controlled by the first, smaller tail height.}
Write $R=(U,0)$, $S=(0,U')$, $P=(u+b,b')$, $Q=(b,v+b')$, each with errors at most $3\eta$ per component. From QM12 and QM17,
\[
 m<7900,\qquad s,r\le\frac{(d+36)(L+1)}{V_o}<360,\qquad
 I\le\frac{(d+36)^2}{V_o}<16 .
\]
Substitution in (23) gives
\[
 |U-mb|,\,|U'-mb'|<10^5\eta,\qquad
 |u-(s-1)b|,\, |v-(r-1)b'|<10^8\eta.
\]
Consequently $s\ge50$, and $|V-mbb'|<10^{11}\eta$ by expanding $\det(R,S)/m$. Since $V_o>134400$, we have $m\ge2100$.

\lh{Angles.} In $\R/(2\pi\Z)$ write $\theta=\arg\Omega_C$, $\phi=\arg\lambda^2\in(0,\pi]$. The four angle increments on $P,Q,R,S$ are respectively $-\theta,\phi-\theta,0,0$ with errors at most $6\eta$ by (18). Thus (23) puts $m\theta,m\phi$ within $2\cdot10^5\eta$ of multiples of $2\pi$. Choose the corresponding integers $j,h$ modulo $m$. The last relation in (23) forces
\[
 (r-1)j+h\equiv0\pmod m,
\]
since the error after multiplication by $m$ is below $10^9\eta$. The two chords in (18) give, with $B_1,B_2$ positive,
\[
 B_1=\frac{\sin(\pi j/m)}{\sin(\pi h/m)},\qquad
 B_2=\frac{|\sin(\pi(j-h)/m)|}{\sin(\pi h/m)},\quad
 |\log B_1-b|,\,|\log B_2-b'|<10^{10}\eta. \tag{24}
\]
Indeed $E>\e^{-7.2}$ and the chords at the center have lengths $E\e^b,E\e^{b'}$. Thus $0<h<m/2$ and $0<j<m$, $j\ne h$. Since $B_1>61$, $\sin(\pi h/m)<1/61$, implying $h/m<1/180$ by concavity on $[0,\pi/6]$.\par

\start{Integer trace and second coefficient}
\fref{The small real conjugate may change sign. Its entire contribution is in the error budget.}
Because $||Z_C|-1|\le |Z_C-\lambda|$, we have $|b-b'|=|\log|Z_C||<.017$. Thus $s\le r$ gives $u\le1.01w$ by QM18. The fixed mark $A$ therefore suffices for the precision argument, even if $v<u$.

Take the quartic unit $\gamma=L(A)/L(C)$. Use the two real embeddings in the order of the tails and choose the complex embedding giving the angle in QM10. Put
\[
 G=(B_1^s B_2)^{1/4},\qquad z=\cos(\pi j/m).
\]
If $P=(x,y)$, its complex modulus is $G_0=\exp((x+y)/4)$ and its real moduli are $G_0\e^{-x},G_0\e^{-y}$. From QM18,
\[
 |x-s\log B_1|,\ |y-\log B_2|<10^{14}\eta,\qquad
 |\cos(\arg\gamma_3)\mp z|<10^6\eta
\]
for one sign, since $2\arg\gamma_3=\arg(\Omega_A/\Omega_C)$ modulo $2\pi$. The tiny real modulus is at most $2G_0\eta$ and $G\le\e^{.253w+5}$. The real trace and the second elementary symmetric coefficient of all four conjugates are integers. Consequently, for one common sign $\epsilon=\pm1$,
\[
 \begin{split}
 \operatorname{dist}\big(G(2z+\epsilon/B_2),\Z\big)&<10^{-50},\\
 \operatorname{dist}\big(G^2(1+2\epsilon z/B_2),\Z\big)&<10^{-50}. \end{split} \tag{25}
\]
Indeed absorb an overall sign in the trace. In the second expression the complex pair contributes $G_0^2$ and its products with real conjugate 2 contribute $2G_0^2(\pm\e^{-y})\cos(\arg\gamma_3)$. The other products contain real conjugate 1. Using $|\e^\delta-1|\le2|\delta|$ for $|\delta|\le1/2$, both total errors are bounded by $10^{17}\eta G^2<10^{-50}$ for $w>410$. This test uses the trace in the quartic field and counts all four embeddings even in the presence of a subfield.

\start{Exhaustion of the integer data}
\fref{The proof uses \textnormal{\ttfamily trace\_sieve.py}, with only Python integer arithmetic.}
Loop over $50\le s\le r\le360$ and $1\le I\le16$. Require $m=(rs-1)/I$ integral in $[2100,7900]$. Take $1\le h\le m/180$. The congruence in QM18 is soluble only if $g=\gcd(r-1,m)$ divides $h$. In that case invert $(r-1)/g$ modulo $m/g$ and take all $g$ lifts of $j$. Exclude only $j=0,h$ and the following proved filters.

By QM18 and $|b-b'|<.017$ both $\log B_i$ exceed each of
\[
  \sqrt{134000/m}-.03,\qquad 400/(s-1),\qquad \log61 .
\]
Indeed $mbb'>134000$ and $(s-1)b>410$ with $s\le360$. Both $B_i<2700$ by (22), (24). Put
\[
 N=\max\{\lfloor100\sqrt{134000/m}\rfloor-3,
                     \lfloor40000/(s-1)\rfloor-1\},
\quad M_0=\max\left\{61000,\sum_{i=0}^{39}
 \left\lfloor\frac{1000N^i}{100^i i!}\right\rfloor\right\}.
\]
Then $1000\min B_i\ge M_0$. From $\sin(\pi h/m)\ge3h/m$ and $\pi<3.142$ we require
$3hM_0\le\min(1000m,3142\min(j,m-j))$. The later fixed-point check allows $2^{-100}$ slack on the scaled lower bound. The upper test at 2700 has slack since $\exp(7.9)<2698$.

\lh{A purely analytic fallback.} If the reader omits the finite calculation, $d\ge2600$ already suffices. There $V_o/(L+1)>7.86$ and $(L+1)^2/V_o<7550$. Repeat QM13 with $a\ge3.56$ to obtain $m\phi<6.12$, again impossible. Hence $b,b'<7.814$ in the ordinary remaining case, incompatible with (22)'s determinant lower bounds. The argument for a short diagonal needs no change.

\start{Fixed-point certificate and outcome}
\fref{Roundoff is bounded here independently of agreement with another implementation.}
Let $B=2^{1400}$ for this paragraph. All stored real quantities are integers divided by $B$. Machin's identity for $\pi$ uses $16\arctan(1/5)-4\arctan(1/239)$, obtained by the tangent addition formula. Each inverse-tangent series uses fewer than 1000 floored terms and stops when the next power is below one scale unit. Thus the error in $\pi$ is below $2^{15}/B$.

For $\exp(i\pi/m)$ the positive term recurrence at the truncated angle $z<.002$ uses $t_i=t_{i-1}z/i$ rounded down, with error per step below $1/B$. The accumulated error per term is below $2/B$ by contraction. When zero is reached the omitted tail is below $3/B$. With at most 220 terms and angle error below $17/B$, the complex error is below $2^{12}/B$. Binary powering to $j$ or $h$ takes at most 26 successive levels of complex multiplication. A level changes a common error $\delta$ to at most $3\delta+2/B$ while $\delta<1/2$. Hence each sine and cosine error is below $2^{-1340}$.

The denominator is above $2^{-12}$ and the numerators, including the subtracted-angle sine, have error below $8\cdot2^{-1340}$. Division gives errors below $2^{-1310}$ in $B_1,B_2$. For retained ratios above 60, every subsequent floored product costs relative error at most $1/B$. Expanding the powering tree uses at most 361 factors. Thus the relative error in $B_1^s B_2$ is below $2^{-1290}$. Integer square roots with the indicated scale shifts give $G,G^2$ to relative error below $2^{-1280}$. The program checks $G<2^{1031}$ and, whenever needed, $G^2<2^{1200}$ on the approximants. Including the final products and rounding, both errors are below $2^{-70}$.

\lh{Result.} Of 172736 coarse tuples, 150891 passed the scale tests. Of 301782 signed cases the trace excluded 301777 and the second coefficient excluded the remaining five. The least respective distances on the two rejection lists exceeded $1.30\cdot10^{-6}$ and $.00846$. Both margins exceed $10^{-12}$, contradicting (25) with room for roundoff. This proves the mixed claim under (16). \hfill$\square$\par

\start{Extending the mixed proof to 1000}
\fref{Additional interval $1000\le d<1400$. The earlier certificate remains independently usable.}
Use (16) unchanged. We need allow minors of modulus two. This section and the next five give all modifications for the additional interval. Write $V_o,V_s$ as in QM12. Evaluating at $d=1000$ gives the lower bounds or upper bounds in this table. The relevant ratios are monotone since $L$ is affine increasing and $D_*=d-12\log2$.
\[
\begin{array}{lrr}
\toprule
 &\text{ordinary}&\text{short diagonal}\\\midrule
 V\text{ lower bound}&68294&54635\\
 V/(L+1)\text{ lower bound}&2.895&2.316\\
 (L+1)^2/V\text{ upper bound}&8150&10200\\
 (d+36)(L+1)/V\text{ upper bound}&360&450\\
 (d+36)^2/V\text{ upper bound}&16&20\\
\bottomrule
\end{array}
\]
Here $k>83$. The three gaps (21) persist with center gap $>297$ and changes in $X,Y$ exceeding 132. Absolute affine coefficients from four points sum to at most 260000 by the rectangle estimate. The collinear bound 80 still holds since $3.08(L+16)/D_*<74$. The three-tail exclusion in QM13 is unchanged. Its four-tail angular error is below $.030E$. In the ordinary case $a\ge3.65$ gives $m\phi\le8150\cdot1.001\e^{-7.30}<5.52$, impossible. In the short diagonal case $h\le72$ and $|j|\le144$ in QM14, so $a\ge1.30$ gives $h\phi<5.36$, also impossible.

With two centers $a>69$. After removal of the center of smallest $H$, all angles are within $3\e^{-132}$ of 1. The first supported center with $X_C<-16$ still dominates, since $260000\cdot1.002(\e^{-16}+\e^{-132})<.030$. Otherwise $H_C\ge-48$, so every supported tail has $u>249$. In the projection of QM15 use 248 in place of 379 and $10^{-95}$ in place of $10^{-130}$. The contradiction persists since $.999\cdot248>1.002\cdot237$. Thus the only case left is one center and two pairs.

\start{Large positive center coordinates}
\fref{At a short diagonal the projection to the real ratio carries extra information.}
At four tails, $X_C,Y_C>-8$ in the ordinary case and $>-3.30$ in the short diagonal case. Every tail has $u>280$ by (21). Suppose $X_C\ge2.31$. Then $|Y_C|\le1/(\e^{2.31}-2)<.13$, so the center and the positive pair are collinear by the area bound. Extrapolate the line through the two tails over $u+16<u'-u$. This gives $|Y_C|<5\e^{-280}$. In particular $|Z_C|=\e^{X_C-Y_C}$.

In the ordinary case we need only rule out $X_C\ge2.88$. Use the three coefficients of QM13 with the complex quotient $1-\lambda/Z$ at these three points. This quotient is a fixed multiple of $r_3/r_2$, so the product with these exponents is one. The weighted principal logs have total absolute value less than 5.2, using $80/(\e^{2.88}-2)<5.1$. The center dominates, since $|Z_C|\le\e^{16}$ and the other two reciprocal moduli are below $\e^{-280}$. This is impossible.

\lh{Short diagonal.} Use the first marks $A,B$ as in QM17. Even if $a<0$, their sizes satisfy $u,v\le d+30$. Indeed $K=k+\max(0,-a)$, and the chart formula is
$x=\max(|t|,H,-4a-H)+2(k-K)$. The tails are isolated at their respective roots as before, giving the bound from QM7. Put $i=(t_A-t_C)/\rho$, $j=(t_C-t_B)/\rho$. These are positive integers at most 3 since $3(d+46)/D_*<4$. Thus
\[
          (\Omega_A/\Omega_C)^j(\Omega_B/\Omega_C)^i=1.
\]
But $|1/Z_C-2c|=|Z_C||\e^{2Y_C}-1|<10^{-100}$. Consequently $\Omega_C$ differs from $\lambda^4$ by less than $10^{-98}$, on substituting $1/Z_C=2c$ in $(1-\lambda/Z_C)/(1-\bar\lambda/Z_C)$. Also $10^{-8}<\pi-\phi=2\arcsin c<.11$. Thus $(i+2j)\phi$ cannot be within $10^{-90}$ of $2\pi\Z$, a contradiction. We have ruled out $X_C\ge2.31$ here. By symmetry the bounds hold on $Y_C$ as well.

\start{The determinant matrix in the extension}
\fref{Use exactly the orientations of QM17.}
If one of the triples is collinear, the extrapolated transverse coordinate has modulus below $5\e^{-280}$. The inequality $1\le \e^{X_C}(1+\e^{-Y_C})$ or its reverse, with QM23, puts the other determinant strictly below $V$. Thus both triples are collinear and QM16 works with $\eta<\e^{-280}$, $|q_i|<\e^{-800}|p_i|$. For collinear points the tiny slope of the line through the tail pair suffices for the coefficient bound.

Otherwise let $p=[R,P]_\Lambda$ and $q=[Q,S]_\Lambda$. Both are positive by QM23 and the determinant lower bounds. With $b=-X_C,b'=-Y_C$,
\[
\begin{array}{lccc}
 & b,b'&p,q& |b-b'|\\\hline
 \text{ordinary}&(2.89,8)&1,2&<.11\\
 \text{short diagonal}&(2.31,3.30)&1&<.11
\end{array}
\]
For example $pV\le(L+1)(b'+.001)$, and $|\log|Z_C||\le-\log(1-\e^{-b})$. When a minor is 2, $\max(b,b')>5.788$ and $|\e^b-\e^{b'}|\le1$ by the reverse triangle inequality on $Z_C$ and $\lambda$. Then $\min(\e^b,\e^{b'})>319$.

The identities, with $m,s,r,I$ as before, are now
\[
 \begin{gathered}
 mP=sR+pS,\quad mQ=qR+rS,\quad sr-pq=mI,\\
 IR=rP-pQ,\quad IS=sQ-qP.
 \end{gathered}
\]
Order the tails so $s/q\le r/p$. Put $w=\min(u,v)>280$ and $\eta=\e^{-w}$. As $L<33000$, QM18 gives by the same component estimates
\[
 |u-(s/q-1)b|,\ |v-(r/p-1)b'|<10^8\eta,\qquad
 \left|V-\frac{mbb'}{pq}\right|<10^{11}\eta.
\]
In detail, the first component of $mQ$ gives $|qU-mb|<10^5\eta$ and the second of $mP$ gives $|pU'-mb'|<10^5\eta$. Substitute back and use $mV=\det(R,S)$. In particular $s\ge35q$ and $u\le1.05w$.

\start{The additional enumeration}
\fref{Proof program \textnormal{\ttfamily extend.py}. The inputs are only the integer ranges in this section.}
Use QM22 for upper bounds on $m$, $s,r$ and $I$, all inclusive. The volume formula gives $m\ge1050pq$ in the ordinary case and $m\ge4900$ for a short diagonal. Loop over both cases and all allowed ordered $(p,q)$. For each $s\ge35q$, $r\ge\lceil sp/q\rceil$ and $I\ge1$, require $m=(rs-pq)/I$ integral. Equation (24) holds with the same log error $10^{10}\eta$ because $E>\e^{-7.30}$. Both inverse relations now require
\[
      (r-p)j+ph\equiv0,\qquad(s-q)j-sh\equiv0\pmod m .
\]
Put $g=\gcd(r-p,m)$. Loop over $1\le h<m/2$ in positive multiples of $g/\gcd(p,g)$, solve the first congruence by inversion modulo $m/g$ taking all $g$ lifts, and test the second. Again exclude $j=0,h$.

\lh{Short diagonal filter.} The angular character factors through $t/\rho$ on differences. The positive step $n=(t_D-t_A)/\rho$ is integral and at most 72. The angle on $R$ has distance at most $6\eta$ from zero. Since the $t$ steps on $P,Q$ are at most 3 in absolute value, their angles multiplied by $n$ differ from zero modulo $2\pi$ by at most $18\eta$. Thus $nj,nh$ are divisible by $m$ by the rounding of QM18. Require $m/\gcd(m,j,h)\le72$.

\lh{Scale filters.} Use $\ell=68200,54600$ respectively, and
\[
 N=\max\{\lfloor100\sqrt{\ell pq/m}\rfloor-12,
                    \lfloor28000q/(s-q)\rfloor-12\}.
\]
Both log scales exceed $N/100$ by QM24. Form $M_0$ as in QM20 replacing 61000 by 17800 in the ordinary case with $pq=1$, 319000 if $pq>1$, or 9900 in the short case. These lower bounds follow from the table and the strict margin for a doubled minor. As $\sin(\pi h/m)<1/9$, the same two upper bounds on $3h M_0$ apply. Keep $1000\min B_i\ge M_0$ with $2^{-90}$ slack, and $B_i\le3000$ since $\e^8<2981$.

\start{Precision for half-integral powers}
\fref{The second coefficient and the sign convention are the same as in QM19.}
The scales from (24) now predict
\[
 G=(B_1^{s/q}B_2)^{1/4},\qquad z=\cos(\pi j/m).
\]
The angle errors used in QM18 remain valid with $3\cdot10^5\eta$ for the two multiples by $m$, since $m\le10200$, $s,r\le450$. Division by $m$ and taking chords leave the log error in (24) below $10^{10}\eta$. Thus $|x-(s/q)\log B_1|,|y-\log B_2|<10^{14}\eta$. The real-conjugate signs again reduce to one common sign in the two tests. We have $G\le\e^{.263w+5}$ by $u\le1.05w$. The two absolute errors in (25) are now at most $10^{17}\eta G^2<10^{-30}$ for $w>280$.

For the retained case $a>0$, so $u<d+27$ and $x=u+b+O(\eta)$, $y=b'+O(\eta)$ with the component errors bounded by $3\eta$. Thus $70<\log G<362$. The program may discard any approximation outside $[2^{100},2^{530}]$. It computes $B_1^s$ first, takes an integer square root with the scale restored when $q=2$, then multiplies by $B_2$ and takes the fourth root as before.

\lh{Integer error bounds.} Use scale $2^{1220}$. Now $\pi/m<.003$, the initial angle error is below 33 scale units, and at most 28 multiplication levels costing $\delta\mapsto3\delta+2^{1-1220}$ leave each trigonometric error below $2^{-1160}$. The denominator is above $2^{-13}$. The two ratio errors are below $2^{-1128}$, including the subtraction formula and truncations. All retained inputs exceed 9. The powering tree with at most 451 factors, and the positive roots, give relative errors below $2^{-1114}$ for the two final scales. The program checks $G^2<2^{1062}$ when used. Consequently the final distances have absolute error below $2^{-47}$. This is smaller than the $10^{-12}$ rejection threshold even after including the analytic errors.

\start{Complete record for the extension}
\fref{The five rows below include both orderings of unequal minors. Each sign is tested separately.}
The two programs for the additional interval use different enumeration orders. The proof calculation starts with $s,r,I$ and solves for $m$. The cross-check starts with $m,I$ and factors $mI+pq$ by divisors, looking for $sr$. It solves the second angular congruence first and tests the first. Arithmetic in the second program uses a different scale, an arithmetic-geometric mean calculation of $\pi$ and a trigonometric doubling recurrence.
\[
\begin{array}{ccrrrr}
\toprule
 \text{Case}&(p,q)&\text{Coarse}&\text{Scale test passed}&\text{Signs}&\text{Second test}\\\midrule
 \text{Short}&(1,1)&2726&1859&3708&180\\
 \text{Ordinary}&(1,1)&955215&837303&1653616&188\\
 &(1,2)&138372&118772&237544&0\\
 &(2,1)&45369&38898&77796&0\\
 &(2,2)&45189&38413&76826&0\\\midrule
 \text{Total}&&1186871&1035245&2049490&368\\\bottomrule
\end{array}
\]
The column of signs is twice the number remaining after the additional complex-modulus test $2^{100}\le G\le2^{530}$. Of the signed cases, 2049122 failed the trace and the other 368 failed the second coefficient. The smallest distances in these two lists exceeded $3.22\cdot10^{-7}$ and $.00200$. The independent run matched all five rows, all 368 fallback tuples and the recorded floors of their second distances multiplied by $10^9$. The proof uses the fixed-point bounds of QM26. Agreement is a check on implementation.

\lh{Combined conclusion.} For an irreducible integral quartic $F$ with two real roots let $N$ count the integral columns $P$ with $|F(P)|=1$ modulo simultaneous negation. Assuming (16) for all these directions,
\[
                  \boxed{\log|D|\ge1000\quad\Longrightarrow\quad N\le4 .}
\]
These finite tests exhaust necessary data for a counterexample. They neither classify forms at smaller discriminants nor verify the external comparison. \hfill$\square$\par

\renewcommand{\HH}{\mathrm h}

\section*{Acknowledgements}
We gratefully acknowledge substantial assistance from OpenAI's ChatGPT and Anthropic's Claude (Fable) in developing arguments, looking for counterexamples, preparing and testing computations and revising the exposition. Separate sessions were used for independent checks. The authors are responsible for the mathematical claims and verification.

\section*{References and hypotheses}
\begingroup\small\setlength{\parskip}{.21em}
\linehead{\href{https://personal.math.ubc.ca/~bennett/B-Cubic.pdf}{[Ben]}} M. A. Bennett, \emph{On the representation of unity by
binary cubic forms}, Trans. Amer. Math. Soc. \textbf{353} (2001),
1507--1534.
\linehead{\href{https://doi.org/10.1007/BF02404100}{[Lj]}} W. Ljunggren, \emph{Einige Bemerkungen \"uber die
Darstellung ganzer Zahlen durch bin\"are kubische Formen mit positiver
Diskriminante}, Acta Math. \textbf{75} (1942), 1--21.
\linehead{\href{https://publi.math.unideb.hu/paper/601/download/10_5486_PMD_2000_2161.pdf}{[Mi]}} M. Mignotte, \emph{Peth\H{o}'s cubics},
Publ. Math. Debrecen \textbf{56} (2000), 481--505.
\linehead{\href{https://doi.org/10.4064/aa109-3-7}{[Wa]}} I. Wakabayashi, \emph{On a family of cubic Thue
equations with 5 solutions}, Acta Arith. \textbf{109} (2003), 285--298.
\linehead{\href{https://doi.org/10.5802/jtnb.587}{[Zi]}} V. Ziegler, \emph{Thomas' conjecture over function
fields}, J. Th\'eor. Nombres Bordeaux \textbf{19} (2007), 289--309.

\linehead{\href{https://link.springer.com/chapter/10.1007/BFb0086553}{[Pe]}} A. Peth\H{o}, \emph{On the representation of $1$ by binary cubic forms with positive discriminant}, in Number Theory (Ulm, 1987), Lecture Notes in Math. \textbf{1380}, Springer, 1989, 185--196.
\linehead{\href{https://doi.org/10.1006/jsco.1993.1021}{[Li]}} F. Lippok, \emph{On the representation of $1$ by binary cubic forms of positive discriminant}, J. Symbolic Comput. \textbf{15} (1993), 297--313.
\linehead{\href{https://doi.org/10.5802/jtnb.907}{[BG]}} M. A. Bennett and A. Ghadermarzi, \emph{Extremal families of cubic Thue equations}, J. Th\'eor. Nombres Bordeaux \textbf{27} (2015), 389--403. See (1.1)--(1.3), Theorems 1.1 and 1.2.
\linehead{\href{https://arxiv.org/abs/1108.2185}{[Ak]}} S. Akhtari, \emph{Upper bounds for the number of solutions to quartic Thue equations}, Int. J. Number Theory \textbf{8} (2012), 335--360.
\linehead{\href{https://arxiv.org/abs/0907.2097v1}{[ABP]}} A. Alvanos, Yu. Bilu and D. Poulakis, Characterizing algebraic curves with infinitely many integral points, arXiv:0907.2097v1 (13 July 2009).
\linehead{\href{https://arxiv.org/abs/1301.7168v1}{[BEG]}} A. B\'erczes, J.-H. Evertse and K. Gy\H{o}ry, \emph{Effective results for hyper- and superelliptic equations over number fields}, arXiv:1301.7168v1 (30 January 2013), Theorem~2.2, (2.6).
\linehead{\href{https://arxiv.org/abs/2612.21151v1}{[C]}} G. V. Chudnovsky, The number of solutions of Thue equations of large discriminant, arXiv:2612.21151v1 (13 December 2026).
\linehead{[Eight]} G. V. Chudnovsky, Cubic Thue equations $F(x,y)=1$. At most five solutions for large discriminant and at most eight with one exception, \href{https://arxiv.org/abs/2612.29186v1}{arXiv:2612.29186v1} (17 December 2026).

\linehead{[J]} OpenAI, \emph{math}, 14 December 2026 update, Lean source revision\newline
\href{https://github.com/openai/math/tree/d8a83e95f2784780115951f4e26343f0de305676/lean}{\texttt{d8a83e95f2784780115951f4e26343f0de305676}},
Lean 4.34.1. See C.E and QS2--QS4 for the single-band spectral inequality and its applications.
\linehead{[R]} OpenAI, \emph{math}, 12 December 2026 update, reported Lean source revision\newline
\href{https://github.com/openai/math/commit/0a7d702ba75db81ba09de7600adeefcd637588c1}{\texttt{0a7d702ba75db81ba09de7600adeefcd637588c1}}.
See T1 and T10 for \texttt{log\_radical\_bound} and the source records.
\linehead{\href{https://github.com/openai/math/blob/d8a83e95f2784780115951f4e26343f0de305676/preprints/Absolute-spectral-height-inequalities-on-the-projective-line-December-14-2026/paper.pdf}{[H]}} OpenAI, \emph{Absolute spectral height inequalities on the projective line}, supplied manuscript dated 14 December 2026. Section 2.1, (2.2)--(2.4), (2.7), Lemma 2.4 and Theorem 3.3 on pp.~7--13 and 18. Q3 states the additional comparison assumed for the conditional refinement.

\linehead{\href{https://github.com/openai/math/blob/d8a83e95f2784780115951f4e26343f0de305676/preprints/Beals-conjecture-and-primes-of-order-three-December-14-2026/paper.pdf}{[B]}} OpenAI, \emph{Beal's conjecture and primes of order three}, supplied manuscript dated 14 December 2026. Compare Lemma 4.1, pp.~17--18, with the local estimates proved for jets in C.E. We use no conclusion about solutions of Beal's equation.

\linehead{\href{https://github.com/openai/math/blob/d8a83e95f2784780115951f4e26343f0de305676/preprints/Simultaneous-adelic-comparison-and-arithmetic-tensor-geometry-December-14-2026/paper.pdf}{[A]}} OpenAI, \emph{Simultaneous adelic comparison and arithmetic tensor geometry}, supplied manuscript dated 14 December 2026. For the two-level comparison discussed in Q3 see also [H].

\linehead{[S]} D. V. Chudnovsky and G. V. Chudnovsky, \emph{Cubic Thue equations $F(x,y)=1$. At most six solutions with one exception}, \href{https://arxiv.org/abs/2612.33537v1}{arXiv:2612.33537v1} (20 December 2026). We use the paired-start and uniform height results with their stated hypotheses. C.A reproduces the former.
\linehead{Classical facts.}
Apart from elementary algebra and real inequalities, the proof uses the Minkowski convex body theorem, Pick's theorem, the continued fraction criterion of Legendre, the index formula by the greatest common divisor of minors, the product formula for projective heights, and standard local field facts on Hensel lifting, Newton polygons and totally ramified extensions. The programs use directed rounding by MPFR and exact integer arithmetic.
\endgroup
\end{document}